\documentclass[oneside,reqno,a4paper,11pt]{amsart}
\usepackage{amsfonts}
\usepackage{amsmath,amsfonts,amssymb}
\usepackage{float}
\usepackage{cite}
\usepackage[bookmarks=true, colorlinks, citecolor=blue, 
linkcolor=blue]{hyperref}
\usepackage{latexsym, amscd, epsfig}
\usepackage{CJK,bbm,color,soul,supertabular,longtable,verbatim}
\usepackage[warning, easyold,math]{easyeqn}
\usepackage{hypernat}
\usepackage{graphicx}
\usepackage{color}
\usepackage{latexsym, amsfonts,mathrsfs, amsmath, amssymb, amscd, epsfig}
\usepackage{mathrsfs}
\usepackage{esint}
\usepackage{amsthm}
\usepackage{epstopdf}
\usepackage{multicol}
\usepackage{geometry}
\usepackage{subcaption}
\newtheorem {theorem}{Theorem}[section]
\newtheorem {lemma}[theorem]{{\bf Lemma}}
\newtheorem {corollary}[theorem]{{\bf Corollary}}

\newtheorem {proposition}[theorem]{{\bf Proposition}}
\theoremstyle{remark}
\newtheorem {remark}{{\bf Remark}}[section]

\theoremstyle{definition}
\newtheorem {definition}{{\bf Definition}}[section]
\theoremstyle{plain} \numberwithin {equation}{section}

\everymath{\displaystyle}

\def\R{{\mathbb{R}}}

\def\ba{\begin{array}}
\def\ea{\end{array}}
\def\be{\begin{equation}}
\def\ee{\end{equation}}
\def\tr{\text{Tr}}
\def\bes{\begin{mysubequations}}
\def\ees{\end{mysubequations}}
\def\osc{\text{osc}}

\def\Div{\text{div}}

\newcommand{\norms}[1]{ \left\vert #1 \right\vert}
\newcommand{\Norm}[1]{\left\Vert #1 \right\Vert}
\newcommand{\set}[1]{ \left\{#1\right\} }

\newcommand{\ch}[1]{ \left(   #1   \right)}
\begin{document}
\vspace{1cm}
\title[Two phase quasilinear free boundary]{Regularity and classification for a two-phase quasilinear Bernoulli free boundary problem$^\dag$}
\author[Bo Chen,\ \ Ruicen He,\ \ Yongfu Wang,]{ $\text{BO CHEN}^{1}$,\ \ $\text{RUICEN HE}^{2}$, \ \
$\text{YONGFU WANG}^{3,*}$}
\thanks {Y. Wang is supported by National Natural Science Foundation of China (Grant Nos. 12671280, 12171394, 12371210), and Natural Science Foundation of Sichuan Province (Grant Nos. 2025ZNSFSC0069, 2025ZYD0157).}
\thanks{ E-Mail: bochenmath@outlook.com\textsuperscript{1}\ \ heruicen1026@163.com\textsuperscript{2}\ \ wangyf@swufe.edu.cn\textsuperscript{3} } 
\thanks{${}^*$Corresponding author.}

\maketitle

\begin{center}
 School of Mathematics, Southwestern University of Finance and Economics,\\ Chengdu 611130, P. R. China.
\end{center}

\begin{abstract}
This paper investigates the regularity of the two-phase quasilinear Bernoulli elliptic free boundary problem. We first prove a partial boundary Harnack inequality at two-phase free boundary points. It gives a uniform decay of the flatness at such points, and hence the \(C^{1,\eta}\) regularity of the flat part of the free boundary. A dichotomy argument then yields the local Lipschitz regularity of minimizers, without any monotonicity formula. Using a quadratic improvement of flatness, we prove a global classification theorem: a globally Lipschitz minimizer in \(\mathbb R^d\) with the origin as a two-phase point and a zero set of measure zero is a two-plane solution, with slopes bounded below by the corresponding Bernoulli constants and satisfying the same Bernoulli relation. Consequently, each phase boundary is a \(C^{1,\eta}\) graph near any two-phase
point where the zero phase has vanishing lower density. In particular, the
interior two-phase free boundary is locally a \(C^{1,\eta}\) hypersurface.
This interior regularity result extends the work of Alt, Caffarelli and
Friedman [\textit{Trans. Amer. Math. Soc.}, \textbf{282}, 1984;
\textit{Ann. Scuola Norm. Sup. Pisa Cl. Sci. (4)}, \textbf{11}, 1984]
to the two-phase quasilinear setting. The proofs combine linear and quadratic improvement of flatness, which give uniform flat decay at two-phase points, with a linear dichotomy and a nonlinear dichotomy.
\end{abstract}

\begin{center}
\begin{minipage}{5.5in}

\

\end{minipage}
\end{center}
\setcounter{tocdepth}{2}
\tableofcontents

\section{Introduction and main results}
\subsection{Introduction}
In this paper, we study a two-phase quasilinear Bernoulli elliptic free boundary problem associated with the functional
\begin{equation}\label{tp-f}
 J_{tp}(v,D) := \int_{D} F(|\nabla v|^2)+ \Lambda(\lambda^2_{+}) \chi_{\{v>0\}} + \Lambda(\lambda^2_{-} )\chi_{\{v < 0\}} \ dx, \tag{$J_{tp}$}
\end{equation}
considered in the admissible class
\[
K = \bigl\{ v \in L_{loc}^1(D) \ | \ \nabla v \in L^2(D),\ v = g \text{ on } \partial D\bigr\},
\]
where \(D \subset \mathbb{R}^d \ (d \ge 2)\) is a domain, not necessarily bounded, with nonempty locally Lipschitz boundary. The boundary value \(g\) satisfies \( g \in L_{loc}^1(D) \cap L^{\infty}(D), \ \nabla g \in L^2 (D) \). 
The constants \(\lambda_+>\lambda_->0\) are fixed, and
\[
\Lambda(t):= 2t F^{\prime}(t) - F(t).
\]

Throughout the paper we assume that \(F \in C^{2,1}[0,+\infty)\) is convex on \((0,+\infty)\) and satisfies
\begin{equation}\label{F-condition}
 F(0)=0, \qquad c_0 \leq F^{\prime}(t) \leq C_0,\qquad  0 \leq  F^{\prime \prime}(t) \leq \frac{C_0}{1+t},
\end{equation}
for some constants \(c_0,C_0 >0\). We also assume that
\begin{equation}\label{F-cd-2}
  t \Lambda^{\prime}(t)\ \text{is non-decreasing on } [0,+\infty).
\end{equation}

Next, we give the definition of the local minimizer.

\begin{definition}
A function $u\in H^1_{\mathrm{loc}}(D)$ is a \textbf{local minimizer}
of \eqref{tp-f} if
\[
J_{tp}(u,E)\le J_{tp}(v,E)
\]
for every bounded open set $E\subset  \subset D$ and every
$v-u\in H^1_0(E)$.
\end{definition}

Set
\begin{equation}\label{eq:flux-operator-notation}
A(p):=F'(|p|^2)p,
\qquad
DA(p)=F'(|p|^2)I+2F''(|p|^2)p\otimes p,
\end{equation}
and
\begin{equation}\label{eq:coefficient-matrix-notation}
a_{ij}(p):=\partial_{p_j}A_i(p)
=F'(|p|^2)\delta_{ij}+2F''(|p|^2)p_ip_j.
\end{equation}
The corresponding quasilinear operator is
\begin{equation}\label{eq:quasilinear-operator-notation}
\mathcal Q u:=\operatorname{div}A(\nabla u)
=a_{ij}(\nabla u)\partial_{ij}^2u,
\end{equation}
where the last identity holds for smooth functions.
Condition~\eqref{F-condition} gives
\begin{equation}\label{ellptic-cd}
c_0|\xi|^2\le DA(p)\xi\cdot\xi\le3C_0|\xi|^2
\qquad\text{for all }p,\xi\in\mathbb R^d.
\end{equation}
Thus $\mathcal Q$ is uniformly elliptic. Moreover,
\[
\Lambda'(t)=F'(t)+2tF''(t)\ge c_0,
\]
so $\Lambda$ is strictly increasing.

We now list some definitions of the free boundaries used in this paper:
\begin{enumerate}
\item $\Omega_u^+ :=\{u>0\}\cap D$ denotes the positive phase of the minimizer $u$.
\item $\Omega_u^- :=\{u<0\}\cap D$ denotes the negative phase of the minimizer $u$.
\item $\Gamma(u) := \partial \Omega_u^+ \cup \partial \Omega_u^- $ denotes the free boundary of the minimizer $u$.
\item $\Gamma_{tp}(u) := \partial \Omega_u^+ \cap \partial \Omega_u^- $ denotes the set of two-phase points of the free boundary $\Gamma(u)$.
\item $\Gamma_{op}^+(u) := \partial \Omega_u^+ \setminus \partial \Omega_u^-$ and $\Gamma_{op}^-(u) :=\partial \Omega_u^- \setminus \partial \Omega_u^+$ denote the positive-phase points and negative-phase points of the free boundary \(\Gamma(u)\), respectively.  
\item We decompose the set \(\Gamma_{tp}\) into interior two-phase points $\Gamma_{tp}^{\text{int}}$ and branch two-phase points \(\Gamma_{tp}^{\text{br}}\). If there exists some \(r>0\) such that \(|B_r(x_0) \cap \{u = 0\}| = 0\), we say $x_0 \in \Gamma_{tp}^{int}$. If for every \(r>0\), \(|B_r(x_0) \cap \{u = 0\}| > 0\), we say $x_0 \in \Gamma_{tp}^{br}$.
\end{enumerate}
The boundaries \(\partial\Omega_u^\pm\) are understood
relative to \(D\), that is, \(\partial\Omega_u^\pm:=\partial\Omega_u^\pm\cap D\).

In the weak sense, any minimizer \(u\) satisfies the following system of equations:
\begin{equation}\label{free-probelm}
  \left\{   
  \begin{array}{ll}
   \mathcal{Q}u =0, \quad &\text{in } \ \Omega_u^+ \cup \Omega_u^-, \\
  \Lambda( \norms{\nabla u^+}^2) -\Lambda(\norms{\nabla u^-}^2) = \Lambda(\lambda_+^2) -\Lambda(\lambda_-^2), \quad & \text{on} \  \Gamma_{tp}(u), \\
    \norms{\nabla u^+} \geq \lambda_+ ,\   \norms{\nabla u^-} \geq \lambda_-, \quad &\text{on} \ \Gamma_{tp}(u),\\
 \norms{\nabla u^+} = \lambda_+, \quad &\text{on} \  \Gamma_{op}^+(u),\\
 \norms{\nabla u^-} = \lambda_-, \quad &\text{on} \  \Gamma_{op}^-(u),\\
  \end{array}
  \right.
\end{equation}
Here \(u^+ := \max\{u, 0\}, \
u^- := \max\{-u, 0\}\).

Next, we give the definition of a two-plane solution.
\begin{definition}
Let $e\in\mathbb S^{d-1}$ and let $\alpha,\beta>0$ satisfy
\[
\alpha\ge\lambda_+,\qquad
\beta\ge\lambda_-,\qquad
\Lambda(\alpha^2)-\Lambda(\beta^2)
=\Lambda(\lambda_+^2)-\Lambda(\lambda_-^2).
\]
Then
\[
H_{\alpha,e}(x):=\alpha(x\cdot e)^+-\beta(x\cdot e)^-
\]
is called a \textbf{two-plane solution} of \eqref{free-probelm}.
Since $\Lambda$ is strictly increasing, $\beta$ is uniquely determined by $\alpha$.
\end{definition}

For later use, we introduce the linearized operators.
For $\gamma>0$, set
\begin{equation}\label{eq:frozen-linearized-notation}
\begin{aligned}
T_\gamma&:=F'(\gamma^2),\qquad
N_\gamma:=F'(\gamma^2)+2\gamma^2F''(\gamma^2),\qquad
B_\gamma:=2\gamma^2\Lambda'(\gamma^2),\\
\mathcal L_\gamma\phi
&:=a_{ij}(\gamma e_d)\partial_{ij}^2\phi
=F'(\gamma^2)\Delta\phi
+2\gamma^2F''(\gamma^2)\partial_{dd}\phi.
\end{aligned}
\end{equation}
In particular, condition \eqref{F-condition} implies
\[
c_0\le T_\gamma\le C_0,
\qquad
c_0\le N_\gamma\le 3C_0
\qquad\text{for every }\gamma>0.
\]

Bernoulli elliptic free boundary problems arise in jet and cavity flows;
see \cite{alt_axially_1983,alt_jets_1984,alt_jets_1984-1,alt_compressible_1985}.
For the one-phase problem with quadratic Dirichlet energy,
Alt and Caffarelli \cite{alt_existence_1981} established the basic existence and regularity theory.
Caffarelli developed the regularity theory for Lipschitz and flat free boundaries in
\cite{caffarelli_harnack_1987,caffarelli_harnack_1988,caffarelli_harnack_1989}. Further details can be found in \cite{caffarelli_geometric_2005,velichkov_regularity_2023}.

The variational study of two-phase Bernoulli problems goes back to
Alt, Caffarelli and Friedman \cite{alt_variational_1984}. They introduced the
monotonicity formula now named after them, used it to prove the Lipschitz
continuity of minimizers, established the jump condition for \(|\nabla u|^2\)
across the free boundary, and showed that the free boundary is \(C^1\) in
dimension two. De Silva, Ferrari and Salsa \cite{de_silva_two-phase_2014,silva_two-phase_2017}
developed flatness and linearization arguments for two-phase problems with distributed sources, where the equation carries a nonzero right-hand side.
Their formulation uses $\partial\{u>0\}$ as the free boundary and $\{u\le0\}^\circ$ as the negative phase.
De Philippis, Spolaor and Velichkov
\cite{de_philippis_regularity_2021}
proved regularity near every two-phase point of a minimizer of the classical two-phase functional, in any dimension \(d\geq 2\). While the regularity at interior two-phase points was already known, their main contribution was to establish regularity at branch points.

For one-phase problems with the $p$-Laplace operator, 
regularity results were obtained in
\cite{danielli_minimum_2005,danielli_full_2006,petrosyan_full_2008}.
Bayrami and Fotouhi \cite{bayrami_regularity_2024}
proved flatness improvement and local Lipschitz regularity for the two-phase $p$-Laplace problem, including the analysis of branch points.
For one-phase quasilinear problems arising in compressible flow, Alt, Caffarelli, and Friedman \cite{alt_free_1984} established the Lipschitz regularity of minimizers and the regularity of flat free boundaries. Further results for nonlinear one-phase energies were obtained in \cite{karakhanyan_full_2021}.

Global classification results give another  route to local free boundary regularity. In \cite{de_silva_savin_global_2019}, De Silva and Savin classified global Lipschitz solutions for a class of nonlinear two-phase free boundary problems. The proof uses quadratic improvement of flatness and a nonlinear dichotomy. Bayrami and Fotouhi \cite[Theorems~1.1--1.2]{bayrami-aminlouee_global_2023} adapted this approach to the two-phase $p$-Laplace free boundary problem.  Moreover, our  classification requires global minimality and a zero set of measure zero, while our local regularity criterion is vanishing lower density of the zero phase at a two-phase point.

We study the regularity of quasilinear two-phase free boundary problems. Combining the improvement of flatness with the global classification theorem, we prove that two-phase boundaries are regular near every interior two-phase point. This extends the one-phase quasilinear theory of \cite{alt_free_1984} to the two-phase setting. We prove it here for the quasilinear operator \(\mathcal Q\), where the Bernoulli condition is given by \(\Lambda\); in the quasilinear setting, neither the ACF monotonicity formula \cite{alt_variational_1984} nor the Weiss monotonicity formula \cite{weiss_partial_1999} is available. The flatness result also applies at branch points. At an interior two-phase point the classification theorem gives flatness at a small scale; at branch points, however, the $C^{1,1/2}$ regularity of the two-membrane problem does not provide the quadratic approximation on which the classification argument relies.
In \cite{de_philippis_regularity_2021}, the Weiss monotonicity formula shows that every blow-up limit at a two-phase point, including a branch point, is a two-plane solution.

Compared with \cite{bayrami_regularity_2024}, the scheme is similar at the level of flatness improvement and linearized transmission arguments.
The operator here is not the \(p\)-Laplacian.
The energy density is \(F(|\nabla u|^2)\), and the free boundary condition is given by \(\Lambda\).
Since \(F(|\nabla u|^2)\) need not be homogeneous, we refine the method of \cite{bayrami_regularity_2024} and introduce a new quasilinear blow-up construction; see Lemma~\ref{new functional}.
This construction gives the viscosity free boundary condition and the Lipschitz continuity of minimizers. In the classical ACF paper, the monotonicity of the ACF energy is exactly the tool that gives the Lipschitz continuity of minimizers. Without Lipschitz continuity, even the viscosity free boundary condition is hard to establish.

For the two-phase \(p\)-Laplacian, Bayrami and Fotouhi \cite{bayrami_regularity_2024} combined a blow-up method with a dichotomy argument to prove the viscosity free boundary condition and the Lipschitz continuity of minimizers, thus replacing the missing monotonicity formula.
Their method, however, relies on the homogeneity of the \(p\)-Laplace energy. For the $p$-Laplace operator, Lewis and Nystr\"om proved that Lipschitz free
boundaries are $C^{1,\gamma}$~\cite{lewis_nystrom_lipschitz_2010} and that flat
free boundaries are regular~\cite{lewis_nystrom_flat_2012}, while Dipierro and
Karakhanyan~\cite{dipierro_karakhanyan_2018} established the local Lipschitz
regularity of minimizers and a stratification of the free boundary for the
two-phase variational problem.

For the regularity of the free boundary we follow \cite{de_silva_savin_global_2019,bayrami-aminlouee_global_2023}: a quadratic improvement of flatness gives the uniform flat decay, and a nonlinear dichotomy then yields the conclusions.
Both steps must be adapted to the non-homogeneity of \(F\).

\subsection{Main results}
We first prove a flatness criterion for $C^{1,\eta}$ regularity at two-phase points.
We then establish local Lipschitz continuity of minimizers.
Our classification theorem concerns globally Lipschitz minimizers whose zero set has measure zero.
As a consequence, we obtain regularity  near any two-phase
point where the zero phase has vanishing lower density.

\begin{theorem}[Flatness implies $C^{1,\eta}$ regularity]\label{flat-reg}
Let \(B_1\subset D\) and $u : D \to \mathbb{R}$ be a local minimizer of the functional \eqref{tp-f} in $D$, where $F \in C^{2,1}[0,+\infty)$ satisfies \eqref{F-condition} and \eqref{F-cd-2}, and suppose that $0 \in \Gamma_{tp}$. Given any constant $L_1>0$, there exists \(\varepsilon_1=\varepsilon_1(d,c_0,C_0,\lambda_\pm,L_1,F)>0\) such that the following holds.

Assume that there exist a unit vector \(e\in\mathbb{S}^{d-1}\) and a constant \(\alpha\) with \(\lambda_+ \leq \alpha \le L_1\),
such that
\begin{equation}\label{flat-condition-1}
  \| u - H_{\alpha, e} \|_{L^{\infty}(B_1)} \le \varepsilon_1.
\end{equation}
Then there exists \(r_0>0\) such that, for some \(\eta>0\), the free boundary \(\partial\Omega_{u}^{\pm}\cap B_{r_0}\) is the graph of a \(C^{1,\eta}\) function.
\end{theorem}

\begin{remark}
Under the assumptions of Theorem~\ref{flat-reg}, suppose
in addition that \(0\in\Gamma_{tp}^{\mathrm{int}}\).
We decrease \(r_0\) if necessary. Then
\[ \partial\Omega_u^+\cap B_{r_0} = \partial\Omega_u^-\cap B_{r_0} = \Gamma_{tp}^{\mathrm{int}}\cap B_{r_0}. \]
Under our assumptions on \(F\), the higher regularity argument in \cite{kinderlehrer_regularity_1978} shows that this hypersurface is \(C^{2,\alpha}\) for some \(\alpha\in(0,1)\).
\end{remark}

Our second result gives the Lipschitz regularity of minimizers.

\begin{theorem}[Lipschitz regularity]\label{thm:lipschitz-regularity}
Let \(u:D\to\mathbb{R}\) be a local minimizer of the functional \eqref{tp-f} in \(D\), where $F \in C^{2,1}[0,+\infty)$ satisfies \eqref{F-condition} and \eqref{F-cd-2}. Then \(u\) is locally Lipschitz continuous in \(D\).
\end{theorem}

 The proof of Theorem~\ref{thm:lipschitz-regularity} does not use monotonicity formula. The Lipschitz estimate gives compactness for the first-order rescalings used in the blow-up arguments below. It is the quasilinear analogue of the Lipschitz bounds for the classical Bernoulli problem and for \(p\)-growth energies.

Theorem~\ref{thm:lipschitz-regularity} gives blow-up limits along subsequences. For \(x_0\in \Gamma(u)\) and \(r>0\), set
\[
u_{x_0,r}(x):=\frac{u(x_0+rx)}{r}.
\]
Then for every sequence \(r_k\downarrow 0\), there exists a subsequence, still denoted by \(u_{x_0, r_k}\), and a function \(u_0:\mathbb{R}^d\to\mathbb{R}\) such that
\[
u_{x_0,r_k}\to u_0, \qquad \text{locally uniformly in }\mathbb{R}^d.
\]
We call \(u_0\) a \textbf{blow-up limit} of \(u\) at \(x_0\).

Suppose that \(u_0\) is a blow-up limit of \(u \) at \(x_0\) and that \(u_0\) is a two-plane solution of \eqref{free-probelm}. By the convergence of the blow-up sequence, \(u_{x_0,r_k}\) satisfies the flatness assumption of Theorem~\ref{flat-reg} for all sufficiently large \(k\). Hence, the free boundary is \(C^{1,\eta}\) near \(x_0\).

We next define regular points in terms of blow-up limits.

\begin{definition}\label{def:reg-free-boundary}
Let \(x_0 \in \Gamma(u)\). We say that \(x_0\) is a \textbf{regular point} if there exists a blow-up limit \(u_0\) of \(u\) at \(x_0\) such that
\[
u_0(x)=H_{\alpha,e}(x)\qquad \text{for all }x\in\mathbb{R}^d.
\]
The set of all regular points is denoted by
\[
\operatorname{Reg}(\Gamma(u)):=\{x_0\in \Gamma(u): x_0 \text{ is a regular point}\}.
\]
\end{definition}

By Theorem~\ref{flat-reg}, a single two-plane blow-up limit at
$x_0\in\Gamma_{\mathrm{tp}}(u)$ suffices for regularity. At an interior two-phase point,
every blow-up limit satisfies the hypotheses of Theorem~\ref{thm:classification-global-solutions}
by Lemma~\ref{lem:interior-blowup-zero-phase} and Corollary~\ref{cor:interior-two-phase-blowup-limit}.  Two-phase singular perturbation problems for the $p$-Laplacian,
which converge to Bernoulli-type free boundary problems,
were studied in \cite{karakhanyan_singular_2021}.
 The following classification theorem is used to prove Theorem \ref{thm:ref-inter}.
 
\begin{theorem}[Classification of Lipschitz global minimizers]
\label{thm:classification-global-solutions}
Let \(u:\mathbb R^d\to\mathbb R\) be a globally Lipschitz minimizer of \eqref{tp-f}, that is, a local minimizer in every ball
in \(\mathbb R^d\). Assume that
\[
0\in\Gamma_{tp}(u),
\qquad
|B_R\cap\{u=0\}|=0
\quad\text{for every }R>0,
\]
and $F \in C^{2,1}[0,+\infty)$ satisfies \eqref{F-condition} and \eqref{F-cd-2}. Then \(u\) is a two-plane solution. More precisely, there exist
\(e\in\mathbb S^{d-1}\) and constants \(\alpha\ge\lambda_+,
\beta\ge\lambda_-\) such that
\[
u(x)=H_{\alpha,e}(x)
=\alpha(x\cdot e)^+-\beta(x\cdot e)^-
\qquad\text{for every }x\in\mathbb R^d,
\]
and
\[
\Lambda(\alpha^2)-\Lambda(\beta^2)
=
\Lambda(\lambda_+^2)-\Lambda(\lambda_-^2).
\]
\end{theorem}
Combining Theorems \ref{flat-reg} and~\ref{thm:classification-global-solutions}, we obtain the following local regularity results.
\begin{theorem}[Regularity at two-phase points]
\label{thm:ref-inter}
Suppose that \(F\in C^{2,1}[0,+\infty)\) satisfies
\eqref{F-condition} and \eqref{F-cd-2}, and let \(u\) be a local minimizer
of \eqref{tp-f} in \(D\subset\mathbb R^d\). If \(x_0\in\Gamma_{\mathrm{tp}}(u)\) satisfies
\[
  \liminf_{r\downarrow0}
  \frac{|B_r(x_0)\cap\{u=0\}|}{|B_r|}=0,
\]
then there exist \(r_0>0\) and \(\eta\in(0,1)\), \(\partial\Omega_u^{\pm}\cap B_{r_0}(x_0)\)
is the graph of a \(C^{1,\eta}\) graph. In particular,
\(\Gamma_{tp}^{\mathrm{int}}(u)\) is locally a \(C^{1,\eta}\) hypersurface.
\end{theorem}

\begin{remark}
If \(x_0\in\Gamma_{\mathrm{tp}}^{\mathrm{int}}(u)\), one has
\(|B_r(x_0)\cap\{u=0\}|=0\) for all sufficiently small \(r>0\).
It follows from Theorem~\ref{thm:ref-inter} and Lemma~\ref{lem:interior-two-phase-local-purity} that \(\Gamma_{\mathrm{tp}}^{\mathrm{int}}(u)\)
is locally a \(C^{1,\eta}\) hypersurface.
\end{remark}

\subsection{Strategy of the proof}

We follow the flatness scheme, but we must rebuild each of its ingredients for the operator \(\mathcal Q\). We first prove the basic estimates for minimizers and a rescaling lemma. We then linearize the free boundary condition at a two-phase point and get the improvement of flatness from the limiting problem. Instead of a monotonicity formula, we use a dichotomy to prove that minimizers are locally Lipschitz, and then run the blow-up analysis. In the last part we replace the linear approximation by a quadratic one and classify global minimizers.

\textbf{Step 1: basic estimates and a rescaling lemma.}
In Section 2 we compare a minimizer with solutions of \(\mathcal Q v=0\) on small balls. The energy gap controls \(\nabla(u-v)\), and an interior gradient estimate for \(v\) then gives H\"older continuity of \(u\). A radial barrier built from the inverse of \(q\mapsto qF'(q^2)\) gives the matching nondegeneracy. These two bounds use only \eqref{F-condition}, so they survive rescaling. Since \(F\) need not be homogeneous, the normalization in Lemma~\ref{new functional} changes the energy density. Lemma \ref{new functional} tracks the rescaled integrand \(F(\sigma^2t)/\sigma^2\) as \(\sigma\to\infty\) and shows that it tends to a linear function, with the same ellipticity constants at every scale. The limit of a rescaled sequence is therefore harmonic. We use this in the contradiction arguments below. Combining it with the nondegeneracy, we get comparable linear growth of the two phases at a two-phase point, and then the free boundary condition in the viscosity sense.

\textbf{Step 2: linearization and improvement of flatness.}
In Section 3 we subtract a two-plane solution from a nearly flat minimizer and divide by the flatness, with a different normalization in each phase. We choose the normalization so that the limiting transmission condition involves the coefficients \(B_\gamma\) of \eqref{eq:frozen-linearized-notation}. Two partial boundary Harnack inequalities give the compactness of this sequence. Its limit solves a transmission problem when \((\alpha_k-\lambda_+)/\varepsilon_k\to\infty\) and a two-membrane problem when this ratio stays bounded; here \(\varepsilon_k\) is the flatness. The two limiting problems have different regularity: the first has a quadratic expansion, the second only an expansion of order \(3/2\). We therefore split the argument by the size of \(\alpha-\lambda_+\) compared with the flatness, and get the improvement of flatness in both cases. Iteration gives a unique blow-up limit at each two-phase point of the flat region, together with H\"older dependence of its slope and normal. This proves Theorem \ref{flat-reg}.

\textbf{Step 3: Lipschitz continuity by a dichotomy.}
In Section 4 we show that at some fixed scale a minimizer either decays by a factor, or is flat enough for Step 2 to apply. We argue by contradiction. If both alternatives fail, the rescaling of Lemma \ref{new functional} gives a harmonic limit, and its gradient at the origin selects one of the two cases. Iterating the first alternative gives linear growth, and the second gives a Lipschitz bound directly, so Theorem \ref{thm:lipschitz-regularity} follows. A density estimate for the zero phase excludes one-phase points near an interior two-phase point. Every blow-up limit at such a point satisfies the hypotheses of Theorem~\ref{thm:ref-inter}.

\textbf{Step 4: quadratic approximation.}
In Section 5 we replace the two-plane profiles by piecewise quadratic ones, built from a symmetric matrix \(M\) and a direction \(\nu\) with \(M\nu=0\) and \(\operatorname{tr}M=0\). The two constraints make the first-order terms in \(M\) vanish in the phase equations, and the rotations used in the iteration preserve the constraints. We build explicit comparison functions with strict inequalities in both phases and a strict Bernoulli jump. A Harnack-type reduction of oscillation and a compactness argument then give the quadratic improvement of flatness. The sliding comparison uses the monotonicity of \(t\Lambda'(t)\) in \eqref{F-cd-2}.

\textbf{Step 5: dichotomy with a fixed slope, and classification.}
In Section 6 we keep the positive slope fixed and prove that either the gradient trace at the origin has a quantitative deficit, or the quadratic flatness improves. In Section 7 we use a stopping-time argument to propagate a near-maximal axial gradient to all scales. We use the dichotomy above at only finitely many scales, and the quadratic iteration afterwards. Together with the rigidity of half-space solutions and the Bernoulli relation for the maximal phase gradients, this identifies the normalized minimizer as a two-plane solution and proves Theorem \ref{thm:classification-global-solutions}. Applying it to a blow-up selected by the density hypothesis and then using
Theorem \ref{flat-reg} gives Theorem \ref{thm:ref-inter}.

In light of the difficulties outlined earlier, three points deserve emphasis. The rescaling argument in Lemma~\ref{new functional}, combined with the dichotomy in Section 4, allows us to establish the local Lipschitz continuity of minimizers without using any monotonicity formula. The possible non-homogeneity of \(F\) is handled by tracking the rescaled integrand and establishing uniform ellipticity and uniform improvement of flatness for slopes bounded away from zero and infinity. In Theorem~\ref{thm:ref-inter}, the quadratic argument enters through the classification
of the selected blow-up limit, for which the origin is an interior
two-phase point.

The paper is organized as follows. In Section 2, we establish the basic properties of minimizers. In Section 3, we prove the flatness-improvement theorem and deduce Theorem~\ref{flat-reg}. In Section 4, we obtain the local Lipschitz regularity of minimizers, which implies Theorem~\ref{thm:lipschitz-regularity}. In Section 5, we replace the linear flatness improvement of Section 3 by a quadratic approximation scheme in pure two-phase neighborhoods, and obtain a higher-order version of the flatness improvement. In Section 6, we establish the nonlinear dichotomy. In Section 7, wwe prove the global classification theorem (Theorems~\ref{thm:classification-global-solutions}) and deduce Theorem~\ref{thm:ref-inter}. In Section 8, we prove the auxiliary lemmas used in the paper.

\section{Basic properties of the minimizer}

In this section, we collect some basic properties of minimizers of \eqref{tp-f}. 

\begin{lemma}
\label{lem:existence-local-minimizer}
If \(J_{tp}(g) < \infty\), then there exists a function $u\in K$ that is a  minimizer of  \eqref{tp-f}. Moreover, \(u\) satisfies 
\[
\left\{ 
\begin{array}{ll}
    \mathcal Q u=0, & \text{in} \quad \Omega_u^+\cup \Omega_u^-,\\
    \mathcal Q u^\pm \geq 0, & \text{in} \quad D,\\
    \norm{u}_{L^{\infty}(D)} \leq \norm{g}_{L^{\infty}(D)}.
  \end{array} 
  \right.
  \]
\end{lemma}

\begin{proof}
Firstly, the existence of the minimizer \(u\) of the functional \eqref{tp-f} can be obtained by convexity of \(F\) by a standard argument. See \cite{alt_free_1984,alt_variational_1984} for the details. For any \(t > 0\) and \(\varphi \in C^{1}_0 (\Omega^+_u) \), comparing the values of the functional at \(u\) and \(u+t\varphi\), we find that \( \mathcal{Q}u = 0 \) in \( \Omega^+_u \) in the sense of distributions. And \( \mathcal{Q}u = 0 \) in \( \Omega^-_u \) is analogous. 

Next, we prove that \(\mathcal{Q}u^\pm \geq 0\) in \(D\). Fix \(B_r\subset\subset D\) and take \(\varphi\in C_c^\infty(B_r)\) with \(\varphi\geq0\). For every \(t>0\), define \(V_t=(u^+-t\varphi)^+-u^-\).
The minimality of \(u\) implies that
\begin{equation*}
    \int_{{B_r}\cap \{u>t\varphi\}} \left(F\left(|\nabla V_t|^2\right) - F\left(|\nabla u|^2\right) \right) dx \geq \int_{B_r \cap \{t\varphi\geq u>0\}} \left(F\left(|\nabla u|^2\right)+ \Lambda(\lambda_+^2)\right) dx \geq 0.
\end{equation*}
Since \(t>0\) and \(F\) is convex on \((0,+\infty)\), we have 
\[
0\leq \int_{B_r} \frac{\left(F\left(|\nabla V_t|^2\right) - F\left(|\nabla u|^2\right) \right)\chi_{\{u>t\varphi\}}}{t} dx \leq \int_{B_r} -2F'\left(|\nabla V_t|^2\right)\nabla V_t \cdot \nabla \varphi \chi_{\{u>t\varphi\}} dx.
\]
Letting $t\to0^+$, we obtain
 \(t\to 0^+\), we have
\[
    \int_{D} F'\left(|\nabla u^+|^2\right)\nabla u^+ \cdot \nabla \varphi dx \leq 0,
\]
which gives \(\mathcal{Q}u^+ \geq 0\) in \(D\). The proof for \( \mathcal{Q}u^- \geq 0 \) in \( D \) is similar.  

Finally, we prove \(\|u\|_{L^\infty(D)} \leq \|g\|_{L^\infty(D)}\). Set \(M:=\|g\|_{L^\infty(D)}\) and \(M_\varepsilon:=M+\varepsilon>0\) for the fixed $\varepsilon>0$.
Define \(u_\varepsilon:=T_{M_\varepsilon}(u)\), where
\[
T_{M_\varepsilon}(s)
:=
\max\{-M_\varepsilon,\min\{s,M_\varepsilon\}\}.
\]
Since $T_{M_\varepsilon}$ is Lipschitz continuous and the Lipschitz constant is 1, we have
\[
u_\varepsilon\in L^1_{\mathrm{loc}}(D),
\qquad
\nabla u_\varepsilon\in L^2(D),
\qquad
|\nabla u_\varepsilon|\leq |\nabla u|
\quad\text{a.e. in }D,
\]
and
\[
\nabla u_\varepsilon=\nabla u
\quad\text{a.e. on }\{|u|<M_\varepsilon\},
\qquad
\nabla u_\varepsilon=0
\quad\text{a.e. on }\{|u|>M_\varepsilon\}.
\]

Since $\partial D$ is locally Lipschitz and $|g|\leq M<M_\varepsilon$, we can obtain 
\[
\tr(u_\varepsilon)
=
T_{M_\varepsilon}(\tr(u))
=
T_{M_\varepsilon}(g)
=
g
\quad\text{on }\partial D,
\]
where \(\tr\) denotes the trace operator on \(\partial D\).
Hence, \(u_\varepsilon\in K\).

By the minimality of $u$, we have \(J_{tp}(u,D)\leq J_{tp}(u_\varepsilon,D)\). On the other hand, condition \eqref{F-condition} and $|\nabla u_\varepsilon|\leq |\nabla u|$ give
\[
F(|\nabla u_\varepsilon|^2)
\leq
F(|\nabla u|^2)
\quad\text{a.e. in }D.
\]
Therefore, 
\[
0
\leq
J_{tp}(u_\varepsilon,D)-J_{tp}(u,D)
=
-\int_D
\left(
F(|\nabla u|^2)-F(|\nabla u_\varepsilon|^2)
\right)\,dx
\leq 0.
\]
Hence,
\[
\int_D
\left(
F(|\nabla u|^2)-F(|\nabla u_\varepsilon|^2)
\right)\,dx
=0.
\]

Since $\nabla u_\varepsilon=0$ a.e. on $\{|u|>M_\varepsilon\}$, we have
\[
0\geq
\int_{\{|u|>M_\varepsilon\}}
\left(
F(|\nabla u|^2)-F(0)
\right)\,dx 
\geq
c_0\int_{\{|u|>M_\varepsilon\}}|\nabla u|^2\,dx
\geq 0.
\]
Hence \(\nabla u=0\) a.e. on \(\{|u|>M_\varepsilon\}\).

Now define
\[
U_\varepsilon^+
:=
(u-M_\varepsilon)^+,
\qquad
U_\varepsilon^-
:=
(-u-M_\varepsilon)^+.
\]
Therefore,
\[
\nabla U_\varepsilon^+
=
\chi_{\{u>M_\varepsilon\}}\nabla u,
\qquad
\nabla U_\varepsilon^-
=
-\chi_{\{u<-M_\varepsilon\}}\nabla u
\quad\text{a.e. in }D.
\]
Hence,
\[
\nabla U_\varepsilon^+
=
\nabla U_\varepsilon^-
=
0
\quad\text{a.e. in }D.
\]
Since $D$ is connected, $U_\varepsilon^+$ and $U_\varepsilon^-$ are
constant a.e. in $D$. Moreover, note that 
\[
\tr(U_\varepsilon^+)
=
(g-M_\varepsilon)^+
=
0,
\quad \text{and} \quad
\tr(U_\varepsilon^-)
=
(-g-M_\varepsilon)^+
=
0
\quad \text{on } \partial D,
\]
we obtain \(U_\varepsilon^+=U_\varepsilon^-=0\) a.e. in \(D\). Hence \(\|u\|_{L^\infty(D)}\leq M_\varepsilon =M+\varepsilon\).
Since $\varepsilon>0$ is arbitrary, letting $\varepsilon\downarrow0$
yields \(\|u\|_{L^\infty(D)}\leq\|g\|_{L^\infty(D)}\).

This completes the proof.
\end{proof}

In the following lemma, we establish the local H\"{o}lder continuity of \(u\). 

\begin{lemma}\label{BMO-holder} Assume that $u$ is a local minimizer of \eqref{tp-f}. Then for every \(D' \subset \subset D\), there exists $\eta\in (0,1)$ such that 
\(u\in C^{0,\eta}(D')\). 
\end{lemma}

\begin{proof} 
The truncation argument in the proof of
Lemma~\ref{lem:existence-local-minimizer}
also gives $\mathcal Q u^\pm\geq0$ for local minimizers.
Hence, by De Giorgi iteration,
$u\in L^\infty_{\mathrm{loc}}(D)$.
Fix a ball $B_r(x_0)\subset D'\subset \subset D$ and set \(M:=\|u\|_{L^\infty(B_r(x_0))}\). For any $y\in B_{\frac{r}{2}}(x_0)$ and $\rho\le \frac{r}{4}$, take a ball $B_\rho(y)$ satisfies  
\(B_{2\rho}(y)\subset B_{r}(x_0)\). Define \( s:=\left(\frac r4\right)^{\frac{2}{d+2}}\rho^{\frac d{d+2}}\). Since $\rho\le \frac{r}{4}$, we have \(\rho\le s\le \frac r4\). Hence \(B_{2s}(y)\subset B_r(x_0)\). Take a function $v$ that satisfies
\[
\begin{cases}
\mathcal Q v=0, & \text{in } B_{2s}(y),\\
v=u, & \text{on } \partial B_{2s}(y).
\end{cases}
\]

The minimality of $u$ implies 
\begin{equation}\label{9-1}
  \int_{B_{2s}(y)} \left(F(\norms{\nabla u}^2) - F(\norms{\nabla v}^2)\right)dx \leq \int_{B_{2s}(y)} \left(\Lambda(\lambda^2_+) + \Lambda(\lambda^2_-)\right) dx = C s^d.
\end{equation}
Now, define the function $u_t$ as 
\[ u_t := t u + (1-t)v.\]
For the left-hand side of \eqref{9-1}, we can obtain 
\begin{equation}\label{9-2}
 \begin{array}{ll}
  \int_{B_{2s}(y)} \left(F(\norms{\nabla u}^2) - F(\norms{\nabla v}^2) \right) dx & =  \int_0^1 \int_{B_{2s}(y)} \frac{d}{dt} F(\norms{\nabla u_t}^2)   dxdt \\
  & = 2 \int_0^1 \int_{B_{2s}(y)} F^{\prime}(\norms{\nabla u_t}^2)\nabla u_t \cdot \ch{\nabla u - \nabla v}  dxdt \\
  & = 2 \int_0^1 \int_{B_{2s}(y)}  \ch{F^{\prime}(\norms {\nabla u_t}^2)\nabla u_t - F^{\prime}(\norms{\nabla v}^2) \nabla v} \cdot \nabla \ch{u-v}  dxdt \\ 
  & \geq  2c_0 \int_0^1 \int_{B_{2s}(y)} t \norms{\nabla (u-v)}^2  dxdt  \\
  & = c_0 \int_{B_{2s}(y)} \norms{\nabla (u-v)}^2  dx,
\end{array}   
\end{equation} 
where we have used condition \eqref{F-condition}, \eqref{ellptic-cd} and \(
\int_{B_{2s}(y)}A(\nabla v)\cdot\nabla(u-v) dx=0.
\) Hence,
\begin{equation}\label{holder-eq1}
\int_{B_{2s}(y)} |\nabla(u-v)|^2\,dx \le C s^d,
\end{equation}
where $C$ depends only on $d,c_0,C_0,\lambda_\pm$.

Next, since $\norm{u}_{L^{\infty} (B_{2s}(y))} \le M$, the maximum principle gives \(\|v\|_{L^\infty(B_{2s}(y))}\le M\).
Therefore, the interior gradient estimate for uniformly elliptic quasilinear
equations (Theorem 2.2.1 in \cite{han_nonlinear_2016}) implies
\begin{equation}\label{holder-eq2}
\sup_{B_s(y)} |\nabla v|
\le \frac{C}{s}\|v\|_{L^\infty(B_{2s}(y))}
\le \frac{C}{s}M.
\end{equation}

Since $\rho\le s$, using \eqref{holder-eq1} and \eqref{holder-eq2}, we obtain
\begin{equation*}\label{holder-eq3}
\begin{aligned}
\int_{B_\rho(y)} |\nabla u|^2\,dx
&\le
2\int_{B_\rho(y)} |\nabla(u-v)|^2\,dx
+
2\int_{B_\rho(y)} |\nabla v|^2\,dx \\
&\le
2\int_{B_{2s}(y)} |\nabla(u-v)|^2\,dx
+
2|B_\rho|\,\sup_{B_s(y)} |\nabla v|^2 \\
&\le
C s^d + C M^2 \frac{\rho^d}{s^2}.
\end{aligned}
\end{equation*}

Note that \(s^d =
\left(\frac r4\right)^{\frac{2d}{d+2}}\rho^{\frac{d^2}{d+2}},
\frac{\rho^d}{s^2}
=\left(\frac r4\right)^{-\frac{4}{d+2}}\rho^{\frac{d^2}{d+2}}\). Set
\(\eta:=\frac{2}{d+2}\in(0,1)\). We conclude that when $B_{2\rho}(y)\subset B_r(x_0)$,
\begin{equation*}
\int_{B_\rho(y)} |\nabla u|^2\,dx
\le
C\Big(r^{2-2\eta}+M^2 r^{-2\eta}\Big)\rho^{d-2+2\eta}.
\end{equation*}
By Morrey's lemma, we have
\(u\in C^{0,\eta}(B_{\frac{r}{2}}(x_0))\). 
Since the ball $B_{\frac{r}{2}}(x_0)$ is arbitrary, $u\in C^{0,\eta}(D')$. 

This completes the proof.
\end{proof}

In the following lemma, we establish the non-degeneracy property of the minimizers. Here and after, we use \(\fint_{\Omega} u\ dx\) to represent the average value of \(u\) integrated over \(\Omega\).

\begin{lemma}\label{non-deg-1} Assume that $u$ is a local minimizer of \eqref{tp-f}. For every $0<r<s<1$, there are constants
$c_\pm=c_\pm(d,c_0,C_0,\lambda_\pm,r,s)>0$ such that,
for every $x_0\in\overline{\Omega_u^\pm}\cap D$ and every $R>0$
with $\overline{B_R(x_0)}\subset D$,
\begin{equation*}
 \fint_{B_R(x_0)}(u^\pm)^2\,dx\geq c_\pm R^2. 
\end{equation*}
Consequently, \( \sup_{B_R(x_0)}u^\pm\geq\sqrt{c_\pm}\,R\).
\end{lemma}
\begin{proof} 
Fix $x_0\in D$, $R>0$ with $\overline{B_R(x_0)}\subset D$, and $0<r<s<1$. By Lemma \ref{lem:existence-local-minimizer}, \(u^\pm\) is a weak subsolution, so the local boundedness estimate obtained by De Giorgi iteration yields that there exists a \(C_1=C_1(d,c_0,C_0,s)>0\) such that
\begin{equation}\label{eq:nd-moser}
 \sup_{B_{s R}(x_0)}u^\pm
 \leq C_1
\left(\fint_{B_R(x_0)}(u^\pm)^2\,dx\right)^{\frac{1}{2}}.
\end{equation}

Set \(M=\sup_{B_{sR}(x_0)}u^+\). We claim that if there is a $\delta_+>0$ such that \(M<\delta_+R\), then \(u^+\equiv 0\) in \(B_{rR}(x_0)\). The case $M=0$ is obvious. Suppose $M>0$. Without loss of generality, assume that \(x_0=0\) and \(R=1\). For \(q \in \mathbbm{R}\), define
\[
 H(q)=qF'(q^2),\qquad  \text{in } B_s\setminus\overline{B_r}.
\]
By \eqref{F-condition}, we obtain
\begin{equation}\label{eq:nd-A}
 c_0q\leq H(q)\leq C_0q \quad (q\geq0),
 \qquad \text{and} \qquad 
H'(q)=F'(q^2)+2q^2F''(q^2)\geq c_0 \quad (q\in \R).
\end{equation}
Hence $H$ is a strictly increasing bijection from
$\mathbbm{R}$ to $\mathbbm{R}$. For $T\in \mathbbm{R}$, set
\(\Psi(T)=\int_r^s H^{-1}(Tt^{1-d})dt\). Here, \(H^{-1}\) denotes the inverse function of \(H\). Then $\Psi$ is a strictly increasing continuous function with $\Psi(0)=0$ and \(\Psi(T)\in \mathbbm{R}\).
Since $M>0$, there exists a unique $T>0$ such that $\Psi(T)=M$.
Define
\begin{equation*}
 v(t)=\int_r^t H^{-1}(T\tau^{1-d})\,d\tau,
 \quad r\leq t\leq s,
 \qquad \text{and} \qquad V(x)=v(|x|),\quad x\in B_s\setminus\overline{B_r}.
\end{equation*}Then $v(r)=0$, $v(s)=M$, $v'(t)=H^{-1}(Tt^{1-d})>0$ and $0<V<M$ in $B_s\setminus\overline{B_r}$. Moreover,
\[
 t^{d-1}H(v'(t))=t^{d-1}F'(v'(t)^2)v'(t)=T,
\]
and
\begin{equation*}
 \mathcal{Q}V=\frac{1}{t^{d-1}}\frac{d}{dt}
 \left(t^{d-1}F'(v'(t)^2)v'(t)\right)=0,
 \qquad r<t<s.
\end{equation*}
The condition of $F$ gives that
$V\in C^2(B_s\setminus\overline{B_r})\cap C^1(\overline{B_s\setminus\overline{B_r}})$.
For every $t\in[r,s]$, \eqref{eq:nd-A} implies
\[
 c_0r^{d-1}v'(r)
 \leq r^{d-1}H(v'(r))
 =t^{d-1}H(v'(t))
 \leq C_0t^{d-1}v'(t).
\]
Integrating this inequality in \(t\) from $r$ to $s$
and using $\int_r^s v'(t)\,dt=v(s)-v(r)=M$, we obtain
\begin{equation*}
 0<v'(r)\leq
 \frac{C_0M}{c_0(s-r)}\left(\frac{s}{r}\right)^{d-1}.
\end{equation*}

Let $V=0$ in $B_r$, \(W=\min\{u,V\}\) in \(B_s\) and \(W=u\) in \(B_s^c\).
Thus $V \in W^{1,\infty}(B_s)$ and $V\geq0$. Since $u\leq u^+\leq M$ in $B_s$ and $u$ is continuous in a neighborhood of $\overline{B_s}$, we have $u\leq M=V$ on
$\partial B_s$. Hence, \( W-u\in H_0^1(B_s)\). 
Let
\[
 E=\{x\in B_s\setminus\overline{B_r}:u(x)>V(x)\}.
\]
Then $E\subset\{u>0\}$, $W=V>0$ in $E$ and $W=u$ in $B_s\setminus(\overline{B_r}\cup E)$.

The local minimality of \(u\) implies that \( J_{tp}(W,B_s)\geq J_{tp}(u,B_s)\), thus 
\[
\int_{B_r\cap\{u>0\}}
 \left(F(|\nabla u|^2)+\Lambda(\lambda_+^2)\right)dx \leq
 \int_E\left(F(|\nabla V|^2)-F(|\nabla u|^2)\right)dx.
\]
Since $F$ is convex on \((0,\infty)\), setting
$h=(u-V)^+\in H^1(B_s\setminus\overline{B_r})$ gives
\begin{equation*}
 \int_{B_r\cap\{u>0\}}
 \left(F(|\nabla u|^2)+\Lambda(\lambda_+^2)\right)dx\leq-2\int_{B_s\setminus\overline{B_r}}
 F'(|\nabla V|^2)\nabla V\cdot\nabla h\,dx.
\end{equation*}
Then
\begin{equation}\label{eq:nd-boundary}
 \int_{B_r\cap\{u>0\}}
 \left(F(|\nabla u|^2)+\Lambda(\lambda_+^2)\right)dx\leq
 2F'(v'(r)^2)v'(r)\int_{\partial B_r}u^+\,dS
 \leq 2\frac{C_0^2M}{c_0(s-r)}\left(\frac{s}{r}\right)^{d-1}
 \int_{\partial B_r}u^+\,dS.
\end{equation}
Since $F(t)\geq c_0t$ for $t\geq0$, we have
\begin{equation}\label{eq:nd-coercive}
 \int_{B_r\cap\{u>0\}}
 \left(F(|\nabla u|^2)+\Lambda(\lambda_+^2)\right)dx\geq
 c_0\int_{B_r}|\nabla u^+|^2\,dx
 +\Lambda(\lambda_+^2)|B_r\cap\{u>0\}|.
\end{equation}
By the trace inequality, we have
\begin{equation*}
 \int_{\partial B_r}u^+\,dS
 \leq C(d)\left(
 \frac1r\int_{B_r}u^+\,dx
 +\int_{B_r}|\nabla u^+|dx\right).
\end{equation*}
Using $0\leq u^+\leq M$ on $B_r$ and
\eqref{eq:nd-coercive}, we obtain
\[
 \int_{B_r}u^+\,dx
 \leq\frac{M}{\Lambda(\lambda_+^2)}\int_{B_r\cap\{u>0\}}
 \left(F(|\nabla u|^2)+\Lambda(\lambda_+^2)\right)dx,\]
 and 
 \[
 \int_{B_r}|\nabla u^+|\,dx
 \leq
 \left(\int_{B_r}|\nabla u^+|^2\,dx\right)^{\frac{1}{2}}
 |B_r\cap\{u>0\}|^{\frac{1}{2}}
 \leq\frac{\int_{B_r\cap\{u>0\}}
 \left(F(|\nabla u|^2)+\Lambda(\lambda_+^2)\right)dx}{\sqrt{c_0\Lambda(\lambda_+^2)}}.
\]
Combining these inequalities with \eqref{eq:nd-boundary} gives
\begin{equation*}
 \int_{B_r\cap\{u>0\}}
 \left(F(|\nabla u|^2)+\Lambda(\lambda_+^2)\right)dx\leq
 \frac{KM}{s-r}
 \left(\frac{M}{r\Lambda(\lambda_+^2)}+\frac1{\sqrt{c_0\Lambda(\lambda_+^2)}}\right)
 \int_{B_r\cap\{u>0\}}
 \left(F(|\nabla u|^2)+\Lambda(\lambda_+^2)\right)dx,
\end{equation*}
where $K=\frac{2C_0^2C(d)}{c_0}\left(\frac{s}{r}\right)^{d-1}$.
Since \(\Lambda(0)=0\) and \(\Lambda'(t) \geq c_0\), we have \(\Lambda(\lambda_+^2)\geq c_0\lambda_+^2\). 
Choose $\delta_+>0$ so small that
\begin{equation*}
 \frac{K\delta_+}{s-r}
 \left(\frac{\delta_+}{r\Lambda(\lambda_+^2)}+\frac{1}{\sqrt{c_0\Lambda(\lambda_+^2)}}\right)<\frac12.
\end{equation*}
If $M<\delta_+$, then 
\[
\int_{B_r\cap\{u>0\}}\left(F(|\nabla u|^2)+\Lambda(\lambda_+^2)\right)dx=0.
\]
Moreover, \eqref{eq:nd-coercive} gives $|B_r\cap\{u>0\}|=0$.
Since $u$ is continuous, the set $B_r\cap\{u>0\}$ is open and
must therefore be empty. This proves the claim.

Let $x_0\in\overline{\{u>0\}}\cap D$ and
$\overline{B_R(x_0)}\subset D$. For 
$0<r<s<1$, the ball
$B_{rR}(x_0)\cap\{u>0\}\neq \emptyset$. Thus
\[
 \sup_{B_{s R}(x_0)}u^+\geq\delta_+R.
\]
Together with \eqref{eq:nd-moser}, this implies
\begin{equation*}
 \fint_{B_R(x_0)}(u^+)^2\,dx
 \geq \left(\frac{\delta_+}{C_1}\right)^2R^2.
\end{equation*}
The case of \(u^-\) is similar. 

This completes the proof.
\end{proof}

Since the Lipschitz continuity of \(u\) has not yet been established, the following lemma will be crucial to our argument.

\begin{lemma}\label{new functional}
Let \(u_j\) be bounded local minimizers of \eqref{tp-f} in \(B_2\), and let
\(x_j\in B_1\) satisfy \(u_j(x_j)=0\). For \(r_j>0\), \(S_j>0\), and
\(0<R<\frac{1}{r_j}\), define \[\sigma_j:=\frac{S_j}{r_j}, \quad F_j(t):=\frac{F(\sigma_j^2 t)}{\sigma_j^2}, \quad v_j(x):=\frac{u_j(x_j+r_jx)}{S_j}, \quad x\in B_R.\] Then \(v_j\) is a local minimizer of
\begin{equation}\label{eq:scaled_functional_j_new}
J_{tp}^j(v,B_R):=
\int_{B_R}F_j(|\nabla v|^2)
+\frac{\Lambda(\lambda_+^2)}{\sigma_j^2}\chi_{\{v>0\}}
+\frac{\Lambda(\lambda_-^2)}{\sigma_j^2}\chi_{\{v < 0\}}\,dx, 
\end{equation}
with respect to its own boundary values. Assume in addition that, for some \(M=M(R)>0\), \(|v_j|\le M \ \text{in } B_{R}\), for all sufficiently large \(j\). Then, after passing to a subsequence, the following properties hold:
\begin{enumerate}
\item[(i)] There exists a function \(v_\infty\) such that \(v_j\to v_\infty
\) in \( C^{0,\eta'}(B_{\frac{R}{2}})\) for some $\eta' \in (0,\eta)$, and \(v_j \to v_\infty
\) weakly in \(  H^1(B_{\frac{R}{2}})\).

\item[(ii)] If \(\sigma_j\to+\infty\), set \(L:=\lim_{t\to+\infty}F'(t)\in[c_0,C_0]\). Then
\[F_j(t)\to F_\infty(t):=Lt, \] 
locally uniformly on \([0,+\infty)\). Moreover, \(v_j\to v_\infty \) strongly in \( H_{loc}^1(B_{\frac{R}{2}})\).

\item[(iii)] If \(\sigma_j\to+\infty\), for every \(E\subset \subset B_{\frac{R}{2}}\), \(v_\infty\) is a local minimizer of
\[
J_\infty(v,E):=\int_E F_\infty(|\nabla v|^2)\,dx
=
L\int_E |\nabla v|^2\,dx.
\]
In particular, \(\Delta v_\infty=0\) in \(B_{\frac{R}{2}}\).
\end{enumerate}
\end{lemma}

\begin{proof}
By condition \eqref{F-condition}, \(F_j(0)=0\). We divide the proof into five steps.

Step 1. We first prove that \(v_j\) is a local minimizer of \(J_{tp}^j\) in \(B_R\).

Let \(G \subset \subset B_R\), and let
\(w\in v_j+H_0^1(G)\). Define \(\widetilde w(y):=S_j\,w\!\left(\frac{y-x_j}{r_j}\right)\) for \(y\in x_j+r_jG\).
Since \(w=v_j\) on \(\partial G\), it follows from the definition of \(v_j\) that
\(\widetilde w = u_j\) on \(\partial(x_j+r_jG)\).
Moreover,
\[
\nabla \widetilde w(y)
=
\sigma_j\,\nabla w\!\left(\frac{y-x_j}{r_j}\right),
\quad \text{and} \quad
\nabla v_j(x)
=
\frac1{\sigma_j}\nabla u_j(x_j+r_jx).
\]
Note that
\[
\begin{aligned}
J_{tp}(\widetilde w, x_j+r_jG)
&=
\int_{x_j+r_jG}
F(|\nabla \widetilde w|^2)
+\Lambda(\lambda_+^2)\chi_{\{\widetilde w>0\}}
+\Lambda(\lambda_-^2)\chi_{\{\widetilde w<0\}}\,dy \\
&=
r_j^d\int_G
F(\sigma_j^2|\nabla w|^2)
+\Lambda(\lambda_+^2)\chi_{\{w>0\}}
+\Lambda(\lambda_-^2)\chi_{\{w<0\}}\,dx \\
&=
r_j^d\sigma_j^2
\int_G
F_j(|\nabla w|^2)
+\frac{\Lambda(\lambda_+^2)}{\sigma_j^2}\chi_{\{w>0\}}
+\frac{\Lambda(\lambda_-^2)}{\sigma_j^2}\chi_{\{w<0\}}\,dx \\
&=
r_j^d\sigma_j^2\,J_{tp}^j(w,G).
\end{aligned}
\]
Applying the same computation to \(v_j\), we also get \(J_{tp}(u_j,x_j+r_jG)=r_j^d\sigma_j^2\,J_{tp}^j(v_j,G)\). 
Since \(u_j\) is a local minimizer of \(J_{tp}\) in \(B_2\) and
\(x_j+r_jG\subset \subset B_2\), we can obtain
\[
J_{tp}(u_j,x_j+r_jG) = r_j^d\sigma_j^2\,J_{tp}^j(v_j,G) \le r_j^d\sigma_j^2\,J_{tp}^j(w,G) = J_{tp}(\widetilde w,x_j+r_jG).
\]
Since \(G\subset \subset B_R\) and \(w\in v_j+H_0^1(G)\) are arbitrary, 
\(v_j\) is a local minimizer of \(J_{tp}^j\) in \(B_R\).

Step 2. By conditions \eqref{F-condition}, \eqref{eq:flux-operator-notation} -- \eqref{eq:quasilinear-operator-notation} and Lemma~\ref{lem:scaled-structure}, the coefficient matrix \(a_{kl}^{(j)}\) associated with \(F_j\) satisfies
\[
c_0 |\xi|^2 \le a_{kl}^{(j)}(p)\xi_k\xi_l \le 3C_0 |\xi|^2,
\qquad \text{for any }p,\xi\in\mathbb R^d,
\]
uniformly in \(j\). Define \(\mathcal Q_j u:=\operatorname{div}\left(F'_j(|\nabla u|^2)\nabla u\right)\). Then \(\mathcal Q_j\) has the same uniform ellipticity bounds as \(\mathcal Q\). By Lemma~\ref{non-deg-1} and \(|v_j|\le M\) in \(B_R\),
\(\sigma_j\) has a uniform positive lower bound whenever
\(v_j\not\equiv0\) in \(B_{\frac{R}{2}}\). Otherwise, the estimates
below are trivial. Therefore the proof of Lemma~\ref{BMO-holder} applies to the local minimizers of
\(J_{tp}^j\), with constants independent of \(j\). Since \(|v_j|\le M\) in \(B_{R}\),  there exist \(0<\eta<1\) and \(C>0\), depending only on
\(d,c_0,C_0,\lambda_\pm,M,R\), such that
\[
\sup_j \|v_j\|_{C^{0,\eta}(B_{\frac{R}{2}})}<+\infty,
\quad \text{and} \quad
\sup_j \|v_j\|_{H^1(B_{\frac{R}{2}})}<+\infty.
\]
Therefore, after passing to a subsequence, there exists a function \(v_\infty\) such
that
\[
v_j\to v_\infty
\ \text{in } C^{0,\eta'}(B_{\frac{R}{2}}) \ \text{for every } 0<\eta'<\eta
\quad \text{and} \quad
v_j\to v_\infty
\ \text{weakly in } H^1(B_{\frac{R}{2}}).
\]
This proves \textnormal{(i)}.

Step 3. Assume that \(\sigma_j\to+\infty\). We claim that \(v_j\to v_\infty \) strongly in \( H_{loc}^1(B_{\frac{R}{2}})\). 
Fix \(I\subset \subset B_{\frac{R}{2}}\), for each \(j\), let \(w_j\in v_j+H_0^1(I)\) be the weak solution of
\[
\begin{cases}
\mathcal{Q}_j w_j=0, & \text{in } I,\\
w_j=v_j, & \text{on } \partial I.
\end{cases}
\]
We claim that
\begin{equation}\label{eq:new-functional-comparison-polished}
\|v_j-w_j\|_{H^1(I)}
\le \frac{C}{\sigma_j}.
\end{equation}

Indeed, since \(v_j\) is a local minimizer of \(J_{tp}^j\) and \(w_j=v_j\) on
\(\partial I\), we have
\begin{equation}\label{eq:new-functional-upper-polished}
\int_I \Bigl(F_j(|\nabla v_j|^2)-F_j(|\nabla w_j|^2)\Bigr)\,dx
\le\frac{C}{\sigma_j^2},
\end{equation}
Then, as in the proof of \eqref{9-2} and from \eqref{eq:new-functional-upper-polished}, we get
\[
\int_I |\nabla(v_j-w_j)|^2\,dx
 \le \frac{1}{c_0}\int_I \Bigl(F_j(|\nabla v_j|^2)-F_j(|\nabla w_j|^2)\Bigr)\,dx
\le
\frac{C}{\sigma_j^2}.
\]
Since \(v_j-w_j\in H_0^1(I)\), Poincar\'e's inequality yields \eqref{eq:new-functional-comparison-polished}.

Because \(|v_j|\le M\) in \(B_{R}\), the maximum
principle gives \(\|w_j\|_{L^\infty(I)}\le M\). Moreover, \(w_j\) solves a uniformly elliptic quasilinear equation with uniform elliptic
constants independent of \(j\). The interior \(C^{1,s}\)-estimate Theorem 2.4.1 in \cite{han_nonlinear_2016} implies that,
for some \(s\in(0,1)\) and \(E \subset \subset I\),
\(\sup_j \|w_j\|_{C^{1,s}(E)}<+\infty\). Passing to a subsequence, we assume that \(w_j\to w_\infty\) in \( C^1(E)\).
 
By \eqref{eq:new-functional-comparison-polished} and \(\sigma_j \to +\infty\), we obtain that
 \[
     \norm{v_j - w_{\infty}}_{H^1(E)} \leq \norm{v_j - w_j}_{H^1(E)}+\norm{w_j - w_{\infty}}_{H^1(E)} \to 0.
 \]
Since \(v_j \to v_\infty\) weakly in \(H^1(I)\) and  weak limits in \(H^1(E)\) are unique, we conclude that \(w_\infty=v_\infty \) a.e. in \(E\).
Since both functions are continuous in \( E\), \(w_\infty=v_\infty \) throughout \( E\).
Hence
\[
w_j\to v_\infty
\qquad\text{in } C^1(E).
\]
Finally,
\[
\|v_j-v_\infty\|_{H^1(E)}
\le
\|v_j-w_j\|_{H^1(I)}+\|w_j-v_\infty\|_{H^1(E)}
\to 0.
\]
Thus \(v_j\to v_\infty\) strongly in \( H^1(E)\). Since \(E\subset \subset I \subset \subset B_{\frac{R}{2}}\) is arbitrary, we conclude that
\[
v_j\to v_\infty
\qquad\text{in } H_{loc}^1(B_{\frac{R}{2}}).
\]

Step 4. Define \(L:=\lim_{t\to+\infty}F'(t)\in[c_0,C_0]\). We next prove that
\[
F_j(t)\to F_\infty(t):=Lt
\qquad\text{locally uniformly in } [0,+\infty).
\]

By condition \eqref{F-condition}, the limit \(L:=\lim_{t\to+\infty}F'(t)\) exists and  \(L \in [c_0,C_0]\). For \(t\ge0\), we write
\[
F_j(t)-Lt
=
\frac{F(\sigma_j^2 t)}{\sigma_j^2}-Lt
=
\frac1{\sigma_j^2}\int_0^{\sigma_j^2 t}\bigl(F'(s)-L\bigr)\,ds.
\]
Fix \(\varepsilon>0\). Choose \(A_\varepsilon>0\) so large that \(|F'(s)-L|\le \varepsilon
\) for all \(s\ge A_\varepsilon\). Define \(C_2:=\int_0^{A_\varepsilon}|F'(s)-L|\,ds\). When \({A_\varepsilon} \geq \sigma_j^2 t\), we have
\[
|F_j(t)-Lt|\le\frac1{\sigma_j^2}\int_0^{A_\varepsilon}|F'(s)-L|\,ds\leq\frac{C_2}{\sigma_j^2}+\varepsilon t.
\]
When \({A_\varepsilon} < \sigma_j^2 t\), we obtain
\[
|F_j(t)-Lt|
\le
\frac1{\sigma_j^2}\int_0^{A_\varepsilon}|F'(s)-L|\,ds
+
\frac1{\sigma_j^2}\int_{A_\varepsilon}^{\sigma_j^2 t}|F'(s)-L|\,ds <
\frac{C_2}{\sigma_j^2}
+\varepsilon t.
\]
In particular, for every \(T>0\),
\[
\sup_{0\le t\le T}|F_j(t)-Lt|
\le
\frac{C_2}{\sigma_j^2}+\varepsilon T.
\]
Letting \(j\to\infty\) and then \(\varepsilon\downarrow0\), we obtain that 
\[
F_j\to F_\infty,\qquad F_\infty(t)=Lt.
\]

\textbf{Step 5.}
Fix \(E\subset \subset B_{\frac{R}{2}}\). We will show \(v_\infty\) is a local minimizer in \(E\) of functional
\[
J_\infty(v,E):=L\int_E |\nabla v|^2\,dx.
\]
Let \(\phi\in C_c^\infty(E)\).
Since \(v_j+\phi=v_j\) on \(\partial E\), the local minimality of \(v_j\) gives
\begin{equation}\label{the minimality inequality}
  \int_E F_j(|\nabla v_j|^2)\,dx
\le
\int_E F_j(|\nabla(v_j+\phi)|^2)\,dx
+
R_j(\phi),
\end{equation}
where
\[
R_j(\phi)
:=
\frac{\Lambda(\lambda_+^2)}{\sigma_j^2}
\int_E \Bigl(\chi_{\{v_j+\phi>0\}}-\chi_{\{v_j>0\}}\Bigr)\,dx +
\frac{\Lambda(\lambda_-^2)}{\sigma_j^2}
\int_E \Bigl(\chi_{\{v_j+\phi<0\}}-\chi_{\{v_j<0\}}\Bigr)\,dx, 
\]
and \(\left|R_j(\phi)\right| \le \frac{C|E|}{\sigma_j^2}\to 0\) as \(j\to \infty\).

By Step~4, for every \(\varepsilon>0\) and every \(t\ge0\),
\begin{equation}\label{eq:new-functional-global-error-polished}
|F_j(t)-Lt|
\le
\varepsilon t+\frac{C_2}{\sigma_j^2}.
\end{equation}
Applying \eqref{eq:new-functional-global-error-polished} with
\(t=|\nabla v_j|^2\), we obtain
\[
\left|
\int_E F_j(|\nabla v_j|^2)\,dx
-
L\int_E |\nabla v_j|^2\,dx
\right|
\le
\varepsilon\int_E |\nabla v_j|^2\,dx+\frac{C_2 |E|}{\sigma_j^2}.
\]
Since \(v_j\to v_\infty\) strongly in \(H^1(E)\), the sequence \(\{\nabla v_j\}\) is
bounded in \(L^2(E)\), and
\[
\int_E |\nabla v_j|^2\,dx\to \int_E |\nabla v_\infty|^2\,dx.
\]
Therefore letting \(j \to \infty\),
\[
\limsup_{j\to\infty}
\left|
\int_E F_j(|\nabla v_j|^2)\,dx
-
L\int_E |\nabla v_\infty|^2\,dx
\right|
\le
\varepsilon\int_E|\nabla v_{\infty}|^2dx.
\]
Letting \(\varepsilon\downarrow0\), we conclude that
\begin{equation}\label{eq:new-functional-main-conv-1-polished}
\int_E F_j(|\nabla v_j|^2)\,dx
\to
L\int_E |\nabla v_\infty|^2\,dx.
\end{equation}

Applying the same argument to \(v_j+\phi\), we have 
\begin{equation}\label{eq:new-functional-main-conv-2-polished}
\int_E F_j(|\nabla(v_j+\phi)|^2)\,dx
\to
L\int_E |\nabla(v_\infty+\phi)|^2\,dx.
\end{equation}
Passing to the limit in \eqref{the minimality inequality}, using
\eqref{eq:new-functional-main-conv-1-polished},
\eqref{eq:new-functional-main-conv-2-polished}, and \(R_j(\phi)\to0\), we obtain
\[
L\int_E |\nabla v_\infty|^2\,dx
\le
L\int_E |\nabla(v_\infty+\phi)|^2\,dx,
\qquad\text{for every }\phi\in C_c^\infty(E).
\]
Hence \(v_\infty\) is a local minimizer of
\[
J_\infty(v,E):=L\int_E |\nabla v|^2\,dx.
\]
Since \(E\subset \subset B_{\frac{R}{2}}\) is arbitrary, this proves \textnormal{(iii)}. In
particular, the Euler--Lagrange equation of \(J_\infty\) gives
\[
\Delta v_\infty=0
\qquad\text{in } B_{\frac{R}{2}}.
\]
This completes the proof.
\end{proof}

\begin{remark}\label{rmk:fixed-functional-compactness}
Under the assumptions of Lemma~\ref{new functional},
if $\sigma_j=1$ for every $j$, then $v_\infty$
is also a local minimizer of \eqref{tp-f}. Indeed, fix $B_r\subset\subset B_{\frac{R}{2}}$
and $w-v_\infty\in H_0^1(B_r)$.
For sufficiently small $h>0$, choose
$\eta_h\in C_c^\infty(B_{r+h})$ such that
$0\leq\eta_h\leq1$, $\eta_h=1$ in $B_r$ and
$|\nabla\eta_h|\leq\frac{C}{h}$.
Set $w_{j,h}=w$ in $B_r$ and
$w_{j,h}=\eta_hv_\infty+(1-\eta_h)v_j$
in $B_{r+h}\setminus B_r$.
Then $w_{j,h}-v_j\in H_0^1(B_{r+h})$.

Since
\[
\nabla w_{j,h}
=
\eta_h\nabla v_\infty+(1-\eta_h)\nabla v_j
+(v_\infty-v_j)\nabla\eta_h
\]
in $B_{r+h}\setminus B_r$, by the boundedness
of $F'$, the uniform $H^1$ bound and the
convexity of $F(|p|^2)$, we obtain
\[
\int_{B_{r+h}\setminus B_r}
F(|\nabla w_{j,h}|^2)dx\leq
\int_{B_{r+h}\setminus B_r}
\left(
\eta_h F(|\nabla v_\infty|^2)
+(1-\eta_h)F(|\nabla v_j|^2)
\right)dx+
C(h)\|v_j-v_\infty\|_{L^\infty(B_{r+h})},
\]
where $C(h)$ is independent of $j$.
By the minimality of $v_j$ and the local uniform
convergence, we obtain
\[
\limsup_{j\to+\infty}J_{tp}(v_j,B_r)
\leq\ J_{tp}(w,B_r)
+\int_{B_{r+h}\setminus B_r}
\left(F(|\nabla v_\infty|^2)
+\Lambda(\lambda_+^2)
+\Lambda(\lambda_-^2)\right)dx.
\]
Letting $h\downarrow0$, by weak lower
semicontinuity and Fatou's lemma, we have
\[
J_{tp}(v_\infty,B_r)
\leq\liminf_{j\to+\infty}J_{tp}(v_j,B_r)
\leq J_{tp}(w,B_r).
\]
Since the ball and the competitor are arbitrary,
$v_\infty$ is a local minimizer of \eqref{tp-f}.
\end{remark}

In order to show that minimizers are viscosity solutions of \eqref{free-probelm}, it is crucial to establish comparable linear growth of \(u^+\) and \(u^-\) at two-phase points. The following lemma provides this fact.

\begin{lemma}\label{sup-inf} 
Assume that $u$ is a bounded local minimizer of \eqref{tp-f}. Let $x_0 \in \Gamma_{tp}$, and suppose that there exists $r_0 >0$ such that $B_{r_0}(x_0) \subset \subset D$. If there exists a constant $K_1 > 0$ such that 
\[
 \sup_{B_r(x_0)} u^- \left(\  \text{respectively, } \sup_{B_r(x_0)} u^+\right) \leq K_1 r, \quad  0<r \leq r_0, 
\]
then there exists a constant $K_2 > 0$ such that 
\[
 \sup_{B_r(x_0)} u^+ \left( \  \text{respectively, } \sup_{B_r(x_0)} u^-\right) \leq K_2 r, \quad 0<r \leq r_0. 
\]
In particular, \(\norm{u}_{L^{\infty}(B_r(x_0))} \le \max\{K_1,K_2\} r \) for every \( 0<r\le r_0\).
\end{lemma}

\begin{proof}
Suppose that $x_0 \in \Gamma_{tp}, B_{r_0}(x_0) \subset \subset D$, and \( \sup_{B_r(x_0)} u^- \leq K_1 r\) for every $r \leq r_0$. Without loss of generality, we assume that \(x_0=0\) and \(r_0=1\).
We first claim that there exists a constant $K_3$ such that
\begin{equation}\label{sup-inf-eq1}
   S(k+1) \leq \max \set{\frac{K_3}{2^{k+1}}, \frac{1}{2}S(k)} \ \text{for every} \ k \geq 0,
\end{equation}
where $S(k) := \sup_{B_{2^{-k}}} \norms{u}$. 

If this claim fails, then one can construct a sequence $k_j \rightarrow +\infty$ such that
\[
 S(k_j+1) > \max \set{\frac{j}{2^{k_j+1}}, \frac{1}{2}S(k_j)}.
\]
Next, for every \(x \in B_1\), define $v_j(x) := \frac{u(2^{-k_j} x)}{S(k_j+1)}$. Then $v_j$ satisfies
\begin{enumerate}
  \item[(v.1)]  $\sup_{B_1} \norms{v_j} \leq 2$, \quad  $\sup_{B_{\frac{1}{2}}} \norms{v_j} = 1$, \quad $v_j (0)=\frac{u(0)}{S(k_j+1)}=0$. 
  \item[(v.2)] $\sup_{B_1} v_j^- \leq \frac{K_1}{2^{k_j}S(k_j+1)} \leq K_1 \frac{2}{j} \rightarrow 0$ as $j \rightarrow +\infty$.
\end{enumerate}

Choose $\sigma_j := 2^{k_j} S(k_j+1) $, and note that $\sigma_j \to + \infty$ as \(j \to +\infty\). Define $F_j(t):= \frac{F(\sigma_j^2 t)}{\sigma_j^2}$. Then Lemma \ref{lem:scaled-structure} implies that 
\[ \int_{B_1} F_j(\norms{\nabla \psi}^2) \ dx < +\infty, \quad \text{for any $\psi \in H^1(B_1)$}. \]

By Lemma \ref{new functional}, \(v_j\) is a minimizer of the scaled functional \eqref{eq:scaled_functional_j_new} with \(R = 1\). It follows from Lemma \ref{BMO-holder} and (v.1) that $v_j$ is uniformly Hölder and uniformly bounded in $B_{\frac{1}{2}}$. By item (i) of Lemma \ref{new functional}, we can extract a subsequence such that 
\[
v_{j_k} \to v_{\infty} \quad \text{in } C^{0,\eta}(B_{\frac{1}{2}}) \text{ for some } \eta \in (0,1) \text{ and weakly in } H^{1}(B_{\frac{1}{2}}).
\] 
From the uniform convergence and properties (v.1)–(v.2), we deduce that \(v_{\infty}\) satisfies
\begin{enumerate}
  \item[(v.3)] $ v_{\infty}(0) = 0$, \quad $\sup_{B_{\frac{1}{2}}} v_{\infty} = 1$, \quad $ 0 \leq v_{\infty} \leq 1$.
\end{enumerate}
By item (iii) of Lemma \ref{new functional}, we know $v_{\infty}$ satisfies the equation
\[
 \Delta v_{\infty}= 0, \quad \text{in $B_{\frac{1}{2}}$}.
\]

Property (v.3) contradicts the strong maximum principle. 
Therefore, we have established claim \eqref{sup-inf-eq1}.

Define \(K_4:=\max\{K_3,\; S(0)\}\). From \eqref{sup-inf-eq1}, \(S(k)\le K_4 2^{-(k-1)}\) for every \( k\ge 0\). For every \(r\in(0,1]\), choose \(k\ge0\) such that \( 2^{-(k+1)}\leq r \leq 2^{-k} \). Then
\[
\|u\|_{L^\infty(B_r)}
\le
\|u\|_{L^\infty(B_{2^{-k}})}
=
S(k)
\le
K_4 2^{-(k-1)}
\le
4K_4 r.
\]
This completes the proof. 
\end{proof}

Now we consider the free boundary condition satisfied by the minimizers. We first establish the free boundary condition in the following weak sense. 

\begin{lemma}\label{2.8}
Let $u$ be a local minimizer of \eqref{tp-f}. 
For any $D'\subset\subset D$ with $|D'\cap\{u=0\}|=0$ and any $\eta\in C_c^1(D';\mathbb R^d)$, we have 
\[ \lim_{\varepsilon \to 0^+} \int_{D^{\prime} \cap \partial \set{u> \varepsilon}} \ch{\Lambda(\norms{\nabla u^+}^2) - \Lambda(\lambda_+^2)} \eta \cdot \nu dS + \lim_{\delta \to 0^-} \int_{D^{\prime} \cap \partial \set{u < \delta} } \ch{\Lambda(\norms{\nabla u^-}^2) - \Lambda(\lambda_-^2)} \eta \cdot \nu dS  =0,\]
where $\varepsilon >0, \delta <0$ and $\nu$ denotes the outward unit normal vector. 
\end{lemma}

The proof can be established exactly as the proof of Theorem 2.4 in \cite{alt_variational_1984}.

As a consequence of Lemma \ref{2.8}, we obtain the following corollary.

\begin{corollary}\label{twp-plane-index}
Suppose that \(D\cap\{x\cdot e=0\}\neq\varnothing\) and  $H(x)= \alpha(x\cdot e)^+ - \beta(x \cdot e)^-$, where $e \in \mathbb{S}^{d-1}$ and $\alpha, \beta >0$, is a local minimizer of \eqref{tp-f}. Then $\alpha$ and $\beta$ satisfy
\[
 \Lambda \left( \alpha ^2  \right)- \Lambda\left( \beta^2  \right) = \Lambda \left( \lambda_+ ^2  \right)- \Lambda\left( \lambda_-^2  \right)
\text{ and }
\alpha \geq \lambda_+, \ \beta \geq \lambda_-.
\]
\end{corollary}

\begin{proof}
    The identity \(\Lambda \left( \alpha ^2  \right)- \Lambda\left( \beta^2  \right) = \Lambda \left( \lambda_+ ^2  \right)- \Lambda\left( \lambda_-^2  \right)\) follows directly from Lemma \ref{2.8}. It remains to prove that \(\beta \geq \lambda_-\), since the proof of \(\alpha \geq \lambda_+\) is analogous.

    Let \(B_R \subset \subset D\) and choose \( \eta \in C_c^{\infty} (B_R; \mathbb{R}^d) \) such that $\eta\cdot e\leq0$ and $\eta\cdot e\not\equiv0$ on $B_R\cap\{H=0\}$. For \(\tau >0\), define the comparison function \(H_\tau (x) = H^+ (x) - H^-(x- \tau \eta(x) ) \), then \(\left\{ H_{\tau} < 0  \right\} \subset \left\{ H < 0  \right\}\). Since \(H\) is a local minimizer, we have \(J_{tp} (H,B_R) \leq J_{tp} (H_{\tau},B_R)\). Dividing by \(\tau\) and letting \(\tau \to 0^+\), we obtain
  \[
      \int_{\left\{H=0\right\} \cap B_R} \left( \Lambda \left( |\nabla H^-|^2 \right) - \Lambda \left( \lambda_-^2 \right) \right)(\eta \cdot e) \ dS \leq 0,
      \]
Since $\int_{B_R\cap\{H=0\}}\eta\cdot e\,dS<0$, we have \(\Lambda \left(|\nabla H^-|^2\right) \geq \Lambda \left(\lambda_-^2\right)\). Moreover, condition \eqref{F-condition} implies that \(\Lambda(t)\) is strictly increasing on \((0,+\infty)\), so \(|\nabla H^-| = \beta \geq \lambda_-\).
 
This completes the proof.
\end{proof}

We now prove that local minimizers \(u\) satisfy the free boundary problem \eqref{free-probelm} in the viscosity sense. We first introduce some necessary concepts. 

\begin{definition} Let $D$ be an open set, and let $\phi, u : D \rightarrow \R$. We say that $\phi$ touches $u$ from below (respectively, from above) at $x_0 \in D$ if 
\[\phi(x_0)=u(x_0) \ \text{and} \  \phi \leq u \ (\text{respectively, } \phi \geq u),\]
in a neighborhood of $x_0$. If $\phi(x) = u(x)$ only at $x = x_0$ in this neighborhood, we say the contact is strict.
\end{definition}

\begin{definition}A function $\phi :D \rightarrow \R$ is called an admissible comparison function in $D$ if it satisfies the following conditions:
\begin{enumerate}
  \item $\phi \in C^1(\overline{\set{\phi >0}} \cap D) \cap C^1(\overline{\set{\phi < 0}} \cap D)$.\\
  \item $\phi \in C^2(\set{\phi>0} \cap D) \cap C^2(\set{\phi <  0}\cap D)$.\\
  \item The boundaries $\partial \set{\phi >0}$ and $\partial \set{\phi < 0}$ are smooth manifolds in $D$. 
\end{enumerate}
\end{definition}

The following lemma shows that a local minimizer $u$ of \eqref{tp-f}  satisfies the free boundary conditions in \eqref{free-probelm} in the viscosity sense.

\begin{lemma}\label{free-cd-visco}
 Assume that $u$ is a local minimizer of \eqref{tp-f}. Let $x_0 \in \Gamma(u)$, then the following statements hold for every admissible comparison function \(\phi\):
 \begin{enumerate}
     \item [(a)] Assume that \(\phi\) touches \(u\) from below at \(x_0\).
     \begin{enumerate}
         \item [(a.1)] If \(x_0 \in \Gamma^+_{op}\), then \(|\nabla\phi^+(x_0)|\leq \lambda_+\);
         \item [(a.2)] If \(x_0 \in \Gamma^-_{op}\), then \(\phi^+ \equiv 0\) in a neighborhood of \(x_0\) and  \(|\nabla\phi^-(x_0)|\geq \lambda_-\);
         \item [(a.3)] If \(x_0 \in \Gamma_{tp}\), then \( \Lambda(\norms{\nabla \phi^+(x_0)}^2) - \Lambda(\norms{\nabla \phi^-(x_0)}^2) \leq \Lambda( \lambda_+^2) - \Lambda(\lambda_-^2)\) and \(|\nabla\phi^-(x_0)|\geq \lambda_-\).
     \end{enumerate}
     \item [(b)] Assume that \(\phi\) touches \(u\) from above at \(x_0\).
     \begin{enumerate}
         \item [(b.1)] If \(x_0 \in \Gamma^-_{op}\), then \(|\nabla\phi^-(x_0)|\leq \lambda_-\);
         \item [(b.2)] If \(x_0 \in \Gamma^+_{op}\), then \(\phi^- \equiv 0\) in a neighborhood of \(x_0\) and  \(|\nabla\phi^+(x_0)|\geq \lambda_+\);
         \item [(b.3)] If \(x_0 \in \Gamma_{tp}\), then \( \Lambda(\norms{\nabla \phi^+(x_0)}^2) - \Lambda(\norms{\nabla \phi^-(x_0)}^2) \geq \Lambda( \lambda_+^2) - \Lambda(\lambda_-^2)\) and \(|\nabla\phi^+(x_0)|\geq \lambda_+\).
     \end{enumerate}
 \end{enumerate}
\end{lemma}
\begin{proof}
We only prove (a.1), (b.2) and (a.3). The proofs of (a.2), (b.1) and (b.3) are analogous.

First, suppose that $x_0\in\Gamma_{op}^+$ and
that $\phi$ touches $u$ from below at $x_0$.
Then $u$ is a local minimizer of the one-phase
functional in a neighborhood of $x_0$.
By \cite[Lemma~3.4]{alt_free_1984},
\[
\limsup_{\substack{x\to x_0, \ u(x)>0}}
|\nabla u(x)|=\lambda_+.
\]
Since $\phi^+\leq u$ near $x_0$ and
$\phi^+(x_0)=u(x_0)=0$, we obtain
\(|\nabla\phi^+(x_0)|\leq\lambda_+\).

Next, suppose that $x_0\in\Gamma_{op}^+$ and
that $\phi$ touches $u$ from above at $x_0$.
Then $\phi^-\equiv0$ and
\[
0\leq u(x)\leq\phi^+(x)\leq C|x-x_0|
\]
in a neighborhood of $x_0$.
By Lemma~\ref{new functional}(i) and
Remark~\ref{rmk:fixed-functional-compactness},
up to a subsequence,
\[
u_{x_0,r_k}\to v,\qquad
\phi^+_{x_0,r_k}\to H_{\phi^+}:=(x\cdot e')^+,
\qquad e'=\nabla\phi^+(x_0),
\]
locally uniformly, where $v$ is a local minimizer
of the one-phase functional. 
Since $0\leq v\leq H_{\phi^+}$,
Lemma~\ref{non-deg-1} implies that $e'\neq0$.
By Lemma~\ref{asy-1}(i), after a rotation,
\[
v(x)=\gamma(x\cdot e')^++o(|x|),
\qquad 0<\gamma\leq1.
\]
Taking a further blow-up limit of $v$ at $0$,
we obtain the one-phase minimizer
$v_0(x)=\gamma(x\cdot e')^+$.
By \cite[Theorem~1.9]{alt_free_1984},
\(\gamma|e'|=\lambda_+\), we obtain $|\nabla\phi^+(x_0)|\geq\lambda_+$. Hence (b.2) follows.
 
Finally, suppose that \(x_0 \in \Gamma_{tp}\) and that \(\phi\) touches \(u\) from below at \(x_0\). Then \( u^- \leq \phi^-\). Moreover, for \(|x-x_0|\) sufficiently small, we have \(u^- \leq C_3 |x-x_0| \). By Lemma \ref{sup-inf}, it follows that \(|u(x)| \leq C_4|x-x_0| \)  in a neighborhood of \(x_0\). 
   
Now we again consider the blow-up sequences of \(u\) and \( \phi \) at \(x_0\). As in the proof of Lemma \ref{new functional}, after passing to a subsequence, we may assume that \(u_{x_0,r_k} \to v\) locally uniformly. By Remark~\ref{rmk:fixed-functional-compactness}, $v$ is also a local minimizer of \eqref{tp-f}. Moreover, \( |v(x)| \leq C_4 |x|\). By Lemma~\ref{non-deg-1} and the local uniform convergence, we have \(\sup_{B_r}v^\pm\geq c_\pm r\) for every \(r>0\). In particular, $0\in\Gamma_{tp}(v)$.

Since \(u^-\leq\phi^-\) near \(x_0\) and
\(x_0\in\overline{\Omega_u^-}\),
Lemma~\ref{non-deg-1} implies that
\(|\nabla\phi^-(x_0)|>0\). Set
\(e=-\frac{\nabla\phi^-(x_0)}{|\nabla\phi^-(x_0)|}\).
Since \(\phi^+\phi^-\equiv0\), the phasewise first-order
expansions give
\[
(\nabla\phi^+(x_0)\cdot x)^+
(\nabla\phi^-(x_0)\cdot x)^+=0
\qquad\text{for all }x\in\mathbb R^d.
\]
Hence \(\nabla\phi^+(x_0)=|\nabla\phi^+(x_0)|e\),
including the case \(\nabla\phi^+(x_0)=0\).
Therefore, the rescaled comparison functions converge
locally uniformly to
\[
H_\phi
=
|\nabla\phi^+(x_0)|(x\cdot e)^+
-
|\nabla\phi^-(x_0)|(x\cdot e)^-.
\]

Since $H_\phi\leq v$, we have
\[
0\leq v^-(x)\leq
|\nabla\phi^-(x_0)|(x\cdot e)^-.
\]
By Lemma~\ref{asy-1} (i), after a rotation, we obtain
\[
v^-(x)=\beta(x\cdot e)^-+o(|x|),
\]
where $\beta>0$ follows from Lemma~\ref{non-deg-1}.
Let $w$ be a blow-up limit of $v$ at $0$.
By Lemma~\ref{new functional} (i) and
Remark~\ref{rmk:fixed-functional-compactness},
$w$ is a local minimizer of \eqref{tp-f}, and \(w^-(x)=\beta(x\cdot e)^-\). Since $\beta>0$ and $w^+w^-\equiv0$, we have \(w^+\equiv0\) in \(\{x\cdot e\leq0\}\). Let $h$ solve
\[
\begin{cases}
\mathcal Qh=0,
&\text{in }B_1\cap\{x\cdot e>0\},\\
h=w^+,
&\text{on }\partial(B_1\cap\{x\cdot e>0\}).
\end{cases}
\]
Since $\mathcal Qw^+\geq0$ and $h=0$ on
$B_1\cap\{x\cdot e=0\}$, by the comparison principle,
odd reflection and the interior gradient estimate,
we obtain
\[
0\leq w^+(x)\leq h(x)\leq C(x\cdot e)
\quad\text{in }B_{\frac12}\cap\{x\cdot e>0\}.
\]
Applying Lemma~\ref{asy-1} (i) again, we obtain
\[
w^+(x)=\alpha(x\cdot e)^++o(|x|).
\]
Moreover, Lemma~\ref{non-deg-1} and the local
uniform convergence of the blow-up sequences give \(\sup_{B_r}w^+\geq c_+r\), which implies $\alpha>0$.

Taking a blow-up limit $v_0$ of $w$ at $0$, we obtain
\[
v_0(x)=\alpha(x\cdot e)^+-\beta(x\cdot e)^-,
\qquad \alpha,\beta>0,
\]
and $v_0$ is also a local minimizer of \eqref{tp-f}.
Since $H_\phi$ is one-homogeneous and $H_\phi\leq v$,
we have $H_\phi\leq v_0$.
By Corollary \ref{twp-plane-index}, we get 
\[
\Lambda \left( \alpha ^2  \right)- \Lambda\left( \beta^2  \right) = \Lambda \left( \lambda_+ ^2  \right)- \Lambda\left( \lambda_-^2  \right)
\qquad
\beta \geq \lambda_-,
\]
Since $H_\phi\leq v_0$, we have
\[
    |\nabla \phi^+ (x_0)| \leq \alpha, \qquad |\nabla \phi^- (x_0)|\geq \beta \geq \lambda_-.
\]
The fact that \(\Lambda\) is strictly increasing yields the conclusion of (a.3).

This completes the proof.
\end{proof}

\begin{remark}
Let \(u: D \to \mathbb{R} \) be continuous. If the conclusions of Lemma \ref{free-cd-visco} hold for every admissible comparison function \(\phi\), then we say that \(u\) satisfies the free boundary condition in \eqref{free-probelm} in the viscosity sense.
\end{remark}

The following consequence of Lemma \ref{free-cd-visco} concerns comparison functions that touch only one phase.

\begin{corollary}\label{viscosity solution cor}
    Let \(u : D\to \mathbb{R}\) be a continuous function satisfying the free boundary condition in \eqref{free-probelm} in the viscosity sense.
    \begin{enumerate}
    \item [(1)] If an admissible comparison function \(\phi\) touches \(u^+\) from above at \(x_0\in \partial\Omega^+_u\) (respectively, \(-u^-\) from below at \( x_0 \in \partial \Omega^-_u \)), then
        \[
                       |\nabla \phi^+(x_0)| \geq \lambda_+ \ ( \text{respectively,} \ |\nabla \phi^-(x_0)| \geq \lambda_-) .
        \]
        \item [(2)] If an admissible comparison function \(\phi\) touches \(u^+\) from below at \(x_0\in \Gamma^+_{op}\) (respectively, \(-u^-\) from above at \( x_0 \in \Gamma^-_{op} \)), then
        \[
            |\nabla \phi^+(x_0)| \leq \lambda_+ \ ( \text{respectively,} \ |\nabla \phi^-(x_0)| \leq \lambda_- ).
        \]
    \end{enumerate}
\end{corollary}
\begin{proof}
    Statements (1) and (2) follow directly from Lemma \ref{free-cd-visco}.
\end{proof}

\begin{definition}
    Let \(O \subset \mathbbm{R}^d \) be open and \(v\in C^2(O)\). If
 \[
     \mathcal{Q}v > 0 \quad (\text{respectively, } \mathcal{Q}v< 0) \quad \text{in } O, 
 \]
 then \(v\) is called a strict classical subsolution (respectively, supersolution) of \(\mathcal{Q}v = 0\) in \( O\).

 A function \(u \in C(O) \) is called a viscosity solution of 
 \[
     \mathcal{Q}u = 0 \quad \text{in } O,
 \]
 if \(u\) cannot be touched from below by a strict classical subsolution or from above by a strict classical supersolution at any point \(x_0 \in O\).

  We say that $u$ is a viscosity solution of problem \eqref{free-probelm} if \(u\) is a viscosity solution of \(\mathcal{Q}u = 0\) in \(\Omega_{u}^+ \cup \Omega_u^-\) and  satisfies the free boundary condition in \eqref{free-probelm} on \(\Gamma(u)\) in the viscosity sense.
\end{definition}

\section{Flatness implies \texorpdfstring{$C^{1,\gamma}$}{C1,gamma}}

In this section, we prove an improvement of flatness result. More precisely, suppose that \(u\) is \(\varepsilon\)-flat in a ball, that is, the function \(u\) is close to a two-plane solution \(H_{\alpha,e}\) in a ball. We show that, after a suitable rescaling, \(u\) is even closer to another two-plane solution \(H_{\tilde{\alpha}, \tilde{e}}\) in a smaller ball, where the parameters \(\alpha, \beta\) and the direction \(e\) are only slightly perturbed. This result is crucial for the proof of Theorem \ref{flat-reg}. To establish the improvement of flatness, we use the viscosity solution framework together with a partial Harnack inequality. These tools allow us to study the properties of the linearized sequence and identify the corresponding linearized problem. We then obtain the following improvement of flatness Theorem \ref{flat-lem}. 

\begin{theorem}\label{flat-lem}
For every \(L_1\geq\lambda_+>\lambda_->0\) and
\(\gamma\in(0,\frac{1}{2})\), there exist
\(\varepsilon_0>0\), \(C>0\) and \(\rho>0\),
depending only on \(d,c_0,C_0,\lambda_\pm,L_1,\gamma\)
and \(F\), such that if
\(u:B_1\to\mathbb{R}\) satisfies:
\begin{enumerate}
    \item $0 \in \Gamma_{tp}(u)$;
    \item $u$ satisfies the equation \eqref{free-probelm} in the viscosity sense;     
    \item $u$ is $\varepsilon_{0}$-flat in $B_{1}$, that is,
    \begin{equation*}
        \|u - H_{\alpha, e_{d}}\|_{L^{\infty}(B_{1})} \leq \varepsilon_{0}, \quad \text{for some } \lambda_+ \leq \alpha \leq L_1,
    \end{equation*}
\end{enumerate}
then there exist $\tilde{e} \in \mathbb{S}^{d - 1}$ and $\tilde{\alpha} \geq \lambda_+$ such that 
\begin{equation}\label{flat-result-1}
    |\tilde{e}- {e}_{d}| + |\tilde{\alpha} - \alpha| \leq C\|u - H_{\alpha, e_{d}}\|_{L^{\infty}(B_{1})}, 
\end{equation}
and
\begin{equation}\label{flat-result-2}
    \|u_{\rho} - H_{\tilde{\alpha}, \tilde{e}}\|_{L^{\infty}(B_{1})} \leq \rho^{\gamma}\|u - H_{\alpha, e_{d}}\|_{L^{\infty}(B_{1})},
\end{equation}
where  $u_{\rho}(x) = u_{0,\rho}(x) = \frac{u(\rho x)}{\rho}$.

\end{theorem}

The proof of Theorem~\ref{flat-lem} follows from
the two lemmas below. The associated linearized
problem is either a two-membrane problem or a
transmission problem, depending on the size of
$\alpha-\lambda_+$ relative to the flatness.

\begin{lemma}[Improvement of flatness: branching points]\label{lem-branch}
For every \(L_1\geq\lambda_+>\lambda_->0\),
\(\gamma\in(0,\frac{1}{2})\), and \(M>0\),
there exist
\(\varepsilon_1
=\varepsilon_1(\gamma,d,c_0,C_0,\lambda_\pm,L_1,M,F)>0\),
\(C_5
=C_5(\gamma,d,c_0,C_0,\lambda_\pm,L_1,M,F)>0\)
and
\(\rho
=\rho(\gamma,d,c_0,C_0,\lambda_\pm,L_1,M,F)>0\)
such that the following holds. Let \(u : B_1 \to \mathbb{R} \) satisfy conditions (1) and (2) of Theorem \ref{flat-lem}. Assume that $u$ is $\varepsilon_{1}$-flat in $B_{1}$, \(\lambda_+ \leq \alpha \leq L_1\) and \(0\leq \alpha-\lambda_+ \leq M \|u - H_{\alpha, e_d}\|_{L^\infty(B_1)}\). Then there exist \( \tilde{e} \in S^{d-1} \) and \( \tilde{\alpha} \geq \lambda_+ \) such that \eqref{flat-result-1} and \eqref{flat-result-2} hold with \(C=C_5\).
\end{lemma}

\begin{lemma}[Improvement of flatness: interior two-phase points]\label{lem-nonbranch}
For every \(L_1\geq\lambda_+>\lambda_->0\) and
\(\gamma\in(0,1)\), there exist
\(\varepsilon_2
=\varepsilon_2(\gamma,d,c_0,C_0,\lambda_\pm,L_1,F)>0\),
\(M_1
=M_1(\gamma,d,c_0,C_0,\lambda_\pm,L_1,F)>0\),
\(\rho
=\rho(\gamma,d,c_0,C_0,\lambda_\pm,L_1,F)>0\)
and
\(C_6
=C_6(\gamma,d,c_0,C_0,\lambda_\pm,L_1,F)>0\)
such that the following holds. Let \( u : B_1 \to \mathbb{R} \) satisfy conditions (1) and (2) of Theorem \ref{flat-lem}. Assume that $u$ is $\varepsilon_{2}$-flat in $B_{1}$, \(\lambda_+\leq \alpha\leq L_1\) and \( \alpha -\lambda_+\geq  M_1 \|u - H_{\alpha, e_d}\|_{L^\infty(B_1)}\). Then there exist \( \tilde{e} \in S^{d-1} \) and \( \tilde{\alpha} \geq \lambda_+ \) such that \eqref{flat-result-1} and \eqref{flat-result-2} hold with \(C=C_6\).
\end{lemma}

Next, we show that Theorem \ref{flat-lem} follows from Lemmas \ref{lem-branch} and \ref{lem-nonbranch}.

\begin{proof}[Proof of Theorem \ref{flat-lem}]
Fix \(\gamma\in(0,\frac12)\).
First apply Lemma~\ref{lem-nonbranch} with exponent
\(\frac{1+2\gamma}{4}\) and slope bound \(L_1+1\).
Then apply Lemma~\ref{lem-branch} with the same exponent
and slope bound, taking \(M=M_1\).
Choose
\(\varepsilon_0\leq\min\{\varepsilon_1,\varepsilon_2\}\),
and decrease it below if necessary.

Set \(\rho_0=1\), \(\alpha_0=\alpha\) and \(e_0=e_d\).
At step \(j\), after a rotation, we apply
Lemma~\ref{lem-branch} if
\[
\alpha_j-\lambda_+
\leq M_1
\|u_{0,\rho_j}-H_{\alpha_j,e_j}\|_{L^\infty(B_1)},
\]
and Lemma~\ref{lem-nonbranch} otherwise.
As long as \(\alpha_j\leq L_1+1\), iterating
\eqref{flat-result-2} gives
\[
\|u_{0,\rho_j}-H_{\alpha_j,e_j}\|_{L^\infty(B_1)}
\leq \rho_j^{\frac{1+2\gamma}{4}}
\|u-H_{\alpha,e_d}\|_{L^\infty(B_1)}.
\]
Since \(\sup_{j\geq0}\frac{\rho_{j+1}}{\rho_j}<1\),
we have \(\rho_j\to0\). By \eqref{flat-result-1} and the triangle inequality,
\[
|\alpha_j-\alpha|+|e_j-e_d|
\leq \max\{C_5,C_6\}
\sum_{i=0}^{j-1}\rho_i^{\frac{1+2\gamma}{4}}
\|u-H_{\alpha,e_d}\|_{L^\infty(B_1)}
\leq C\|u-H_{\alpha,e_d}\|_{L^\infty(B_1)}.
\]
Choose \(\varepsilon_0\) sufficiently small that
\(C\varepsilon_0<1\).
Then \(\lambda_+\leq\alpha_j<L_1+1\) at every step,
so the iteration can continue.

Now fix \(r\in(0,1)\) and choose \(j\) such that
\(\rho_{j+1}<r\leq\rho_j\).
By the definitions of \(u_{0,r}\) and \(H_{\alpha_j,e_j}\),
\[
\|u_{0,r}-H_{\alpha_j,e_j}\|_{L^\infty(B_1)}
\leq
\frac{\rho_j}{r}
\|u_{0,\rho_j}-H_{\alpha_j,e_j}\|_{L^\infty(B_1)}
\leq
Cr^{\frac{1+2\gamma}{4}}
\|u-H_{\alpha,e_d}\|_{L^\infty(B_1)}.
\]
Here \(C\) is independent of \(u\), \(r\), and \(j\),
since \(\frac{\rho_j}{r}\) is bounded by a fixed constant.

Finally, choose \(\rho\in(0,1)\) sufficiently small that \(C\rho^{\frac{1-2\gamma}{4}}\leq1\). Take \(j\) such that \(\rho_{j+1}<\rho\leq\rho_j\),
and set \(\tilde\alpha=\alpha_j\) and \(\tilde e=e_j\).
These estimates give
\eqref{flat-result-1} and \eqref{flat-result-2}.
\end{proof}

To prove Lemmas \ref{lem-branch} and \ref{lem-nonbranch}, we argue by contradiction. Hence, we consider a sequence \( u_k \) satisfying the assumptions of the corresponding lemma  such that
\begin{equation}\label{def-uk}
   \varepsilon_k:= \Norm{u_k - H_{\alpha_k,e_d}}_{L^{\infty}(B_1)} \rightarrow 0, \quad \text{as $k \rightarrow +\infty$},
\end{equation}
with
\begin{equation}\label{def-ak}
  \lambda_+ \leq \alpha_k \leq L_1.
\end{equation}

Define
\begin{equation}\label{def-l}
\ell := B_{\lambda_+} \lim_{k \to \infty} \frac{\Lambda(\alpha_k^2) - \Lambda(\lambda_+^2)}{B_{\alpha_k} \varepsilon_k} = B_{\lambda_-} \lim_{k \to \infty} \frac{\Lambda(\beta_k^2) - \Lambda(\lambda_-^2)}{B_{\beta_k} \varepsilon_k}.
\end{equation}
After passing to a subsequence, we may assume that the above limit exists in \([0,\infty]\).  The case \(\ell = \infty\) corresponds to Lemma \ref{lem-nonbranch}, and the case \(0 \leq \ell < \infty\) corresponds to Lemma \ref{lem-branch} and \(\alpha_k \to \lambda_+\).

We define the linearized sequence \( v_k \) by
\begin{equation}\label{def-vk}
  v_{k}(x)=\left\{\begin{array}{ll}v^+_{ k}(x):=\frac{u_{k}(x)-\alpha_{k} x_{d}}{\varepsilon_{k} \alpha_{k}}, & x \in \Omega_{u_{k}}^{+} \cap B_{1}, \\ v^-_{ k}(x):=\frac{u_{k}(x)-\beta_{k} x_{d}}{\varepsilon_{k} \beta_{k}}, & x \in \Omega_{u_{k}}^{-} \cap B_{1}.
  \end{array}\right.
\end{equation}

In the following, for every \(r>0\), we set
\[
B_r^\pm := B_r \cap \{ \pm x_d > 0\}.
\]

We next establish the compactness property of the linearized sequence $v_k$.

\begin{lemma}[Compactness of the linearized sequence]\label{compact-linear} Let \(u_k\) be a sequence of functions satisfying (1) and (2) of Theorem \ref{flat-lem} for every \(k\). Let \(\varepsilon_k\) and \(\alpha_k\) be as in \eqref{def-uk} and \eqref{def-ak}, respectively. Let \(v_k\) be defined by \eqref{def-vk}. Then, up to a subsequence, there exist functions $v^+ \in C^{0,\alpha}(\overline{B_{\frac{1}{2}}^+})$ and $v^- \in C^{0,\alpha}(\overline{B_{\frac{1}{2}}^-})$
satisfying 
\[ v^+ \leq v^- \ \text{on $B_{\frac{1}{2}} \cap \set{x_d=0}$},\ 
\text{and $v^+(0)=v^-(0)=0$},\]
such that:
\begin{enumerate}
  \item the graph 
 \[
\Gamma_{k}^{ \pm}:=\left\{\left(x, v^\pm_{k}(x)\right): x \in \overline{\Omega_{u_{k}}^{ \pm} \cap B_{\frac{1}{2}}}\right\},
\]
converges in the Hausdorff distance to
\[
\Gamma^{ \pm}=\left\{\left(x, v^{ \pm}(x)\right): x \in \overline{B_{\frac{1}{2}}^{ \pm}}\right\};
\]

\item The sequence $v^\pm_{k} \to v^{\pm}$ uniformly on $B_{\frac{1}{2}}^{\pm} \cap \set{\pm x_d \geq \delta}$ for every $\delta >0$;
\item If $x_k \in \overline{\Omega_{u_k}^{\pm}} \cap B_1$,  $x_k \to x_0 \in \overline{B_{\frac{1}{2}}^{\pm}}$, then \( v^{\pm}(x_0) = \lim_{k \rightarrow+\infty} v^\pm_{k}(x_k)\);
\item If $x_k \in \partial \Omega_{u_k}^{\pm}$, $x_k \to x \in B_{\frac{1}{2}}\cap \set{x_d =0}$, then 
\[ v^{\pm}(x) =- \lim_{k \rightarrow+\infty}\frac{x_k \cdot e_d}{\varepsilon_k}.\]
\end{enumerate}
In particular, \(\{x_d = 0\} \cap \overline{B_{\frac{1}{2}}}\) decomposes into an open jump set
\[
\mathcal{J} = \{v^+ < v^-\} \cap \{x_d = 0\} \cap \overline{B_{\frac{1}{2}}},
\]
and its complementary contact set
\[
\mathcal{C} = \{v^+ = v^-\} \cap \{x_d = 0\} \cap \overline{B_{\frac{1}{2}}}.
\]
Moreover, if \(x \in \mathcal{J}\), then
\begin{equation}\label{21}
   \liminf_{k \to \infty} dist(x, \partial\Omega_{u_k}^+ \cap \partial\Omega_{u_k}^-) > 0. 
\end{equation}
 
In particular, for every \(x \in \mathcal{J}\), there exist two sequences \(x_k^\pm \in \Gamma_{op}^{\pm}(u_k)\) such that \(x_k^\pm \to x\).
\end{lemma}

In the next lemma, we identify the limiting problem satisfied by the function \(v\),  which is defined by
\begin{equation}\label{def-v+-}
    v(x) =
\begin{cases} 
v^+(x), & \text{for } x \in B_{\frac{1}{2}}^{+}, \\
v^-(x), & \text{for } x \in B_{\frac{1}{2}}^{-},
\end{cases}
\end{equation}
where \(v^+\) and \(v^-\) are the limiting functions obtained in Lemma \ref{compact-linear}.

Hereafter, after passing to a further subsequence, we may assume that \(\alpha_k \to \alpha_{\infty}\) and $\beta_k \to \beta_{\infty}$ as \(k \to \infty\). The frozen operators appearing in the limiting problem are \(\mathcal L_{\alpha_\infty}\) and \(\mathcal L_{\beta_\infty}\) in \eqref{eq:frozen-linearized-notation}.

\begin{lemma}[The linearized problem]\label{linear-pro} Let $u_k$, $\varepsilon_k$, $\alpha_k$, $v_k$ and $\ell$ be defined as in \eqref{def-uk} -- \eqref{def-vk}, and let $v^+$ and $v^-$ be as in Lemma \ref{compact-linear}:

If \(\ell = \infty\), then \(\mathcal{J} = \emptyset \) and \(v^{\pm}\) solve the following transmission problem in the viscosity sense:
\begin{equation}\label{tra-pro}
  \left\{   
  \begin{array}{ll}
   \mathcal{L}_{\alpha_{\infty}} v^+ =  0, \quad & \text{in $B_{\frac{1}{2}}^+$}, \\
\mathcal{L}_{\beta_{\infty}} v^- =  0, \quad & \text{in $B_{\frac{1}{2}}^-$}, \\
   B_{\alpha_\infty}\partial_d v^{+} =   B_{\beta_\infty}\partial_d v^{-}, \quad & \text{on $B_{\frac{1}{2}} \cap  \set{x_d =0}$}, 
  \end{array}
  \right.
\end{equation}

If \(0 \leq \ell < \infty\), then \(v^{\pm}\) solve the following two-membranes problem in the viscosity sense:
 \begin{equation}\label{mem-pro}
  \left\{   
  \begin{array}{ll}
   \mathcal{L}_{\lambda_+} v^+ =  0, \quad & \text{in $B_{\frac{1}{2}}^+$}, \\
\mathcal{L}_{\lambda_-} v^- =  0, \quad & \text{in $B_{\frac{1}{2}}^-$}, \\
B_{\lambda_\pm}\partial_d v^{\pm} + \ell \geq 0, \quad & \text{on $B_{\frac{1}{2}} \cap  \set{x_d =0}$}, \\
B_{\lambda_\pm}\partial_d v^{{\pm}} + \ell = 0, \quad &\text{in $\mathcal{J}$},\\
B_{\lambda_+}\partial_d v^{+} =   B_{\lambda_-}\partial_d v^{-}, \quad &\text{in $\mathcal{C}$},\\
v^+ \leq v^-,  &\text{in $B_{\frac{1}{2}} \cap  \set{x_d =0}$}.
  \end{array}
  \right.
\end{equation}
\end{lemma}

\begin{remark}
By a viscosity solution of \eqref{tra-pro} or \eqref{mem-pro}, we mean a function \( v \) as in \eqref{def-v+-} such that \( v^\pm \) are continuous in \( B_{\frac{1}{2}}^{\pm}\), satisfy the corresponding equations in \( B_{\frac{1}{2}}^{\pm} \) in the viscosity sense (equivalently, in the classical sense), and satisfy the following statements.

\begin{itemize}
\item If $\ell = \infty$, we consider the transmission problem \eqref{tra-pro}. Let \( s, t \in \mathbb{R} \) and \( \tilde{P} \) be a quadratic polynomial such that \( \partial_d \tilde{P} = 0 \) on \( \{x_d=0\} \). For \(\gamma=\alpha_\infty,\beta_\infty\), if \( \mathcal{L}_{\gamma}\tilde{P} \geq 0 \) (respectively, \( \mathcal{L}_{\gamma}\tilde{P} \leq 0 \)) and 
\[
P := s x_d^+ - t x_d^- + \tilde{P},
\]
touches \( v \) strictly from below (respectively, from  above) at \( x_0 \in B_{\frac{1}{2}} \cap \{x_d = 0\} \), then
\[
B_{\alpha_\infty} s \leq   B_{\beta_\infty} t \quad (\text{respectively, } B_{\alpha_\infty} s \geq   B_{\beta_\infty} t ).
\]

\item If $0 \leq \ell < \infty$, we consider the two-membranes problem \eqref{mem-pro}. Then
\begin{enumerate}

\item if \(P^+\) (respectively, \(P^-\)) is a quadratic
polynomial with \(\mathcal{L}_{\lambda_+}P^+\leq 0\)
(respectively, \(\mathcal{L}_{\lambda_-}P^-\geq 0\))
touching \(v^+\) strictly from above
(respectively, \(v^-\) strictly from below)
at \(x_0\in B_{\frac{1}{2}}\cap\{x_d=0\}\), then
\(B_{\lambda_+}\partial_d P^+(x_0)+\ell\geq 0\) (respectively, \(B_{\lambda_-}\partial_d P^-(x_0)+\ell\geq 0\) ).
\item if \(P^+\) (respectively, \(P^-\)) is a quadratic
polynomial with \(\mathcal{L}_{\lambda_+}P^+\geq 0\)
(respectively, \(\mathcal{L}_{\lambda_-}P^-\leq 0\))
touching \(v^+\) strictly from below
(respectively, \(v^-\) strictly from above)
at \(x_0\in\mathcal{J}\), then
\(B_{\lambda_+}\partial_d P^+(x_0)+\ell\leq 0\) (respectively, \(B_{\lambda_-}\partial_d P^-(x_0)+\ell\leq 0\)).
\item if \( s, t \in \mathbb{R} \) and \( \tilde{P} \) is a quadratic polynomial with \( \mathcal{L}_{\lambda_{\pm}}\tilde{P} \geq 0 \) (respectively, \( \mathcal{L}_{\lambda_{\pm}}\tilde{P} \leq 0 \)) such that \( \partial_d \tilde{P} = 0 \) on \( \{x_d=0\} \) and 
\[
P := s x_d^+ - t x_d^- + \tilde{P},
\]
touches \( v \) strictly from below (respectively, above) at \( x_0 \in B_{\frac{1}{2}} \cap \{x_d = 0\} \), then
\[
B_{\lambda_+} s \leq B_{\lambda_-} t \quad (\text{respectively, } B_{\lambda_+} s \geq B_{\lambda_-} t).
\]
\end{enumerate}
\end{itemize}

It suffices to consider strict differential inequalities.
Indeed, for a test function \(P\) touching from below,
set
\[
P_\delta=P-\delta|x_d|+\delta x_d^2.
\]
Then \(P_\delta\) remains a strict lower test near
the contact point and
\[
\mathcal L_\gamma P_\delta
=\mathcal L_\gamma P+2\delta N_\gamma>0
\]
in the corresponding half-balls.
Letting \(\delta\downarrow0\) gives the desired
inequalities. The case of touching from above
is analogous.
\end{remark}

\subsection{Compactness of the Linearized Sequence}
As shown in \cite{de_philippis_regularity_2021} for the classical two-phase Bernoulli problem, a partial Harnack inequality is a key tool for proving the compactness of \(\{v_k\}\). We follow this approach and begin with the following lemma.

\begin{lemma}\label{har-1}
There exists a constant $\tau_1=\tau_1(d,c_0,C_0) > 0$ such that the following holds. Let $v\in C(B_1(0))$ satisfy $\mathcal{Q}v = 0$ in $\set{v>0}$ and 
\[\lambda(x_d+b)^+ \leq v(x) \leq \lambda(x_d+a)^+, \quad \text{in $B_1(0)$},\]
for some $a, b \in (-\tfrac{1}{100},\tfrac{1}{100})$, $\lambda>0$. Then for every $\varepsilon \in (0,\frac{1}{2})$ and $P := \frac{1}{2}e_d$, we have 
\[
v(P) \leq \lambda(1-\varepsilon)\left(\frac{1}{2}+a\right)^{+} \to v(x) \leq \lambda(1-\tau_1 \epsilon)\left(x_{d}+a\right)^{+} \quad \text{in } B_{\frac{1}{4}}(0),\]
and
\[
v(P) \geq \lambda(1+\varepsilon)\left(\frac{1}{2}+b\right)^{+} \to v(x) \geq \lambda(1+\tau_1 \epsilon)\left(x_{d}+b\right)^{+} \quad \text{in } B_{\frac{1}{4}}(0) .
\]
\end{lemma}

\begin{proof}
We prove only the first assertion, since the second follows from a similar argument. 
By the assumptions and $\norms{a} < \frac{1}{100}$, we have
\[ \lambda(x_d+a)^+ \geq v \geq 0, \quad \text{ in $B_{\frac{1}{4}}(P)$},\]
and 
\[ \lambda(\frac{1}{2}+a)^+ - v(P) \geq \lambda \varepsilon (\frac{1}{2}+a)^+ \geq \frac{49}{100} \lambda \varepsilon.\]

Hence, by the Harnack inequality (Theorem 3.9 and Theorem 3.13 in \cite{maly_fine_1997}), there exists a constant $c_1=c_1(c_0,C_0,d)>0$, such that 
\[ v(x) \leq \lambda(x_d+a)^+ - \lambda c_1 \varepsilon \leq \lambda (1-c_2\varepsilon) (x_d +a)^+,\]
in \(B_r(P)\), for \(0<r <\frac{1}{16}\).

Fix $r>0$ sufficiently small and define $h(x):=\lambda(x_d+a)^+$ in $B_1(0)$ and $w: B_1(0) \to \mathbb{R}$ as 
\[
\left\{\begin{array}{ll}
\mathcal{Q} w=0, & \text{ in }\left(B_{1}(0) \setminus B_{r}(P)\right) \cap\left\{x_{d}>-a\right\}, \\ w=0, & \text{ on } B_{1} \cap\left\{x_{d}=-a\right\}, \\ w=\lambda\left(x_{d}+a\right)^{+}, & \text{on } \partial B_{1}(0) \cap\left\{x_{d}>-a\right\}, \\ w=\lambda(1-c_2 \varepsilon)\left(x_{d}+a\right)^{+}, & \text{on } \partial B_{r}(P) \cap\left\{x_{d}>-a\right\}.\end{array}\right.
\]

Set $z(x): = h(x)-w(x)$. Then \(z(x)=0\) on \((B_{1} \cap\left\{x_{d}=-a\right\} ) \cup (\partial B_{1}(0) \cap\left\{x_{d}>-a\right\} )\) and \(z(x)= c_2\lambda\varepsilon(x_d+a)^+\) on \(\partial B_{r}(P) \cap\left\{x_{d}>-a\right\} \). The comparison principle gives that \(z\geq 0\) in \(\left(B_{1}(0) \setminus B_{r}(P)\right) \cap\left\{x_{d}>-a\right\}\).
 
Since \(\mathcal{Q}h=0\) and \(\mathcal{Q}w=0\), we have 
\[
F'(|\nabla h|^2)\nabla h - F'(|\nabla w|^2)\nabla w = \int_0^1 \frac{d}{dt}\left( F'(|\nabla w + t(\nabla h -\nabla w )|^2) \left(\nabla w + t(\nabla h -\nabla w )\right) \right)dt.
\]
Set \(\epsilon_t := \nabla w (x) + t(\nabla h (x)-\nabla w (x))\) and \(\bar{a}_{ij}(x):= \int_0^1 a_{ij}(\epsilon_t(x)) dt\). By condition \eqref{F-condition}, we obtain that for every \(\eta \in \mathbbm{R}^d \),
\[
    c_0|\eta|^2\leq \bar{a}_{ij}(x)\eta_i\eta_j \leq 3C_0|\eta|^2.
\]
Thus \(z\) satisfies \(\mathcal{G}(z):=\Div(\bar{a}_{ij}(x)\partial_j z) =0\), and \(\mathcal{G}\) is uniformly elliptic. 
Since $h=\lambda(x_d+a)^+$ in $\{x_d>-a\}$, we also have
\(
a_{ij}(\nabla w)\partial_{ij}z=0\). By \eqref{ellptic-cd}, the Harnack inequality and a standard boundary comparison argument, we obtain
\[
    \frac{z(x)}{(x_d+a)^+} \geq \lambda\tau_1\varepsilon >0, \quad \text{in $B_{\frac{1}{4}}(0) \cap \set{x_d >-a}$}, 
\] 
for some constant \(\tau_1>0\). Hence,
\[ w \leq \lambda(1- \tau_1 \varepsilon)(x_d+a)^+, \quad \text{in $B_{\frac{1}{4}}(0) \cap \set{x_d >-a}$}.\]
Furthermore, an application of the comparison principle gives 
\[ v \leq  w, \quad \text{in $B_1 \setminus B_r(P)$}.\]
Choose $ 0<r<\frac{1}{16}$ sufficiently small so that $B_{\frac{1}{4}}(0) \subset B_1 \setminus B_r(P)$. Combining the above estimates yields the desired conclusion.

This completes the proof.
\end{proof}

We next prove two partial Harnack inequalities. Their proofs are based on comparison with suitable test functions. To construct these test functions, we introduce the following auxiliary function \(\psi\).

Set \( Q := \frac{1}{5} e_d \), and define the function \( \psi:B_1 \rightarrow \R \) as 
\begin{equation}\label{psi}
    \psi := \begin{cases}
  1, \quad &\text{if $x \in \overline{B_{\frac{1}{100}}(Q)}$}, \\
  \kappa_1 \ch{ \norms{x-Q}^{-m} - \ch{\tfrac{3}{4}}^{-m}}, \quad &\text{if $x \in B_{\frac{3}{4}}(Q) \setminus \overline{B_{\frac{1}{100}}(Q)}$}, \\
  0, \quad &\text{otherwise},
\end{cases}
\end{equation}
where \( \kappa_1 >0 \) is chosen so that \(  \kappa_1 \ch{ \ch{\tfrac{1}{100}}^{-m} - \ch{\tfrac{3}{4}}^{-m}} = 1\) and \( m > \frac{3dC_0}{c_0}-2\). 

A direct computation shows that \( \psi \) satisfies the following properties: 
\begin{itemize}
  \item[$(\psi. 1)$] $0 \leq \psi \leq 1$ in $B_1$, and $\psi = 0$ on $\partial B_1$.
  \item[$(\psi.2)$] For any \(p>0\) and
\(q\in\mathbb R\setminus\{0\}\),
\(
q\,\operatorname{div}\left(
F'(|p(e_d-q\nabla\psi)|^2)p(e_d-q\nabla\psi)
\right)<0\) in \(\{\psi>0\}\setminus\overline{B_{\frac{1}{100}}(Q)}.\)
  \item[$(\psi. 3)$]$\partial_d \psi >0$ in $\set{\psi >0} \cap \set{\norms{x_d}\leq \tfrac{1}{100}}$. 
  \item[$(\psi. 4)$] $\psi \geq c_3 >0$ in $B_{\frac{1}{6}}$.
\end{itemize}

\begin{lemma}[Partial Boundary Harnack I]
\label{lem:3.8}
Let \(\lambda_+ > \lambda_- > 0\). There exist constants 
\(\varepsilon_3 = \varepsilon_3(d,c_0,C_0, \lambda_{\pm}) > 0\) and 
\(c_4 = c_4(d,c_0,C_0, \lambda_{\pm}) \in (0, 1)\) such that the following holds. 

Let
\(u : B_4 \to \mathbb{R}\) satisfy (2) in Theorem \ref{flat-lem}.
Let \(|a_{\pm}|, |b_{\pm}| < \frac{1}{100}\) be such that
\[
b_\pm \leq a_\pm, \qquad b_+ \leq b_-, \qquad  a_+\leq a_-,
\]
and
\[
(a_- - b_-) + (a_+ - b_+) \leq \varepsilon_3.
\]
Assume that for \(x \in B_4\):
\[
\lambda_+(x_d + b_+)^+ \leq u^+(x) \leq \lambda_+(x_d + a_+)^+
\]
and
\[
-\lambda_-(x_d + b_-)^- \leq -u^-(x) \leq -\lambda_-(x_d + a_-)^-.
\]
Then there exist \(\bar{a}_{\pm}, \bar{b}_{\pm} \in (-\frac{1}{100}, \frac{1}{100})\) satisfying
\[
b_\pm\leq\bar{b}_\pm\leq\bar{a}_\pm\leq a_\pm,\qquad
\bar{b}_+ \leq \bar{b}_-,\qquad
\bar{a}_+ \leq \bar{a}_-,
\]
and
\[
\bar{a}_- - \bar{b}_- \leq c_4(a_- - b_-),\qquad 
\bar{a}_+ - \bar{b}_+ \leq c_4(a_+ - b_+)
\]
such that for \(x \in B_{\frac{1}{6}}\),
\[
\lambda_+(x_d + \bar{b}_+)^+ \leq u^+(x) \leq \lambda_+(x_d + \bar{a}_+)^+
\]
and
\[
-\lambda_-(x_d + \bar{b}_-)^- \leq -u^-(x) \leq -\lambda_-(x_d + \bar{a}_-)^-.
\]
\end{lemma}\begin{proof} We only prove the improvement of the positive part, since the negative part can be treated in the same way. If $a_+=b_+$, no improvement of the positive part
is needed. Thus we may assume that $a_+>b_+$. 
Set \(P = (0, \dots, 0, 2)\) and distinguish the following two cases:

\textbf{Case 1.} Improvement from above. Assume that 
\[
u^+(P) \leq \lambda_+(2 + a_+)^+ - \frac{\lambda_+(a_+ - b_+)}{2}.
\]

Set \(\varepsilon := a_+ - b_+ \leq \varepsilon_3\). Then
\[
u^+(P) \leq \lambda_+(2 + a_+)^+ - \frac{\lambda_+ \varepsilon}{2} \leq \lambda_+(1 - c\varepsilon)(2 + a_+)^+,
\]
for a suitable constant $c$. Applying Lemma \ref{har-1} to $u^+$, we know there exists a $\tau_1(d,c_0,C_0) > 0$ such that
\begin{equation}\label{3.13}
    u^+ \leq \lambda_+(1 - \tau_1\varepsilon)(x_d + a_+)^+ \quad \text{in} \ B_1.
\end{equation}

Let $\psi$ be as in \eqref{psi}. For $t \in [0, 1]$, define
\[
f_t = \lambda_+\left(1 - \frac{\tau_1\varepsilon}{2}\right)\left(x_d + a_+ - t c \varepsilon \psi\right)^+,
\]
where $c = c(d,c_0,C_0)$ is chosen sufficiently small such that for every $x \in B_{\frac{1}{100}}(Q)$ and
$t \in [0, 1)$,
\begin{equation}\label{3.14}
u(x) \leq \lambda_+(1 - \tau_1\varepsilon)(x_d + a_+)^+ 
\leq \lambda_+\left(1 - \frac{\tau_1\varepsilon}{2}\right)(x_d + a_+ - c\varepsilon)^+ < f_t(x). 
\end{equation}
By \eqref{3.13} and (1) in Corollary
\ref{viscosity solution cor}, we have
$f_0>u$ on $\overline{\Omega_u^+}\cap
\overline{B_{\frac34}(Q)}$.

Let $\bar{t} \in (0, 1]$ be the largest $t$ such that $f_t \geq u$ in $B_1$. We claim that 
$\bar{t} = 1$. Suppose  $\bar{t} < 1$. Then there exists $\bar{x}\in
\overline{\Omega_u^+}\cap B_1$ such that
\begin{equation}\label{3.15}
    u(x) - f_{\bar{t}}(x) \leq u(\bar{x}) - f_{\bar{t}}(\bar{x}) = 0 \quad \text{for all } x \in B_1.
\end{equation}

By \eqref{3.14}, we know $\bar{x} \notin B_{\frac{1}{100}}(Q)$. By ($\psi$.1) and \eqref{3.13} we obtain $\bar{x} \in \{1 >\psi > 0\}$. Moreover, $\bar{x} \in \{f_{\bar{t}} = 0\}$. If not, a direct computation gives
\[
    \mathcal{Q} f_{\bar{t}}(\bar{x}) = \lambda_+(1 - \frac{\tau_1\varepsilon}{2}) \Div \left(F'(|\lambda_+(1 - \frac{\tau_1\varepsilon}{2})(e_d-\bar{t}c\varepsilon \nabla \psi)|^2)(e_d-\bar{t}c\varepsilon \nabla \psi) \right) < 0,
\] 
but $\mathcal{Q} u(\bar{x}) = 0$, a contradiction with \eqref{3.15}. Assume now that $\bar{x} \in
\{f_{\bar{t}} = 0\}$. Then $\bar{x} \in \{|x_d| < \frac{1}{100}\}$. Since $u$ is a viscosity solution, by ($\psi$.3) we have
\[
\lambda_+^2 \leq |\nabla f_{\bar{t}}(\bar{x})|^2 = \lambda_+^2\left(1 - \frac{\tau_1\varepsilon}{2}\right)^2\left(1-2c\varepsilon\bar{t}\partial_d\psi(\bar{x}) + o(\varepsilon)\right) < \lambda_+^2
\]
for sufficiently small $\varepsilon$. This also gives a contradiction. Hence, $\bar{t} = 1$. By ($\psi$.4), for every $x \in B_{\frac{1}{6}}$,
\[
u(x) \leq \lambda_+\left(1 - \frac{\tau_1\varepsilon}{2}\right)(x_d + a_+ - c\varepsilon\psi)^+ \leq \lambda_+\left(x_d + a_+ - c_5\varepsilon\right)^+
\]
for a suitable constant $c_5>0$. Setting
\[
\bar{a}_+ = a_+ - c_5\varepsilon, \quad \bar{b}_+ = b_+, \quad c_4 = 1-c_5,
\]
we obtain the desired conclusion in this case.

\textbf{Case 2.} Improvement from below. Assume that
\[
u^+(P) \geq \lambda_+(2 + b_+)^+ + \frac{\lambda_+(a_+ - b_+)}{2}.
\]
Again, set \(\varepsilon := a_+ - b_+ \leq \varepsilon_3\). Arguing as in Case 1 and applying Lemma \ref{har-1}, we obtain
\begin{equation}\label{3.16}
    u^+ \geq \lambda_+(1 + \tau_1\varepsilon)(x_d + b_+)^+ \quad x\in  B_1,
\end{equation}
for some \(\tau_1=\tau_1(d,c_0,C_0) >0\).

We divide the argument into two subcases:

\textbf{Case 2.1.} Assume that
\[
0\leq b_- - b_+ \leq \eta\varepsilon,
\]
where $\eta \ll \tau_1(d)$ is a small universal constant to be fixed later. In this case, for $x \in B_1$,
\begin{equation}
\begin{aligned}\label{3.17}
u = u^+ -u^-&\geq \lambda_+(1 + \tau_1\varepsilon)(x_d + b_+)^+ - \lambda_-(x_d + b_-)^-\\
&\geq \lambda_+(1 + \tau_1\varepsilon)(x_d + b_+)^+ - \lambda_-(1+c_6\eta\varepsilon)(x_d + b_+)^-,
\end{aligned}
\end{equation}
for a small constant \(c_6>0\). Choose a universal constant $0 < c_7 \ll \tau_1(d,c_0,C_0)$ such that 
\[
(1 + \tau_1\varepsilon)(x_d + b_+)^+ \geq \left(1 + \frac{\tau_1\varepsilon}{2}\right)(x_d + b_+ + c_7\varepsilon)^+
\]
in $B_{\frac{1}{100}}(Q)$. Let $\psi$ be as in \eqref{psi} and for $t \in [0, 1]$, define
\[
f_t(x) = \lambda_+\left(1 + \frac{\tau_1\varepsilon}{2}\right)\left(x_d + b_+ + c_7 t\varepsilon\psi\right)^+ - \lambda_-(1 + c_6\eta\varepsilon)\left(x_d + b_+ + c_7 t\varepsilon\psi\right)^-
\]
By \eqref{3.16}
\[
u(x) \geq \lambda_+(1 + \tau_1\varepsilon)(x_d + b_+)^+ \geq \lambda_+\left(1 + \frac{\tau_1\varepsilon}{2}\right)(x_d + b_+ + c_7\varepsilon)^+ 
\geq f_1(x) > f_t(x),
\]
for every $x \in B_{\frac{1}{100}}(Q)$, $t \in [0, 1)$. Moreover, by the first inequality in \eqref{3.17}
and the strict Bernoulli inequalities below at $t=0$,
we have $u>f_0$ in $\overline{B_{\frac34}(Q)}$.

As in Case 1, let $\bar t\in(0,1]$ be the largest
$t$ such that $f_t\leq u$ in $B_1$. If $\bar t<1$,
there exists $\bar x\in\{0<\psi<1\}$ such that
\begin{equation}\label{3.188}
u(x)-f_{\bar t}(x)\geq
u(\bar x)-f_{\bar t}(\bar x)=0,
\quad x\in B_1.
\end{equation}

Since \( \mathcal{Q} f^{+}_{\bar{t}} > 0\) in $\{f_{\bar{t}} > 0\} \setminus B_{\frac{1}{100}}(Q)$ and \(\mathcal{Q}f^{-}_{\bar{t}} < 0\) in $\{f_{\bar{t}} < 0\} \setminus B_{\frac{1}{100}}(Q)$, the same argument as in Case 1 shows that $\bar{x}$ must be a free boundary
point. Since $f_{\bar{t}}$ changes sign in a neighborhood of $\bar{x}$, \eqref{3.188} implies that either \( \bar{x} \in \Gamma_{op}^+ \) or \(\bar{x} \in \Gamma_{tp} \).

If \( \bar{x} \in \Gamma_{op}^+ \), then by the definition of viscosity solution and ($\psi$.3),
\[
\lambda_+^2 \geq |\nabla f_{\bar{t}}^+(\bar{x})|^2 =  \lambda_+^2\left(1 + \frac{\tau_1\varepsilon}{2}\right)^2\left(1 + 2c_7\varepsilon\bar{t}\partial_d\psi(\bar{x}) + o(\varepsilon)\right)> \lambda_+^2,
\]
which is a contradiction for sufficiently small  $\varepsilon >0$. 

If \(\bar{x} \in \Gamma_{tp} \), then
\[ \begin{array}{ll}
  \Lambda( \lambda_+^2 )-\Lambda(\lambda_-^2 ) &\geq \Lambda(\norms{\nabla f_{\bar{t}}^+(\bar{x})}^2) -\Lambda(\norms{\nabla f_{\bar{t}}^-(\bar{x})}^2) \\
   & = \Lambda(\lambda^2_+) + \frac{B_{\lambda_+}}{2}(\tau_1+ 2c_7\bar{t} \partial_d \psi ) \varepsilon - \Lambda(\lambda^2_-) -   B_{\lambda_-}(c_6\eta+ c_7\bar{t} \partial_d \psi ) \varepsilon  + o(\varepsilon) \\
   & = \Lambda(\lambda^2_+) - \Lambda(\lambda^2_-) + c_7\bar{t} \partial_d \psi \varepsilon (B_{\lambda_+}-B_{\lambda_-}) + \frac{B_{\lambda_+}}{2}\tau_1 \varepsilon -c_6\eta B_{\lambda_-}\varepsilon + o(\varepsilon)\\
   & > \Lambda(\lambda^2_+) - \Lambda(\lambda^2_-),
\end{array}\]
Here we use condition \eqref{F-cd-2} and choose \(c_6\), \(\eta\), \(\varepsilon>0\) sufficiently small.
This also gives a contradiction. 
Therefore, $\bar t=1$. By $(\psi.4)$, choosing
$c_6\eta,c_5\leq\frac{c_3c_7}{2}$, we obtain
\[
(1+c_6\eta\varepsilon)
(x_d+b_++c_7\varepsilon\psi)^-
\leq (x_d+b_++c_5\varepsilon)^-
\]
in $B_{\frac16}$. Hence the conclusion holds with
\[
\bar b_+=b_++c_5\varepsilon,\qquad
\bar b_-=\max\{b_-,\bar b_+\},\qquad
\bar a_\pm=a_\pm.
\]

\textbf{Case 2.2.} Assume that
\[
 b_- - b_+ \geq \eta\varepsilon,
\]
where $\eta$ is chosen as in Case 2.1. Consider the function
\[
f_t(x) = \lambda_+\left(1 + \frac{\tau_1\varepsilon}{2}\right)\left(x_d + b_+ + \eta t\varepsilon\psi\right)^+ - \lambda_-(x_d + b_-)^-.
\]
Choosing $\eta$ sufficiently small in Case 2.1, we have
\[
u(x)\geq f_1(x)>f_t(x)
\quad\text{in }\overline{B_{\frac{1}{100}}(Q)},
\quad t\in[0,1).
\]
By \eqref{3.16} and the one-phase viscosity condition,
$f_0<u$ on $\{x_d+b_+\geq0\}\cap B_1$.
As in Case 1, let $\bar t\in(0,1]$ be the largest
$t$ such that $f_t\leq u$ in $B_1$.
If $\bar t<1$, since only the positive part of $f_t$ changes, the first contact occurs at
\[
\bar x\in\overline{\{f_{\bar t}>0\}}
\cap\{0<\psi<1\}.
\]
By $(\psi.2)$, we have
$\bar x\in\partial\{f_{\bar t}>0\}
\cap\partial\Omega_u^+$.
Moreover,
\[
\bar x_d+b_-
=b_--b_+-\eta\bar t\varepsilon\psi(\bar x)
\geq\eta\varepsilon(1-\bar t)>0.
\]
Thus $\bar x\in\Gamma_{op}^+$.
Arguing as in Case 2.1, we obtain a contradiction
to the viscosity free boundary condition.
Hence $\bar t=1$.
By $(\psi.4)$, the desired bounds hold with
\[
\bar b_+=b_++c_5\varepsilon,\qquad
\bar b_-=b_-,\qquad
\bar a_\pm=a_\pm,
\]
where $0<c_5\leq c_3\eta$.

Taking $c_7$ and $\eta$ are sufficiently small, the strict
Bernoulli inequality in Case 2.1 also holds after
exchanging $\lambda_+$ and $\lambda_-$.

In all three cases, we choose
\(0<c_5\leq\min\left\{
cc_3,\frac{c_3c_7}{2},c_3\eta,\frac12
\right\}\). Applying the same argument to $-u(x',-x_d)$,
we obtain the improvement of the negative part
in $B_{\frac16}$.
For each phase, taking the larger lower endpoint
and the smaller upper endpoint, we obtain the
desired conclusion with $c_4=1-c_5$.

This completes the proof.
\end{proof}

The next lemma considers the case where the origin is not a branching point.

\begin{lemma}[Partial Boundary Harnack Inequality II]\label{har-2}
Let \( L_1 \geq \lambda_+ > \lambda_- >0\). Then there exist constants \( \varepsilon_4= \varepsilon_4(\lambda_{\pm},d,c_0,C_0,L_1) >0 \), \( M_2= M_2(\lambda_{\pm},d,c_0,C_0,L_1)\)  and \( c_8= c_8(\lambda_{\pm},d,c_0,C_0,L_1) \in (0,1) \) such that the following holds. 

Let \( u: B_4 \to \mathbb{R} \) satisfy (2) in Theorem \ref{flat-lem}. Suppose that for some \(|a|,|b| < \frac{1}{100} \) with 
\[0 \leq \varepsilon:= a -b \leq \varepsilon_4,\] 
we have 
\[ H_{\alpha,e_d}(x+ be_d) \leq u(x) \leq H_{\alpha,e_d}(x+ ae_d) \quad \text{in }  B_4, \]
and
\[
    \lambda_+ \leq \alpha \leq L_1, \qquad
 \alpha -\lambda_+ \geq M_2\varepsilon.
\]
Then there exist \(|\tilde{a}|,|\tilde{b}| < \frac{1}{100} \)such that 
\[ b\leq\tilde b\leq\tilde a\leq a,\qquad
\tilde a-\tilde b\leq c_8(a-b),\]
and
\[H_{\alpha,e_d}(x+ \tilde{b}e_d) \leq u(x) \leq H_{\alpha,e_d}(x+ \tilde{a}e_d) \quad \text{in } B_{\frac{1}{6}}.\]
\end{lemma}

\begin{proof}
Set \( P = 2e_d \). Then one of the following two cases must occur: 
\[ u(P) - \frac{\alpha(a-b)}{2} \geq H_{\alpha,e_d}(P+be_d),\quad \text{or} \quad H_{\alpha,e_d}(P+ae_d) - \frac{\alpha(a-b)}{2} \geq u(P).\]
We only consider the second case, since the first follows by a similar argument. 

Since \( \varepsilon = a - b \), we have 
\[ u^+(P)=u(P) \leq \alpha(2+a)^+ - \frac{\alpha \varepsilon}{2} \leq \alpha(1-c_9\varepsilon)(2+a)^+,\]
for some $c_9(d)>0$. By Lemma \ref{har-1}, there exists \(\tau_1= \tau_1(d) > 0\) such that 
\[
    u(x)^+ \leq \alpha(1-\tau_1 \varepsilon)(x_d +a)^+, \quad x \in B_1,
\]
Therefore,
\begin{equation}\label{har-2-eq1}
  u(x) \leq \alpha(1-\tau_1 \varepsilon)(x_d +a)^+ - \beta(x_d +a)^-, \quad x \in B_1. 
\end{equation}

For \(t\in[0,1]\), define
\[
f_t(x):=\alpha\left(1-\frac{\tau_1\varepsilon}{2}\right)
\left(x_d+a+c_{10}(1-t)\varepsilon
-c_{10}t\varepsilon\psi(x)\right)^+ -\beta
\left(x_d+a+c_{10}(1-t)\varepsilon
-c_{10}t\varepsilon\psi(x)\right)^-.
\]
Choose \(c_{10}>0\) sufficiently small so that
\begin{equation*}\label{har-2-eq2}
u(x)\leq f_1(x)<f_t(x),
\qquad
x\in\overline{B_{\frac{1}{100}}(Q)},
\quad t\in[0,1).
\end{equation*}

By \eqref{har-2-eq1}, \(f_0>u\) on \(\overline{B_1}\).
Let \(t_0\) be the largest \(t\in[0,1]\) such that
\(f_t\geq u\) in \(B_1\). Then \(t_0>0\).
We claim that \(t_0=1\). Suppose that \(t_0<1\).
For every \(t<1\), we have \(f_t>u\) on \(\{\psi=0\}\)
and \(f_t>f_1\geq u\) on \(\{\psi=1\}\).
Thus \(f_{t_0}\) touches \(u\) from above at some
\(x_0\in B_1\) with \(0<\psi(x_0)<1\).
We distinguish the following two cases.

\textbf{Case 1:} If \( x_0 \in \set{f_{t_0}\neq 0} \). Since \( f_{t_0} \) touches \( u \) from above at \( x_0 \) and \( u \) is a viscosity solution of \( \mathcal{Q}u =0 \) in a neighborhood of \( x_0 \), we have \(\mathcal{Q}f_{t_0}(x_0) \geq 0\). However, a direct computation gives \( \mathcal{Q} f^{+}_{t_0}(x_0) < 0\) in $\{f_{t_0} > 0\} \setminus B_{\frac{1}{100}}(Q)$ and \(\mathcal{Q}f^{-}_{t_0}(x_0) > 0\) in $\{f_{t_0} < 0\} \setminus B_{\frac{1}{100}}(Q)$, which is a contradiction.

\textbf{Case 2:} If \( x_0  \in \set{ f_{t_0} = 0} \), \( x_0 \) is a free boundary point. 
The case \(x_0 \in \Gamma_{op}^+\) is impossible, since \(f_{t_0}\) changes sign in a neighborhood of \(x_0\) and touches \(u\) from above at \(x_0\). Hence \(x_0 \in \Gamma_{tp}\) or \(x_0 \in \Gamma_{op}^-\). If \(x_0 \in \Gamma_{tp}\), then 
\[ \begin{array}{ll}
  \Lambda( \lambda_+^2 )-\Lambda(\lambda_-^2 ) &\leq \Lambda(\norms{\nabla f_{t_0}^+(x_0)}^2) -\Lambda(\norms{\nabla f_{t_0}^-(x_0)}^2) \\
   & = \Lambda(\alpha^2) - \frac{B_\alpha}{2}(\tau_1+ 2c_{10}t_0 \partial_d \psi ) \varepsilon - \Lambda(\beta^2) +  c_{10}t_0 B_\beta \varepsilon \partial_d \psi + o(\varepsilon) \\
   & = \Lambda(\lambda^2_+) - \Lambda(\lambda^2_-) - c_{10}t_0 \partial_d \psi \varepsilon (B_\alpha-B_\beta) - \frac{B_\alpha}{2}\tau_1 \varepsilon + o(\varepsilon).
\end{array}\]
By \eqref{F-cd-2}, \(\tau_1 > 0\), and since $\varepsilon>0$ is sufficiently small, this yields a contradiction. 

If \(x_0 \in \Gamma_{op}^-\), then 
 \[ \begin{array}{ll}
     \Lambda(\lambda_-^2) \geq \Lambda(|\nabla f^-_{t_0}(x_0)|^2) &= \Lambda(\beta^2) -c_{10}t_0\varepsilon\partial_d\psi B_\beta + o(\varepsilon)\\
     &\geq \Lambda(\lambda_-^2) -\Lambda(\lambda_+^2) + \Lambda(\alpha^2) -c_{10}t_0\varepsilon\partial_d\psi B_\beta+o(\varepsilon)\\
     &\geq \Lambda(\lambda_-^2)+2c_0M_2\lambda_+\varepsilon-c_{10}t_0\varepsilon\partial_d\psi B_\beta+o(\varepsilon).
 \end{array}\]
This is impossible if \(M_2\) is chosen sufficiently large. 

Therefore, \( t_0 = 1 \). By property $(\psi.4)$, we obtain 
\[ 
   u(x) \leq f_1(x)\leq \alpha\left(x_{d}+a-c_3c_{10}  \varepsilon \right)^{+}-\beta\left(x_{d}+a-c_3c_{10} \varepsilon \right)^{-},
\]
for every $x\in B_{\frac{1}{6}}$. The proof of Lemma \ref{har-2} is completed by setting 
\[ \tilde{a} := a - c_3c_{10}\varepsilon, \quad \tilde{b}:= b, \quad c_8 = 1-c_3c_{10}.\]

This completes the proof of Lemma \ref{har-2}.
\end{proof}

\begin{proof}[Proof of  Lemma \ref{compact-linear}]
We distinguish two cases:

\textbf{$0 \leq \ell < +\infty$}: For $k$ sufficiently large, we have
\[\begin{array}{ll}
\|u_k - H_{\lambda_+,e_d}\|_{L^\infty(B_1)} &\leq \|u_k - H_{\alpha_k,e_d}\|_{L^\infty(B_1)} +\|H_{\alpha_k,e_d} - H_{\lambda_+,e_d}\|_{L^\infty(B_1)}\\
& \leq 
 ( \max\{\frac{3\lambda_+\ell}{2B_{\lambda_+}},\frac{3\lambda_-\ell}{2B_{\lambda_-}}\}+ 2)\varepsilon_k
\end{array}\]
Define the sequence \(w_k\) by
\[
w_k(x) =
\begin{cases}
w^+_{k}(x) := \dfrac{u_k(x) - \lambda_+ x_d}{\alpha_k \varepsilon_k},  & x \in \Omega_{u_k}^+ \cap B_1, \\[1em]
w^-_{k}(x) := \dfrac{u_k(x) - \lambda_- x_d}{\beta_k \varepsilon_k},  & x \in \Omega_{u_k}^- \cap B_1,
\end{cases}
\]
By definition,
\[
w_k^+-v_k^+
=\frac{\alpha_k-\lambda_+}{\alpha_k\varepsilon_k}x_d,
\qquad
w_k^--v_k^-
=\frac{\beta_k-\lambda_-}{\beta_k\varepsilon_k}x_d.
\]
By iterating Lemma~\ref{lem:3.8} in balls centred on
$\{x_d=0\}$ and using interior H\"older estimates,
as in the proofs of
\cite[Corollary~3.4]{de_philippis_regularity_2021}
and \cite[Lemma~4.4]{bayrami_regularity_2024},
we obtain
\[
|w_k^\pm(x)-w_k^\pm(y)|
\leq C|x-y|^\gamma,
\qquad
x,y\in\overline{\Omega_{u_k}^\pm}\cap B_{\frac12},
\quad
|x-y|\geq\frac{\varepsilon_k}{\varepsilon_3},
\]
for some $\gamma\in(0,1)$ and $C$ independent of $k$. Hence, up to a subsequence, there exist H\"older continuous 
functions $w^\pm:\overline{B_{\frac{1}{2}}^\pm}\to\mathbb R$
such that the graphs

\[
\tilde{\Gamma}_k^\pm := \left\{ (x, w^{\pm}_{k}(x)) : x \in \overline{\Omega_{u_k}^\pm \cap B_{\frac{1}{2}}} \right\}
\]
converge in the Hausdorff distance to 
\[
\tilde{\Gamma}^\pm = \left\{ (x, w^\pm(x)) : x \in \overline{B_{\frac{1}{2}}^\pm} \right\},
\]
where $w^{\pm} \in C^{0,\eta}$ for a suitable $\eta >0$. Moreover, since
\[
h_k(x) :=  \frac{H_{\alpha_k,e_d} - H_{\lambda_+,e_d}}{\varepsilon_k} \to
\begin{cases}
\frac{\lambda_+\ell x_d}{B_{\lambda_+}}, \quad &x_d > 0, \\
\frac{\lambda_-\ell x_d}{B_{\lambda_-}}, \quad &x_d < 0,
\end{cases}
\]
the graphs of the original sequence $v_k$  converge to the graph of a limiting function $v$ as desired. This in particular proves (1) -- (3).

Since $0 \in \Gamma_{tp}(u_k)$, $0 \in \Omega_{v_{k}}$ and \(v^{\pm}_{k}(0) = 0\), passing to the limit gives $v^\pm(0) = 0$. We next show that $v^+(x) \leq v^-(x)$ for $x \in \{x_d = 0\} \cap B_{\frac{1}{2}}$. Fix $x=(x',0) \in B_{\frac{1}{2}} \cap \set{x_d =0}$, and choose $x_{k}^+=(x',t_k^+) \in B_{\frac{1}{2}} \cap \partial \Omega_{u_k}^+$, $x_{k}^-=(x',t_k^-) \in B_{\frac{1}{2}} \cap \partial \Omega_{u_k}^-$, where
\[
    t_k^+=\sup\{t:(x',t)\in \partial \Omega_{u_k}^+\} \quad \text{and} \quad t_k^-=\inf\{t:(x',t)\in \partial \Omega_{u_k}^-\}.
\] 
Then 
\[ v^+(x) = \lim_{k \rightarrow+\infty} v^+_{k}(x_k^+) = \lim_{k\rightarrow+\infty}-\frac{x_k^+\cdot e_d}{\varepsilon_k}= \lim_{k\rightarrow+\infty}-\frac{t_k^+}{\varepsilon_k},\]
and
\[ v^-(x) = \lim_{k \rightarrow+\infty} v^-_{k}(x_k^-) = \lim_{k\rightarrow+\infty}-\frac{x_k^-\cdot e_d}{\varepsilon_k}= \lim_{k\rightarrow+\infty}-\frac{t_k^-}{\varepsilon_k}.\]
Since \(t_k^+ \geq t_k^-\), it follows that \(v^+(x) \leq v^-(x)\).

Finally, we prove the last claim \eqref{21}. If \eqref{21} is false, there exists a subsequence \(x_k \in \partial \Omega_{u_k}^+\cap\partial \Omega_{u_k}^- \) such that \(x_k \to x \in \mathcal{J}\) and \( dist (x,\partial \Omega_{u_k}^+\cap\partial \Omega_{u_k}^- ) \to 0\). By the previous argument, $v_k^+(x_k) = -\frac{x_k \cdot e_d}{\varepsilon_k} = v_k^-(x_k)$. Passing to the limit yields $v^+(x) = v^-(x)$, and hence $x \in \mathcal{C}$, which contradicts \(x \in \mathcal{J}\). Therefore, \eqref{21} holds.

\textbf{$\ell = \infty$}: According to the assumption on $u_k$ in \eqref{def-uk}, for $k$ sufficiently large, we can find constants $a$ and $b$ satisfying \(|a|,|b| <\frac{1}{100}\) and \( 0 \leq a-b \leq \varepsilon_4\), such that 
\[ H_{\alpha_k,e_d}(x+be_d) \leq u_k(x) \leq  H_{\alpha_k,e_d}(x+ae_d), \quad \text{for $x \in B_1$}.\]
Since $\ell=\infty$ and $a-b=O(\varepsilon_k)$,
the assumptions of Lemma~\ref{har-2} are satisfied
after rescaling, for all sufficiently large $k$.

Extend $v_k$ to $\{u_k=0\}$ by
$v_k(x)=-\frac{x_d}{\varepsilon_k}$.
Similar to the case $0\leq\ell<\infty$, the translated
iteration of Lemma~\ref{har-2}, together with interior
estimates, gives, for every fixed $r\in(0,\frac{1}{2})$
and all sufficiently large $k$ depending on $r$,
\[
\norms{v_k(x)-v_k(y)}
\leq C\norms{x-y}^{\gamma},
\qquad
x,y\in B_{\frac{1}{2}},
\quad
\norms{x-y}\geq r,
\]
where $\gamma\in(0,1)$ and $C$ are independent of $k$ and $r$.

Then, based on the preceding estimate, as in the proof for the case \(0\leq \ell<\infty\), we complete the proof of Lemma \ref{compact-linear}.
\end{proof}

\subsection{The linearized problem}

The following technical lemma is the key tool in the proof of Lemma \ref{linear-pro}.

\begin{lemma}\label{Pk}
Let the sequences \( u_k, \varepsilon_k \) and \( \alpha_k \) be as in Lemma \ref{compact-linear}, let \( v_k \) be defined by \eqref{def-vk}, and let \( v^\pm \) be the limits obtained in Lemma \ref{compact-linear}. Then the following statements hold.

\begin{enumerate}
    \item Let \( P^+ \) be a quadratic polynomial satisfying $\mathcal{L}_{\alpha_{\infty}}P^+ >0$  (respectively, $<0$) in \( B_{\frac{1}{2}}^+ \) and suppose that \(P^+\) touches \( v^+ \) strictly from below (respectively, from above) at \( x_0 \in \{x_d = 0\} \cap B_{\frac{1}{2}} \). Then there exist a sequence of points \( x_k \in \partial \Omega_{u_k}^+ \) with \( x_k \to x_0 \) and a sequence of comparison functions \( Q_k \) such that each \( Q_k \) touches \( u_k^+ \) from below (respectively, from above) at \( x_k \), and
    \[
    \nabla Q_k^+(x_k) = \alpha_k e_d + \alpha_k \varepsilon_k \nabla P^+(x_0) + o(\varepsilon_k). 
    \]

    \item Let \( P^- \) be a quadratic polynomial satisfying $\mathcal{L}_{\beta_{\infty}}P^- >0 $ (respectively, $ <0$) in \( B_{\frac{1}{2}}^- \) and suppose that \(P^-\) touches \( v^- \) strictly from below (respectively, from above) at \( x_0 \in \{x_d = 0\} \cap B_{\frac{1}{2}} \). Then there exist a sequence of points \( x_k \in \partial \Omega_{u_k}^- \) with \( x_k \to x_0 \) and a sequence of comparison functions \( Q_k \) such that each \( Q_k \) touches \( -u_k^- \) from below (respectively, from above) at \( x_k \), and
    \begin{equation}\label{36}
        \nabla Q_k^-(x_k) = -\beta_k e_d -\beta_k \varepsilon_k \nabla P^-(x_0) + o(\varepsilon_k).
    \end{equation}

    \item Let \( s, t \in \mathbb{R} \) and let \( \tilde{P} \) be a quadratic polynomial satisfying  $\mathcal{L}_{\gamma} \tilde{P}>0 $, $(\gamma=\alpha_\infty,\beta_\infty)$ (respectively, $<0$) defined in \( B_{\frac{1}{2}} \) and \( \partial_d \tilde{P} = 0 \) on \( \{x_d=0\} \). Assume that the function
    \[
    P(x) := s\,x_d^+ - t\,x_d^- + \tilde{P}(x)
    \]
    touches \( v \) strictly from below (respectively, from above) at a point \( x_0 \in \mathcal{C}\). Then one can find a sequence of points \( x_k \to x_0 \) and a sequence of comparison functions \( Q_k \) such that \( Q_k \) touches \( u_k \) from below (respectively, from above) at \( x_k \in \partial \Omega_{u_k} \), and
    \begin{equation}\label{37}
    \begin{aligned}
    \nabla Q_k^+(x_k) &= \alpha_k e_d + \alpha_k \varepsilon_k  \left(se_d +\sum\limits_{i=1}^{d-1} \partial_i P(x_0)e_i\right)+ o(\varepsilon_k), \\
    \nabla Q_k^-(x_k) &= -\beta_k e_d - \beta_k \varepsilon_k  \left(te_d +\sum\limits_{i=1}^{d-1} \partial_i P(x_0)e_i\right) + o(\varepsilon_k). 
    \end{aligned}
    \end{equation}
\end{enumerate}
In particular, if \(s>0\) and \(Q_k\) touches \(u_k\) from below then \(x_k \notin \partial \Omega_{u_k}^- \setminus \partial \Omega_{u_k}^+\), while if \(t<0\) and \(Q_k\) touches \(u_k\) from above then \(x_k \notin \partial \Omega_{u_k}^+ \setminus \partial \Omega_{u_k}^-\).

\end{lemma}

\begin{proof}
The proof follows the argument of
\cite[Lemma~3.10 and Appendix~A]{de_philippis_regularity_2021};
see also \cite[Lemma~4.11]{bayrami_regularity_2024}.
The touching argument is unchanged.
 For (1) and (2), respectively, we use
\[
Q_k=\alpha_k\bigl(x_d+\varepsilon_k(P^++c_k)\bigr)^+,
\qquad
Q_k=-\beta_k\bigl(x_d+\varepsilon_k(P^-+c_k)\bigr)^-.
\]
For (3), we use the comparison functions
\[
Q_k=
\alpha_k(1+\varepsilon_ks)
\bigl(x_d+\varepsilon_k(\tilde P+c_k)\bigr)^+
-
\beta_k(1+\varepsilon_kt)
\bigl(x_d+\varepsilon_k(\tilde P+c_k)\bigr)^-,
\]
where \(c_k\to0\) is chosen by the same touching
argument. For the corresponding phasewise comparison functions,
the strict differential inequalities follow from
\[
\frac{\mathcal Q Q_k}{\gamma_k\varepsilon_k}
=
\mathcal L_\gamma P_0+o(1),
\]
where \(P_0=P^\pm\) or \(\tilde P\),
and \(\gamma_k\to\gamma\in
\{\alpha_\infty,\beta_\infty\}\).
The gradient expansions follow by direct computation.
\end{proof}

\begin{proof}[Proof of Lemma \ref{linear-pro}]
\textbf{Step 1}: We first prove that \(\mathcal{L}_{\alpha_{\infty}} v^+ =0 \) in \(B^+_{\frac{1}{2}}\) and 
\(\mathcal{L}_{\beta_{\infty}} v^- =0 \) in \(B^-_{\frac{1}{2}}\). 

Let \( P(x) \) be a quadratic polynomial that touches \( v^+ \) strictly from below at \( \bar{x} \in B_{\frac{1}{2}}^+ \). We show that 
\[
\mathcal{L}_{\alpha_{\infty}}P = F^{\prime}(\alpha_{\infty}^2)\Delta P + 2 F^{\prime \prime}(\alpha_{\infty}^2)\alpha_{\infty}^2 \partial_{dd} P \leq 0.
\]

Since \( v^+_{k} \to v^+ \), there exist points \( x_k \in \Omega_{u_k}^+ \cap B_{\frac{1}{2}}\) with \(x_k \to \bar{x} \) and constants \( c_k \to 0 \) such that
\[
    v^+_{k}(x_k) = P(x_k) + c_k,\qquad
    v^+_{k} (x)\geq P(x) + c_k,
\]
in a neighborhood of \(x_k\).

By the definition of \( v^+_{k} \),
\[
Q_k(x):= \varepsilon_k \alpha_k(P(x) + c_k) + \alpha_k x_d,
\qquad
u_k(x_k) = Q_k(x_k), 
\]
and 
\[
u_k(x) \geq Q_k(x) \ \text{in a neighborhood of } x_k. 
\]

Moreover,
\[
\nabla Q_k = \varepsilon_k \alpha_k \nabla P + \alpha_k e_d \to \alpha_{\infty}e_d,
\]
as \(k\to \infty\). Hence, \(\nabla Q_k(x_k) \neq 0\) for all sufficiently large \(k\).

Since \( Q_k \) touches \( u_k \) from below at \( x_k \), we have
\begin{equation*}
    \begin{aligned}
0 = \mathcal{Q} u_k(x_k) &\geq \mathcal{Q} Q_k(x_k)\\
&= \Div \left( F'(|\nabla Q_k(x_k)|^2) \nabla Q_k(x_k) \right)\\
&= 2F''(|\nabla Q_k(x_k)|^2) \partial_{dd}P(x_k) \varepsilon_k\alpha_k^3 + F'(|\nabla Q_k(x_k)|^2) \varepsilon_k\alpha_k\Delta P(x_k) + o(\varepsilon_k).
\end{aligned}
\end{equation*}
Dividing by \( \alpha_k\varepsilon_k \) and letting \( k \to \infty \), we obtain
\[
F^{\prime}(\alpha_{\infty}^2)\Delta P + 2 F^{\prime \prime}(\alpha_{\infty}^2)\alpha_{\infty}^2 \partial_{dd} P \leq 0.
\]

The reverse inequality is obtained by using a quadratic polynomial touching \(v^+\) strictly from above. The proof for \(\mathcal{L}_{\beta_{\infty}} v^- =0 \) in \(B^-_{\frac{1}{2}}\) is analogous.

\textbf{Step 2:} We show that \( \mathcal{J} = \emptyset \) when \( \ell = \infty \).

Suppose not. Since the set $\{v^- > v^+\}$ is open in $\{x_d = 0\}$, there exist \(y'\) and \(\varepsilon>0\) such that
\[
B'_\epsilon(y') := B_\epsilon((y', 0)) \cap \{x_d = 0\} \subset \mathcal{J}.
\]

Consider the quadratic polynomial
\[
P(x)=A\left(d-\frac12\right)x_d^2
-A|x'-y'|^2-Bx_d,
\]
where \(A>0\) is chosen such that
\(
A\varepsilon^2>
\osc_{\overline{B_\varepsilon^+((y',0))}}v^+
\), and \(B>A(d+\frac12)\varepsilon\).
Then
\[\mathcal L_\gamma P>0, \qquad \gamma=\alpha_\infty,\beta_\infty, \qquad
P\leq-A\varepsilon^2
\quad\text{on }
\partial B_\varepsilon((y',0))\cap\{x_d\geq0\}.
\]
Set
\[
C:=\min_{\overline{B_\varepsilon^+((y',0))}}
(v^+-P).
\]
Since \(P(y',0)=0\), the minimum is attained at
a point \(x_0\) away from the spherical boundary.
Moreover, \(\mathcal L_{\alpha_\infty}P>0\)
implies that \(x_0\in B'_\varepsilon(y')\subset\mathcal J\).
Replacing \(P+C\) by \(P+C-\delta|x-x_0|^2\)
for sufficiently small \(\delta>0\), we obtain
a strict lower test with the same gradient at \(x_0\).

By Lemma \ref{Pk}, there exist points $x_k \in \partial\Omega_{u_k}^+ $ with $ x_k \to x_0$ and comparison functions $Q_k$ touching $u_k^+$ from below at $x_k$ such that
\[
\nabla Q_k^+(x_k) = \alpha_k e_d + \varepsilon_k \alpha_k \nabla P(x_0) + o(\varepsilon_k).
\]
Since $x_0 \in \mathcal{J}$, it follows from \eqref{21} in Lemma \ref{compact-linear} that $x_k \in \Gamma_{op}^+$. Hence, by (2) in Corollary \ref{viscosity solution cor} and the strict monotonicity of \(\Lambda\), we obtain
\[
\Lambda(\lambda_+^2) \ge \Lambda(|\nabla Q_k^+(x_k)|^2) = \Lambda(\alpha_k^2) + B_{\alpha_k}\varepsilon_k \partial_d P(x_0) + o(\varepsilon_k).
\]
Recalling \eqref{def-l} and the definition of $\ell$, we obtain
\[
-B = \partial_d P(x_0) \le \frac{\Lambda(\lambda_+^2) - \Lambda(\alpha_k^2)}{B_{\alpha_k}\varepsilon_k} + o(1) \to -\infty,
\]
which is impossible. Therefore, $\mathcal{J} = \emptyset$.

\textbf{Step 3:} We verify the transmission condition in \eqref{tra-pro} when $\ell = \infty$.

We first prove
\[
B_{\alpha_\infty}\partial_d v^+ -  B_{\beta_\infty}\partial_d v^- \le 0.
\]
The reverse inequality follows analogously. Suppose that there exist $s,t\in \mathbb{R}$ satisfying $ B_{\alpha_\infty}s >  B_{\beta_\infty}t$ and a polynomial $\tilde{P}$ satisfying $\mathcal{L}_
{\gamma} \tilde{P} > 0$, $(\gamma=\alpha_\infty,\beta_\infty)$ and \( \partial_d \tilde{P} = 0 \) on \( \{x_d=0\} \) such that
\[
P = s x_d^+ - t x_d^- + \tilde{P},
\]
touches $v$ strictly from below at $x_0 \in \{x_d = 0\} \cap B_{\frac12} = \mathcal{C}$. By Lemma \ref{Pk}, there exist points $ x_k \in \partial\Omega_{u_k}$ with $ x_k \to x_0$ and comparison functions $Q_k$ touching $u_k$ from below at $x_k$ and satisfying \eqref{37}. 

In particular, $x_k \notin \Gamma_{op}^-$, otherwise \(Q^+_k \equiv 0\) in a neighborhood of \(x_k\), and hence \(\nabla Q^+_k(x_k) = 0\), which contradicts \eqref{37}. Thus, $x_k \in \Gamma_{op}^+$ or $x_k \in \Gamma_{tp}$. 
 
If $x_k \in \Gamma_{op}^+$, by (a.1) in Lemma \ref{free-cd-visco}, we obtain
\[
\Lambda(\lambda_+^2) \ge \Lambda(|\nabla Q_k^+(x_k)|^2) = \Lambda(\alpha_k^2) + B_{\alpha_k}\varepsilon_k s + o(\varepsilon_k).
\]
Arguing as in Step 2, we obtain a contradiction to \(\ell = \infty\). If $x_k \in \Gamma_{tp}$, by (a.3) in Lemma \ref{free-cd-visco}, 
\[
    \begin{aligned}
    \Lambda(\lambda_+^2) - \Lambda(\lambda_-^2) &\geq \Lambda(|\nabla Q_k^+|^2) - \Lambda(|\nabla Q_k^-|^2) \\
    & = \Lambda(\alpha_k^2)  - \Lambda(\beta_k^2) + \varepsilon_k \left( B_{\alpha_k}s - B_{\beta_k}t\right) +o(\varepsilon_k) \\
    & = \Lambda(\lambda_+^2) - \Lambda(\lambda_-^2) + \varepsilon_k \left( B_{\alpha_k}s - B_{\beta_k}t\right) +o(\varepsilon_k),
\end{aligned}
\]
dividing by \(\varepsilon_k\) and letting \(k \to +\infty\), we obtain a contradiction. This proves the desired inequality. 

\textbf{Step 4}: When $0 \leq \ell < \infty$. We show that $B_{\lambda_\pm} \partial_d v^\pm \geq -\ell$ on $B_{\frac{1}{2}} \cap \{x_d = 0\}$.

We consider $v^-$, since the argument for \(v^+\)
is analogous. Suppose that there exists a quadratic
polynomial \(P\) satisfying
\[
\mathcal{L}_{\beta_\infty}P>0,
\qquad
B_{\lambda_-}\partial_d P(x_0)<-\ell,
\]
which touches \(v^-\) strictly from below at
\(x_0\in B_{\frac{1}{2}}\cap\{x_d=0\}\).
Set \(q:=\partial_d P(x_0)\). Let $x_k$ and $Q_k$ be as in Lemma \ref{Pk}  (2) . By (1) in Corollary~\ref{viscosity solution cor},
we obtain 
\[
\Lambda(\lambda_-^2) \leq \Lambda(|\nabla Q_k^-(x_k)|^2) = \Lambda(\beta_k^2) + \varepsilon_k q B_{\beta_k}  + o(\varepsilon_k).
\]
Since $\ell < \infty$, we have $\beta_k \to \lambda_-$. Thus
\[
-\frac{\ell}{B_{\lambda_-}} = \lim_{k \to \infty} \frac{\Lambda(\lambda_-^2) - \Lambda(\beta_k^2)}{B_{\beta_k} \varepsilon_k} \leq q < -\frac{\ell}{B_{\lambda_-}},
\]
which is a contradiction.

\textbf{Step 5}: When $0 \leq \ell < \infty$. We now prove that $B_{\lambda_\pm} \partial_d v^\pm = -\ell$ on $\mathcal{J}$.

We also consider $v^-$. In view of Step 4,
suppose that there exists a quadratic polynomial
\(P\) satisfying \(\mathcal{L}_{\beta_\infty}P<0\)
which touches \(v^-\) strictly from above at
\(x_0\in\mathcal{J}\).
Set \(q:=\partial_d P(x_0)\).
We show that \(B_{\lambda_-}q\leq-\ell\). By Lemma \ref{Pk}, there exist points \(x_k \in \partial \Omega_{u_k}^-\) with $x_k \to x_0$ and comparison functions $Q_k$ satisfying \eqref{36} and touching $-u_k^-$ from above at $x_k$. Since $x_0 \in \mathcal{J}$, \eqref{21} implies that $x_k \in \Gamma_{op}^-$. Hence, by (b.1) in Lemma \ref{free-cd-visco},
\[
\Lambda(\lambda_-^2) \geq \Lambda(|\nabla Q_k^-(x_k)|^2) = \Lambda(\beta_k^2) + \varepsilon_k q B_{\beta_k} + o(\varepsilon_k),
\]
Arguing as in Step 4, we obtain $B_{\lambda_-} q \leq -\ell$.

\textbf{Step 6}: When \(0 \leq \ell < \infty\), we finally prove that \( B_{\lambda_+} \partial_d v_+ = B_{\lambda_-} \partial_d v_- \) in $\mathcal{C}$. 

By symmetry, it is enough to prove
\[
B_{\lambda_+} \partial_d v^+ - B_{\lambda_-} \partial_d v^- \leq 0 \quad \text{in } \mathcal{C}.
\]
Suppose not. Then there exist $s,t \in \mathbb{R}$ such that $B_{\lambda_+} s > B_{\lambda_-} t$ and a  polynomial $\tilde{P}$ satisfying $\mathcal{L}_
{\gamma} \tilde{P} > 0$, $(\gamma=\alpha_\infty,\beta_\infty)$ and \( \partial_d \tilde{P} = 0 \) on \( \{x_d=0\} \) such that
\[
P = s x_d^+ - t x_d^- + \tilde{P}
\]
touches $v^+$ and $v^-$ strictly from below at $x_0 \in \mathcal{C}$. By Lemma \ref{Pk}, there exist $x_k \in \partial \Omega_{u_k}$ with $x_k \to x_0$ and comparison functions $Q_k$ satisfying \eqref{37}. 

As in Step 3, $x_k \notin \Gamma_{op}^-$. Moreover, Step 4 gives  $B_{\lambda_-} t \geq -\ell$. Therefore, $B_{\lambda_+} s > -\ell$. If $x_k \in \Gamma_{op}^+$, then
\[
\Lambda(\lambda_+^2) \geq \Lambda(|\nabla Q_k^+(x_k)|^2) = \Lambda(\alpha_k^2) + B_{\alpha_k}\varepsilon_k s  + o(\varepsilon_k),
\]
by arguing as in Step 4, we obtain a contradiction with $B_{\lambda_+} s > -\ell$.

Hence, $x_k \in \Gamma_{tp}$, by Lemma \ref{free-cd-visco},
\[
    \begin{aligned}
    \Lambda(\lambda_+^2) - \Lambda(\lambda_-^2) &\geq \Lambda(|\nabla Q_k^+|^2) - \Lambda(|\nabla Q_k^-|^2) \\
    & = \Lambda(\alpha_k^2)  - \Lambda(\beta_k^2) + \varepsilon_k \left( B_{\alpha_k}s - B_{\beta_k}t\right) +o(\varepsilon_k) \\
    & = \Lambda(\lambda_+^2) - \Lambda(\lambda_-^2) + \varepsilon_k \left( B_{\lambda_+}s - B_{\lambda_-}t\right) +o(\varepsilon_k),
\end{aligned}
\]
dividing by \(\varepsilon_k\) and letting \(k \to +\infty\), we obtain the desired contradiction.

This completes the proof. 
\end{proof}

\subsection{Flatness decay}
Next, we recall the following regularity results for the transmission problem and two-membrane problem.

\begin{lemma}[Regularity for the transmission problem]\label{lem:transmission-regularity}
There exists a universal constant
\(C=C(\alpha_\infty,\beta_\infty,d,c_0,C_0)>0\)
with the following property. Assume that \( v \in C^0(B_{\frac{1}{2}}) \) is a viscosity solution of \eqref{tra-pro} in Lemma \ref{linear-pro} and satisfies \(\|v\|_{L^\infty(B_{\frac{1}{2}})} \leq 1\).
Then there exist \( \nu \in \mathbb{R}^{d-1} \) and \( s, t \in \mathbb{R} \) with \( B_{\alpha_\infty} s = B_{\beta_\infty} t \). Moreover, for every \( r \leq \frac{1}{4} \), the following estimate holds:
\[
\sup_{x \in B_r} \left|v(x) - v(0) - \left(\nu \cdot x' + s x_d^+ - t x_d^-\right)\right|  \leq Cr^2.
\]
\end{lemma}
\begin{proof}
The conclusion follows from
Lemma~\ref{lem:frozen-flat-transmission-regularity}
and Taylor's formula.
\end{proof}

The following regularity estimate for the thin
two-membrane problem is obtained by reduction to
the thin obstacle problem, as in
\cite[Lemma~3.12 and Appendix~B]{de_philippis_regularity_2021}.

\begin{lemma}[Regularity for the two-membrane problem]\label{lem:membrane-regularity}
There exists a constant
\(C=C(\lambda_\pm,d,c_0,C_0)>0\)
such that the following holds. Let $v$ be a viscosity solution of \eqref{mem-pro}
in Lemma \ref{linear-pro} with $0\in\mathcal C$ and $\|v\|_{L^\infty(B_{\frac{1}{2}})} \leq 1$. Then there exist $\nu \in \mathbb{R}^{d-1}$ and $s,t \in \mathbb{R}$ satisfying $B_{\lambda_+} s = B_{\lambda_-} t \geq -\ell$. Moreover, for every \(0<r\leq r_1 =\frac{1}{4}\min\left\{\sqrt{\frac{F'(\alpha_\infty^2)}{\Lambda'(\alpha_\infty^2)}},\sqrt{\frac{F'(\beta_\infty^2)}{\Lambda'(\beta_\infty^2)}}\right\}\), the following estimate holds:  
\[
\sup_{x \in B_r} \left|v(x) - v(0) - \left(\nu \cdot x' + s x_d^+ - t x_d^-\right)\right| \leq C(1 + \ell)r^{\frac{3}{2}}. 
\]
\end{lemma}

\begin{proof}
By Lemma \ref{linear-pro}, we have \(0\leq\ell <\infty, \alpha_\infty = \lambda_+\) and \(\beta_\infty = \lambda_-\). For the solution \( v \), define
\[
\omega(x) = \begin{cases}
\omega^+(x)=v^+\bigl(x', \sqrt{\frac{\Lambda'(\lambda_+^2)}{F'(\lambda_+^2)}} x_d\bigr) + \frac{\ell}{B_{\lambda_+}}\sqrt{\frac{\Lambda'(\lambda_+^2)}{F'(\lambda_+^2)}} x_d, \quad x \in B_{2r_1}^+\\
\omega^-(x)=v^-\bigl(x', \sqrt{\frac{\Lambda'(\lambda_-^2)}{F'(\lambda_-^2)}} x_d\bigr) + \frac{\ell}{B_{\lambda_-}}\sqrt{\frac{\Lambda'(\lambda_-^2)}{F'(\lambda_-^2)}} x_d, \quad x \in B_{2r_1}^-
\end{cases}
\]
A direct computation shows that \( \omega^{\pm} \) satisfy the following system in the viscosity sense:
\[
\begin{cases}
\Delta\omega^{+} = 0, & \text{in } B_{2r_1}^{+}, \\
\Delta\omega^{-} = 0, & \text{in } B_{2r_1}^{-}, \\
\partial_d \omega^{\pm} \geq 0, & \text{on } B_{2r_1} \cap \{x_d = 0\}, \\
\partial_d \omega^{\pm} = 0, & \text{on } \mathcal{J} = \{\omega^+ < \omega^-\} \cap \{x_d = 0\}, \\
B_{\lambda_+}\sqrt{\frac{F'(\lambda_+^2)}{\Lambda'(\lambda_+^2)}} \partial_d \omega^+ = B_{\lambda_-}\sqrt{\frac{F'(\lambda_-^2)}{\Lambda'(\lambda_-^2)}} \partial_d \omega^-, & \text{on } \mathcal{C} = \{\omega^+ = \omega^-\} \cap \{x_d = 0\}, \\
\omega^+ \leq \omega^-, & \text{on } B_{2r_1} \cap \{x_d = 0\}.
\end{cases}
\]

Arguing as in Appendix~B of
\cite{de_philippis_regularity_2021},
we obtain the following decomposition for
\(x=(x',x_d)\in B_{2r_1}^\pm\)
\[
\omega^{\pm}(x', x_d) = \tilde{\omega}(x', \mp x_d) \mp \frac{2}{B_{\lambda_\pm}}\sqrt{\frac{\Lambda'(\lambda_\pm^2)}{F'(\lambda_\pm^2)}}\omega_S(x', \mp x_d),
\]
where \( \tilde{\omega}(x)\) solves the Neumann problem
\[\begin{cases}
\Delta \tilde{\omega} = 0,
& \text{in } B_{2r_1}^{-}, \\
\partial_d \tilde{\omega} = 0,
& \text{on } B_{2r_1}\cap\{x_d=0\},
\end{cases}\]
and \( \omega_S (x)\) solves the following obstacle problem
\[
\begin{cases}
\Delta \omega_S = 0,
& \text{in } B_{2r_1}^{-}, \\
\omega_S \geq 0,
& \text{on } B_{2r_1}\cap\{x_d=0\}, \\
\partial_d \omega_S \geq 0,
& \text{on } B_{2r_1}\cap\{x_d=0\}, \\
\omega_S \partial_d \omega_S = 0,
& \text{on } B_{2r_1}\cap\{x_d=0\}.
\end{cases}
\]
Consequently, the boundary values of \( \tilde{\omega} \) and \( \omega_S \) on \( \partial B_{2r_1} \cap \{x_d < 0\} \) are uniquely determined. Clearly, $\tilde{\omega}\in C^\infty(\overline{B_{r_1}^-})$
with
\[
\|\tilde{\omega}\|_{C^k(\overline{B_{r_1}^-})}
\leq C_k\|\tilde{\omega}\|_{L^\infty(B_{2r_1}^-)}.
\]
On the other hand, by \cite{athanasopoulos_optimal_2004},
$\omega_S\in C^{1,\frac{1}{2}}(\overline{B_{r_1}^-})$
with
\[
\|\omega_S\|_{C^{1,\frac{1}{2}}(\overline{B_{r_1}^-})}
\leq C\|\omega_S\|_{L^\infty(B_{2r_1}^-)}.
\]
Combining these two estimates, for every \(r \leq r_1\),
we obtain 
\[
\sum_{\pm}
\sup_{x\in B_r^\pm}
\left|\omega^\pm(x)-\omega^\pm(0)
-\nabla\omega^\pm(0)\cdot x\right|\leq
C\|\omega\|_{L^\infty(B_{2r_1}^+\cup B_{2r_1}^-)}
r^{\frac32}\leq C(1+\ell)r^{\frac32}.
\]
By the definition of \(\omega\), we have \[
\partial_i\omega^+(0)
=\partial_i\omega^-(0)
=\partial_i\tilde{\omega}(0),
\qquad i=1,\ldots,d-1,
\]
\[
\partial_d\omega^+=\sqrt{\frac{\Lambda'(\lambda_+^2)}{F'(\lambda_+^2)}}\partial_d v^++\frac{\ell}{B_{\lambda_+}}\sqrt{\frac{\Lambda'(\lambda_+^2)}{F'(\lambda_+^2)}} = -\partial_d\tilde{\omega}+\frac{2}{B_{\lambda_+}}\sqrt{\frac{\Lambda'(\lambda_+^2)}{F'(\lambda_+^2)}}\partial_d \omega_S,
\]
and
\[
\partial_d\omega^-=\sqrt{\frac{\Lambda'(\lambda_-^2)}{F'(\lambda_-^2)}}\partial_d v^-+\frac{\ell}{B_{\lambda_-}}\sqrt{\frac{\Lambda'(\lambda_-^2)}{F'(\lambda_-^2)}} = \partial_d\tilde{\omega} + \frac{2}{B_{\lambda_-}}\sqrt{\frac{\Lambda'(\lambda_-^2)}{F'(\lambda_-^2)}}\partial_d \omega_S.
\]
Then the conclusion of the lemma holds with
\[
 s := \frac{2\partial_d \omega_S(0)-\ell}{B_{\lambda_+}}, \qquad  t := \frac{2\partial_d \omega_S(0)-\ell}{B_{\lambda_-}},\qquad
    \nu := (\nu_1,\nu_2,\cdots,\nu_{d-1}),
\]
where \(\nu_i := \partial_i \tilde{\omega}(0) \) for \( i=1,2,\cdots,d-1\).

By homogeneity, the above regularity estimates
also hold for bounded $v$, with the right-hand sides
replaced by
$C\|v\|_{L^\infty(B_{\frac12})}r^2$ and
$C(\|v\|_{L^\infty(B_{\frac12})}+\ell)r^{\frac32}$,
respectively.

This completes the proof.
\end{proof}

Based on the regularity theory for the limiting problems and a classical compactness argument, we give the proofs of Lemmas \ref{lem-branch} and \ref{lem-nonbranch} here.

\begin{proof}[Proof of Lemma \ref{lem-branch}]
We argue by contradiction. Suppose that, for some fixed $\gamma \in \left(0, \frac{1}{2}\right)$ and $M>0$, there exist sequences of functions $u_k$ and numbers $\alpha_k$ such that
\[
\varepsilon_k = \|u_k - H_{\alpha_k,e_d}\|_{L^\infty(B_1)} \to 0 \quad \text{and} \quad 0 \leq \alpha_k - \lambda_+ \leq M\varepsilon_k,
\] 
but the conclusion of Lemma \ref{lem-branch} fails. By the second assumption, we have
\[
\ell = B_{\lambda_+} \lim\limits_{k \to \infty} \frac{\Lambda(\alpha_k^2)-\Lambda(\lambda_+^2)}{B_{\alpha_k}\varepsilon_k}= \lim\limits_{k \to \infty} \frac{B_{\lambda_+}(\alpha_k-\lambda_+)}{\lambda_+\varepsilon_k} \leq \frac{B_{\lambda_+}}{\lambda_+}M < \infty.
\]

Let \(\{v_k\}\) be the sequence defined in \eqref{def-vk}. By Lemma \ref{compact-linear}, after passing to a subsequence, we may assume that \(v_k \to v\) as \(k \to \infty\), and \(\|v\|_{L^\infty(B_{\frac{1}{2}})} \le \max\left(\frac{1}{\lambda_+}, \frac{1}{\lambda_-}\right)\). By Lemma \ref{linear-pro}, the limit function \(v\) solves \eqref{mem-pro}. Therefore, Lemma \ref{lem:membrane-regularity} implies that there exist \(\nu \in \mathbb{R}^{d-1}\) and \(s, t \in \mathbb{R}\) such that
\[
B_{\alpha_\infty} s = B_{\beta_\infty}  t \geq -\ell.
\]
Moreover, for every \(r \in \left(0, r_1\right)\),
\[
\sup_{x \in B_r} \left|v(x) - v(0) - \left(\nu \cdot x' + s x_d^+ - t x_d^-\right)\right|\leq C(1 + M) r^{\frac{1}{2} - \gamma} \cdot r^{1+\gamma}.
\]
We now choose $\rho = \rho(\lambda_\pm, \gamma, M)$ such that \(C(1 + M) \rho^{\frac{1}{2} - \gamma} \leq \frac{1}{2\max\{1,L_1\}}\). Then
\begin{equation*}
   \sup_{x \in B_\rho} \left|v(x) - v(0) - \left(\nu \cdot x' + s x_d^+ - t x_d^-\right)\right| \leq \frac{\rho^{1+\gamma}}{2\max\{1,L_1\}}. 
\end{equation*}

Set
\[
\tilde{\alpha}_k
:=\max\{\lambda_+,\alpha_k(1+\varepsilon_k s)\},
\qquad
e_k:=\frac{e_d+\varepsilon_k\nu}
{\sqrt{1+\varepsilon_k^2|\nu|^2}}.
\]
Since $B_{\lambda_+}s\geq-\ell$, we have
\[
\alpha_k(1+\varepsilon_k s)
=\lambda_+
+\lambda_+\left(\frac{\ell}{B_{\lambda_+}}+s\right)
\varepsilon_k+o(\varepsilon_k)
\geq\lambda_++o(\varepsilon_k).
\]
Hence
\[
\tilde{\alpha}_k
=\alpha_k(1+\varepsilon_k s)+o(\varepsilon_k).
\]
By the boundary condition and
$B_{\lambda_+}s=B_{\lambda_-}t$, we obtain
\[
\tilde{\beta}_k
=\beta_k(1+\varepsilon_k t)+o(\varepsilon_k).
\]

Let $H_k := H_{\tilde{\alpha}_k, e_k}$, there exists a constant $C>0$ independent of $k$ such that
\[
|\tilde{\alpha}_k - \alpha_k| + |e_k - e_d| \leq C \varepsilon_k.
\]
 
By our assumption, we have
\[
\rho^{1+\gamma} < \frac{1}{\epsilon_k} \sup_{B_\rho} |u_k(x) - H_k(x)|.
\]
By Lemma~\ref{compact-linear}, applied to the phase graphs and their boundary traces, and the above expansions, we obtain
\[
\limsup_{k\to\infty}
\frac{\|u_k-H_k\|_{L^\infty(B_\rho)}}{\varepsilon_k}
\leq L_1
\left\|v-\left(\nu\cdot x'+s x_d^+-t x_d^-\right)
\right\|_{L^\infty(B_\rho)}\leq
\frac{L_1\rho^{1+\gamma}}{2\max\{1,L_1\}}
<\rho^{1+\gamma},
\]
which gives a contradiction.
\end{proof}

\begin{proof}[Proof of Lemma \ref{lem-nonbranch}]
We again argue by contradiction. Suppose that, for some fixed $\gamma \in (0, 1)$, there exist sequences of functions $u_k$ and numbers $\alpha_k$ and $M_k\to\infty$ such that
\[
\varepsilon_k = \|u_k - H_{\alpha_k,e_d}\|_{L^\infty(B_1)} \to 0 \quad \text{and} \quad \frac{\alpha_k - \lambda_+}{\varepsilon_k} \geq M_k \to \infty,
\]
but the conclusion of Lemma \ref{lem-nonbranch} fails. It follows that $\ell = \infty$ and the limiting functions $v$ obtained in Lemma \ref{linear-pro} are solutions of \eqref{tra-pro}. Then we can give the proof similar to the proof of Lemma \ref{lem-branch} by using Lemma \ref{lem:transmission-regularity}.
\end{proof}

\subsection{Regularity of the flat boundary }
To complete the regularity argument, it remains to show that \(|\nabla u^\pm|\) are uniformly H\"older continuous up to the free boundary. Once this is established, \(u^\pm\) can be viewed as viscosity solutions of the classical one-phase free boundary problem, and the desired regularity then follows from the results in \cite{alt_free_1984}.

\begin{lemma}\label{bl-up-reg}
There exist \(\varepsilon_5>0\), \(r_0>0\),
\(\eta\in(0,\frac{1}{3})\) and \(C_7>0\),
depending only on \(d,c_0,C_0,\lambda_\pm,L_1\)
and \(F\), such that the following holds.
Suppose that the minimizer \(u\) satisfies
\eqref{flat-condition-1} with \(\varepsilon_1=\varepsilon_5\). Then, for every \(x_0\in\Gamma_{tp}\cap B_{r_0}\),
\(u\) has a unique blow-up limit at \(x_0\).
Moreover, \(u\) is Lipschitz continuous in
\(B_{\frac{r_0}{2}}\).
In addition, for every
\(x_0,y_0\in\Gamma_{tp}\cap B_{\frac{r_0}{2}}\),
    \[
    |\alpha(x_0) - \alpha(y_0)| \leq C_7\, |x_0 - y_0|^{\eta},
    \qquad
    |\mathbf{e}(x_0) - \mathbf{e}(y_0)| \leq C_7\, |x_0 - y_0|^{\eta},
    \]
    where the functions \(H_{\alpha(x_0), \mathbf{e}(x_0)}\) and \(H_{\alpha(y_0), \mathbf{e}(y_0)}\) denote the blow-up limits at \(x_0\) and \(y_0\), respectively.
\end{lemma}

\begin{proof} 
Apply Theorem~\ref{flat-lem} with \(L_1=2L\)
and some \(\gamma\in(0,\frac{1}{2})\), and let
\(\varepsilon_0>0\), \(\rho>0\) and \(C>0\)
be the corresponding constants. Choose $\varepsilon_5 < \min\bigl\{(1-\rho^\gamma)\frac{L}{4C}, \frac{\varepsilon_0}{4}\bigr\}$ and $r_0 < \frac{\varepsilon_5}{L}$. Suppose that the minimizer $u$ satisfies \eqref{flat-condition-1} for some $\mathbf{e} \in \mathbb{S}^{d-1}$, $\varepsilon_1=\varepsilon_5$ and $\lambda_+ \leq \alpha \leq L$, then for every $x_0 \in \Gamma_{tp} \cap B_{r_0}$,
\[
\|u_{x_0, \frac{1}{2}} - H_{\alpha,\mathbf{e}}\|_{L^\infty(B_1)} \leq 2\varepsilon_5 + 2L|x_0| \leq 4\varepsilon_5 <  \varepsilon_0.
\]
Hence, we can apply Theorem \ref{flat-lem} iteratively. This yields a sequence $u_{x_0, \frac{\rho^k}{2}}(x) = \frac{2}{\rho^k}u\left(x_0 + \frac{\rho^k}{2}x\right)$ together with \(\alpha_k\) and  $\mathbf{e}_k \in \mathbb{S}^{d-1}$ satisfying $ \lambda_+ \leq \alpha_k \leq L_1$ and
\[
\left\|u_{x_0, \frac{\rho^k}{2}} - H_{\alpha_k,\mathbf{e}_k}\right\|_{L^\infty(B_1)} \leq 4\varepsilon_5\rho^{\gamma  k} \leq \varepsilon_0\rho^{\gamma k}, \quad |\mathbf{e}_{k+1} - \mathbf{e}_k| + |\alpha_{k+1} - \alpha_k|  \leq 4C\varepsilon_5\rho^{\gamma  k}  \leq C\varepsilon_0\rho^{\gamma k} .
\]
It follows that $\alpha_k$ and $\mathbf{e}_k$  are Cauchy sequences. Let  $\alpha_k \to \alpha(x_0)$ and $\mathbf{e}_k \to \mathbf{e}(x_0)$. Moreover,
\[
   |\mathbf{e}_{k} - \mathbf{e}(x_0)| + |\alpha_{k} - \alpha(x_0)| \leq  \sum_{i=k}^{\infty} C\varepsilon_0\rho^{\gamma i}\leq \frac{C\varepsilon_0\rho^{\gamma k}}{1-\rho^{\gamma}}. 
\]

Now let $r \leq \frac{1}{2}$ be arbitrary and choose $k \in \mathbb{N}$ such that $\rho^{k+1} \leq 2r \leq \rho^k$, then
\begin{align*}
\|u_{x_0, r} - H_{\alpha(x_0),\mathbf{e}(x_0)}\|_{L^\infty(B_1)} &=\norm{\frac{\rho^k}{2r}\left(u_{x_0,\frac{\rho^k}{2}}\left(\frac{2r}{\rho^k}x\right)- H_{\alpha(x_0),\mathbf{e}(x_0)}\left(\frac{2r}{\rho^k}x\right) \right)}_{L^\infty(B_1)} \\
&\leq \frac{1}{\rho}\left\|u_{x_0, \frac{\rho^k}{2}} - H_{\alpha(x_0),\mathbf{e}(x_0)}\right\|_{L^\infty(B_1)} \\
&\leq \frac{1}{\rho}\Bigl(\left\|u_{x_0, \frac{\rho^k}{2}} - H_{\alpha_k,\mathbf{e}_k}\right\|_{L^\infty(B_1)} + \|H_{\alpha_k,\mathbf{e}_k} - H_{\alpha(x_0),\mathbf{e}(x_0)}\|_{L^\infty(B_1)}\Bigr)\\ &\leq C\varepsilon_0\rho^{\gamma k-1}.
\end{align*}
Therefore, there exists a universal constant $C_7=C_7(d,c_0,C_0,\lambda_\pm,L_1,F)$ such that for every $r \leq \frac{1}{2}$ and $x_0 \in \Gamma_{tp} \cap B_{r_0}$,
\begin{equation}\label{44}
    \|u_{x_0, r} - H_{\alpha(x_0),\mathbf{e}(x_0)}\|_{L^\infty(B_1)} \leq C_7 r^\gamma,
\end{equation}
where $\gamma \in (0, \frac{1}{2})$. Letting \(r\to 0\), we conclude that \(u\) has a unique blow-up limit at \(x_0\). Moreover, \eqref{44} yields
\[
\|u\|_{L^\infty(B_r(x_0))} \leq (L_1 + C_7)r, \quad r \leq \frac{1}{2},
\]
for every $x_0 \in \Gamma_{tp} \cap B_{r_0}$. Combining this estimate with the local Lipschitz regularity near one-phase free boundary points given by Theorem 2.3 of \cite{alt_free_1984}, we conclude that \(u\) is Lipschitz continuous in \(B_{\frac{r_0}{2}}\). The Lipschitz bound is uniform by considering
the nearest free boundary point and using the
above growth estimate at two-phase points
and the interior tangent-ball comparison
at one-phase points.

Finally, set \(\eta:=\frac{\gamma}{1+\gamma}\).
After decreasing \(r_0\) if necessary, we may assume
that \(u\) is Lipschitz continuous in
\(B_{2r_0^{1-\eta}}\) with Lipschitz constant \(L_2\).
For any distinct \(x_0,y_0\in\Gamma_{tp}\cap B_{\frac{r_0}{2}}\),
set \(r:=|x_0-y_0|^{1-\eta}\). Then
\(B_r(x_0)\cup B_r(y_0)\subset B_{2r_0^{1-\eta}}\),
and by \eqref{44}, we obtain
\begin{align*}
&\|H_{\alpha(x_0),\mathbf{e}(x_0)} - H_{\alpha(y_0),\mathbf{e}(y_0)}\|_{L^\infty(B_1)}\\
\leq& \|u_{x_0, r} - H_{\alpha(x_0),\mathbf{e}(x_0)}\|_{L^\infty(B_1)} + \|u_{x_0, r} - u_{y_0, r}\|_{L^\infty(B_1)} + \|u_{y_0, r} - H_{\alpha(y_0),\mathbf{e}(y_0)}\|_{L^\infty(B_1)} \\
\leq& \bigl(C_7 r^\gamma + \frac{L_2}{r}|x_0 - y_0| + C_7 r^\gamma\bigr) \\ =& (L_2 + 2C_7)|x_0 - y_0|^\eta.
\end{align*}
The desired conclusion then follows from Lemma 8.8 in \cite{velichkov_regularity_2023}.

This completes the proof.
\end{proof}

\begin{lemma}\label{bl-up-regularity-2}
Under the same hypotheses as in Lemma \ref{bl-up-reg}, there exist H\"older continuous functions 
\(\alpha:\partial\Omega_u^+\cap B_{r_0}
\to\mathbb{R}\) and
\(\beta:\partial\Omega_u^-\cap B_{r_0}
\to\mathbb{R}\) 
with exponent \(\eta\), satisfying \(\alpha \ge \lambda_+\) and \(\beta \ge \lambda_-\). 
Furthermore, \(u^+\) and \(u^-\) are viscosity solutions 
of the following one-phase free‑boundary problems:
\[
\mathcal{Q} u^+ = 0 \quad \text{in } \Omega_u^+, \qquad |\nabla u^+| = \alpha \quad \text{on } \partial\Omega_u^+,
\]
and
\[
\mathcal{Q} u^- = 0 \quad \text{in } \Omega_u^-, \qquad |\nabla u^-| = \beta \quad \text{on } \partial\Omega_u^-.
\]
\end{lemma}

\begin{proof}
Since the proof for $u^-$ is analogous, we only present the proof for $u^+$.
First, it is clear that \( \mathcal{Q} u^+ = 0\)  in \(\Omega_u^+\).  
After decreasing \(r_0\) if necessary, fix
\(x_0\in\Gamma_{tp}\cap B_{r_0}\). By \eqref{44}, 
\begin{equation*}\label{eq:holder-growth}
\bigl| u^+(x) - \alpha(x_0)((x - x_0) \cdot \mathbf{e}(x_0))^+ \bigr| \leq C_8 |x - x_0|^{1+\gamma}
\end{equation*}
for every \( x \in B_{r_0}(x_0) \cap \Omega_u^+ \).   Thus, \( u^+ \) is differentiable in the classical sense on \(\Omega^+_u\) up to \( x_0 \) and satisfies \( |\nabla u^+(x_0)| = \alpha(x_0) \). On the other hand, if $x_0 \in \Gamma_{op}^+$, then $|\nabla u^+(x_0)| = \lambda_+$ in the viscosity sense.

It remains to prove that $\alpha \in C^{0,\eta}(\partial \Omega_u^+)$. By Lemma \ref{bl-up-reg}, $\alpha$ is $\eta$-H\"older continuous on $\Gamma_{tp}$, and is a constant on $\Gamma_{op}^+$ in the viscosity sense. We only need to show that if $x_0 \in \Gamma_{tp}$ is such that there is a sequence $x_k \in \Gamma_{op}^+$ satisfying \(x_k \to x_0\), then $\alpha(x_0) = \lambda_+$. Thus we take $y_k \in \Gamma_{tp}$ and let
\[
\operatorname{dist}(x_k, \Gamma_{tp}) = |x_k - y_k|,
\qquad
r_k = |x_k - y_k|, \qquad u_k(x) = \frac{1}{r_k} u^+(x_k + r_k x).
\]
Since $u_k$ is a viscosity solution of the free boundary problem
\[
\mathcal{Q} u_k = 0 \quad \text{in } \Omega_{u_k^+} \cap B_1, \qquad |\nabla u_k| = \lambda_+ \quad \text{on } \partial \{u_k > 0\} \cap B_1.
\]
By Lemma~\ref{bl-up-reg}, $\{u_k\}$ is uniformly Lipschitz in $B_{\frac{1}{2}}$. After passing to a subsequence, \(u_k \to u_\infty\) locally uniformly, and \(u_\infty\) is also a viscosity solution of the same problem (see e.g. \cite{de_silva_free_2011}). Define $z_k := \frac{y_k - x_k}{r_k}$, after passing to a further subsequence, we assume that $z_k \to z_0$. Taking positive parts in \eqref{44} at
$y_k\in\Gamma_{tp}$, we obtain
\begin{align*}
    \left| u_k(x) - \alpha(y_k) \big( (x - z_k) \cdot \mathbf{e}(y_k) \big)^+ \right|&=\left| \frac{1}{r_k}u^+(x_k+r_kx) - \alpha(y_k) \big( (x - \frac{y_k - x_k}{r_k}) \cdot \mathbf{e}(y_k) \big)^+ \right|\\ 
&= \left| \frac{1}{r_k}u^+(x_k+r_kx) - \frac{\alpha(y_k)}{r_k} \big( (x_k+r_kx -y_k ) \cdot \mathbf{e}(y_k) \big)^+ \right| \\
&\leq\frac{C_8}{r_k}|x_k+r_kx -y_k|^{1+\gamma}\\
&= C_8 r_k^\gamma |x - z_k|^{1+\gamma}.
\end{align*}
Let \(k\to \infty\), we have
\[
u_\infty(x) = \alpha(x_0) \big( (x - z_0) \cdot \mathbf{e}(x_0) \big)^+, \quad \text{in } B_{\frac{1}{2}}.
\]
Moreover, by \eqref{44} and $u(x_k)=0$,
\[
\lambda_-|z_k\cdot\mathbf{e}(y_k)|
\leq C_7r_k^\gamma.
\]
Thus $z_0\cdot\mathbf{e}(x_0)=0$.
Since \(u_\infty\) satisfies the one-phase free boundary condition in the viscosity sense, we obtain \(\alpha(x_0)=\lambda_+\).
Finally, for $x\in\Gamma_{tp}$ and
$y\in\Gamma_{op}^+$ in a sufficiently small ball,
let $z\in\Gamma_{tp}$ be such that
\[
|y-z|=\operatorname{dist}(y,\Gamma_{tp}).
\]
If $\alpha(z)>\lambda_+$, then by the preceding
argument, $\partial\Omega_u^+$ coincides locally
with $\Gamma_{tp}$. By \eqref{44}, for every unit vector
$\tau\perp\mathbf{e}(z)$, there exist points
of $\Gamma_{tp}$ of the form
$z\pm t\tau+O(t^{1+\gamma})$ as $t\downarrow0$.
The minimality of $|y-z|$ implies that
$y-z$ is parallel to $\mathbf{e}(z)$. Hence,
by \eqref{44},
\[
0=|u(y)|\geq\lambda_-|y-z|
-C_7|y-z|^{1+\gamma}>0,
\]
a contradiction. Thus $\alpha(z)=\lambda_+$,
and by Lemma~\ref{bl-up-reg},
\[
|\alpha(x)-\alpha(y)|
=|\alpha(x)-\alpha(z)|
\leq C_7|x-z|^\eta
\leq 2^\eta C_7|x-y|^\eta.
\]
\end{proof}

\begin{proof}[Proof of Theorem \ref{flat-reg}]
Let $0\in\Gamma_{tp}$ and suppose that
\eqref{flat-condition-1} holds for a sufficiently
small $\varepsilon_1=\varepsilon_5>0$.
We only consider $u^+$, since the proof for $u^-$
is analogous.

By Lemmas~\ref{non-deg-1} and \ref{bl-up-reg},
together with \cite[Theorem~2.8]{alt_free_1984},
we obtain
\begin{equation}\label{density-estimate}
    \min\left\{
|B_r(x_0)\cap\Omega_u^+|,
|B_r(x_0)\setminus\Omega_u^+|
\right\}\geq cr^d
\end{equation}
for every $x_0\in\partial\Omega_u^+\cap B_{r_0}$
and sufficiently small $r>0$.

Arguing as in
\cite[Theorems~3.1--3.2 and 3.6]{alt_free_1984},
and using \eqref{44} at two-phase points, we obtain
\[
-\int_{B_{r_0}}
F'(|\nabla u^+|^2)\nabla u^+
\cdot\nabla\varphi\,dx
=
\int_{\partial\Omega_u^+\cap B_{r_0}}
\alpha F'(\alpha^2)\varphi\,d\mathcal H^{d-1}
\]
for every $\varphi\in C_c^\infty(B_{r_0})$.

For \(z\in\partial\Omega_u^+\cap B_r(x_0)\),
Lemma~\ref{bl-up-regularity-2} and the blow-up argument in
\cite[Lemma~3.4]{alt_free_1984} give for \(x\in \Omega_u^+\),
\[
\limsup\limits_{x\to z}|\nabla u(x)|
\le \alpha(z)\le \alpha(x_0)+Cr^\eta.
\]
Using \eqref{density-estimate} and arguing as in
\cite[Theorem~4.1]{alt_free_1984}, we obtain
\[
\sup_{B_r(x_0)\cap\Omega_u^+}|\nabla u|
\le \alpha(x_0)+Cr^{\gamma_0}
\qquad\text{for some }\gamma_0>0.
\]
Moreover, if \(\phi^+\) touches \(u^+\) from above at \(z\),
then Lemma~\ref{bl-up-regularity-2} gives
\(|\nabla\phi^+(z)|\ge\alpha(z)\), as in \cite[Theorem~5.1, (5.7)]{alt_free_1984}. Testing the above integral identity with a cutoff
and using \eqref{F-condition} and the Lipschitz bound,
we obtain
\[
c_0\lambda_+\mathcal H^{d-1}
(\partial\Omega_u^+\cap B_r(x_0))
\leq\frac{C}{r}\int_{B_{2r}(x_0)}|\nabla u^+|\,dx
\leq Cr^{d-1}.
\]
Lemma~\ref{bl-up-regularity-2} also gives
\[
\osc_{\partial\Omega_u^+\cap B_r(x_0)} \bigl(\alpha F'(\alpha^2)\bigr)\leq Cr^\eta.
\]
Freezing the boundary flux at $x_0$ in \cite[Lemma~5.4]{alt_free_1984} gives an error of order $r^\eta$ after rescaling.

By \eqref{44}, we may take $\sigma=r^\mu$
as the initial flatness bound for sufficiently small $r$,
where $\mu<\min\{\gamma,\frac{\eta}{2},\frac{\gamma_0}{2}\}$
is smaller than the flatness decay exponent in
\cite[Sections~5--6]{alt_free_1984}.
Since
\[
r^\eta+r^{\gamma_0}=o(\sigma^2),
\]
the argument in
\cite[Sections~5--6 and Remark~6.4]{alt_free_1984}
applies. Consequently, after decreasing $r_0$
and $\eta$ if necessary,
$\partial\Omega_u^\pm\cap B_{r_0}$
are $C^{1,\eta}$ graphs.
\end{proof}

\section{Lipschitz regularity of minimizers}\label{sec:lipschitz-regularity}
In this section, we prove Theorem \ref{thm:lipschitz-regularity}. Following the strategy of Section~6 in \cite{bayrami_regularity_2024}, we reduce the proof to a dichotomy argument: either the solution decays at a smaller scale, or, after a suitable normalization, it is uniformly close to a two-plane solution. If the second alternative occurs, the flatness theorem established in the previous section provides a Lipschitz estimate at a fixed scale. If the first alternative occurs, iteration yields linear growth at all sufficiently small scales, which implies local Lipschitz continuity.

\begin{proposition}\label{prop:decay-or-flat}
Let $u$ be a bounded local minimizer of \eqref{tp-f} in $B_2$, and assume that \(0\in \Gamma_{tp}(u)\). Then there exist constants \(c>0\), \(P\ge1\), \(\delta\in \left(0,\frac{1}{4}\right)\), \(\varepsilon_0>0\) and \(0<\alpha_0\le \alpha_1<+\infty\) depending only on \(d\), \(c_0\), \(C_0\), \(\lambda_\pm\) and \(F\), such that, with \(A:=\max\bigl\{\|u\|_{L^\infty(B_1)},\,P\bigr\}\), at least one of the following two alternatives holds:
\begin{enumerate}
    \item[(i)] \(\frac{1}{\delta}\|u\|_{L^\infty(B_\delta)}\le \frac12\,A\).
    
    \item[(ii)] there exist \(\rho\in\left(\frac{\delta}{2},\frac{1}{2}\right), e\in\mathbb S^{d-1}, \alpha\in[\alpha_0,\alpha_1]\) and $\beta_A\ge0$ satisfying
\[
\Lambda_A(\alpha^2)-\Lambda_A(\beta_A^2)
=
\frac{1}{A^2}\Bigl(\Lambda(\lambda_+^2)-\Lambda(\lambda_-^2)\Bigr),
\]
such that
\[
\left\|
\frac{u(\rho x)}{A\rho}
-
H_{\alpha,e}^{(A)}(x)
\right\|_{L^\infty(B_1)}
\le \varepsilon_0,
\qquad
\text{and} 
\qquad
H_{\alpha,e}^{(A)}(x):=\alpha(x\cdot e)^+-\beta_A(x\cdot e)^-.
\]
where \(\Lambda_A(t):=\frac{\Lambda(A^2t)}{A^2}\). 
Moreover, in this case, $u$ is Lipschitz
continuous in a neighborhood of the origin, and
\[
\|u\|_{L^\infty(B_r)}\leq CAr,
\qquad 0<r\leq1.
\]
\end{enumerate}
\end{proposition}

\begin{proof}
We argue by contradiction, assuming that the conclusion of Proposition \ref{prop:decay-or-flat} is false. Then for $j\ge 1$ large enough, there exist
$P_j\ge j$ and a bounded local minimizer $u_j$ of \eqref{tp-f} in $B_2$ with \(0\in\Gamma_{tp}(u_j)\) such that the conclusion of Proposition \ref{prop:decay-or-flat} fails.
 
Set \(A_j:=\max\{\|u_j\|_{L^\infty(B_1)}, P_j\}\). Then \(A_j\ge P_j\ge j \to +\infty\). Define 
\[
v_j(x):=\frac{u_j(x)}{A_j}, x\in B_2.
\]
Then \(\|v_j\|_{L^\infty(B_1)}\le 1\) and \(v_j(0)=0\).

By Lemma \ref{new functional}, let \(x_j=0\), \(r_j=1\), \(S_j=A_j\), \(R=\frac{3}{4}\). Hence, $\{v_j\}$ is a family of minimizers of the scaled functionals
\[
J_{tp}^{A_j}(v,B_{\frac{3}{4}})
=
\int_{B_{\frac{3}{4}}} F_{A_j}(|\nabla v|^2)
+\frac{\Lambda(\lambda_+^2)}{A_j^2}\chi_{\{v>0\}}
+\frac{\Lambda(\lambda_-^2)}{A_j^2}\chi_{\{v<0\}}\,dx,
\]
where \(F_{A_j}(t) =\frac{F(A_j^2t)}{A_j^2}\). After passing to a subsequence, there exists $v_0$ such that
\[
v_j\to v_0 \qquad \text{locally uniformly in } B_{\frac{3}{8}}  \text{ and weakly in } H^1(B_{\frac{3}{8}}).
\]
Moreover, since $A_j\to+\infty$, Lemma \ref{new functional} yields \(\Delta v_0=0 \) in \( B_{\frac{1}{4}}\).
Since \(\norm{v_0}_{L^{\infty}{(B_{\frac{1}{4}})}}\leq 1 \) and \(v_0(0)=0\), the standard interior derivative estimates for harmonic functions, there exists a constant \(C_9>0\), depending only on \(d\), such that \(|\nabla v_0(0)|\le C_9\) and
\[
\sup\limits_{B_r}\norms{v_0(x)-\nabla v_0(0)\cdot x}\leq C_9 r^2, \qquad 0< r\leq \frac{1}{8}.
\]
Taking \(C_9\) large if necessary, we may assume that \(C_9\ge1\). Set \(\alpha_0=\frac{1}{4},\alpha_1 =C_9\). Choose \(\varepsilon_0>0\) sufficiently small for the
uniform iteration in Remark~\ref{rmk:uniform-scaled-flatness}.
Fix \(0<\delta <\frac{1}{8}\) such that \(C_9 \delta \leq \min \left\{\frac{1}{12},\frac{\varepsilon_0}{4}\right\}\).
Now we distinguish two cases.

\textbf{Case 1.} \(|\nabla v_0(0)|\le \frac14\). By the estimate above and \(0< \delta<\frac{1}{8}\), we have 
\[
\frac1\delta\|v_0\|_{L^\infty(B_\delta)} \le \frac14+C_9\delta\le\frac13.
\] 
By the local uniform convergence $v_j\to v_0$ in $B_{\frac{3}{8}}$, for all sufficiently large $j$,
$$ \|v_j-v_0\|_{L^\infty(B_\delta)} \le\frac{\delta}{6}. $$
Hence,
$$ \frac1\delta\|v_j\|_{L^\infty(B_\delta)} \le\frac12. $$
Rescaling back, we obtain
$$ \frac1\delta\|u_j\|_{L^\infty(B_\delta)} \le\frac12A_j, $$
which is alternative \textnormal{(i)} for $u_j$, a contradiction.

\textbf{Case 2.} $|\nabla v_0(0)|> \frac14$. Set \(\alpha:=|\nabla v_0(0)|\), \( e:=\frac{\nabla v_0(0)}{|\nabla v_0(0)|}\) and \(\rho=\delta\). Then \(\alpha \in [\alpha_0, \alpha_1]\). For every \(x\in B_1\), we have \(\rho x \in B_\rho \subset B_{\frac{1}{8}}\), thus
\[
\left\| \frac{v_0(\rho x)}{\rho}-\alpha (x\cdot e)\right\|_{L^\infty(B_1)}
\le C_9 \rho \leq \frac{\varepsilon_0}{4}.
\]
Therefore, for all sufficiently large $j$,
\[
\left\| \frac{v_j(\rho x)}{\rho}-\alpha (x\cdot e)\right\|_{L^\infty(B_1)}
\le \frac{\varepsilon_0}{2}.
\]

Next, for each $j$, define $\beta_j\ge 0$ by
\[
\Lambda_{A_j}(\alpha^2)-\Lambda_{A_j}(\beta_j^2)
=
\frac{1}{A_j^2}\Bigl(\Lambda(\lambda_+^2)-\Lambda(\lambda_-^2)\Bigr),
\]
where \(\Lambda_A(t):=\frac{\Lambda(A^2t)}{A^2}\).
Take \(P_j\alpha_0 \geq \lambda_+\). Since $\Lambda$ is continuous and strictly increasing, this equation has a unique solution
$\beta_j\in \left[\frac{\lambda_-}{A_j},\alpha\right]$. 
Since $\Lambda'\geq c_0$, we have
\[
0\leq\alpha-\beta_j
\leq
\frac{\Lambda(\lambda_+^2)-\Lambda(\lambda_-^2)}
{c_0\alpha_0A_j^2}.
\]
Hence $\beta_j\to\alpha$, and for all sufficiently large $j$,
\[
\left\|
\frac{u_j(\rho x)}{A_j\rho}
-
H_{\alpha,e}^{(A_j)}(x)
\right\|_{L^\infty(B_1)}
\leq \varepsilon_0,
\]
where $H_{\alpha,e}^{(A_j)}(x)
:=\alpha(x\cdot e)^+-\beta_j(x\cdot e)^-$.

Set $w_j(x):=\frac{u_j(\rho x)}{A_j\rho}$.
For all sufficiently large $j$,
$\alpha,\beta_j\in[\frac{\alpha_0}{2},\alpha_1]$.
By Remark~\ref{rmk:uniform-scaled-flatness},
we may iterate Lemma~\ref{lem-nonbranch}
with constants independent of $j$.
For sufficiently small $\varepsilon_0$, in every iteration steps, the slopes stay in
$[\frac{\alpha_0}{4},2\alpha_1]$.
Similar arguments as the proof of Lemma~\ref{bl-up-reg},
we obtain that $w_j$ is Lipschitz continuous and
\[
\|w_j\|_{L^\infty(B_r)}\leq Cr,
\qquad 0<r\leq\frac12,
\]
with $C$ independent of $j$.

Hence, $u_j$ is Lipschitz continuous and
\[
\|u_j\|_{L^\infty(B_r)}\leq CA_jr,
\qquad 0<r\leq\frac{\rho}{2}.
\]
For $\frac{\rho}{2}<r\leq1$, we have
\[
\|u_j\|_{L^\infty(B_r)}
\leq A_j
\leq\frac{2}{\rho}A_jr
\leq\frac{4}{\delta}A_jr,
\]
which gives
\[
\|u_j\|_{L^\infty(B_r)}\leq CA_jr,
\qquad 0<r\leq1.
\]
Thus $u_j$ satisfies alternative \textnormal{(ii)},
again a contradiction.

This completes the proof.
\end{proof}

\begin{proof}[Proof of Theorem \ref{thm:lipschitz-regularity}] Let $K\subset\subset D$ be arbitrary. We show that $u$ is Lipschitz near each point of $K\cap \Gamma(u)$, and then conclude by a finite covering argument together with the standard interior estimate away from the free boundary.

Fix $x_0\in K\cap \Gamma(u)$. Since the Lipschitz continuity near one phase has been established in \cite[Theorem 2.3]{alt_free_1984}, we assume $x_0\in K\cap\Gamma_{tp}(u)$ and choose $r_0>0$ such that \(B_{2r_0}(x_0)\subset\subset D\). Define 
\[
u_0(x):=\frac{u(x_0+r_0x)}{r_0},
\qquad x\in B_2.
\]
Then $u_0$ is a bounded local minimizer of \eqref{tp-f} in $B_2$ with \(0\in\Gamma_{tp}(u_0)\). Let $P$ and $\delta$ be the constants in Proposition \ref{prop:decay-or-flat}, and set \(A_0:=\max\bigl\{\|u_0\|_{L^\infty(B_1)},\,P\bigr\}\).

For $k\ge0$, define
\[
u_k(x):=\frac{u_0(\delta^k x)}{\delta^k},
\qquad x\in B_{2\delta^{-k}}.
\]
Then $u_k$ is also a bounded local minimizer of \eqref{tp-f}, and \(0\in\Gamma_{tp}(u_k)\). We now apply Proposition \ref{prop:decay-or-flat} successively to the functions $u_k$.

If alternative \textnormal{(ii)} first occurs for \(u_k\),
the preceding iterations give
\(\max\{\|u_k\|_{L^\infty(B_1)},P\}\le A_0\).
Applying the growth estimate in the proof of
Lemma~\ref{bl-up-reg} to the normalized function in
Proposition~\ref{prop:decay-or-flat}, and using
\(\rho>\frac{\delta}{2}\), we obtain
\[
\|u_k\|_{L^\infty(B_r)}\le CA_0r,
\qquad 0<r\le1,
\]
with \(C\) independent of \(k\). Hence
\[
\|u_0\|_{L^\infty(B_r)}
=
\delta^k\|u_k\|_{L^\infty(B_{\frac{r}{\delta^k}})}
\le CA_0r,
\qquad 0<r\le\delta^k.
\]
For \(\delta^k<r\le1\), the same bound follows from
the decay estimates before step \(k\).

If alternative \textnormal{(i)} holds for every $k\ge0$, then we claim that  
\begin{equation}\label{u_k-estimate}
\|u_k\|_{L^\infty(B_1)}  \le \frac{A_0}{2}, 
\qquad\text{for }k\ge1.
\end{equation}
Set \(A_k := \max\{\norm{u_k}_{L^{\infty}({B_1})},P\}\). If $k=1$, 
\[
    \|u_{1}\|_{L^\infty(B_1)}
=
\frac{1}{\delta}\|u_0\|_{L^\infty(B_\delta)}
\le \frac{A_0}{2},
\]
thus \eqref{u_k-estimate} holds for \(k=1\). If it holds at $k$, then
\[
\|u_{k+1}\|_{L^\infty(B_1)}
=
\frac{1}{\delta}\|u_k\|_{L^\infty(B_\delta)}
\le \frac{A_k}{2}
\le \frac{A_0}{2}.
\]
Therefore,
\[
\|u_0\|_{L^\infty(B_{\delta^k})}
=
\delta^k \|u_k\|_{L^\infty(B_1)}
\le
\frac{A_0}{2}\delta^k,
\qquad\text{for }k\ge1.
\]
Hence, for every \(0<r\le\delta\), choose \(k\ge1\) such that
\(\delta^{k+1}\le r\le\delta^k\). Then
\[
\|u_0\|_{L^\infty(B_r)}\le \|u_0\|_{L^\infty(B_{\delta^k})} \le
\frac{A_0}{2}\delta^k  \le \frac{A_0}{2\delta} r.
\]
For \(\delta\le r\le1\),
\[
\|u_0\|_{L^\infty(B_r)}
\le A_0\le\frac{A_0}{\delta}r.
\]
Thus, in either case, rescaling back yields
\begin{equation*}\label{eq:local-linear-growth}
\sup_{B_r(x_0)}|u|\le CA_0r,
\qquad 0<r\le r_0.
\end{equation*}

Let \(x\in B_{\frac{r_0}{8}}(x_0)\) with \(u(x)\ne0\), and set \(d_x:=\operatorname{dist}(x,\Gamma(u))\). Choose \(y_x\in\Gamma(u)\) such that \(|x-y_x|=d_x\).
Since \(x_0\in\Gamma(u)\),
\[
d_x\le |x-x_0|<\frac{r_0}{8},
\qquad
|y_x-x_0|\le2|x-x_0|<\frac{r_0}{4}.
\]

If \(y_x\in\Gamma_{tp}(u)\), repeat the preceding argument
at \(y_x\) with \(\frac{r_0}{2}\).
Since
\[
B_{r_0}(y_x)\subset B_{2r_0}(x_0),
\qquad
\max\left\{
\frac{2}{r_0}\|u\|_{L^\infty(B_{\frac{r_0}{2}}(y_x))},P
\right\}\le2A_0,
\]
we obtain
\[
\sup_{B_r(y_x)}|u|\le CA_0r,
\qquad 0<r\le\frac{r_0}{2},
\]
uniformly in \(y_x\). In particular,
\(\frac{3d_x}{2}<\frac{r_0}{2}\), and the interior gradient estimate gives
\[
|\nabla u(x)|
\le \frac{C}{d_x}
\sup_{B_{\frac{d_x}{2}}(x)}|u|
\le \frac{C}{d_x}
\sup_{B_{\frac{3d_x}{2}}(y_x)}|u|
\le CA_0.
\]

If \(y_x\in\Gamma_{op}^{\pm}(u)\), the boundary gradient
estimate in \cite[Lemma 3.4]{alt_free_1984} together with
Harnack's inequality and the boundary point estimate in
\(B_{d_x}(x)\) gives
\[
|u(x)|\le C\lambda_\pm d_x.
\]
Hence, by the interior gradient estimate and Harnack's inequality, we have
\[
|\nabla u(x)|
\le \frac{C}{d_x}\sup_{B_{\frac{d_x}{2}}(x)}|u|
\le \frac{C}{d_x}|u(x)|
\le C\lambda_\pm.
\]
Since \(\nabla u=0\) a.e. on \(\{u=0\}\),
we obtain \(u \in C^{0,1}(B_{\frac{r_0}{8}}(x_0))\).

For every \(x \in K\setminus\Gamma(u)\), either \(u(x)\equiv0\) in a neighborhood or the interior gradient estimate applies.
Thus a finite cover gives \(u\in C^{0,1}(K)\) for every \(K\subset\subset D\), hence \(u\in C^{0,1}_{\mathrm{loc}}(D)\).
\end{proof}

We next recall a zero phase density estimate at one phase free boundary points. 

\begin{lemma}
\label{lem:one-phase-zero-density}
Let \(u\) be a local minimizer of \eqref{tp-f} in \(D\). For every
\(K\subset\subset D\), there exist constants
\(r_2>0\) and \(\theta\in(0,1)\), depending only on the
structural data, \(\operatorname{dist}(K,\partial D)\), and a local
Lipschitz bound for \(u\) on a fixed neighborhood of \(K\), such that the
following holds.

If \(y\in\Gamma_{op}^+\cap K\) and \(0<r\le r_2\) is such that 
\(B_r(y)\cap\Omega_u^-=\varnothing\),
then
\begin{equation*}
|B_r(y)\cap\{u=0\}|\ge \theta |B_r|.
\end{equation*}
The analogous conclusion holds for \(y\in\Gamma_{op}^-\cap K\) whenever
\(B_r(y)\cap\Omega_u^+=\varnothing\).
\end{lemma}

\begin{proof}
The proof of this lemma can be found in \cite[Theorem 2.8]{alt_free_1984}; we omit it here.
\end{proof}

We next use Lemma~\ref{lem:one-phase-zero-density} to show that, near an interior two-phase point, the free boundary consists only of two-phase points.

\begin{lemma}
\label{lem:interior-two-phase-local-purity}
Let \(u\) be a local minimizer of \eqref{tp-f} in \(D\). If \(x_0\in\Gamma_{tp}^{\mathrm{int}}\),
then there exists \(r_3>0\) such that
\begin{equation}\label{eq:local-purity-no-one-phase-points}
\Gamma_{op}^+\cap B_{r_3}(x_0)
=
\Gamma_{op}^-\cap B_{r_3}(x_0)
=\varnothing.
\end{equation}
Consequently,
\begin{equation}\label{eq:local-purity-free-boundary-equality}
\Gamma(u)\cap B_{r_3}(x_0)
=
\Gamma_{tp}\cap B_{r_3}(x_0).
\end{equation}
\end{lemma}

\begin{proof}
Since \(x_0\in\Gamma_{tp}^{\mathrm{int}}\), we can choose
\(R_0>0\) such that
\begin{equation}\label{eq:local-purity-fixed-zero-measure-ball}
B_{4R_0}(x_0)\subset\subset D,
\qquad
|B_{4R_0}(x_0)\cap\{u=0\}|=0.
\end{equation}
Apply Lemma~\ref{lem:one-phase-zero-density} with
\(K=\overline{B_{2R_0}(x_0)}\), and let \(r_2>0\) and
\(\theta>0\) be the corresponding constants.

We first show that there are no positive one-phase points
in \(B_{R_0}(x_0)\). Suppose that \(y\in\Gamma_{op}^+\cap B_{R_0}(x_0)\). Since \(y\notin\partial\Omega_u^-\) and \(u(y)=0\),
there exists \(\rho>0\) such that \(B_\rho(y)\cap\Omega_u^-=\varnothing\).
Choose
\[
0<s<\min\{\rho,r_2,R_0\}.
\]
Then \(B_s(y)\subset B_{4R_0}(x_0)\) and
\(B_s(y)\cap\Omega_u^-=\varnothing\).
By Lemma~\ref{lem:one-phase-zero-density},
\[
|B_s(y)\cap\{u=0\}|
\ge \theta |B_s|>0,
\]
which contradicts
\eqref{eq:local-purity-fixed-zero-measure-ball}.
Thus
\[
\Gamma_{op}^+\cap B_{R_0}(x_0)=\varnothing.
\]

The same argument applies to the negative phase, giving \(\Gamma_{op}^-\cap B_{R_0}(x_0)=\varnothing\).
Hence \eqref{eq:local-purity-no-one-phase-points}
holds with \(r_3=R_0\). Finally, since \(\Gamma(u)=\Gamma_{tp}\cup\Gamma_{op}^+\cup\Gamma_{op}^-\), we obtain
\eqref{eq:local-purity-free-boundary-equality}.

This completes the proof.
\end{proof}

By Lemma~\ref{lem:interior-two-phase-local-purity} and Theorem~\ref{thm:lipschitz-regularity}, the local compactness argument of Lemma~\ref{lem:global-pure-minimizer-compactness} applies to blow-ups at interior two-phase points. This gives the following lemma, while the corollary follows from nondegeneracy.

\begin{lemma}
\label{lem:interior-blowup-zero-phase}
Let \(u\) be a local minimizer of \eqref{tp-f} in \(D\), let
\(x_0\in\Gamma_{tp}^{\mathrm{int}}(u)\),
and let \(r_k\downarrow0\). Define
\[
u_k(x):=\frac{u(x_0+r_kx)}{r_k}.
\]
Assume that after passing to a subsequence, \(u_k\to u_0\) locally uniformly in \(\mathbb R^d\). Then, $u_0$ is a global Lipschitz local minimizer of \eqref{tp-f} in $\R^d$. Moreover, for every \(R>0\),
\begin{equation*}
|B_R\cap\{u_0=0\}|=0,
\qquad 
\chi_{\{\pm u_k>0\}}\to\chi_{\{\pm u_0>0\}}
\quad\text{in }L^1_{\mathrm{loc}}(\mathbb R^d).
\end{equation*}
\end{lemma}

\begin{corollary}[Interior two-phase character of blow-up limits]
\label{cor:interior-two-phase-blowup-limit}
Under the assumptions of Lemma~\ref{lem:interior-blowup-zero-phase},
the limit \(u_0\) satisfies \(0\in\Gamma_{tp}^{\mathrm{int}}(u_0)\). Moreover, \(u_0\) is a global Lipschitz local minimizer of \eqref{tp-f} and a global Lipschitz viscosity solution of \eqref{free-probelm}.
\end{corollary}

\begin{proof}
Lemma~\ref{lem:interior-blowup-zero-phase} gives
\begin{equation}\label{eq:cor-blowup-global-zero-phase}
|B_R\cap\{u_0=0\}|=0
\qquad\text{for every }R>0.
\end{equation}
Next we show that neither phase vanishes at the origin.
Fix $\rho>0$. Since \(x_0\in\Gamma_{tp}^{\mathrm{int}}(u)\),
Lemma~\ref{non-deg-1} implies that, for all sufficiently
large $k$ and some constants $c_\pm>0$,
\[
\sup_{B_{\rho r_k}(x_0)}u^+\ge c_+\rho r_k,
\qquad
\sup_{B_{\rho r_k}(x_0)}u^-\ge c_-\rho r_k.
\]
After rescaling,
\[
\sup_{B_\rho}u_k^+\ge c_+\rho,
\qquad
\sup_{B_\rho}u_k^-\ge c_-\rho.
\]
Passing to a subsequence, we have
\begin{equation}\label{eq:cor-blowup-both-phases-survive}
\sup_{B_\rho}u_0^+\ge c_+\rho>0,
\qquad
\sup_{B_\rho}u_0^-\ge c_-\rho>0.
\end{equation}
Since \(u_0(0)=0\) and \eqref{eq:cor-blowup-both-phases-survive}
holds for every \(\rho>0\), we have \(0\in\Gamma_{tp}(u_0)\).
Thus \(0\in\Gamma_{tp}^{\mathrm{int}}(u_0)\)
by \eqref{eq:cor-blowup-global-zero-phase}.

By Lemma~\ref{lem:interior-blowup-zero-phase}, \(u_0\) is a
globally Lipschitz local minimizer of \eqref{tp-f}.
Hence \(u_0\) solves \eqref{free-probelm} in the viscosity sense
by Lemma~\ref{free-cd-visco}.
\end{proof}

\section{Quadratic improvement of flatness}
\label{sec:quadratic-improvement}

We prove a fixed-scale improvement of flatness for piecewise
quadratic approximations.
For an open set \(U\subset\mathbb R^d\), we write
\begin{equation}\label{eq:pure-two-phase-class}
u\in\mathscr P(U),
\end{equation}
if \(
\{u=0\}\cap U
=\Gamma_{tp}(u)\cap U.
\)
Thus every zero point of \(u\) in \(U\) is a two-phase free boundary
point. This property is preserved under translations, rotations and the first-order rescalings
\[
u_r(x):=\frac{u(rx)}{r}.
\]
By Lemma~\ref{lem:interior-two-phase-local-purity}, for every \(x_0\in \Gamma_{tp}^{int}\) of a minimizer \(u\), \(x_0\) has a neighborhood \(U\) such that \(u\in\mathscr P(U)\).

Set
\begin{equation*}
J
:=
\Lambda(\lambda_+^2)-\Lambda(\lambda_-^2)>0.
\end{equation*}
Since
\(
\Lambda(t)
\) is strictly increasing and \(\alpha\ge\lambda_+\), there exists a unique
\(\beta=\beta(\alpha)\ge\lambda_-\) satisfying
\begin{equation}\label{eq:beta-of-alpha-quadratic}
\Lambda(\alpha^2)-\Lambda(\beta(\alpha)^2)=J.
\end{equation}

We call a pair \((M,\nu)\in\mathcal S^{d\times d}\times\mathbb S^{d-1}\) \emph{admissible} if
\begin{equation}\label{eq:quad-M-cd}
M\nu=0,
\qquad
\operatorname{tr}M=0,
\end{equation}
where \(\operatorname{tr}M\) denotes the trace of the matrix \(M\). 
For an admissible pair \((M,\nu)\), define
\[
P_{M,\nu}(x)
:=
x\cdot\nu+\frac12x^TMx,\qquad
V_{\alpha,M,\nu}(x)
:=
\alpha P_{M,\nu}^+(x)
-
\beta(\alpha)P_{M,\nu}^-(x).
\]
In particular,
\begin{equation}\label{eq:quadratic-function-scaling} 
V_{\alpha,0,\nu}=H_{\alpha,\nu}, 
\qquad \text{and} \qquad 
\frac{V_{\alpha,M,\nu}(rx)}{r}
=
V_{\alpha,rM,\nu}(x)
\qquad
\text{for every }r>0.
\end{equation}

For matrices, we use the operator norm
\[
\|M\|:=\|M\|_{\mathrm{op}}
=\sup_{|x|=1}|Mx|,
\]
which is invariant under orthogonal changes of coordinates.

Fix
\begin{equation}\label{eq:quadratic-coefficient-range}
\lambda_+\le L_1<L_*.
\end{equation}
The larger bound \(L_*\) allows the slope \(\alpha\) to vary during the iteration, while the initial slope is bounded by \(L_1\).

We can now state the quadratic improvement of flatness proposition.

\begin{proposition}[Quadratic improvement of flatness]
\label{prop:quadratic-flatness}
Fix \(L_1\) and \(L_*\) as in
\eqref{eq:quadratic-coefficient-range}. Then there exist 
\(C_{10}>1\), 
\(C_{11}\ge1\), 
\(r_5\in\left(0,\frac14\right)\), \(\delta_2>0\), 
\(\varepsilon_6>0\), 
depending only on \(d,c_0,C_0,\lambda_\pm,F\) and \(L_*\), such that \(q_1:=C_{10}r_5<1\), 
and the following holds.

Let \(u\) be a Lipschitz viscosity solution of
\eqref{free-probelm} in \(B_1\), and assume that 
\(u\in\mathscr P(B_1)\),
\(0\in\Gamma_{tp}(u)\). 
Suppose that, for some
\(
\alpha\in[\lambda_+,L_*]
\), some admissible pair \((M,\nu)\),
\(
0<\varepsilon\le \varepsilon_6\), 
\(\|M\|\le\delta_2\sqrt{\varepsilon}\) and
\begin{equation*}
\|u-V_{\alpha,M,\nu}\|_{L^\infty(B_1)}
\le \varepsilon.
\end{equation*}
Then there exist
\(
\widetilde\alpha\ge\lambda_+
\)
and an admissible pair
\((\widetilde M,\widetilde\nu)\) such that
\begin{equation*}
|\widetilde\alpha-\alpha|
+
|\widetilde\nu-\nu|
+
\|\widetilde M-M\|
\le
C_{11}\varepsilon,
\quad \text{and} \quad
\|u-
V_{\widetilde\alpha,\widetilde M,\widetilde\nu}
\|_{L^\infty(B_{r_5})}
\le
C_{10}\varepsilon r_5^2.
\end{equation*}
\end{proposition}

The proof of Proposition~\ref{prop:quadratic-flatness}
relies on a Harnack-type oscillation reduction. If \(u\) lies between two small vertical shifts of the same two-phase quadratic polynomial, then the gap between the shifts is reduced by at least a fixed factor in a smaller ball. This is established in the following lemma.

\subsection{Harnack-type inequality}
\begin{lemma}\label{lem:harnack-quadratic}
Fix \(L_*>\lambda_+\). There exist constants
\(\sigma_0>0\), \(\varepsilon_1>0\), 
\(\delta_1>0\) and \(\theta_1\in(0,1)\), 
depending only on \(d,c_0,C_0,\lambda_\pm,F\) and \(L_*\), such that the
following holds.

Let \(u\) be a Lipschitz viscosity solution of
\eqref{free-probelm} in \(B_1\), and assume that
\(
u\in\mathscr P(B_1)
\). 
Let
\(
\alpha\in[\lambda_+,L_*]\) and let \((M,e_d)\) be admissible. Suppose that \(\sigma_1\le\sigma_2\) and \(|\sigma_1|+|\sigma_2|\le\sigma_0\). Assume that
\[
0<\varepsilon:=\sigma_2-\sigma_1\le\varepsilon_1,
\qquad
\|M\|\le\delta_1\sqrt{\varepsilon},
\]
and
\[
V_{\alpha,M,e_d}(x+\sigma_1e_d)
\le u(x)\le
V_{\alpha,M,e_d}(x+\sigma_2e_d)
\qquad\text{in }B_1.
\]
Then there exist \(\sigma_1\le\bar\sigma_1
\le\bar\sigma_2\le\sigma_2\) such that
\[
\bar\sigma_2-\bar\sigma_1
\le\theta_1\varepsilon,
\quad \text{and} \quad
V_{\alpha,M,e_d}(x+\bar\sigma_1e_d)
\le u(x)\le
V_{\alpha,M,e_d}(x+\bar\sigma_2e_d)
\qquad\text{in }B_{\frac{1}{2}}.
\]
\end{lemma}

\begin{proof}
By the admissibility of \((M,e_d)\), for \(i=1,2\), we obtain 
\[
P_i(x)
:=
P_{M,e_d}(x+\sigma_i e_d) =
x_d+\sigma_i+\frac12 x^TMx.\] 
Then 
\[
V_i(x):
=
V_{\alpha,M,e_d}(x+\sigma_i e_d)=
\alpha P_i(x)^+-\beta P_i(x)^-.
\]
We divide the proof into 7 steps.

\textbf{Step 1.} Set \(\bar x:=\frac15e_d\). If \(\sigma_0\), \(\delta_1\), and
\(\varepsilon_1\) are small, there exists a fixed
\(\rho_0>0\) such that
\[
P_i(x)\ge c_0'>0,
\qquad
\text{for }x\in B_{\rho_0}(\bar x) \ \text{and } i=1,2.
\]
Hence,
\[
V_2(\bar x)-V_1(\bar x)
=
\alpha(\sigma_2-\sigma_1)
=
\alpha\varepsilon.
\]
Since
\[
V_1(\bar x)\le u(\bar x)\le V_2(\bar x),
\]
at least one of the following alternatives holds:
\begin{equation}\label{eq:hq-lower-alternative}
u(\bar x)-V_1(\bar x)
\ge
\frac{\alpha\varepsilon}{2},
\end{equation}
or
\begin{equation}\label{eq:hq-upper-alternative}
V_2(\bar x)-u(\bar x)
\ge
\frac{\alpha\varepsilon}{2}.
\end{equation}

We only prove the consequence of \eqref{eq:hq-upper-alternative}. Namely, we show that there exists
a universal \(c_1\in(0,1)\) such that
\begin{equation}\label{eq:hq-upper-conclusion}
u(x)
\le
V_{\alpha,M,e_d}
\bigl(x+(\sigma_2-c_1\varepsilon)e_d\bigr),
\qquad
\text{in }B_{\frac{1}{2}}.
\end{equation}
A completely analogous argument together with \eqref{eq:hq-lower-alternative} yields
\[
u(x)
\ge
V_{\alpha,M,e_d}
\bigl(
x+(\sigma_1+c_1\varepsilon)e_d
\bigr),
\qquad
\text{in } B_{\frac{1}{2}}.
\]

\textbf{Step 2.} We first prove that there exist \(r_0 > 0\) and \(a_0 > 0\) such that
\begin{equation}\label{eq:hq-upper-propagated}
V_2 - u
\ge
2\alpha a_0 \varepsilon,
\qquad
\text{in } B_{r_0}(\bar x).
\end{equation}
By Step 1, we have \(V_2=\alpha P_2>V_1=\alpha P_1>0\) in \(B_{\rho_0}(\bar x)\). Since \(u\ge V_1\), it follows that \(u>0\) in \(B_{\rho_0}(\bar x)\). Let \(h:=V_2-u\ge0\). Since
\(
\mathcal Qu=0
\)
in \(B_{\rho_0}(\bar x)\), \(h\) satisfies
\begin{equation}\label{eq:hq-upper-linearized}
\operatorname{div}
\bigl(\mathcal B(x)\nabla h\bigr)
=
\mathcal QV_2 =
\alpha
a_{ij}(\alpha\nabla P_2)M_{ij}, \qquad
\text{in }B_{\rho_0}(\bar x),
\end{equation}
where
\(
\mathcal B(x)
:=
\int_0^1
DA\bigl(\nabla u+t(\nabla V_2-\nabla u)\bigr)\,dt\). 
By the condition \eqref{F-condition}, \(\mathcal B\) is uniformly elliptic.

On the other hand, the admissibility of \((M,e_d)\) gives
\[
a_{ij}(\alpha e_d)M_{ij}
=
F'(\alpha^2)\operatorname{tr}M
+
2F''(\alpha^2)\alpha^2M_{dd}
=
0.
\]
Consequently,
\[
|\mathcal QV_2|
\le
C\|M\|^2
\le
C\delta_1^2\varepsilon,
\qquad
\text{in }B_{\rho_0}(\bar x).
\]

Taking \(r_0\in\left(0,\frac{\rho_0}{2}\right)\) and choosing \(\delta_1>0\) sufficiently small, applying the Harnack inequality with a bounded right-hand side to \eqref{eq:hq-upper-linearized}, and using
\eqref{eq:hq-upper-alternative}, we obtain that there exists \(a_0>0\) such that \eqref{eq:hq-upper-propagated} holds.

\textbf{Step 3.} In this step, we construct a suitable annular barrier. Set \(R=\frac34\) and notice that \(\overline{B_R(\bar x)}\subset B_1\), \(B_{\frac{1}{2}}\subset \subset B_R(\bar x)\). For \(r=|x-\bar x|\), define
\[
\psi(x)
=
\frac{r_0^{-m}-r^{-m}}
{r_0^{-m}-R^{-m}}
\quad
\text{in } B_R(\bar x)\setminus\overline{B_{r_0}(\bar x)},
\quad
\psi=0
\quad\text{in }B_{r_0}(\bar x),
\quad
\psi=1
\quad\text{outside }B_R(\bar x).
\]
Here \(m>0\) is fixed sufficiently large.


For \(\gamma\in[\lambda_-,L_*+1]\), take the frozen operator \(\mathcal L_\gamma\) as in Definition \eqref{eq:frozen-linearized-notation}. 
Thus, if \(m\) is sufficiently large, there exists \(c_\psi>0\) such that
\begin{equation}\label{eq:hq-upper-barrier-PDE}
\mathcal L_\gamma\psi
\le
c_0\psi''(r)
+
3C_0(d-1)\frac{\psi'(r)}r
\le
-c_\psi,
\qquad
\text{in } B_R(\bar x)\setminus\overline{B_{r_0}(\bar x)}.
\end{equation}

Moreover, we can find small constants \(\kappa > 0\), \(\eta_0 > 0\), \(c_2 > 0\) such that
\begin{equation*}
1 - \psi - \kappa \ge \kappa
\qquad
\text{in } B_{\frac{1}{2}},
\end{equation*}
and
\begin{equation}\label{eq:hq-upper-psi-d}
\partial_d \psi \le -c_2
\qquad
\text{in } \left(B_R(\bar x)\setminus\overline{B_{r_0}(\bar x)}\right) \cap \{|x_d| \le \eta_0\}.
\end{equation}

\textbf{Step 4.} Fix \(a > 0\) and \(l > 0\) sufficiently small. Define \(\alpha_\varepsilon := \alpha(1 - l\varepsilon)\). It can be verified that, after decreasing \(\varepsilon_1\), we have 
\(\alpha_\varepsilon > \beta\) uniformly.

For \(t\in[0,1]\), define
\begin{equation}\label{eq:hq-upper-phi}
\phi_t
:=
P_2+a\varepsilon(\psi+\kappa-t),
\end{equation}
and
\begin{equation*}
w_t
:=
\alpha_\varepsilon\phi_t^+
-
\beta\phi_t^-.
\end{equation*}

We first prove that
\begin{equation}\label{eq:hq-upper-initial-order}
w_0\ge u
\qquad
\text{in }B_R(\bar x).
\end{equation}

For \(\gamma>\beta\), write
\[
\Phi_{\gamma,\beta}(s)
:=
\gamma s^+-\beta s^-.
\]

We obtain
\[
\begin{aligned}
w_0
&=
\Phi_{\alpha_\varepsilon,\beta}
\bigl(P_2+a\varepsilon(\psi+\kappa)\bigr)\\
&\ge
\Phi_{\alpha_\varepsilon,\beta}(P_2)
+
\beta a\varepsilon(\psi+\kappa)
\\
&=
\Phi_{\alpha,\beta}(P_2)
-
\alpha l\varepsilon P_2^+ +
\beta a\varepsilon(\psi+\kappa)
\\&\geq
u-\alpha l\varepsilon P_2^+ +
\beta a\varepsilon(\psi+\kappa).
\end{aligned}
\]
Since \(P_2^+\) is uniformly bounded in \(B_R(\bar x)\), choosing \(l\) sufficiently small gives \eqref{eq:hq-upper-initial-order}.

On \(\partial B_R(\bar x)\), we have \(\psi=1\), and hence
\[
\phi_t-P_2
=
a\varepsilon(1+\kappa-t)
\ge
a\kappa\varepsilon.
\]
The same argument as above gives
\begin{equation*}\label{eq:hq-upper-outer-separation}
w_t > V_2 \ge u
\qquad
\text{on } \partial B_R(\bar x),
\quad
0 \le t \le 1.
\end{equation*}

In \(B_{r_0}(\bar x)\), we have \(\psi=0\)
and \(P_2\ge c>0\). Take \(\varepsilon_1\) small enough, then
\[
\phi_t=P_2+a\varepsilon(\kappa-t) >0 \quad \text{in}\  B_{r_0}(\bar x),
\qquad \text{and} \qquad
w_t
=
\alpha(1-l\varepsilon)
\bigl(P_2+a\varepsilon(\kappa-t)\bigr). \]
Therefore, choosing \(l\) sufficiently small, we obtain \(|w_t-V_2|\le C\alpha(a+l)\varepsilon\).

We choose \(a\) and \(l\) such that \(C(a+l)\le a_0\). Combining this with \eqref{eq:hq-upper-propagated}, we obtain
\begin{equation*}\label{eq:hq-upper-inner-separation}
w_t
\ge
V_2-\alpha a_0\varepsilon
>
u
\qquad
\text{in }B_{r_0}(\bar x),
\quad
0\le t\le1.
\end{equation*}
Thus, any first contact between \(w_t\) and \(u\) must occur in \(B_R(\bar x)\setminus\overline{B_{r_0}(\bar x)}\).

\textbf{Step 5.} We now show that, for sufficiently small \(\delta_1\) and
\(\varepsilon_1\), for every \(t\in[0,1]\),
\begin{equation}\label{eq:hq-upper-strict-PDE}
\mathcal Qw_t<0
\qquad
\text{in }
\left(B_R(\bar x)\setminus\overline{B_{r_0}(\bar x)}\right)\cap\bigl(\{w_t>0\}\cup\{w_t<0\}\bigr).
\end{equation}

From \eqref{eq:hq-upper-phi},
\[
\nabla\phi_t
=
e_d+Mx+a\varepsilon\nabla\psi,
\qquad
D^2\phi_t
=
M+a\varepsilon D^2\psi.
\]
Let \(
\gamma\in\{\alpha_\varepsilon,\beta\}\). Then
\[
\mathcal Q(\gamma\phi_t)
=
\gamma
a_{ij}(\gamma\nabla\phi_t)
\bigl(
M_{ij}
+
a\varepsilon\partial_{ij}\psi
\bigr).
\]
and 
\[
a_{ij}(\gamma\nabla\phi_t)
=
a_{ij}(\gamma e_d)
+
O(\|M\|+\varepsilon)
\]
uniformly in \(B_R(\bar x)\setminus\overline{B_{r_0}(\bar x)}\). By admissibility, \(a_{ij}(\gamma e_d)M_{ij}=0\). Hence, taking \(\varepsilon_1\) and \(\delta_1\) sufficiently small, we have
\[
\mathcal Q(\gamma\phi_t)
=
\gamma a\varepsilon
a_{ij}(\gamma e_d)\partial_{ij}\psi
+
O\bigl((\|M\|+\varepsilon)^2\bigr)
\le
-c a\varepsilon
+
C\|M\|^2
+
C\varepsilon^2 \le
-\frac{ca}{2}\varepsilon < 0,
\]
where we used \eqref{eq:hq-upper-barrier-PDE}. This proves \eqref{eq:hq-upper-strict-PDE}.

\textbf{Step 6. } Let \(x\in \left(B_R(\bar x)\setminus\overline{B_{r_0}(\bar x)}\right)\cap\{\phi_t=0\}\). By \eqref{eq:hq-upper-phi}, we have
\[
0
=
x_d+\sigma_2+\frac12x^TMx
-a\varepsilon(t-\psi-\kappa),
\]
then
\[
|x_d|
\le
|\sigma_2|
+
C\|M\|
+
C\varepsilon
\le
\sigma_0
+
C\delta_1\sqrt{\varepsilon_1}
+
C\varepsilon_1.
\]
Choosing
\(\sigma_0\), \(\delta_1\) and \(\varepsilon_1\) sufficiently small that \(|x_d|\le\eta_0\).
Hence, \eqref{eq:hq-upper-psi-d} gives \(\partial_d\psi(x)\le-c_2\).

Since \((M,e_d)\) is admissible, we have \(e_d\cdot Mx=0\). Hence,
\[
\partial_d\phi_t
=
1+a\varepsilon\partial_d\psi
\le
1-a c_2\varepsilon.
\]
Moreover, by Young's inequality we can obtain
\[
|\nabla\phi_t|^2
=
|e_d+Mx+a\varepsilon\nabla\psi|^2
\le
1-2a c_2\varepsilon
+
C\|M\|^2
+
C\varepsilon^2.
\]
Using \(\|M\|^2\le\delta_1^2\varepsilon\) and decreasing \(\delta_1,\varepsilon_1\), we obtain
\begin{equation}\label{eq:hq-upper-q}
q:=|\nabla\phi_t|^2
\le
1-c_3\varepsilon
<1,
\qquad
\text{on }\left(B_R(\bar x)\setminus\overline{B_{r_0}(\bar x)}\right)\cap\{\phi_t=0\},
\end{equation}
for some universal \(c_3>0\).

On \(\{\phi_t=0\}\), we have 
\[
|\nabla w_t^+|
=
\alpha_\varepsilon|\nabla\phi_t|,
\qquad
|\nabla w_t^-|
=
\beta|\nabla\phi_t|.
\]
Define
\[
G_\varepsilon(q)
:=
\Lambda(\alpha_\varepsilon^2q)
-
\Lambda(\beta^2q).
\]
Since \(\alpha_\varepsilon>\beta\), for \(q>0\),
\[
G_\varepsilon'(q)
=
\alpha_\varepsilon^2
\Lambda'(\alpha_\varepsilon^2q)
-
\beta^2\Lambda'(\beta^2q)
=
\frac
{
B_{\alpha_\varepsilon\sqrt q}
-
B_{\beta\sqrt q}
}
{2q}
\ge
0,
\]
where we used the condition \eqref{F-cd-2}.
Hence, by \eqref{eq:hq-upper-q},
\(G_\varepsilon(q)
\leq
G_\varepsilon(1)\).
Since
\(
\alpha_\varepsilon
=
\alpha(1-l\varepsilon)
<
\alpha
\)
and \(\Lambda\) is strictly increasing, we obtain 
\[
G_\varepsilon(1)
=
\Lambda\bigl(\alpha^2(1-l\varepsilon)^2\bigr)
-
\Lambda(\beta^2)
<
\Lambda(\alpha^2)-\Lambda(\beta^2)
=
J.
\]
Therefore
\begin{equation}\label{eq:hq-upper-jump}
\Lambda(|\nabla w_t^+|^2)
-
\Lambda(|\nabla w_t^-|^2)
<J \quad  \text{on } \left(B_R(\bar x)\setminus\overline{B_{r_0}(\bar x)}\right)\cap\{\phi_t=0\}.
\end{equation}

\textbf{Step 7.}
Define
\[
\bar t
:=
\sup
\left\{
t\in[0,1]:
w_s\ge u
\text{ in }B_R(\bar x)
\text{ for every }s\in[0,t]
\right\}.
\]
By \eqref{eq:hq-upper-initial-order},
\(
\bar t\ge0\). We claim that \(\bar t=1\). 
Suppose not, then \(\bar t < 1\).
By Step 4, there exists \(y \in B_R(\bar x)\setminus\overline{B_{r_0}(\bar x)}\) such that
\[
w_{\bar t}(y) = u(y),
\qquad \text{and} \qquad w_{\bar t}(x) \ge u(x) \quad \text{in } B_R(\bar x)\setminus\overline{B_{r_0}(\bar x)}.
\]

If \(w_{\bar t}(y) = u(y)\neq 0\), then \(y \in \Omega_u^+\) or \(y \in \Omega_u^-\). This contradicts
\eqref{eq:hq-upper-strict-PDE}.
If \(w_{\bar t}(y)=u(y)=0\), then \(y\in\Gamma_{tp}(u)\), since \(u\in\mathscr P(B_1)\). This contradicts \eqref{eq:hq-upper-jump}.

Hence, \(\bar t=1\) and \(w_1\ge u\) in \(B_R(\bar x)\). 
On the other hand, we have
\[
\phi_1
=
P_2 - a\varepsilon(1-\psi-\kappa)
\le
P_2 - a\kappa\varepsilon
\qquad
\text{in } B_{\frac{1}{2}}.
\]
and
\[
u
\le
w_1
=
\alpha_\varepsilon \phi_1^+
-
\beta \phi_1^-
\le
\alpha \phi_1^+
-
\beta \phi_1^-
\le
\alpha(P_2 - a\kappa\varepsilon)^+
-
\beta(P_2 - a\kappa\varepsilon)^-.
\]
Since \(M e_d = 0\), we obtain
\[
u(x)
\le
V_{\alpha,M,e_d}
\bigl(
x + (\sigma_2 - a\kappa\varepsilon)e_d
\bigr)
\qquad
\text{in } B_{\frac{1}{2}}.
\]
This proves \eqref{eq:hq-upper-conclusion} with \(c_1 := a\kappa\).

If \eqref{eq:hq-upper-alternative} holds, set \(\bar\sigma_1:=\sigma_1\) and \(\bar\sigma_2:=\sigma_2-c_1\varepsilon\). If \eqref{eq:hq-lower-alternative} holds, set
\(\bar\sigma_1:=\sigma_1+c_1\varepsilon\) and \(\bar\sigma_2:=\sigma_2\).
After decreasing \(c_1\), if necessary, we may assume
\(c_1\in(0,\frac{1}{2})\). Then we have
\[
\sigma_1
\le
\bar\sigma_1
\le
\bar\sigma_2
\le
\sigma_2,
\quad \text{and} \quad
\bar\sigma_2-\bar\sigma_1
\le
(1-c_1)\varepsilon.
\]
Thus the conclusion follows with \(\theta_1:=1-c_1\in(0,1)\).

This completes the proof.
\end{proof}

\subsection{Constructing comparison functions}
In this subsection, we construct comparison functions
for the quadratic linearized limit.
Under
\eqref{eq:pure-two-phase-class}, it suffices to verify
the strict inequalities in both phases and the
Bernoulli jump condition.

Without loss of generality, we take \(\nu=e_d\). Let \(\alpha\in[\lambda_+,L_*]\), \(\beta=\beta(\alpha)\) as in \eqref{eq:beta-of-alpha-quadratic}, and let \((M,e_d)\) be
admissible in the sense of \eqref{eq:quad-M-cd}. Assume in addition that
\( \|M\|\leq \delta\sqrt{\varepsilon}\). Fix
\(b, s, t\in\mathbb R\), \(\xi'\in\mathbb R^{d-1}\) and let \(N\in\mathcal S^{d\times d}\) satisfty
\begin{equation}\label{eq:comparison-subsection-N}
    Ne_d=N_{dd}e_d.
\end{equation}
Set
\[
\widehat\xi:=(\xi',0),
\qquad
\phi(x):=b+\xi'\cdot x'+\frac12x^TNx.
\]
Fix \(c_4>0\). For \(|c|\leq c_4\), define
\begin{equation*}
    Q_\varepsilon^c(x)
    :=
    P_{M,e_d}(x)+\varepsilon\bigl(\phi(x)+c\bigr),
\end{equation*}
\begin{equation}\label{eq:comparison-phase-coefficients}
    \alpha_\varepsilon:=\alpha(1+\varepsilon s),
    \qquad
    \beta_\varepsilon:=\beta(1+\varepsilon t),
\end{equation}
and
\begin{equation*}
    W_\varepsilon^c
    :=
    \alpha_\varepsilon(Q_\varepsilon^c)^+
    -
    \beta_\varepsilon(Q_\varepsilon^c)^-.
\end{equation*}

\begin{lemma}[Quadratic comparison perturbations]
\label{lem:comparison-functions-quasilinear-short}
Fix \(m_0>0\). There exist
\(
\delta_0>0,
\varepsilon_0>0\), depending only on \(d,c_0,C_0,\lambda_\pm,F\), \(L_*\), \(c_4\), the bounds for \(b\), \(\xi'\), \(s\), \(t\), \(N\) and \(m_0\), such that the following holds.
Assume \(0<\delta\leq\delta_0\), \(0<\varepsilon\leq\varepsilon_0\), \(|c|\leq c_4\), and
\begin{equation}\label{eq:comparison-subsection-signs}
\mathcal L_\alpha\phi\geq m_0,
\qquad
\mathcal L_\beta\phi\geq m_0,
\qquad
B_\alpha s-B_\beta t\geq m_0.
\end{equation}
Then \(W_\varepsilon^c\) is an admissible comparison function in
\(B_1\) and satisfies
\begin{equation}\label{eq:comparison-subsection-PDE}
    \mathcal QW_\varepsilon^c>0,
    \qquad
    \text{in }
    \bigl(
    \{Q_\varepsilon^c>0\}
    \cup
    \{Q_\varepsilon^c<0\}
    \bigr)\cap B_1,
\end{equation}
and
\begin{equation}\label{eq:comparison-subsection-jump}
\Lambda\bigl(|\nabla(W_\varepsilon^c)^+|^2\bigr)
-
\Lambda\bigl(|\nabla(W_\varepsilon^c)^-|^2\bigr)
>J,
\qquad
\text{on }\{Q_\varepsilon^c=0\}\cap B_1,
\end{equation}
where the constants are uniform for \(|c|\leq c_4\).
\end{lemma}

\begin{proof}
For \(\delta_0\) and \(\varepsilon_0\) sufficiently small,
\(W_\varepsilon^c\) is an admissible comparison function in \(B_1\),
uniformly for \(|c|\leq c_4\). We only verify the two strict
inequalities.

\textbf{Step 1}. 
Since \((M,e_d)\) is admissible, for every \(\gamma>0\),
\begin{equation}\label{eq:comparison-subsection-cancel}
    a_{ij}(\gamma e_d)M_{ij}=0.
\end{equation}

In \(\{Q_\varepsilon^c>0\}\), \(W_\varepsilon^c=\alpha_\varepsilon Q_\varepsilon^c\) and \eqref{eq:comparison-subsection-cancel}, together
with the local Lipschitz continuity of \(a_{ij}(p)\), gives
\begin{equation*}
    \mathcal QW_\varepsilon^c
    =
    \alpha_\varepsilon\varepsilon
    \mathcal L_{\alpha_\varepsilon}\phi
    +
    O\bigl(\delta^2\varepsilon+\varepsilon^{\frac{3}{2}}\bigr).
\end{equation*}
Since
\(\alpha_\varepsilon\to\alpha\) as \(\varepsilon \to 0\), \eqref{eq:comparison-subsection-signs} implies
\(
\mathcal L_{\alpha_\varepsilon}\phi\geq\frac{m_0}{2}\) for \(\varepsilon_0\) sufficiently small. Hence, after first choosing
\(\delta_0\) small and then \(\varepsilon_0\) small,
\[
\mathcal QW_\varepsilon^c>0
\qquad
\text{in }\{Q_\varepsilon^c>0\}\cap B_1.
\]

The same argument gives 
\[
\mathcal QW_\varepsilon^c>0
\qquad
\text{in }\{Q_\varepsilon^c<0\}\cap B_1.
\]
This proves \eqref{eq:comparison-subsection-PDE}.

\textbf{Step 2.} 
Let \(x\in\{Q_\varepsilon^c=0\}\cap B_1\). Then
\begin{equation}\label{eq:comparison-subsection-interface-xd-small}
    |x_d|
    \leq
    C\bigl(\delta\sqrt\varepsilon+\varepsilon\bigr),
\end{equation}
uniformly for \(|c|\leq c_4\). Moreover,
\[
\nabla Q_\varepsilon^c
=
e_d+Mx+\varepsilon(Nx+\widehat\xi).
\]
Using \eqref{eq:comparison-subsection-N} and
\eqref{eq:comparison-subsection-interface-xd-small}, we obtain
\begin{equation}\label{eq:comparison-subsection-q-close-one}
    |\nabla Q_\varepsilon^c|^2
    =
    1+O\bigl(\delta^2\varepsilon+\varepsilon^{\frac{3}{2}}\bigr),
\end{equation}
on \(\{Q_\varepsilon^c=0\}\cap B_1\), uniformly for
\(|c|\leq c_4\).

On this interface,
\[
|\nabla(W_\varepsilon^c)^+|^2
=\alpha_\varepsilon^2|\nabla Q_\varepsilon^c|^2,
\qquad
|\nabla(W_\varepsilon^c)^-|^2
=\beta_\varepsilon^2|\nabla Q_\varepsilon^c|^2.
\]
Using \eqref{eq:beta-of-alpha-quadratic},
\eqref{eq:comparison-phase-coefficients},
\eqref{eq:comparison-subsection-q-close-one}, and Taylor's formula, we
obtain
\begin{equation*}
\Lambda\bigl(|\nabla(W_\varepsilon^c)^+|^2\bigr)
-
\Lambda\bigl(|\nabla(W_\varepsilon^c)^-|^2\bigr)
-J
=
\varepsilon(B_\alpha s-B_\beta t)
+
O\bigl(\delta^2\varepsilon+\varepsilon^{\frac{3}{2}}\bigr).
\end{equation*}
Therefore, after choosing \(\delta_0\) sufficiently small first and then choosing \(\varepsilon_0\) sufficiently small, we have
\[
\begin{aligned}
\Lambda\bigl(|\nabla(W_\varepsilon^c)^+|^2\bigr)
-
\Lambda\bigl(|\nabla(W_\varepsilon^c)^-|^2\bigr)
-J
\geq
m_0\varepsilon
-
C\bigl(\delta^2\varepsilon+\varepsilon^{\frac{3}{2}}\bigr)
>0l,
\end{aligned}
\]
which yields
\eqref{eq:comparison-subsection-jump}.

For touching from above, we assume
\[
\mathcal L_\alpha\phi\leq-m_0,
\qquad
\mathcal L_\beta\phi\leq-m_0,
\qquad
B_\alpha s-B_\beta t\leq-m_0.
\]
The same computation gives the reverse inequalities. We omit the proof here.
\end{proof}

\begin{remark}\label{rmk:comparison-functions-quasilinear-short}
By \eqref{eq:pure-two-phase-class}, every zero contact point is a two-phase free boundary point, so we need no one-phase gradient condition.
\end{remark}

\subsection{Proof of Proposition~\ref{prop:quadratic-flatness}}
We prove this by contradiction, using a compactness argument.
By \eqref{eq:pure-two-phase-class}, the two phase limits agree on the interface.
The comparison functions in
Lemma~\ref{lem:comparison-functions-quasilinear-short}
then yield the transmission condition.

For \(r>0\) and \(x_0\in D\), set
\[
B_r'(x_0):=B_r(x_0)\cap\{x_d=0\}.
\]

\begin{lemma}[Quadratic compactness and trace decomposition]
\label{lem:quadratic-phasewise-compactness-new}
Let \(\varepsilon_k\downarrow0\) and \(\delta_k\downarrow0\). Assume that
\(u_k\) are Lipschitz viscosity solutions of \eqref{free-probelm} in
\(B_1\) with 
\( u_k\in\mathscr P(B_1)\) and \(0\in\Gamma_{tp}(u_k)\). Suppose that \(\alpha_k\in[\lambda_+,L_*]\), \(\beta_k=\beta(\alpha_k)\) as in \eqref{eq:beta-of-alpha-quadratic}, let \((M_k,e_d)\) be
admissible and satisfies \(\|M_k\|\le\delta_k\sqrt{\varepsilon_k}\), together with
\begin{equation*}
\|u_k-V_{\alpha_k,M_k,e_d}\|_{L^\infty(B_1)}
\le\varepsilon_k.
\end{equation*}
Set
\[
P_k(x):=P_{M_k,e_d}(x)
=x_d+\frac12x^TM_kx,
\]
and define
\[
 v_k^+(x):=
 \frac{u_k(x)-\alpha_kP_k(x)}{\alpha_k\varepsilon_k},
 \qquad x\in\Omega_{u_k}^+,
\qquad
 v_k^-(x):=
 \frac{u_k(x)-\beta_kP_k(x)}{\beta_k\varepsilon_k},
 \qquad x\in\Omega_{u_k}^-.
\]
Then, after passing to a subsequence,
\[
\alpha_k\to\alpha_\infty\in[\lambda_+,L_*],
\qquad
\beta_k\to\beta_\infty:=\beta(\alpha_\infty),
\qquad
M_k\to0,
\]
and there exist
\[
v^+\in C^{0,\gamma}(\overline{B_{\frac{1}{2}}^+}),
\qquad
v^-\in C^{0,\gamma}(\overline{B_{\frac{1}{2}}^-}),
\]
for some universal \(\gamma\in(0,1)\), with the following properties.

\begin{enumerate}
\item For every \(\tau>0\), \(v_k^\pm \to v^\pm \) uniformly in \(B_{\frac{1}{2}}\cap\{\pm x_d\ge\tau\}\). The corresponding closed graphs converge in Hausdorff distance up to
\(\{x_d=0\}\).

\item On the flat interface,
\begin{equation*}
v^+\le v^-
\qquad\text{on }B_{\frac{1}{2}}',
\qquad 
v^+(0)=v^-(0)=0.
\end{equation*}
and 
\begin{equation}\label{eq:quadratic-pure-collapse}
\mathcal J:=\{v^+<v^-\}\cap B_{\frac{1}{2}}'=\varnothing,
\qquad
\mathcal C:=\{v^+=v^-\}\cap B_{\frac{1}{2}}'=B_{\frac{1}{2}}'.
\end{equation}

\item The function
\begin{equation}\label{eq:quadratic-glued-limit}
v(x):=
\begin{cases}
v^+(x),&x_d\ge0,\\
v^-(x),&x_d\le0,
\end{cases}
\end{equation}
is continuous in \(B_{\frac{1}{2}}\).  If
\[
T_k(z):=
\begin{cases}
\frac{z}{\alpha_k},&z\ge0,\\

\frac{z}{\beta_k},&z\le0,
\end{cases}
\qquad
\mathcal V_k(x):=
\frac{T_k(u_k(x))-P_k(x)}{\varepsilon_k},
\]
then
\begin{equation}\label{eq:quadratic-global-normalized-convergence}
\mathcal V_k\to v
\qquad\text{locally uniformly in }B_{\frac{1}{2}}.
\end{equation}
\end{enumerate}
\end{lemma}

\begin{proof}
The convergence result and the \(C^{0,\gamma}\) estimate can be obtained by an argument similar to the proof of Lemma~\ref{compact-linear} based on Lemma~\ref{lem:harnack-quadratic}. The proof of Lemma~\ref{lem:harnack-quadratic} can also be
repeated in balls centred at arbitrary free boundary points,
keeping $P_k$ fixed. Indeed, the identities
$\partial_dP_k=1$ and $|\nabla P_k|^2=1+|M_kx|^2$,
together with $\|M_k\|^2=o(\varepsilon_k)$, allow the
translation errors to be absorbed at each fixed scale for
all sufficiently large $k$. Interior estimates handle
points away from the free boundary. Moreover, by the compactness argument, as in Lemma~\ref{compact-linear}, if \(x\in\mathcal J\), then for all sufficiently large \(k\), there exist \(x_k^\pm\in \Gamma_{op}^{\pm}(u_k)\) such that \(x_k^\pm\to x\). Since \(u_k\in\mathscr P(B_1)\), \(B_1 \cap \Gamma_{op}^{\pm}(u_k)=\emptyset\). Hence \(\mathcal J=\varnothing\), which proves \eqref{eq:quadratic-pure-collapse}.
Since the phasewise closed graphs converge and the
limiting traces coincide, \(\mathcal V_k \to v\) locally uniformly in \(B_{\frac{1}{2}}\), which proves \eqref{eq:quadratic-global-normalized-convergence}.

This completes the proof.
\end{proof}

We next identify the limiting equation. 

\begin{lemma}[Quadratic frozen transmission limit]
\label{lem:quadratic-linearized-problem-new}
Under the hypotheses and notation of
Lemma~\ref{lem:quadratic-phasewise-compactness-new}, recall the definition of \(\ell\) in \eqref{def-l} and \(B_\gamma\) in \eqref{eq:frozen-linearized-notation}. After passing to a subsequence, 
the function \(v\) in
\eqref{eq:quadratic-glued-limit} satisfies the following equations in the viscosity sense,
\begin{equation*}
\left\{
\begin{aligned}
&\mathcal L_{\alpha_\infty}v^+=0
&&\text{in }B_{\frac{1}{2}}^+,\\
&\mathcal L_{\beta_\infty}v^-=0
&&\text{in }B_{\frac{1}{2}}^-,\\
&v^+=v^-
&&\text{on }B_{\frac{1}{2}}',\\
&B_{\alpha_\infty}\partial_dv^+
 =B_{\beta_\infty}\partial_dv^-
&&\text{on }B_{\frac{1}{2}}'.
\end{aligned}
\right.
\end{equation*}
If \(0\le\ell<\infty\), then
\[
\alpha_\infty=\lambda_+,
\qquad
\beta_\infty=\lambda_-,
\]
and 
\begin{equation}\label{eq:quadratic-endpoint-asymptotics-new}
\frac{\alpha_k-\lambda_+}{\varepsilon_k}
\to
\frac{\lambda_+\ell}{B_{\lambda_+}},
\qquad
\frac{\beta_k-\lambda_-}{\varepsilon_k}
\to
\frac{\lambda_-\ell}{B_{\lambda_-}}.
\end{equation}
In addition,
\begin{equation}\label{eq:quadratic-unilateral-new}
B_{\lambda_+}\partial_dv^++\ell\ge0,
\qquad
B_{\lambda_-}\partial_dv^-+\ell\ge0
\qquad\text{on }B_{\frac{1}{2}}'
\end{equation}
in the viscosity sense.
\end{lemma}

\begin{proof}
We divide the proof into two steps.

\textbf{Step 1.}
We prove \(\mathcal L_{\alpha_\infty}v^+=0 \) in \(B_{\frac{1}{2}}^+\). The proof for the negative phase is similar.

Fix \(x_0\in B_{\frac{1}{2}}^+\), and let a quadratic polynomial
\(\phi\) touch \(v^+\) strictly from below at \(x_0\).
By contradiction, suppose that
\[
\mathcal L_{\alpha_\infty}\phi(x_0)>0.
\]
Choose \(r>0\) such that \(\overline{B_{2r}(x_0)}\subset B_{\frac{1}{2}}^+\). By Lemma~\ref{lem:quadratic-phasewise-compactness-new}, for all sufficiently
large \(k\), \(\overline{B_r(x_0)}\subset\Omega_{u_k}^+\).
Set
\[
m_k
:=
\min_{\overline{B_r(x_0)}}(v_k^+-\phi),
\]
and let \(x_k\) be a point at which \(v_k^+-\phi\) attains its minimum in \(B_r(x_0)\).
The strictness of the contact and the local uniform convergence imply
\[
m_k\to0,
\qquad
x_k\to x_0,
\qquad \text{and} \qquad
x_k\in B_r(x_0)\subset \subset\Omega_{u_k}^+,
\]
for all large \(k\).

Define
\[
\psi_k(x)
:=
\alpha_kP_k(x)
+
\alpha_k\varepsilon_k\bigl(\phi(x)+m_k\bigr).
\]
Then
\[
\psi_k\le u_k
\quad\text{in }B_r(x_0),
\qquad
\psi_k(x_k)=u_k(x_k),
\]
so that \(\psi_k\) touches \(u_k\) from below at \(x_k \in \Omega_{u_k}^+\).

Since \((M_k,e_d)\) is admissible, we have \(a_{ij}(\alpha_ke_d)M_{k,ij}=0\).
Consequently, 
\begin{equation*}
\mathcal Q\psi_k(x_k)
=
\alpha_k\varepsilon_k
\mathcal L_{\alpha_k}\phi(x_k)
+
R_k,
\end{equation*}
where
\(
|R_k|
\le
C\Bigl(
\|M_k\|^2
+
\varepsilon_k\|M_k\|
+
\varepsilon_k^2
\Bigr)\). By the quadratic compactness assumption,
\(\frac{\|M_k\|^2}{\varepsilon_k}\to0\), \(\|M_k\|\to0\) and \(\varepsilon_k\to0\). Hence,  \(R_k=o(\varepsilon_k)\).
Since
\(\alpha_k\to\alpha_\infty\), \(x_k\to x_0\) and \(\mathcal L_{\alpha_\infty}\phi(x_0)>0\), we obtain \( \mathcal Q\psi_k(x_k)>0\) for all sufficiently large \(k\). This gives a contradiction. Thus
\[
\mathcal L_{\alpha_\infty}\phi(x_0)\le0.
\]
The corresponding argument for a strict test touching from above gives
the reverse inequality. Therefore
\[
\mathcal L_{\alpha_\infty}v^+=0,
\qquad\text{in }B_{\frac{1}{2}}^+.
\]
The same argument in the negative phase yields
\[
\mathcal L_{\beta_\infty}v^-=0,
\qquad\text{in }B_{\frac{1}{2}}^-.
\]

\textbf{Step 2.}
By Lemma~\ref{lem:quadratic-phasewise-compactness-new},
\[
v^+=v^-,
\qquad\text{on }B_{\frac{1}{2}}'.
\]
It remains to prove
\begin{equation}\label{eq:qft-step2-target}
B_{\alpha_\infty}\partial_dv^+
=
B_{\beta_\infty}\partial_dv^-,
\qquad\text{on }B_{\frac{1}{2}}'.
\end{equation}

Fix \(x_0\in B_{\frac{1}{2}}'\) and let
\[
w(x)
=
\phi(x)+s x_d^+-t x_d^-,
\qquad
\phi(x)
=
b+\xi'\cdot x'+\frac12x^TNx,
\qquad
Ne_d=N_{dd}e_d.
\]
Suppose that \(w\) touches \(v\) strictly
from below at \(x_0\) and that
\(\mathcal L_{\alpha_\infty}\phi>0\) and
\(\mathcal L_{\beta_\infty}\phi>0\)
in a sufficiently small ball
\(B_r(x_0)\subset \subset B_{\frac{1}{2}}\).
We show \(B_{\alpha_\infty}s
\le
B_{\beta_\infty}t\). 
Suppose not, then
\[
B_{\alpha_\infty}s
-
B_{\beta_\infty}t>0.
\]
Let \(m_0:=\frac{1}{2}\min\{\mathcal L_{\alpha_\infty}\phi, \mathcal L_{\beta_\infty}\phi,B_{\alpha_\infty}s
-
B_{\beta_\infty}t \)\}, then 
\[
    \mathcal L_{\alpha_\infty}\phi>m_0,
\qquad
\mathcal L_{\beta_\infty}\phi>m_0,
\qquad \text{and} \qquad
B_{\alpha_\infty}s-B_{\beta_\infty}t>m_0
\quad\text{in }B_r(x_0).
\]
Hence, for all sufficiently large \(k\),
\[
\mathcal L_{\alpha_k}\phi>m_0,
\qquad
\mathcal L_{\beta_k}\phi>m_0,
\qquad \text{and} \qquad
B_{\alpha_k}s-B_{\beta_k}t>m_0
\quad\text{in }B_r(x_0).
\]

For \(c\in\mathbb R\) with \(\norms{c}\leq c_4\), set
\[
Q_k^c
:=
P_k+\varepsilon_k(\phi+c),
\qquad \text{and} \qquad
W_k^c
:=
\alpha_k(1+\varepsilon_ks)(Q_k^c)^+
-
\beta_k(1+\varepsilon_kt)(Q_k^c)^-.
\]
Lemma~\ref{lem:comparison-functions-quasilinear-short} gives, for \(k\)
large,
\begin{equation}\label{eq:qft-comparison-strict}
\mathcal QW_k^c>0
\quad\text{in }
\bigl(
    \{Q_k^c>0\}
    \cup
    \{Q_k^c<0\}
    \bigr)\cap B_r(x_0),
\end{equation}
and
\begin{equation}\label{eq:qft-comparison-jump}
\Lambda\bigl(|\nabla(W_k^c)^+|^2\bigr)
-
\Lambda\bigl(|\nabla(W_k^c)^-|^2\bigr)
>J
\quad\text{on }
\{Q_k^c=0\}\cap B_r(x_0).
\end{equation}

Recall
\[
\mathcal N_k(f)
:=
\frac{T_k(f)-P_k}{\varepsilon_k}.
\]
For bounded \(c\), the definition of \(W_k^c\) and
\eqref{eq:quadratic-global-normalized-convergence} give
\[
\mathcal N_k(W_k^c)\to w+c,
\qquad \text{and} \qquad
\mathcal V_k\to v
\]
uniformly in \(\overline{B_r(x_0)}\).

Since the contact of \(w\) with \(v\) is strict, there exists
\(\eta>0\) such that, for all large \(k\),
\[
W_k^{-\eta}<u_k
\quad\text{in }\overline{B_r(x_0)},
\qquad
W_k^{c}<u_k
\quad\text{on }\partial B_r(x_0)
\quad\text{for }|c|\le\eta,
\]
whereas \(W_k^{\eta}(x_0)>u_k(x_0)\).
Define
\[
c_k
:=
\sup\Bigl\{
c\in[-\eta,\eta]:
W_k^c\le u_k
\text{ in }\overline{B_r(x_0)}
\Bigr\}.
\]
Then there exists \(x_k\in B_r(x_0)\) such that
\[
W_k^{c_k}(x_k)=u_k(x_k),
\qquad
W_k^{c_k}\le u_k
\quad\text{in }B_r(x_0),
\qquad c_k\to0,
\qquad
x_k\to x_0.
\]

If \(u_k(x_k)\ne0\), then \(x_k\in\Omega_{u_k}^+\cup\Omega_{u_k}^-\),
and \eqref{eq:qft-comparison-strict} gives a contradiction. 
Consequently, \(u_k(x_k)=0\). Since \(u_k\in\mathscr P(B_1)\), we have \(x_k\in\Gamma_{tp}(u_k)\), then \eqref{eq:qft-comparison-jump} gives
\[
J<
\Lambda \left(|\nabla(W_k^{c_k})^+(x_k)|^2\right)
-\Lambda \left(|\nabla(W_k^{c_k})^-(x_k)|^2\right)
\le J.
\]
Hence,
\[
B_{\alpha_\infty}s
\le
B_{\beta_\infty}t.
\]
Applying the same argument to a strict test function touching \(v\) from
above, using the reversed comparison inequalities, gives
\(
B_{\alpha_\infty}s
\ge
B_{\beta_\infty}t\).
Then \eqref{eq:qft-step2-target} holds.

The asymptotics \eqref{eq:quadratic-endpoint-asymptotics-new}
follow directly from the definition of $\ell$
and Taylor expansion of $\Lambda$ at $\lambda_\pm^2$.
To prove \eqref{eq:quadratic-unilateral-new},
we only consider the negative phase.
Let $P$ be a quadratic polynomial with
$\mathcal L_{\beta_\infty}P>0$ touching $v^-$
strictly from below at $x_0\in B_{\frac12}'$.
Similar arguments as in Step 4 in Lemma~\ref{linear-pro} (touching $-u_k^-$ from below at $x_k\in\partial\Omega_{u_k}^-$), one has
\[
Q_k=-\beta_k
\bigl(P_k+\varepsilon_k(P+c_k)\bigr)^-.
\]

Due to $M_ke_d=0$ and
$\|M_k\|^2=o(\varepsilon_k)$, we obtain
\[
|\nabla Q_k^-(x_k)|^2
=
\beta_k^2
\bigl(1+2\varepsilon_k\partial_dP(x_0)
+o(\varepsilon_k)\bigr).
\]
It follows from Corollary~\ref{viscosity solution cor} that
\[
\Lambda(\lambda_-^2)
\leq \Lambda(|\nabla Q_k^-(x_k)|^2)
=
\Lambda(\beta_k^2)
+\varepsilon_k B_{\beta_k}\partial_dP(x_0)
+o(\varepsilon_k).
\]
Thus, we obtain
\[
B_{\lambda_-}\partial_dP(x_0)+\ell\geq0.
\]

The proof of positive phase is similar.

We finish the proof of Lemma \ref{lem:quadratic-linearized-problem-new}.
\end{proof}

\begin{proof}[Proof of Proposition~\ref{prop:quadratic-flatness}]
Since \(\alpha\in[\lambda_+,L_*]\), the corresponding
\(\beta=\beta(\alpha)\) lies in a fixed compact interval.
Thus the constants in the frozen transmission estimates
can be chosen independently of \(\alpha\).

Let \(C_1\ge1\) and \(r_1\in(0,\frac18)\) be the constants
given by Lemma~\ref{lem:frozen-flat-transmission-regularity}.
Next, choose \(C_2,C_3\ge1\) sufficiently large for the
estimates below, and fix \(C_{10}\ge2C_2\) and \(C_{11}\ge2C_3\).
We then choose
\[
0<r_5<
\min\left\{
\frac14,\,
r_1,\,
\frac1{2C_{10}}
\right\}.
\]
In particular, \(q_1:=C_{10}r_5<1\). We now show that there exist
\(\delta_2>0\) and
\(\varepsilon_6>0\)
such that the conclusion holds.

\textbf{Step 1.}
We argue by contradiction, assuming that the conclusion of Proposition \ref{prop:quadratic-flatness} is false. Then taking \(\delta_2=\frac1k\),
\(\varepsilon_6=\frac1k\) and rotating the coordinates such that \(\nu=e_d\), there exist 
\begin{equation*}
0<\varepsilon_k\le\frac1k,
\qquad
\delta_k:=\frac1k,
\qquad
\alpha_k\in[\lambda_+,L_*],
\qquad
\beta_k:=\beta(\alpha_k),
\end{equation*}
Lipschitz viscosity solutions \(u_k\) in \(B_1\), and symmetric
matrices \(M_k\) such that
\begin{equation*}
\begin{gathered}
u_k\in\mathscr P(B_1),
\qquad
0\in\Gamma_{tp}(u_k),\qquad
\|u_k-V_{\alpha_k,M_k,e_d}\|_{L^\infty(B_1)}
\le\varepsilon_k,
\end{gathered}
\end{equation*}
and
\begin{equation*}
M_ke_d=0,
\qquad
\operatorname{tr}M_k=0,
\qquad
\|M_k\|\le\delta_k\sqrt{\varepsilon_k}.
\end{equation*}
But the conclusion of the Proposition \ref{prop:quadratic-flatness} fails.

Let \(P_k\) and \(v_k^\pm\) be defined as in Lemma~\ref{lem:quadratic-phasewise-compactness-new}, after passing
to a subsequence,
\begin{equation}\label{eq:qflat-global-compactness}
\alpha_k\to\alpha_\infty,
\quad
\beta_k\to\beta_\infty:=\beta(\alpha_\infty),
\quad
\mathcal V_k\to v
\quad\text{locally uniformly in }B_{\frac{1}{2}},
\quad
v(0)=0.
\end{equation}
And Lemma~
\ref{lem:quadratic-linearized-problem-new} therefore gives \(v\) satisfies the equation 
\begin{equation*}
\left\{
\begin{aligned}
&\mathcal L_{\alpha_\infty}v^+=0
&&\text{in }B_{\frac{1}{2}}^+,\\
&\mathcal L_{\beta_\infty}v^-=0
&&\text{in }B_{\frac{1}{2}}^-,\\
&v^+=v^-
&&\text{on }B_{\frac{1}{2}}',\\
&B_{\alpha_\infty}\partial_dv^+
=
B_{\beta_\infty}\partial_dv^-
&&\text{on }B_{\frac{1}{2}}'.
\end{aligned}
\right.
\end{equation*}

\textbf{Step 2.}
By Lemma~\ref{lem:frozen-flat-transmission-regularity},
we fix \(r_1\in(0,\frac18)\) and \(C_1\ge1\)
such that the uniform \(C^2\) estimates hold in
\(B_{r_1}^\pm\). Set
\begin{equation*}
\xi':=\nabla_{x'}v(0),
\qquad
s:=\partial_dv^+(0),
\qquad
t:=\partial_dv^-(0).
\end{equation*}
Then
\begin{equation*}
B_{\alpha_\infty}s
=
B_{\beta_\infty}t,
\qquad
|\xi'|+|s|+|t|
\le C_1,
\end{equation*}
and
\begin{equation*}
|v(x)-\xi'\cdot x'-s x_d^++tx_d^-|
\le C_1|x|^2
\qquad
\text{in }B_r
\ \text{for }
0<r\le r_1.
\end{equation*}

Fixing \(r=r_5\) and then letting \(k\to\infty\), the convergence
\eqref{eq:qflat-global-compactness} gives
\begin{equation*}
\|\mathcal V_k-\xi'\cdot x'-s x_d^++tx_d^-\|_{L^\infty(B_{r_5})}
\le
C_1r_5^2+o_k(1).
\end{equation*}
On the positive phase, if \(P_k<0\), the flatness assumption implies
\[
P_k^-\le C\varepsilon_k,
\qquad
x_d^-
\le
C\varepsilon_k+C\|M_k\|r_5^2,
\]
while on the negative phase
\[
x_d^+
\le
C\varepsilon_k+C\|M_k\|r_5^2.
\]
Consequently,
\begin{equation*}
\varepsilon_kx_d^\mp
\le
C\varepsilon_k^2
+
C\varepsilon_k\|M_k\|r_5^2
=
o(\varepsilon_kr_5^2),
\quad
\text{in }\Omega_{u_k}^\pm\cap B_{r_5}.
\end{equation*}
Hence,
\begin{equation}\label{eq:quadratic-step3-pos-phase-approx}
\left|
u_k-
\alpha_k
\left(
P_k+\varepsilon_k\xi'\cdot x'
+\varepsilon_ksx_d
\right)
\right|
\le
C\varepsilon_kr_5^2
\quad
\text{in }\Omega_{u_k}^+\cap B_{r_5},
\end{equation}
and
\begin{equation}\label{eq:quadratic-step3-neg-phase-approx}
\left|
u_k-
\beta_k
\left(
P_k+\varepsilon_k\xi'\cdot x'
+\varepsilon_ktx_d
\right)
\right|
\le
C\varepsilon_kr_5^2
\quad
\text{in }\Omega_{u_k}^-\cap B_{r_5}.
\end{equation}

\textbf{Step 3.}
Define 
\begin{equation*}
\widetilde\alpha_k
:=
\max\left\{
\lambda_+,\,
\alpha_k(1+\varepsilon_ks)
\right\},
\qquad
\widetilde\beta_k
:=
\beta(\widetilde\alpha_k).
\end{equation*}
Then \eqref{eq:quadratic-endpoint-asymptotics-new} and \eqref{eq:quadratic-unilateral-new} gives
\begin{equation}\label{eq:quadratic-endpoint-safe-expansions-new}
\widetilde\alpha_k
=
\alpha_k(1+\varepsilon_ks)+o(\varepsilon_k),
\qquad \text{and} \qquad 
\widetilde\beta_k
=
\beta_k(1+\varepsilon_kt)+o(\varepsilon_k).
\end{equation}
In particular,
\begin{equation}\label{eq:qflat-coefficient-admissibility}
\widetilde\alpha_k\ge\lambda_+,
\qquad
\widetilde\beta_k\ge\lambda_-,
\qquad \text{and} \qquad
|\widetilde\alpha_k-\alpha_k|
\le C\varepsilon_k.
\end{equation}

Next set
\begin{equation*}
\nu_k
:=
\frac{e_d+\varepsilon_k(\xi',0)}
{|e_d+\varepsilon_k(\xi',0)|}.
\end{equation*}
Then
\begin{equation}\label{eq:quadratic-step3-dotnu-new}
|\nu_k-e_d|
\le C\varepsilon_k,
\qquad
x\cdot\nu_k
=
x_d+\varepsilon_k\xi'\cdot x'
+O(\varepsilon_k^2|x|).
\end{equation}

Choose an orthogonal matrix \(R_k\) such that
\[
R_ke_d=\nu_k,
\qquad
\|R_k-I\|
\le C|\nu_k-e_d|,
\qquad
\widetilde M_k
:=
R_kM_kR_k^T.
\]
Since \(M_ke_d=0\) and \(\operatorname{tr}M_k=0\), we have
\begin{equation*}
\widetilde M_k\nu_k=0,
\qquad
\operatorname{tr}\widetilde M_k=0,
\qquad
\|\widetilde M_k\|=\|M_k\|.
\end{equation*}
Moreover,
\begin{equation}\label{eq:quadratic-step3-M-close-new}
\|\widetilde M_k-M_k\|
\le
C|\nu_k-e_d|\,\|M_k\|
\le
C\delta_k\varepsilon_k^{\frac{3}{2}}
=o(\varepsilon_k).
\end{equation}
Thus \((\widetilde M_k,\nu_k)\) is admissible.

\textbf{Step 4.}
Set
\begin{equation*}
\widetilde P_k(x)
:=
P_{\widetilde M_k,\nu_k}(x)
=
x\cdot\nu_k+\frac12x^T\widetilde M_kx.
\end{equation*}
From
\eqref{eq:quadratic-step3-dotnu-new} and
\eqref{eq:quadratic-step3-M-close-new},
\begin{equation*}
\widetilde P_k(x)
=
P_k(x)
+\varepsilon_k\xi'\cdot x'
+
O(\varepsilon_k^2|x|)
+
O(\varepsilon_k\|M_k\||x|^2).
\end{equation*}
Combining this with
\eqref{eq:quadratic-endpoint-safe-expansions-new}, and using \(P_k-x_d=\frac12x^TM_kx\),
we have
\begin{equation*}
o(\varepsilon_k)|x|
+
O(\varepsilon_k^2|x|)
+
O(\varepsilon_k\|M_k\||x|^2)
=
o(\varepsilon_kr_5^2)
\end{equation*}
uniformly in \(B_{r_5}\), after \(r_5\) is fixed and \(k\) is
sufficiently large.  Therefore
\eqref{eq:quadratic-step3-pos-phase-approx} and 
\eqref{eq:quadratic-step3-neg-phase-approx} yield
\begin{equation}\label{eq:quadratic-step3-phasewise-pos}
|u_k-\widetilde\alpha_k\widetilde P_k|
\le
C_2\varepsilon_kr_5^2
\quad
\text{in }\Omega_{u_k}^+\cap B_{r_5},
\end{equation}
and
\begin{equation*}
|u_k-\widetilde\beta_k\widetilde P_k|
\le
C_2\varepsilon_kr_5^2
\quad
\text{in }\Omega_{u_k}^-\cap B_{r_5}.
\end{equation*}

Let
\[
V_{\widetilde\alpha_k,\widetilde M_k,\nu_k}
=
\widetilde\alpha_k\widetilde P_k^+
-
\widetilde\beta_k\widetilde P_k^-.
\]
If
\(
x\in\Omega_{u_k}^+\cap B_{r_5}\) and \(\widetilde P_k(x)<0\),
then \eqref{eq:quadratic-step3-phasewise-pos} and \(u_k(x)>0\) give
\[
u_k(x)+\widetilde\alpha_k\widetilde P_k^-(x)
\le
C_2\varepsilon_kr_5^2,
\]
and hence, since \(\widetilde\alpha_k\ge\lambda_+\),
\[
\widetilde P_k^-(x)
\le
C\varepsilon_kr_5^2.
\]
The negative phase is similar.  Moreover,
\[
\{u_k=0\}\cap B_{r_5}
\subset
\Gamma_{tp}(u_k).
\]
Since \(u_k\in\mathscr P(B_1)\), the same estimate extends
to \(\{u_k=0\}\cap B_{r_5}\) by continuity. Increasing \(C_2\) if necessary, we obtain
\[
\|u_k-
V_{\widetilde\alpha_k,\widetilde M_k,\nu_k}
\|_{L^\infty(B_{r_5})}
\le
C_2\varepsilon_kr_5^2
\le
C_{10}\varepsilon_kr_5^2.
\]

Finally,
\eqref{eq:qflat-coefficient-admissibility} --
\eqref{eq:quadratic-step3-M-close-new} give
\[
|\widetilde\alpha_k-\alpha_k|
+
|\nu_k-e_d|
+
\|\widetilde M_k-M_k\|
\le
C_3\varepsilon_k
\le
C_{11}\varepsilon_k.
\]
We also have
\[
\widetilde\alpha_k\ge\lambda_+,
\qquad
\widetilde M_k\nu_k=0,
\qquad \text{and} \qquad
\operatorname{tr}\widetilde M_k=0.
\]
This completes the proof.
\end{proof}

\subsection{Iteration and consequences of the quadratic improvement}
\label{subsec:quadratic-iteration-consequences}
In this subsection, we iterate Proposition~\ref{prop:quadratic-flatness}. This gives the limiting two-plane parameters, the local regularity of the two-phase free boundary, and the phasewise gradient traces. The case where \(\alpha\) is kept fixed will be treated separately in Section~\ref{sec:nonlinear-dichotomy}.

\begin{lemma}[Quadratic iteration]
\label{lem:quadratic-flatness-iteration}
Let \(u\) satisfy the assumptions of
Proposition~\ref{prop:quadratic-flatness} with
\[
\alpha_0\in[\lambda_+,L_1],
\qquad
\|u-V_{\alpha_0,M_0,\nu_0}\|_{L^\infty(B_1)}
\le E_0,
\qquad
\|M_0\|\le\delta_2\sqrt{E_0},
\]
where \(E_0>0\) is sufficiently small.

Set
\[
\rho_m:=r_5^m,
\qquad
E_m:=q_1^mE_0,
\qquad
u_m(x):=\frac{u(\rho_mx)}{\rho_m}.
\]
Then, for every \(m\ge0\), there exist
\(\alpha_m\in[\lambda_+,L_*]\) and \((M_m,\nu_m)\ \text{admissible}\),
such that
\begin{equation*}
\|u_m-V_{\alpha_m,M_m,\nu_m}\|_{L^\infty(B_1)}
\le E_m,
\qquad
\|M_m\|\le\delta_2\sqrt{E_m},
\end{equation*}
and
\begin{equation}
\label{eq:quadratic-iteration-parameter-change}
|\alpha_{m+1}-\alpha_m|
+
|\nu_{m+1}-\nu_m|
\le CE_m.
\end{equation}

Consequently, there exist
\(\alpha_\infty\ge\lambda_+\) and \(\nu_\infty\in\mathbb S^{d-1}\),
such that
\begin{equation}
\label{eq:quadratic-iteration-limit}
\alpha_m\to\alpha_\infty,
\qquad
\nu_m\to\nu_\infty,
\qquad
|\alpha_\infty-\alpha_m|
+
|\nu_\infty-\nu_m|
\le CE_m.
\end{equation}
\end{lemma}

\begin{proof}
Since \(r_5<\sqrt{q_1} \), we may choose \(E_0\)
sufficiently small so that
\[
r_5(\delta_2+C_{11}\sqrt{E_0})
\le\delta_2\sqrt{q_1},
\qquad \text{and} \qquad
\frac{C_{11}E_0}{1-q_1}
<L_*-L_1.
\]
Applying Proposition~\ref{prop:quadratic-flatness} iteratively and using
\eqref{eq:quadratic-function-scaling}, we obtain
\[
E_{m+1}=q_1E_m,\qquad
M_{m+1}=r_5\widetilde M_m,
\qquad
\|M_{m+1}\|
\le r_5\bigl(\delta_2\sqrt{E_m}
+C_{11}E_m\bigr)\le\delta_2\sqrt{E_{m+1}}.
\]
The parameter bounds in the Proposition~\ref{prop:quadratic-flatness} and
\(\sum_{m\ge0}E_m=\frac{E_0}{1-q_1}\) keep
\(\alpha_m\in[\lambda_+,L_*]\) and
give the estimates
\eqref{eq:quadratic-iteration-parameter-change}
and \eqref{eq:quadratic-iteration-limit}.
\end{proof}

We now apply the same iteration at two-phase points to obtain the following local regularity result for the free boundary.

\begin{corollary}[Free boundary regularity and gradient trace]
\label{cor:quadratic-flatness-consequences}
There exist \(r_0\in\left(0,\frac12\right)\) and \(\eta\in(0,1)\) 
such that, under the assumptions of
Lemma~\ref{lem:quadratic-flatness-iteration}, \(\Gamma_{tp}(u)\cap B_{r_0}\)
is a \(C^{1,\eta}\) graph.

For every \(z\in\Gamma_{tp}(u)\cap B_{r_0}\), there exist
\(\alpha(z)\ge\lambda_+\), \(\beta(z)=\beta(\alpha(z))\) and \(\nu(z)\in\mathbb S^{d-1}\) such that
\begin{equation*}
u(z+x)
=
\alpha(z)(x\cdot\nu(z))^+
-
\beta(z)(x\cdot\nu(z))^-
+
O(|x|^{1+\eta}),
\end{equation*}
and
\begin{equation*}
\lim_{\substack{x\to z\\x\in\Omega_u^+}}\nabla u(x)
=
\alpha(z)\nu(z),
\qquad
\lim_{\substack{x\to z\\x\in\Omega_u^-}}\nabla u(x)
=
\beta(z)\nu(z).
\end{equation*}

In particular,
\begin{equation}
\label{eq:quadratic-origin-gradient-trace}
p_+(0)
:=
\lim_{\substack{x\to0\\x\in\Omega_u^+}}\nabla u(x)
=
\alpha_\infty\nu_\infty,
\qquad
|p_+(0)-\alpha_0\nu_0|
\le CE_0.
\end{equation}
\end{corollary}

\begin{proof}
For \(z\in\Gamma_{tp}(u)\cap B_{2r_0}\) and \(r_0<\frac{1}{4}\), we have 
\[
\|u_{z,\frac{1}{2}}-H_{\alpha_0,\nu_0}\|_{L^\infty(B_1)}
\le 2E_0+L_1\|M_0\|+2L_1|z|.
\]
For sufficiently small \(E_0\) and \(r_0\), iterating
Theorem~\ref{flat-lem} as in the proof of Lemma~\ref{bl-up-reg}
gives
\[
\sup_{y\in B_r(z)}
|u(y)-H_{\alpha(z),\nu(z)}(y-z)|
\le Cr^{1+\eta},\qquad 0<r\le 2r_0,
\]
uniformly in \(z\), with \(\alpha,\beta,\nu\in C^{0,\eta}\).

After a rotation, assume that \(\nu(0)=e_d\).
Since \(u\in\mathscr P(B_1)\), for any two zeros
\(y,z\) sufficiently close to \(0\), we have
\[
\lambda_-|(y-z)\cdot\nu(z)|
\le |H_{\alpha(z),\nu(z)}(y-z)|
\le C|y-z|^{1+\eta}.
\]
Hence
\[
|y_d-z_d|\le |(y-z)\cdot\nu(z)|+|y-z||\nu(z)-e_d|\le C(|y-z|^\eta+|z|^\eta)|y-z|
\le \frac{1}{2}|y-z|,
\]
which implies \(|y-z|\le 2|y'-z'|\).

On the other hand, by the expansion at \(0\),
for sufficiently small \(r>0\),
\[
u(x',-r)<0<u(x',r),\qquad x'\in B_r'.
\]
Thus, by continuity, for every \(x'\in B_r'\)
there exists a unique \(f(x')\in(-r,r)\) such that
\[
u(x',f(x'))=0,
\qquad
|f(x')-f(y')|\le 2|x'-y'|,
\quad x',y'\in B_r'.
\]
Moreover, for \(z=(z',f(z'))\), since
\(\nu_d(z)\ge\frac{1}{2}\), we obtain
\[
\left|f(y')-f(z')
+\frac{\nu'(z)}{\nu_d(z)}\cdot(y'-z')\right|
\le C|y'-z'|^{1+\eta}.
\]
Hence \(\nabla f(z')=-\frac{\nu'(z)}{\nu_d(z)}\)
and \(f\in C^{1,\eta}(B_r')\).

After decreasing \(r_0\) if necessary, for
\(x\in\Omega_u^\pm\cap B_{r_0}\), choose
\(z\in\Gamma_{tp}(u)\) such that
\[
r:=|x-z|=\operatorname{dist}(x,\Gamma_{tp}(u))
\le |x|.
\]
Then \(z\in B_{2r_0}\) and \(x-z=\pm r\nu(z)\).
Set
\[
p_+(z):=\alpha(z)\nu(z),\qquad
p_-(z):=\beta(z)\nu(z).
\]
Since
\[
H_{\alpha(z),\nu(z)}(y-z)=p_\pm(z)\cdot(y-z)
\quad\text{in }B_{\frac{r}{2}}(x),
\]
the interior gradient estimate gives
\[
|\nabla u(x)-p_\pm(z)|
\le \frac{C}{r}
\sup_{y\in B_{\frac{r}{2}}(x)}
|u(y)-p_\pm(z)\cdot(y-z)|
\le Cr^\eta.
\]
For any \(z_0\in\Gamma_{tp}(u)\cap B_{r_0}\),
since \(|z-z_0|\le 2|x-z_0|\), we obtain
\[
|\nabla u(x)-p_\pm(z_0)|\le Cr^\eta+C|z-z_0|^\eta\le C|x-z_0|^\eta.
\]
This gives both gradient traces.
Combining this estimate with the interior H\"older
estimates and decreasing \(\eta\) if necessary, we obtain
\[
\sum_{\pm}
\|\nabla u\|_{C^{0,\eta}
(\overline{\Omega_u^\pm\cap B_{r_0}})}
\leq C,
\]
where \(r_0,\eta,C\) depend only on
\(d,c_0,C_0,\lambda_\pm,L_1,L_*\) and \(F\).

By the expansion at the origin and
Lemma~\ref{lem:quadratic-flatness-iteration},
\[
H_{\alpha(0),\nu(0)}
=\lim_{m\to\infty}u_m
=H_{\alpha_\infty,\nu_\infty}
\qquad\text{in }B_1.
\]
Hence \(p_+(0)=\alpha_\infty\nu_\infty\), and
\eqref{eq:quadratic-iteration-limit} with \(m=0\) gives
\[
|p_+(0)-\alpha_0\nu_0|
\leq|\alpha_\infty-\alpha_0|
+\alpha_0|\nu_\infty-\nu_0|
\leq CE_0.
\]
\end{proof}

\section{Nonlinear dichotomy}
\label{sec:nonlinear-dichotomy}
In this section, we study the quadratic improvement of flatness with \(\alpha\) held fixed. In contrast, the \(\alpha\) in Proposition~\ref{prop:quadratic-flatness} is allowed to vary. We prove that, under the additional phasewise gradient bounds, either the positive-phase gradient has a quantitative deficit or
\[
\|u-V_{\alpha,\bar M,\bar\nu}\|_{L^\infty(B_{r_6})}
\le \kappa_3 Er_6^2,
\qquad 0<\kappa_3<1.
\]
The latter  estimate will be used only for finitely many iterations. When the assumptions of Proposition~\ref{prop:quadratic-flatness} are satisfied, we apply its quadratic improvement at all smaller scales, with \(\alpha\) allowed to vary.

We use the notation \(\mathscr P\), \((M,\nu)\) and \(V_{\alpha,M,\nu}\) introduced in Section~\ref{sec:quadratic-improvement}. We first prove a linear dichotomy for the frozen transmission problem, where the error coefficient in the quadratic estimate can be chosen arbitrarily small. We then use this result to establish the nonlinear dichotomy with \(\alpha\) kept fixed.

\subsection{Linear dichotomy}
\label{subsec:linear-coefficient-preserving-dichotomy}

\begin{proposition}[Linear dichotomy]
\label{prop:linear-dichotomy-quasilinear}
Let \(0<\kappa_1<1\). There exist constants \(r_1\in\left(0,\frac18\right)\), \(c_1>0\) and \(C>0\) depending only on \(d,c_0,C_0,\lambda_\pm,F\), \(L_1\) and
\(\kappa_1\) such that the following holds.

Let \(\alpha\in[\lambda_+,L_1]\), write \(\beta=\beta(\alpha)\) as in \eqref{eq:beta-of-alpha-quadratic}, and let \(v\in C(B_{\frac{1}{2}})\) be a viscosity solution of
\begin{equation}
\label{eq:linear-dichotomy-problem}
\left\{
\begin{aligned}
&\mathcal L_\alpha v^+=0
&&\text{in }B_{\frac{1}{2}}^+,
\\
&\mathcal L_\beta v^-=0
&&\text{in }B_{\frac{1}{2}}^-,
\\
&B_\alpha\partial_dv^+
-
B_\beta\partial_dv^-=0
&&\text{on }B_{\frac{1}{2}}'.
\end{aligned}
\right.
\end{equation}
We also assume
\begin{equation}
\label{eq:linear-dichotomy-bound}
\|v\|_{L^\infty(B_{\frac{1}{2}})}\le1
\end{equation}
and
\begin{equation}
\label{eq:linear-normal-monotonicity}
\partial_dv^+\le0
\quad\text{in }\overline{B_{\frac{1}{2}}^+},
\qquad
\partial_dv^-\le0
\quad\text{in }\overline{B_{\frac{1}{2}}^-}.
\end{equation}
Then either \textup{(L1)} or \textup{(L2)} holds.

\begin{enumerate}
\item[\textup{(L1)}]
\(\partial_d v^+(0)\le -c_1\).

\item[\textup{(L2)}]
For some \(\xi'\in\mathbb R^{d-1}\) and
\(S\in\mathcal S^{(d-1)\times(d-1)}\) with \(\operatorname{tr}S=0\), \(|\xi'|+\|S\|\le C\), we have
\[
\|v-Q\|_{L^\infty(B_{r_1})}\le\kappa_1 r_1^2,
\qquad
Q(x'):=v(0)+\xi'\cdot x'+\frac{1}{2}x'^TSx'.
\]
\end{enumerate}
\end{proposition}

\begin{proof}
Fix \(\eta_0\in(0,1)\). Since \(\alpha\in[\lambda_+,L_1]\) and \(\beta=\beta(\alpha)\), the coefficients of the frozen transmission problem have uniform positive upper and lower bounds. By Lemma~\ref{lem:frozen-flat-transmission-regularity}, there exists \(C_1\ge1\) such that
\begin{equation}
\label{eq:linear-dichotomy-C2eta}
\sum_{\pm}
\|v^\pm\|_{C^{2,\eta_0}(\overline{B_{\frac{1}{4}}^\pm})}
\le C_1.
\end{equation}
We first choose \(0<r_1<\min\left\{\frac18,\frac{\kappa_1}{4}\right\}\) such that
\begin{equation}
\label{eq:linear-dichotomy-r1-choice}
C_1r_1^{\eta_0}
\le
\frac{\kappa_1}{8}.
\end{equation}

We argue by contradiction. Fix \(C>0\)
sufficiently large. Suppose that, for this fixed
\(r_1\), the conclusion fails for every \(c_1>0\).
Then, for each \(k\ge1\), there exist
\(\alpha_k\in[\lambda_+,L_1]\),
\(\beta_k=\beta(\alpha_k)\), and viscosity
solutions \(v_k\) satisfying
\eqref{eq:linear-dichotomy-problem},
\eqref{eq:linear-dichotomy-bound} and
\eqref{eq:linear-normal-monotonicity},
such that
\begin{equation}
\label{eq:linear-dichotomy-counter-normal}
-\frac1k
<
\partial_dv_k^+(0)
\le0,
\end{equation}
and
\begin{equation}
\label{eq:linear-dichotomy-counter-Q}
\|v_k-Q\|_{L^\infty(B_{r_1})}
>
\kappa_1r_1^2
\end{equation}
for every 
\[
Q(x')
=
v_k(0)+\xi'\cdot x'
+\frac12x'^TSx',
\quad
|\xi'|+\|S\|\le C,
\]
where \(S\in\mathcal S^{(d-1)\times(d-1)}\), \(\operatorname{tr}S=0\), \(\xi'\in\mathbb R^{d-1}\).

After passing to a subsequence,
\(\alpha_k\to\alpha_\infty\) and \(\beta_k\to\beta_\infty:=\beta(\alpha_\infty)\).
By \eqref{eq:linear-dichotomy-C2eta}, after passing to a further
subsequence,
\begin{equation}
\label{eq:linear-dichotomy-C2-limit}
v_k^\pm\to v^\pm
\qquad\text{in }
C^2(\overline{B_{\frac{1}{4}}^\pm}).
\end{equation}
In particular, \(v^+=v^-\) on \(B_{\frac{1}{4}}'\) and \(v\) satisfies
\begin{equation}
\label{eq:linear-dichotomy-limit-system}
\left\{
\begin{aligned}
&\mathcal L_{\alpha_\infty}v^+=0
&&\text{in }B_{\frac{1}{4}}^+,
\\
&\mathcal L_{\beta_\infty}v^-=0
&&\text{in }B_{\frac{1}{4}}^-,
\\
&B_{\alpha_\infty}\partial_dv^+
-
B_{\beta_\infty}\partial_dv^-=0
&&\text{on }B_{\frac{1}{4}}'.
\end{aligned}
\right.
\end{equation}
Moreover, \eqref{eq:linear-normal-monotonicity} gives
\begin{equation}
\label{eq:linear-dichotomy-limit-monotonicity}
\partial_dv^+\le0
\quad\text{in }\overline{B_{\frac{1}{4}}^+},
\qquad
\partial_dv^-\le0
\quad\text{in }\overline{B_{\frac{1}{4}}^-},
\end{equation}
then \eqref{eq:linear-dichotomy-counter-normal} yields
\begin{equation}
\label{eq:linear-dichotomy-contact-normal-plus}
\partial_dv^+(0)=0.
\end{equation}
Since \(B_{\beta_\infty}>0\), the transmission condition in
\eqref{eq:linear-dichotomy-limit-system} gives
\begin{equation}
\label{eq:linear-dichotomy-contact-normal-minus}
\partial_dv^-(0)=0.
\end{equation}

Set \(g^\pm:=\partial_dv^\pm\). By
\eqref{eq:linear-dichotomy-limit-monotonicity} --
\eqref{eq:linear-dichotomy-contact-normal-minus}, we have \(g^\pm\le g^\pm(0)=0\). 
Hence \(x'=0\) is a maximum point of \(g^\pm(\,\cdot\,,0)\), and therefore
\begin{equation}
\label{eq:linear-dichotomy-mixed-zero}
\partial_{id}v^\pm(0)=0,
\qquad
i=1,\ldots,d-1.
\end{equation}
Furthermore, 
\[
g^+(te_d)\le g^+(0)=0 \qquad \text{for } t>0, \qquad g^-(te_d)\le g^-(0)=0 \qquad \text{for } t<0.
\]
Consequently,
\begin{equation}
\label{eq:linear-dichotomy-normal-second-sign}
\partial_{dd}v^+(0)\le0,
\qquad
\partial_{dd}v^-(0)\ge0.
\end{equation}

Since \(v^+=v^-\) on \(B'_{\frac{1}{4}}\), we have
\[
S:=D_{x'}^2v^+(0)=D_{x'}^2v^-(0).
\]
Letting \(x\to0\) from the two phases in
\eqref{eq:linear-dichotomy-limit-system}, we obtain
\begin{equation}
\label{eq:linear-dichotomy-phase-equations-at-zero}
T_{\alpha_\infty}\operatorname{tr}S
+
N_{\alpha_\infty}\partial_{dd}v^+(0)
=
0,
\end{equation}
and
\begin{equation}
\label{eq:linear-dichotomy-phase-equations-at-zero-minus}
T_{\beta_\infty}\operatorname{tr}S
+
N_{\beta_\infty}\partial_{dd}v^-(0)
=
0.
\end{equation}
Since \(T_{\alpha_\infty},
T_{\beta_\infty},
N_{\alpha_\infty},
N_{\beta_\infty}>0\), 
\eqref{eq:linear-dichotomy-normal-second-sign} -- \eqref{eq:linear-dichotomy-phase-equations-at-zero-minus} gives \(\operatorname{tr}S=0\). Hence,
\begin{equation}
\label{eq:linear-dichotomy-normal-second-zero}
\partial_{dd}v^+(0)
=
\partial_{dd}v^-(0)
=
0.
\end{equation}

Define
\begin{equation*}
Q_\infty(x')
:=
v(0)
+
\nabla_{x'}v(0)\cdot x'
+
\frac12x'^TSx',
\qquad
\operatorname{tr}S=0.
\end{equation*}
Using \eqref{eq:linear-dichotomy-mixed-zero},
\eqref{eq:linear-dichotomy-normal-second-zero}
and \eqref{eq:linear-dichotomy-C2eta}, we obtain
\begin{equation}
\label{eq:linear-dichotomy-Taylor-error}
\|v-Q_\infty\|_{L^\infty(B_{r_1})}
\le
C_1r_1^{2+\eta_0}
\le
\frac{\kappa_1}{8}r_1^2,
\end{equation}
where the last inequality follows from
\eqref{eq:linear-dichotomy-r1-choice}.

For every \(k\), define
\begin{equation*}
Q_k(x')
:=
v_k(0)
+
\nabla_{x'}v(0)\cdot x'
+
\frac12x'^TSx'.
\end{equation*}
Then, 
\[
\begin{aligned}
\|v_k-Q_k\|_{L^\infty(B_{r_1})}
\le
\|v_k-v\|_{L^\infty(B_{r_1})}
+
\|v-Q_\infty\|_{L^\infty(B_{r_1})}
+
|v_k(0)-v(0)|.
\end{aligned}
\]
By \eqref{eq:linear-dichotomy-C2-limit} and
\eqref{eq:linear-dichotomy-Taylor-error}, for all sufficiently large
\(k\),
\[
\|v_k-Q_k\|_{L^\infty(B_{r_1})}
<
\kappa_1r_1^2,
\]
which contradicts \eqref{eq:linear-dichotomy-counter-Q}.

This completes the proof.
\end{proof}

We now use the linear dichotomy to establish the nonlinear dichotomy. The coefficient \(\alpha\) will be fixed throughout the argument.

\subsection{Nonlinear dichotomy}
\label{subsec:nonlinear-coefficient-preserving-dichotomy}

\begin{proposition}[Nonlinear dichotomy]
\label{prop:coefficient-preserving-quadratic-dichotomy}
There exist constants \(r_6\in\left(0,\frac18\right)\), \(\kappa_3\in(0,1)\), \(\vartheta_1>0\), \(C_{12}\ge1\), \(\varepsilon_7>0\) and \(\delta_3>0\) depending only on \(d,c_0,C_0,\lambda_\pm,F\) and \(L_1\), such that the
following holds.

Let \(\alpha\in[\lambda_+,L_1]\), write \(\beta=\beta(\alpha)\) as in \eqref{eq:beta-of-alpha-quadratic}, let \(u\) be a Lipschitz minimizer of \eqref{tp-f}
in \(B_1\), and assume that \(u\in\mathscr P(B_1)\), \(0\in\Gamma_{tp}(u)\). Suppose that, for some admissible pair \((M,\nu)\),
\begin{equation*}
\|u-V_{\alpha,M,\nu}\|_{L^\infty(B_1)}
\le E,
\qquad
0<E\le\varepsilon_7,
\qquad 
\|M\|
\le
\delta_3 \sqrt{E}.
\end{equation*}
and
\begin{equation*}
|\nabla u|
\le\alpha
\quad\text{in }\Omega_u^+\cap B_1,
\qquad
|\nabla u|
\le\beta
\quad\text{in }\Omega_u^-\cap B_1.
\end{equation*}

Let \(p_+(0)\) be as in \eqref{eq:quadratic-origin-gradient-trace}.
Then at least one of the following alternatives holds.

\begin{enumerate}
\item[\textup{(QF1)}]
\(p_+(0)\) has a quantitative deficit:
\begin{equation*}
|p_+(0)|
\le
\alpha\bigl(1-\vartheta_1E\bigr).
\end{equation*}

\item[\textup{(QF2)}]
There exists an admissible pair \((\bar M,\bar\nu)\) such that
\begin{equation*}
|\bar\nu-\nu|
+
\|\bar M-M\|
\le
C_{12}E,
\qquad \text{and} \qquad
\|u-V_{\alpha,\bar M,\bar\nu}\|_{L^\infty(B_{r_6})}
\le
\kappa_3Er_6^2.
\end{equation*}
\end{enumerate}
\end{proposition}

\begin{proof}
Fix \(0<\kappa_3<1\).
Let \(C_2\ge1\) be a uniform bound for the
normalized limits in
Lemma~\ref{lem:quadratic-phasewise-compactness-new}.

Consider any sequences \(E_k\downarrow0\),
\(\delta_k\downarrow0\), and suppose that,
after a rotation, 
there exist \(\alpha_k\in[\lambda_+,L_1]\),
\(\beta_k:=\beta(\alpha_k)\),
Lipschitz minimizers \(u_k\), and admissible
pairs \((M_k,e_d)\) satisfying the assumptions
of the proposition, with
\[
\|u_k-V_{\alpha_k,M_k,e_d}\|_{L^\infty(B_1)}
\le E_k,
\qquad
\|M_k\|\le\delta_k\sqrt{E_k},
\]
and
\begin{equation*}
|\nabla u_k|\le\alpha_k
\quad\text{in }\Omega_{u_k}^+\cap B_1,
\qquad
|\nabla u_k|\le\beta_k
\quad\text{in }\Omega_{u_k}^-\cap B_1.
\end{equation*}
In particular,
\begin{equation}
\label{eq:qf-proof-curvature-vanishing}
\frac{\|M_k\|^2}{E_k}\to0.
\end{equation}

Let \(v_k\) be the phasewise normalization associated with
\(P_{M_k,e_d}\) and \(E_k\) as in Lemma \ref{lem:quadratic-phasewise-compactness-new}. After passing to a
subsequence, \(\alpha_k\to\alpha_\infty\), \(\beta_k\to\beta_\infty\) and 
\begin{equation}
\label{eq:qf-proof-compactness}
v_k\to v
\quad\text{locally uniformly in }B_{\frac{1}{2}},
\qquad
v(0)=0,
\qquad 
\norm{v}_{L^{\infty}(B_{\frac{1}{2}})}\leq C_2.
\end{equation}
Since \(u_k\in\mathscr P(B_1)\), 
Lemma~\ref{lem:quadratic-linearized-problem-new} gives
\begin{equation}
\label{eq:qf-proof-limit-system}
\left\{
\begin{aligned}
&\mathcal L_{\alpha_\infty}v^+=0
&&\text{in }B_{\frac{1}{2}}^+,
\\
&\mathcal L_{\beta_\infty}v^-=0
&&\text{in }B_{\frac{1}{2}}^-,
\\
&v^+=v^-
&&\text{on }B_{\frac{1}{2}}',
\\
&B_{\alpha_\infty}\partial_dv^+
=
B_{\beta_\infty}\partial_dv^-
&&\text{on }B_{\frac{1}{2}}'.
\end{aligned}
\right.
\end{equation}

Since \(|\nabla u_k|\le\alpha_k\) in \(\Omega_{u_k}^+\cap B_1\), we obtain 
\[
\left|e_d+M_kx+E_k\nabla v_k^+\right|\le1.
\]
Using \(M_ke_d=0\) and \eqref{eq:qf-proof-curvature-vanishing}, we obtain
\[
\partial_dv^+\le0
\qquad\text{in }B_{\frac{1}{2}}^+.
\]
The same argument gives \(\partial_dv^-\le0\) in \(B_{\frac{1}{2}}^-\).
By Lemma~\ref{lem:frozen-flat-transmission-regularity},
\begin{equation*}
\partial_dv^+\le0
\quad\text{in }\overline{B_{\frac{1}{4}}^+},
\qquad
\partial_dv^-\le0
\quad\text{in }\overline{B_{\frac{1}{4}}^-}.
\end{equation*}

The uniform estimates in the proof of
Proposition~\ref{prop:linear-dichotomy-quasilinear}
give constants \(C_3,C_4\ge1\), independent
of \(\kappa_2\) and the chosen radius. 
Choose \(0<\kappa_2<
\frac{\kappa_3}{8C_2C_4}\). Apply Proposition~\ref{prop:linear-dichotomy-quasilinear}
with \(\kappa_2\), and set
\(r_6=r_1\), \(c_2=c_1>0\).
Finally, take 
\[
\vartheta_1:=\frac{C_2c_2}{8},
\qquad
C_{12}:=C_3.
\]

Set \(\widehat v:=\frac{v}{C_2}\).
Then \(\|\widehat v\|_{L^\infty(B_{\frac{1}{2}})}\le1\),
and \(\widehat v\) satisfies the hypotheses of
Proposition~\ref{prop:linear-dichotomy-quasilinear}. We distinguish the following two cases.

\textbf{Case 1.}
Suppose that \textup{(L1)} holds.
Set \(c_3:=C_2c_2>0\), then \(s:=\partial_dv^+(0)\le-c_3\). Set \(t:=\partial_dv^-(0)\), \(\xi':=\nabla_{x'}v(0)\). By \eqref{eq:qf-proof-limit-system}, \(B_{\alpha_\infty}s=B_{\beta_\infty}t\).

Define
\[
\alpha_k^*
:=
\max\{\lambda_+,\alpha_k(1+E_ks)\},
\qquad
\beta_k^*:=\beta(\alpha_k^*).
\]
By \eqref{eq:quadratic-endpoint-asymptotics-new} and \eqref{eq:quadratic-unilateral-new},
\[
\alpha_k^*
=
\alpha_k(1+E_ks)+o(E_k),
\qquad
\beta_k^*
=
\beta_k(1+E_kt)+o(E_k).
\]
Since \(s\le-c_3\), for all sufficiently large \(k\), we have
\begin{equation}
\label{eq:qf-proof-auxiliary-slope-drop}
\alpha_k^*
\le
\alpha_k\left(1-\frac{c_3}{2}E_k\right).
\end{equation}

An argument similar to that in the proof of Proposition \ref{prop:quadratic-flatness} gives for every fixed \(0<r\le \frac{1}{4}\),
\[
\|u_k-
V_{\alpha_k^*,M_k^*,\nu_k^*}\|_{L^\infty(B_r)}
\le
CE_kr^2+o_k(E_kr^2).
\]

Choose a fixed \(0<r_*<\min\left\{\frac14,r_6\right\}\) sufficiently small. Applying Lemma~\ref{lem:quadratic-flatness-iteration}
and Corollary~\ref{cor:quadratic-flatness-consequences}
at scale \(r_*\), we obtain
\begin{equation}
\label{eq:qf-proof-gradient-bridge}
|p_{k,+}(0)-\alpha_k^*\nu_k^*|
\le CE_kr_*
\end{equation}
for all sufficiently large \(k\).

We choose \(r_*\) small enough that
\(Cr_*\le\frac{\lambda_+c_3}{8}\).
Combining
\eqref{eq:qf-proof-auxiliary-slope-drop}
and \eqref{eq:qf-proof-gradient-bridge},
we obtain
\[
|p_{k,+}(0)|
\le
\alpha_k\left(1-\frac{c_3}{4}E_k\right).
\]
Thus \textup{(QF1)} holds for all sufficiently large \(k\).

\textbf{Case 2.} Suppose that \textup{(L2)} holds. There exist
\(\widehat\xi'\in\mathbb R^{d-1}\), \(\widehat S\in\mathcal S^{(d-1)\times(d-1)}\) and \(\operatorname{tr}\widehat S=0\) such that
\[
\left\|
\widehat v-
\left(
\widehat\xi'\cdot x'
+\frac12x'^T\widehat Sx'
\right)
\right\|_{L^\infty(B_{r_6})}
\le
\kappa_2r_6^2.
\]
Set
\[
\xi':=C_2\widehat\xi',
\qquad
S:=C_2\widehat S,
\qquad
Q(x')
:=
\xi'\cdot x'
+\frac12x'^TSx'.
\]
Then
\begin{equation}
\label{eq:qf-proof-linear-remainder}
\|v-Q\|_{L^\infty(B_{r_6})}
\le
C_2\kappa_2r_6^2,
\qquad
|\xi'|+\|S\|\le C.
\end{equation}

Extend \(S\) to \(\mathbb R^d\) by \(Se_d=0\). Define
\begin{equation*}
\bar\nu_k
:=
\frac{e_d+E_k(\xi',0)}
{|e_d+E_k(\xi',0)|}.
\end{equation*}
Let \(R_k\) be an orthogonal matrix satisfying
\[
R_ke_d=\bar\nu_k,
\qquad
\|R_k-I\|\le CE_k,
\qquad 
\bar M_k
:=
R_k(M_k+E_kS)R_k^T.
\]
Then \((\bar M_k,\bar\nu_k)\) is admissible and
\[
|\bar\nu_k-e_d|
+
\|\bar M_k-M_k\|
\le
C_3E_k
=
C_{12}E_k.
\]
This satisfies the bound required in \textup{(QF2)}.

Therefore, using
\eqref{eq:qf-proof-compactness},
\eqref{eq:qf-proof-linear-remainder}, and the same argument in the proof of
Proposition~\ref{prop:quadratic-flatness}, we obtain
\begin{equation*}
\|u_k-
V_{\alpha_k,\bar M_k,\bar\nu_k}\|_{L^\infty(B_{r_6})}
\le
C_4C_2\kappa_2E_kr_6^2
+
o_k(E_kr_6^2).
\end{equation*}
Note that \(\alpha_k\) is fixed.

By the choice of \(\kappa_2\), for all
sufficiently large \(k\),
\[
\|u_k-
V_{\alpha_k,\bar M_k,\bar\nu_k}
\|_{L^\infty(B_{r_6})}
\le
\kappa_3E_kr_6^2.
\]
Thus \textup{(QF2)} holds for all sufficiently
large \(k\).
Since the constants are independent of the
sequence, the preceding argument yields uniform
constants \(\varepsilon_7,
\delta_3>0\).

This completes the proof.
\end{proof}

In \textup{(QF2)}, the flatness improves while \(\alpha\) remains fixed. We next estimate the difference between \(p_+(0)\) and \(\alpha\bar\nu\) for the finite-scale argument.

\begin{corollary}
\label{cor:qf-gradient-calibration}
Under the assumptions of
Proposition~\ref{prop:coefficient-preserving-quadratic-dichotomy}, suppose that
alternative \textup{(QF2)} holds.  After decreasing
\(\varepsilon_7\) and \(\delta_3\), if necessary, there exists
\(C_{13}\ge1\), depending only on \(d,c_0,C_0,\lambda_\pm,F\) and \(L_1\), such
that
\begin{equation*}
|p_+(0)-\alpha\bar\nu|
\le
C_{13}\alpha\kappa_3Er_6.
\end{equation*}
\end{corollary}

\subsection{Finite-scale exclusion of gradient deficit}
\label{subsec:finite-scale-no-gradient-deficit}
We apply
Proposition~\ref{prop:coefficient-preserving-quadratic-dichotomy}
at finitely many scales. Since $r_6<\kappa_3$, we may decrease
$\varepsilon_7$ so that
\[
r_6(\delta_3+C_{12}\sqrt{\varepsilon_7})
\leq\delta_3\sqrt{\kappa_3r_6}.
\]
Since the positive-phase gradient trace is unchanged
under rescaling and the bound on \(M\) is preserved,
the initial gradient bound excludes \textup{(QF1)}
at each step.
The result follows by induction; we omit the details here.

\begin{lemma}
\label{lem:finite-N-no-gradient-deficit}
Set
\begin{equation}
\label{eq:qf-contraction}
q_2:=\kappa_3r_6.
\end{equation}
Fix \(N\ge1\).  Let
\(u\), \(\alpha\), \(E_0\) and \((M_0,\nu_0)\) satisfy the hypotheses of
Proposition~\ref{prop:coefficient-preserving-quadratic-dichotomy}, with
\[
\|u-V_{\alpha,M_0,\nu_0}\|_{L^\infty(B_1)}
\le E_0.
\]
Define
\begin{equation}
\label{eq:finite-N-scales}
\rho_j:=r_6^j,
\qquad
E_j:=q_2^jE_0,
\qquad
j=0,\ldots,N.
\end{equation}
Assume that
\begin{equation}
\label{eq:finite-N-initial-calibration}
|p_+(0)|
\ge
\alpha(1-\delta_1),
\qquad
0\le\delta_1
<
\frac12\vartheta_1E_N.
\end{equation}

Then alternative \textup{(QF1)} does not occur at \(j=0,\ldots,N-1\). Consequently, for every \(j=0,\ldots,N\),
there exists an admissible pair \((M_j,\nu_j)\) such that
\begin{equation}
\label{eq:finite-N-flatness}
\left\|
\frac{u(\rho_j\,\cdot)}{\rho_j}
-
V_{\alpha,M_j,\nu_j}
\right\|_{L^\infty(B_1)}
\le
E_j,
\end{equation}
and
\begin{equation}
\label{eq:finite-N-matrix-bound}
\|M_j\|
\le
\delta_3 \sqrt{E_j}.
\end{equation}
Moreover, for every \(j=1,\ldots,N\),
\begin{equation*}
\frac{E_j}{\rho_j}
=
E_0\kappa_3^j,
\qquad
\alpha_j=\alpha,
\qquad
\beta_j=\beta(\alpha),
\end{equation*}
and
\begin{equation}
\label{eq:finite-N-gradient-calibration}
|p_+(0)-\alpha\nu_j|
\le
C_{13}\alpha E_j.
\end{equation}
\end{lemma}

After finitely many scales, we return to the quadratic improvement of flatness in Proposition~\ref{prop:quadratic-flatness}. Thus, Proposition~\ref{prop:coefficient-preserving-quadratic-dichotomy} is only used for finitely many iterations.

\section{Classification of Lipschitz global minimizers}
\label{sec:classification-global-solutions}
In this section, we prove the global classification stated in Theorem~\ref{thm:classification-global-solutions}. Here, a global minimizer means a function in \(H^1_{\mathrm{loc}}(\mathbb R^d)\) that is a local minimizer of \eqref{tp-f} in every ball. By Lemma~\ref{free-cd-visco}, every such minimizer satisfies the free boundary conditions in \eqref{free-probelm} in the viscosity sense.

Let \(u:\mathbb R^d\to\mathbb R\) be a globally Lipschitz minimizer
of \eqref{tp-f}. We assume that
\begin{equation}
\label{eq:classification-global-assumptions}
0\in\Gamma_{tp}(u),
\qquad
|B_R\cap\{u=0\}|=0
\quad\text{for every }R>0.
\end{equation}

If \(w\) has a positive-phase gradient trace at the origin, we set
\begin{equation}
\label{eq:classification-positive-gradient-trace}
p_{w,+}(0)
:=
\lim_{\substack{x\to0\\x\in\Omega_w^+}}\nabla w(x).
\end{equation}
At a flat interior two-phase point, this limit exists by Section~3
and standard phasewise boundary estimates.

We define the maximal phase gradients as
\begin{equation}
\label{eq:maximal-phase-gradients}
\alpha
:=
\sup_{\Omega_u^+}|\nabla u|,
\qquad
\beta
:=
\sup_{\Omega_u^-}|\nabla u|.
\end{equation}
Since \(u\) is globally Lipschitz, both \(\alpha\) and \(\beta\) are finite.

The next lemma gives the compactness used in the maximal-gradient blow-up arguments. The proof adapts \cite[Lemma~6.3]{velichkov_regularity_2023} to our two-phase quasilinear functional. It also shows that the zero set of the limit has measure zero
and that every zero of the limit is an interior two-phase point.

\begin{lemma}\label{lem:global-pure-minimizer-compactness}
Fix \(L,C>0\). Let \(v_k\) be global minimizers of \eqref{tp-f} such that
\[
\operatorname{Lip}(v_k)\le L,
\qquad
|B_R\cap\{v_k=0\}|=0
\quad\text{for every }k\text{ and }R>0.
\]
suppose that \(v_k(y_k)=0\) and \(|y_k|\le C\) for some \(y_k\in\mathbb R^d\). Then, after passing to a subsequence, there exists a globally Lipschitz minimizer \(V\) such that
\[
v_k\to V
\quad\text{locally uniformly in }\mathbb R^d
\text{ and strongly in }H^1_{\mathrm{loc}}(\mathbb R^d).
\]
Moreover, for every \(R>0\),
\[
|B_R\cap\{V=0\}|=0,
\qquad
\{V=0\}
=
\partial\Omega_V^+\cap\partial\Omega_V^-,
\]
and
\[
\chi_{\{v_k>0\}}\to\chi_{\{V>0\}},
\qquad
\chi_{\{v_k<0\}}\to\chi_{\{V<0\}}
\quad\text{in }L^1_{\mathrm{loc}}(\mathbb R^d).
\]
\end{lemma}

\begin{proof}
Set
\[
f(p)=F(|p|^2),\qquad
q_\pm=\Lambda(\lambda_\pm^2),\qquad
q_*=\min\{q_+,q_-\}.
\]
By \eqref{F-condition}, 
\[
q_* \ge c_0
\min\{\lambda_+^2,
      \lambda_-^2\}>0.
\]
And by \eqref{ellptic-cd}, \(f\) is uniformly convex.

Since \(\operatorname{Lip}(v_k)\le L\),
after passing to a subsequence, we have
\[
v_k\to V
\quad\text{locally uniformly in }\mathbb R^d,
\qquad
\nabla v_k\rightharpoonup\nabla V
\quad\text{weakly in }L^2_{\mathrm{loc}}(\mathbb R^d).
\]
In particular, \(V\) is globally \(L\)-Lipschitz.
Next we prove the minimality of \(V\). Fix a ball \(B_R(a) \subset \mathbb R^d\)
and \(w-V\in H^1_0(B_R(a))\). 
For \(0<h<1\), choose a smooth function \(\theta_h\) such that
\[
0\leq\theta_h\leq1,\qquad
\theta_h=0 \text{ in } B_R(a),\qquad
\theta_h=1 \text{ outside } B_{R+h}(a),\qquad
|\nabla\theta_h|\leq\frac{C}{h}.
\]
Set
\[
g_{k,h}:=(1-\theta_h)V+\theta_hv_k
\quad\text{in }B_{R+h}(a)\setminus B_R(a),
\]
extend \(w=g_{k,h}\) in \(B_{R+h}(a)\setminus B_R(a)\) and \(w=v_k\) outside \(B_{R+h}(a)\). Then
\(w-v_k\in H^1_0(B_{R+h}(a))\).
Since
\(
|\nabla g_{k,h}|
\leq L+\frac{C}{h}|v_k-V|\), the minimality of \(v_k\) gives
\[
J_{tp}(v_k,B_R(a))
\le J_{tp}(w,B_R(a))
+C_R\left((1+L^2)h+
\frac{\varepsilon_k^2}{h}\right),
\]
where
\(\varepsilon_k=\|v_k-V\|_{L^\infty(B_{R+1}(a))}
\to0\).
Letting first \(k\to\infty\) and then \(h\downarrow0\),
we obtain
\begin{equation}
\label{eq:pure-compactness-upper}
\limsup_k J_{tp}(v_k,B_R(a))
\le J_{tp}(w,B_R(a)),
\end{equation}
which shows that \(V\)
is a global minimizer.

Set \(Z=B_R(a)\cap\{V=0\}\) and
\[
\Psi(s)=q_+\chi_{\{s>0\}}+
q_-\chi_{\{s<0\}}.
\]
Since \(|\{v_k=0\}|=0\) and \(v_k\to V\) locally uniformly, one has
\[
\liminf_k\Psi(v_k)
\ge\Psi(V)+q_*\chi_Z
\qquad\text{a.e. in }B_R(a).
\]
It follows from Fatou's lemma and weak lower semicontinuity that
\[
\liminf_k J_{tp}(v_k,B_R(a))
\ge J_{tp}(V,B_R(a))+q_*|Z|.
\]
Taking \(w=V\) in
\eqref{eq:pure-compactness-upper} gives \(q_*|Z|=0\).
Since \(q_*>0\) and \(B_R(a)\) is arbitrary,
\[
|\{V=0\}\cap B_R(a)|=0
\qquad\text{for every ball }B_R(a).
\]
Consequently, uniform convexity and weak convergence yield
\[
\nabla v_k\to\nabla V
\quad\text{strongly in }L^2_{\mathrm{loc}}(\mathbb R^d).
\]
Together with local uniform convergence, this gives
\(v_k\to V\) strongly in
\(H^1_{\mathrm{loc}}(\mathbb R^d)\).

Finally, fix \(z\in\{V=0\}\). If \(V\ge0\) in \(B_r(z)\) for some \(r>0\), then \(V>0\) a.e. in \(B_r(z)\).
Let \(h-V\in H_0^1(B_r(z))\) solve
\[
\begin{cases}
\mathcal Qh=0 &\text{in }B_r(z),\\
h=V &\text{on }\partial B_r(z).
\end{cases}
\]
The comparison principle gives \(h\ge0\) in \(B_r(z)\). If \(h\equiv0\), then \(V\in H_0^1(B_r(z))\). Since \(V>0\) a.e. in \(B_r(z)\), the minimality of \(V\) gives
\[
0=J_{tp}(0,B_r(z))
\ge J_{tp}(V,B_r(z))
\ge q_+|B_r(z)|>0,
\]
a contradiction. Hence \(h>0\) in \(B_r(z)\) by the strong
maximum principle. Thus
\[
0\ge J_{tp}(V,B_r(z))-J_{tp}(h,B_r(z))
\ge c_0
\int_{B_r(z)}|\nabla V-\nabla h|^2.
\]
Thus \(V=h\), contradicting \(V(z)=0<h(z)\).
The case \(V\le0\) follows similarly. Hence 
\[
\{V=0\}
=\partial\Omega_V^+\cap\partial\Omega_V^-.
\]
Since \(v_k\to V\) locally uniformly and \(|\{V=0\}|=0\),
dominated convergence gives
\[
\chi_{\{\pm v_k>0\}}\to\chi_{\{\pm V>0\}}
\quad\text{in }L^1_{\mathrm{loc}}(\mathbb R^d).
\]
This completes the proof. 
\end{proof}

We next show that the \(\alpha\) and \(\beta\) defined as in \eqref{eq:maximal-phase-gradients} satisfy the Bernoulli free boundary condition in equation \eqref{free-probelm}.

\begin{lemma}
\label{lem:maximal-phase-gradient-compatibility}
If \(u\) satisfies
\eqref{eq:classification-global-assumptions}, and \(\alpha,\beta\) defined by
\eqref{eq:maximal-phase-gradients}. Then
\(0<\lambda_+\leq\alpha<\infty\),
\(0<\lambda_-\leq\beta<\infty\)
and
\[
\Lambda(\alpha^2)-\Lambda(\beta^2)
=
\Lambda(\lambda_+^2)-\Lambda(\lambda_-^2).
\]
\end{lemma}

\begin{proof}
Recall that 
\[
J:=\Lambda(\lambda_+^2)-\Lambda(\lambda_-^2).
\]
Since \(0\in\Gamma_{tp}(u)\), we have \(\Omega_u^\pm\neq\varnothing\). The global Lipschitz bound gives
\(\alpha,\beta<\infty\). 
Moreover, \(\alpha,\beta>0\). Indeed, if \(\alpha=0\),
then \(u=C\) on every connected component of
\(\Omega_u^+\). By continuity, \(C=0\) on \(\partial\Omega_u^+\), which is impossible in \(\Omega_u^+\).
The argument for \(\beta\) is the same.

\textbf{Step 1.} Choose
\[
x_k^+\in\Omega_u^+,
\qquad
t_k:=|\nabla u(x_k^+)|\to\alpha,
\qquad
d_k:=\operatorname{dist}
\bigl(x_k^+,\partial\Omega_u^+\bigr).
\]
Choose \(Q_k\in SO(d)=\{Q\in\mathbbm{R}^{d\times d}: Q^TQ=I,\text{det}Q=1 \}\) such that
\[
Q_k^T\nabla u(x_k^+)
=
|\nabla u(x_k^+)|e_d,
\qquad
v_k(x)
:=
\frac{u(x_k^++d_kQ_kx)}{d_k}.
\]
Then \(B_1\subset\Omega_{v_k}^+\), \(\nabla v_k(0)=t_ke_d\) and \(t_k\to\alpha\).

Choose
\(y_k\in
\partial B_1\cap\partial\Omega_{v_k}^+\). The transformations above preserve the minimizing
property, the global Lipschitz bound, and
\[
|B_R\cap\{v_k=0\}|=0
\qquad\text{for every }R>0.
\] Hence
Lemma~\ref{lem:one-phase-zero-density} implies \(
y_k\in\Gamma_{tp}(v_k)\).
After passing to a subsequence, assume that 
\(
y_k\to y_\infty\in\partial B_1\).

By Lemma~\ref{lem:global-pure-minimizer-compactness},
after passing to a further subsequence, \(v_k\to U\) locally uniformly and strongly in
\(H^1_{\mathrm{loc}}(\mathbb R^d)\),
where \(U\) is a globally Lipschitz minimizer
of \eqref{tp-f}. Moreover,
\[
|B_R\cap\{U=0\}|=0
\quad\text{for every }R>0,
\qquad \text{and} \qquad
\{U=0\}
=
\partial\Omega_U^+
\cap
\partial\Omega_U^-.
\]

Since \(y_k\to y_\infty\), \(v_k(y_k)=0\), and
\(v_k\to U\) locally uniformly, we have
\(U(y_\infty)=0\).
By Lemma~\ref{lem:global-pure-minimizer-compactness},
\(y_\infty\in\Gamma_{tp}(U)\).

The interior estimates in \(B_1\) give \(v_k\to U\) in \(C^1_{\mathrm{loc}}(B_1)\). Thus \(U\ge0\) in \(B_1\) and \(\partial_dU(0)=\alpha\).
Since \(\alpha>0\), the strong maximum principle gives \(U>0 \) in \(B_1\).

Let \(O\) be the connected component of \(\Omega_U^+\) containing \(B_1\). On compact subsets of \(O\), phasewise \(C^1\) convergence
gives \(|\nabla U|\le\alpha\). 
By \eqref{eq:coefficient-matrix-notation} and
\eqref{ellptic-cd}, the matrix
\(a_{ij}(\nabla U)\) is uniformly elliptic,
and \(w:=\partial_d U\) satisfies
\[
\partial_i\left(
a_{ij}(\nabla U)\partial_j w
\right)=0
\qquad\text{in }O.
\]
Since
\[
w\le|\nabla U|\le\alpha,
\qquad
w(0)=\alpha,
\]
the strong maximum principle yields
\[
\partial_dU\equiv\alpha
\qquad\text{in }O.
\]
Therefore \(|\nabla_{x'}U|^2=0\) and then
\[
U(x)=\alpha x_d+b
\qquad\text{in }O.
\]

Since \(B_1\subset O\) and \(U\ge0\) in \(B_1\),
we have
\[
0\le U(-te_d)=b-\alpha t,
\qquad 0<t<1.
\]
Letting \(t\to1^-\), we obtain \(b\ge\alpha\).
On the other hand, \(U(y_\infty)=0\) and \(|y_\infty|=1\), so
\[
b=-\alpha(y_\infty)_d\le\alpha.
\]
Thus
\(
b=\alpha\) and \(y_\infty=-e_d\).
Hence,
\[
U(x)=\alpha(x_d+1)
\qquad\text{in }O.
\]
The open and closed argument in the connected half-space
\(\{x_d>-1\}\) now gives
\begin{equation*}
O=\{x_d>-1\},
\qquad
U(x)=\alpha(x_d+1)
\quad\text{for }x_d>-1.
\end{equation*}

\textbf{Step 2.}
On compact subsets of \(\Omega_U^-\), phasewise convergence gives \(|\nabla U|\le\beta\).
Thus 
\(
\operatorname{Lip}(U^-)\le\beta\).
Since \(U=0\) on \(\{x_d=-1\}\), we have
\[
U^-(x)\le\beta|x_d+1|.
\]
Define
\[
H(x)
:=
\alpha(x_d+1)^+
-
\beta(x_d+1)^-
\]
Then 
\[
H\le U
\qquad\text{in }\mathbb R^d,
\qquad \text{and} \qquad
H(y_\infty)=U(y_\infty)=0.
\]
Thus \(H\) touches \(U\) from below at
\(y_\infty\), and Lemma~\ref{free-cd-visco} (a.3) gives
\begin{equation}
\label{eq:maximal-gradient-bernoulli-upper}
\Lambda(\alpha^2)-\Lambda(\beta^2)
\le J,
\qquad
\beta\ge\lambda_-.
\end{equation}

Choose
\(
x_k^-\in\Omega_u^-\) and \(|\nabla u(x_k^-)|\to\beta\), 
repeat Step~1 with the negative phase. 
The same argument
gives 
\begin{equation}
\label{eq:maximal-gradient-bernoulli-lower}
\Lambda(\alpha^2)-\Lambda(\beta^2)
\ge J,
\qquad
\alpha\ge\lambda_+.
\end{equation}

Combining
\eqref{eq:maximal-gradient-bernoulli-upper} and
\eqref{eq:maximal-gradient-bernoulli-lower}, we obtain
\[
\Lambda(\alpha^2)-\Lambda(\beta^2)
=
\Lambda(\lambda_+^2)-\Lambda(\lambda_-^2),
\qquad \text{and} \qquad
\alpha\ge\lambda_+,
\qquad
\beta\ge\lambda_-.
\]
This completes the proof.
\end{proof}

We next establish a half-space rigidity lemma
used in the compactness arguments below.
Its proof uses the viscosity free boundary condition
in Lemma~\ref{free-cd-visco}.

\begin{lemma}\label{lem:saturated-halfspace-completion}
Let \(U:\mathbb R^d\to\mathbb R\) be a globally Lipschitz minimizer of \eqref{tp-f} such that
\[
|B_R\cap\{U=0\}|=0
\qquad\text{for every }R>0.
\]
Let
\[
\alpha\ge\lambda_+,
\qquad
\beta\ge\lambda_-,
\qquad
\Lambda(\alpha^2)-\Lambda(\beta^2)
=
\Lambda(\lambda_+^2)-\Lambda(\lambda_-^2).
\]
Assume that
\[
U(x)=\alpha x_d
\quad\text{in }\{x_d>0\},
\qquad 
U=0
\quad\text{on }\{x_d=0\},
\qquad
\{x_d=0\}\subset\Gamma_{tp}(U),
\]
and
\[
|\nabla U|\le\beta
\qquad\text{in }\Omega_U^-.
\]
Then
\[
U=H_{\alpha,e_d}
=
\alpha x_d^+-\beta x_d^-
\qquad\text{in }\mathbb R^d.
\]
\end{lemma}

\begin{proof}
Set \(Z:=\min\{U,0\}=-U^-\). We prove that \(Z\equiv \beta x_d\) in \(\{x_d<0\}\).

\textbf{Step 1.}
Since \(|\nabla U|\le\beta\) in \(\Omega_U^-\), \(U^-\) is globally \(\beta\)-Lipschitz. Since
\(U=0\) on \(\{x_d=0\}\), for every \(x\in \{x_d<0\}\),
\(U^-(x)\le -\beta x_d\). 
Hence
\begin{equation*}
\beta x_d \le Z\le0
\qquad\text{in } \{x_d<0\}.
\end{equation*}
Let \(w:=U^-\) and
\[
T_\varepsilon(w)
:=
\min\left\{
\frac{(w-\varepsilon)^+}{\varepsilon},1
\right\}.
\]
For \(0\le\varphi\in C_c^\infty(\{x_d<0\})\), \(
\operatorname{supp}(\varphi T_\varepsilon(w))
\subset
\{w>0\}=\Omega_U^-\).  
Thus
\[
\int_{\{x_d<0\}}
T_\varepsilon(w)A(\nabla w)\cdot\nabla\varphi
=
-\frac1\varepsilon
\int_{\{\varepsilon<w<2\varepsilon\}}
\varphi A(\nabla w)\cdot\nabla w
\le0.
\]
Letting \(\varepsilon\downarrow0\) gives
\[
\operatorname{div}A(\nabla w)\ge0,
\qquad
\operatorname{div}A(\nabla Z)\le0
\quad\text{in } \{x_d<0\}
\]
in the weak sense.

\textbf{Step 2.} 
Assume by contradiction that \(Z\not\equiv\beta x_d\). Then there exists
\(y\in \{x_d<0\}\) such that \(Z(y)>\beta y_d\).
Let \(z:=(y',0)\) and \(R:=-y_d\). On \(\partial \left(B_R(z)\cap \{x_d<0\}\right) \), set \(g:=\frac{Z+\beta x_d}{2}\).
Then
\[
\beta x_d\le g\le Z\le0
\qquad\text{on }\partial \left(B_R(z)\cap \{x_d<0\}\right).
\]

Let \(h\) solve
\[
\operatorname{div}A(\nabla h)=0
\quad\text{in }B_R(z)\cap \{x_d<0\},
\qquad
h=g
\quad\text{on }\partial \left(B_R(z)\cap \{x_d<0\}\right).
\]
Then the comparison principle gives
\[
\beta x_d\le h\le Z\le U
\qquad\text{in }B_R(z)\cap \{x_d<0\}.
\]
The strong comparison and maximum principles then yield
\begin{equation}
\label{eq:saturated-halfspace-strict-order}
\beta x_d<h<0
\qquad\text{in }B_R(z)\cap \{x_d<0\}.
\end{equation}

\textbf{Step 3.}
Set
\[
W:=h-\beta x_d.
\]
Since both \(h\) and \(\beta x_d\) solve the same equation in \(B_R(z)\cap \{x_d<0\}\), we have
\[
\operatorname{div}(B(x)\nabla W)=0
\quad\text{in }B_R(z)\cap \{x_d<0\},
\]
where
\(B_{ij}(x)
=
\int_0^1
a_{ij}\bigl(\beta e_d
+t(\nabla h-\beta e_d)\bigr)\,dt\).
By \eqref{ellptic-cd},
\[
c_0I\le B(x)\le3C_0I.
\]
The flat boundary regularity gives \(h\in C^{1,\gamma}\) up to
\(\{x_d=0\}\) near \(z\). Since \(h=0\) on \(\{x_d=0\}\), we can obtain 
\(\nabla h(z)=\partial_d h(z) e_d\). 
By \eqref{eq:saturated-halfspace-strict-order} and the Hopf boundary lemma, we have
\begin{equation}
\label{eq:saturated-halfspace-strict-slope}
0<\partial_d h(z)=\beta+\partial_d W(z)<\beta.
\end{equation}

\textbf{Step 4.}
For \(0<r<R\), set
\[
\phi(x):=
\begin{cases}
\alpha x_d, & x_d\ge0,\\
h(x), & x_d<0,
\end{cases}
\qquad x\in B_r(z).
\]
By Step~2 and the assumptions on \(U\),
\[
\phi\le U\quad\text{in }B_r(z),
\qquad
\phi(z)=U(z)=0,
\qquad
\{\pm\phi>0\}\cap B_r(z)
=\{\pm x_d>0\}\cap B_r(z).
\]
Thus \(\phi\) is an admissible comparison function
touching \(U\) from below at the two-phase point \(z\).

By Lemma~\ref{free-cd-visco} \textup{(a.3)} and
\eqref{eq:beta-of-alpha-quadratic},
\[
\Lambda((\partial_d h(z))^2)
\geq\Lambda(\alpha^2)-\Lambda(\lambda_+^2)
+\Lambda(\lambda_-^2)
=\Lambda(\beta^2).
\]
By the strict monotonicity of \(\Lambda\),
\(|\partial_d h(z)|\ge\beta\), this contradicts
\eqref{eq:saturated-halfspace-strict-slope}.
Hence \(Z=\beta x_d<0\) in \(\{x_d<0\}\).
Since \(Z=\min\{U,0\}\), we obtain
\[
U(x)=\alpha x_d^+-\beta x_d^-
=H_{\alpha,e_d}(x)
\qquad\text{in }\mathbb R^d.
\]
\end{proof}

Using Lemma~\ref{lem:saturated-halfspace-completion},
we next construct a sequence of rescalings of \(u\)
converging to \(H_{\alpha,e_d}\).

\begin{lemma}[Normalized family near the maximal positive slope]
\label{lem:initial-reg-solution}
Let \(L_1>\lambda_+\) and let \(u\) be a globally Lipschitz
minimizer of \eqref{tp-f} in \(\mathbb R^d\) satisfying
\eqref{eq:classification-global-assumptions}. 
Let \(\alpha,\beta\) be defined by
\eqref{eq:maximal-phase-gradients} and assume that
\(\alpha\leq L_1\).
Then there exist \(z_j\in\Gamma_{tp}(u)\), \(r_j>0\),
\(Q_j\in SO(d)\) and \(\gamma_j\in[\lambda_+,\alpha]\)
such that
\[
u_j(x):=\frac{u(z_j+r_jQ_jx)}{r_j}
\to H_{\alpha,e_d}(x)
\qquad\text{locally uniformly in }\mathbb R^d.
\]
Each \(u_j\) is a globally Lipschitz minimizer satisfying
\eqref{eq:classification-global-assumptions}. 
Moreover, with the trace notation
\eqref{eq:classification-positive-gradient-trace},
\(
p_{u_j,+}(0)
=
\gamma_j e_d\) and \(
\gamma_j\to\alpha\).

More precisely, for every \(R\ge1\), \(\varepsilon\in(0,1)\), 
\(\eta\in(0,1)\) and \(
\delta\in(0,1)\),
there exists 
\(j_0=j_0(R,\varepsilon,\eta,\delta)\)
such that, for every \(j\ge j_0\),
\[
\|u_j-H_{\alpha,e_d}\|_{L^\infty(B_R)}
\le\varepsilon,
\]
\begin{equation}
\label{eq:initial-reg-solution-gradient-calibration}
p_{u_j,+}(0)
=
\gamma_j e_d,
\qquad
\alpha(1-\delta)
\le\gamma_j\le\alpha,
\end{equation}
\begin{equation*}
te_d\in\Omega_{u_j}^+
\qquad
\text{for every }
0<t\le\frac12,
\end{equation*}
and
\begin{equation}
\label{eq:initial-reg-solution-axis-derivative}
\partial_du_j(te_d)
\ge
\alpha(1-\eta)
\qquad
\text{for every }
0<t\le\frac12.
\end{equation}
\end{lemma}

\begin{proof}
We use the maximizing sequence from the proof of Lemma~\ref{lem:maximal-phase-gradient-compatibility}.
By Lemma~\ref{lem:saturated-halfspace-completion}, after passing to a subsequence and rotating the
coordinates, we may assume that the positive maximal gradient
points in the \(e_d\) direction. Thus, we have
\[
V_k(x)
:=
\frac{u(x_k+d_k\widehat Q_kx)}{d_k}
\to
P(x)
:=
\alpha(x_d+1)^+-\beta(x_d+1)^-
\quad \text{locally uniformly in } \mathbb R^d,
\] 
where
\(d_k=\operatorname{dist}(x_k,\partial\Omega_u^+)\)
and 
\(\widehat Q_k^T\nabla u(x_k)
=
|\nabla u(x_k)|e_d\).
By Lemma~\ref{lem:maximal-phase-gradient-compatibility},
\[
\alpha\ge\lambda_+,
\qquad
\beta\ge\lambda_-,
\qquad
\Lambda(\alpha^2)-\Lambda(\beta^2)
=
\Lambda(\lambda_+^2)-\Lambda(\lambda_-^2).
\]

\textbf{Step 1.}
Since \(V_k\to P\) locally uniformly in \(\mathbb R^d\),
we may pass to a subsequence, still denoted by \(V_j\), such that
\begin{equation}
\label{eq:initial-reg-proof-diagonal}
\|V_j-P\|_{L^\infty(B_{j+4})}
\le j^{-10}.
\end{equation}
Set \(\rho_j:=j^{-4}\). Since
\[
P(-e_d+\rho_je_d)=\alpha\rho_j,
\qquad
P(-e_d-\rho_je_d)=-\beta\rho_j,
\]
\eqref{eq:initial-reg-proof-diagonal} gives, for
all sufficiently large \(j\),
\[
V_j(-e_d+\rho_je_d)>0,
\qquad
V_j(-e_d-\rho_je_d)<0.
\]
The intermediate value theorem yields
\(q_j\in\{V_j=0\}\) such that \(|q_j+e_d|\le \rho_j\). By Lemma~\ref{lem:one-phase-zero-density}, \(\{V_j=0\}\subset\Gamma_{tp}(V_j)\). Hence \(q_j\in\Gamma_{tp}(V_j)\).

Set
\[
z_j
:=
x_j+d_j\widehat Q_jq_j,
\qquad \text{and} \qquad
W_j(x)
:=
V_j(x+q_j)
=
\frac{u(z_j+d_j\widehat Q_jx)}{d_j}.
\]
Then
\[
z_j\in\Gamma_{tp}(u),
\qquad
0\in\Gamma_{tp}(W_j).
\]
For every fixed \(R\ge1\), if \(j\) is large enough, then
\(B_R+q_j\subset B_{j+4}\).  Therefore
\begin{align}
\|W_j-H_{\alpha,e_d}\|_{L^\infty(B_R)}
\le
\|V_j-P\|_{L^\infty(B_R+q_j)}
+
C|q_j+e_d|\le
j^{-10}+C|q_j+e_d|
=:\tau_j,
\label{eq:initial-reg-proof-recentering}
\end{align}
where
\(
\tau_j\le Cj^{-4}\to 0\).

In particular,
\begin{equation*}
W_j\to H_{\alpha,e_d}
\qquad
\text{locally uniformly in }\mathbb R^d.
\end{equation*}

\textbf{Step 2.}
For sufficiently large \(j\), \(W_j\) satisfies the
initial flatness assumptions of Section~3.
By Theorem~\ref{flat-reg} and
Lemmas~\ref{bl-up-reg} and \ref{bl-up-regularity-2},
the free boundary is \(C^{1,\eta}\) near the origin,
and \(W_j^+\) satisfies the corresponding one-phase
free boundary problem. Standard boundary regularity yields the existence of the positive-phase
gradient trace at the origin.
We denote this trace by
\[
p_{W_j,+}(0)=\gamma_j\nu_j,
\qquad
\gamma_j>0,
\qquad
\nu_j\in\mathbb S^{d-1}.
\]
By iterating Theorem~\ref{flat-lem} starting from \eqref{eq:initial-reg-proof-recentering}, we obtain
\begin{equation*}
|\gamma_j-\alpha|
+
|\nu_j-e_d|
\le C\tau_j.
\end{equation*}
Moreover, the maximal positive-phase gradient bound is not change by
translations, rotations, and rescaling.  Hence \(\gamma_j\le\alpha\).
The positive-phase free boundary condition gives
\(\gamma_j\ge\lambda_+\).
Consequently,
\begin{equation}
\label{eq:initial-reg-proof-gamma-range}
\lambda_+
\le
\gamma_j
\le
\alpha,
\qquad
\gamma_j\to\alpha.
\end{equation}

\textbf{Step 3.}
Choose \(S_j\in SO(d)\) such that
\[
S_je_d=\nu_j,
\qquad
\|S_j-I\|
\le
C|\nu_j-e_d|.
\]
Define
\[
u_j(x):=W_j(S_jx),
\qquad
Q_j:=\widehat Q_jS_j,
\qquad
r_j:=d_j.
\]
Then
\begin{equation}
\label{eq:initial-reg-proof-trace-aligned}
u_j(x)
=
\frac{u(z_j+r_jQ_jx)}{r_j}
\qquad
\text{and}
\qquad
p_{u_j,+}(0)
=
S_j^Tp_{W_j,+}(0)
=
\gamma_je_d.
\end{equation}
Since \(S_j\to I\), for every fixed \(R\ge1\),
\[
\|u_j-H_{\alpha,e_d}\|_{L^\infty(B_R)}
\le
\tau_j
+
CR\|S_j-I\|
\to0.
\]
Thus
\begin{equation}
\label{eq:initial-reg-proof-local-limit}
u_j\to H_{\alpha,e_d}
\qquad
\text{locally uniformly in }\mathbb R^d.
\end{equation}

\textbf{Step 4.}
We claim that, for all sufficiently large \(j\),
\begin{equation}\label{eq:initial-reg-proof-axis-positive}
    te_d\in\Omega_{u_j}^+
\qquad\text{for every }0<t\le\frac12.
\end{equation}

Since each $u_j$ satisfies \eqref{eq:classification-global-assumptions}, Theorem~\ref{flat-reg} and Lemmas~\ref{bl-up-reg} and~\ref{lem:interior-two-phase-local-purity}
give a uniformly controlled $C^{1,\sigma}$ graph for the free boundary
near the origin. In view of \eqref{eq:initial-reg-proof-trace-aligned},
its positive normal at the origin is \(e_d\).
Consequently, there exists \(t_0\in(0,\frac12)\),
independent of \(j\), such that
\[
te_d\in\Omega_{u_j}^+
\qquad\text{for every }0<t\le t_0.
\]

On the other hand, by \eqref{eq:initial-reg-proof-local-limit},
\[
u_j\to H_{\alpha,e_d}
\qquad\text{locally uniformly in }\mathbb R^d.
\]
Since
\[
H_{\alpha,e_d}(te_d)=\alpha t\ge\alpha t_0>0
\qquad\text{for }t_0\le t\le\frac12,
\]
we obtain
\[
u_j(te_d)>0
\qquad\text{for }t_0\le t\le\frac12
\]
for all sufficiently large \(j\). This proves the claim.

\textbf{Step 5.}
We claim that
\begin{equation}
\label{eq:initial-reg-proof-axis-gradient}
\sup_{0<t\le\frac{1}{2}}
|\nabla u_j(te_d)-\alpha e_d|
\to0.
\end{equation}
Suppose not. Then, after passing to
a subsequence, there exist
\(t_j\in(0,\frac{1}{2}]\) and \(c>0\) such that
\[
|\nabla u_j(t_je_d)-\alpha e_d|
\ge c,
\qquad
t_j\to t_*\in\left[0,\frac{1}{2}\right].
\]

If \(t_*>0\), \eqref{eq:initial-reg-proof-local-limit} gives
\[
\nabla u_j(t_je_d)\to\alpha e_d,
\]
a contradiction.

If \(t_*=0\), the uniform phasewise
boundary \(C^{1,\sigma}\) estimate from
Section~3 gives
\[
|\nabla u_j(t_je_d)-p_{u_j,+}(0)|
\le Ct_j^\sigma.
\]
Together with
\eqref{eq:initial-reg-proof-trace-aligned}
and \(\gamma_j\to\alpha\), this yields
\[
|\nabla u_j(t_je_d)-\alpha e_d|
\le Ct_j^\sigma+|\gamma_j-\alpha|
\to0,
\]
a contradiction. Thus
\eqref{eq:initial-reg-proof-axis-gradient}
holds.

Fix
\(
R\ge1\), \(
\varepsilon\in(0,1)\), \(\eta\in(0,1)\) and \(\delta\in(0,1)\). 
By
\eqref{eq:initial-reg-proof-gamma-range}, \eqref{eq:initial-reg-proof-local-limit} and \eqref{eq:initial-reg-proof-axis-positive}, one may choose the same
\(j_0=j_0(R,\varepsilon,\eta,\delta)\) such that, for every
\(j\ge j_0\),
\[
\|u_j-H_{\alpha,e_d}\|_{L^\infty(B_R)}
\le\varepsilon,
\qquad
p_{u_j,+}(0)
=
\gamma_je_d,
\qquad
\alpha(1-\delta)
\le
\gamma_j
\le
\alpha,
\]
and
\[
te_d\in\Omega_{u_j}^+,
\qquad
\partial_du_j(te_d)
\ge
\alpha(1-\eta)
\qquad
\text{for every }0<t\le\frac12.
\]

This completes the proof.
\end{proof}

We next show that an almost maximal positive-phase axial
derivative implies flatness near \(H_{\alpha,e_d}\).
The proof follows by compactness, 
Lemmas~\ref{lem:maximal-phase-gradient-compatibility} and \ref{lem:saturated-halfspace-completion}.

\begin{lemma}[Near-maximal axial gradient implies flatness]
\label{lem:near-maximal-gradient-flatness}
Fix \(L_1>\lambda_+\).
For every \(\varepsilon\in(0,1)\), there exists \(\eta=\eta(\varepsilon)\in(0,1)\) 
such that the following holds.

Let \(v:\mathbb R^d\to\mathbb R\) be a globally Lipschitz minimizer of \eqref{tp-f} satisfying
\eqref{eq:classification-global-assumptions}. Assume that, for some
\(
\alpha\in[\lambda_+,L_1]\) and \(\beta=\beta(\alpha)\),
one has
\[
|\nabla v|\le\alpha
\quad\text{in }\Omega_v^+,
\qquad \text{and} \qquad
|\nabla v|\le\beta
\quad\text{in }\Omega_v^-.
\]
If
\[
te_d\in\Omega_v^+,
\qquad
\partial_dv(te_d)
\ge
\alpha(1-\eta)
\qquad
\text{for every }0<t\le1,
\]
then
\[
\|v-H_{\alpha,e_d}\|_{L^\infty(B_2)}
\le\varepsilon.
\]
\end{lemma}

\begin{proof}
We argue by contradiction. Suppose not,  then there exist \(\varepsilon_0\in(0,1)\), \(\eta_k\downarrow0\), \(\alpha_k\in[\lambda_+,L_1]\), \(\beta_k:=\beta(\alpha_k)\)
and globally Lipschitz minimizers \(v_k\) satisfying the assumptions
of the lemma, but
\begin{equation}
\label{eq:near-maximal-flatness-contradiction}
\|v_k-H_{\alpha_k,e_d}\|_{L^\infty(B_2)}
>\varepsilon_0.
\end{equation}

\textbf{Step 1.}
By \eqref{eq:beta-of-alpha-quadratic} and the strict monotonicity
of \(\Lambda\), we have
\[
\lambda_-\le\beta_k<\alpha_k\le L_1.
\]
Hence, \(\operatorname{Lip}(v_k)\le L_1\).
Up to a subsequence, we can obtain \(\alpha_k\to\alpha_\infty\) and \(\beta_k\to\beta_\infty=\beta(\alpha_\infty)\).
Since \(v_k(0)=0\), Lemma~\ref{lem:global-pure-minimizer-compactness} gives, after passing to a further subsequence, we have
\[
v_k\to U
\quad\text{locally uniformly in }\mathbb R^d
\text{ and strongly in }H^1_{\mathrm{loc}}(\mathbb R^d),
\]
where \(U\in\mathscr P(\mathbb R^d)\) is a globally Lipschitz
minimizer satisfying
\[
|B_R\cap\{U=0\}|=0
\qquad\text{for every }R>0.
\]
For every compact subset of 
\(\Omega_U^{\pm}\), local uniform convergence gives the
same phase for \(v_k\) when \(k\) is large.
Hence the strong \(H^1_{\mathrm{loc}}\)
convergence and the phasewise gradient bounds
imply
\begin{equation}
\label{eq:near-maximal-limit-gradient-bounds}
|\nabla U|\le\alpha_\infty
\quad\text{in }\Omega_U^+,
\qquad
|\nabla U|\le\beta_\infty
\quad\text{in }\Omega_U^-.
\end{equation}
Moreover,
\begin{equation}
\label{eq:near-maximal-limit-compatibility}
\Lambda(\alpha_\infty^2)-\Lambda(\beta_\infty^2)
=
\Lambda(\lambda_+^2)-\Lambda(\lambda_-^2).
\end{equation}

\textbf{Step 2.}
For \(0<s\le t\le1\), \(se_d\in\Omega_{v_k}^+\). Since \(v_k(0)=0\), we obtain
\[
v_k(te_d)
=
\int_0^t\partial_dv_k(se_d)\,ds.
\]
Therefore,
\[
\alpha_k(1-\eta_k)t
\le
v_k(te_d)
\le
\alpha_kt.
\]
Passing to the limit gives
\begin{equation}
\label{eq:near-maximal-axis-saturation}
U(te_d)=\alpha_\infty t
\qquad
0\le t\le1.
\end{equation}
In particular,
\[
U\left(\frac{e_d}{2}\right)=\frac{\alpha_\infty}{2}>0,
\qquad
\partial_dU\left(\frac{e_d}{2}\right)=\alpha_\infty.
\]

Let \(O\) be the connected component of \(\Omega_U^+\) containing \(\frac{e_d}{2}\). In \(O\), the function \(w:=\partial_dU\)
satisfies
\[
\partial_i \left(
a_{ij}(\nabla U)\partial_jw
\right)=0.
\]
By \eqref{ellptic-cd}, this equation is uniformly elliptic. Moreover,
by \eqref{eq:near-maximal-limit-gradient-bounds},
\[
w\le|\nabla U|\le\alpha_\infty
\quad\text{in }O,
\qquad
w\left(\frac{e_d}{2}\right)=\alpha_\infty.
\]
The strong maximum principle gives
\[
\partial_dU\equiv\alpha_\infty
\qquad\text{in }O.
\]
Consequently,
\(
|\nabla_{x'}U|^2
=0\) in \(O\) and hence
\[
U(x)=\alpha_\infty x_d+b
\qquad\text{in }O.
\]
Using \eqref{eq:near-maximal-axis-saturation} at \(\frac{e_d}{2}\), we obtain
\(b=0\). Thus
\begin{equation}
\label{eq:near-maximal-positive-component}
U(x)=\alpha_\infty x_d
\qquad\text{in }O.
\end{equation}

\textbf{Step 3.}
Since \(U>0\) in \(O\), \eqref{eq:near-maximal-positive-component} gives \(O\subset\{x_d>0\}\). We claim that \(O=\{x_d>0\}\). Indeed, if
\[
x\in\overline O\cap\{x_d>0\},
\]
then, by continuity and \eqref{eq:near-maximal-positive-component},
\[
U(x)=\alpha_\infty x_d>0.
\]
Then there exists \(r>0\) such that
\(B_r(x)\subset\Omega_U^+\). As \(x\in\overline O\), we have \(B_r(x)\cap O\neq\emptyset\).
By the connectedness of \(B_r(x)\) and the definition
of \(O\), we conclude that \(x\in O\).

Therefore \(O\) is both open and closed in the connected half-space
\(\{x_d>0\}\). Since \(O\neq\varnothing\),
\begin{equation}
\label{eq:near-maximal-positive-halfspace}
O=\{x_d>0\},
\qquad
U(x)=\alpha_\infty x_d
\quad\text{for }x_d>0.
\end{equation}
By continuity,
\[
U=0
\qquad\text{on }\{x_d=0\}.
\]
Thus we have \(
\{x_d=0\}\subset\partial\Omega_U^+\). 
The zero-measure condition and Lemma~\ref{lem:one-phase-zero-density} imply 
\[
\{x_d=0\}\subset\Gamma_{tp}(U).
\]

\textbf{Step 4. }
By 
\eqref{eq:near-maximal-limit-gradient-bounds},
\eqref{eq:near-maximal-limit-compatibility}, and
\eqref{eq:near-maximal-positive-halfspace}, 
Lemma~\ref{lem:saturated-halfspace-completion} gives
\[
U
=
H_{\alpha_\infty,e_d}
=
\alpha_\infty x_d^+
-
\beta_\infty x_d^-
\qquad\text{in }\mathbb R^d.
\]

Since \(v_k\to U\) uniformly in \(B_2\), when \(\alpha_k\to\alpha_\infty\) and \(\beta_k\to\beta_\infty\),
we obtain
\[
\|v_k-H_{\alpha_k,e_d}\|_{L^\infty(B_2)}
\to0.
\]
This contradicts
\eqref{eq:near-maximal-flatness-contradiction}. 

This completes the proof.
\end{proof}

The last lemma gives flatness while the axial gradient stays almost maximal. The proof uses Proposition~\ref{prop:coefficient-preserving-quadratic-dichotomy} via Lemma~\ref{lem:finite-N-no-gradient-deficit}, and the dichotomy is needed only at finitely many scales.

\begin{lemma}[Persistence of the near-maximal axial gradient]
\label{lem:maximal-gradient-persistence}
Fix \(L_1>\lambda_+\).
There exist
\(
\eta\in\left(0,\frac12\right)\) and \(\delta_0\in(0,1)\) 
depending only on \(d,c_0,C_0,\lambda_\pm,F\) and \(L_1\), such that the
following holds. Let \(v:\mathbb R^d\to\mathbb R\) be a globally Lipschitz minimizer satisfying 
\eqref{eq:classification-global-assumptions}.
Assume that, for some
\(
\alpha\in[\lambda_+,L_1]\) and \(\beta=\beta(\alpha)\),
one has
\[
|\nabla v|\le\alpha
\quad\text{in }\Omega_v^+,
\qquad \text{and} \qquad
|\nabla v|\le\beta
\quad\text{in }\Omega_v^-.
\]
Assume also that, with the notation
\eqref{eq:classification-positive-gradient-trace},
\[
p_{v,+}(0)=\gamma e_d,
\qquad
\alpha(1-\delta_0)\le\gamma\le\alpha,
\]
and
\[
te_d\in\Omega_v^+,
\qquad
\partial_dv(te_d)\ge\alpha(1-\eta)
\qquad
\text{for every }0<t\le\frac12.
\]
Then
\[
te_d\in\Omega_v^+
\qquad \text{and} \quad 
\partial_dv(te_d)
\ge
\alpha(1-\eta)
\qquad
\text{for every }t>0.
\]
\end{lemma}

\begin{proof} Choose \(E_0>0\) sufficiently small so that \(E_0
\le
\min\{\varepsilon_6,\varepsilon_7\}\),
and so that the quadratic flatness theory and
Corollary~\ref{cor:quadratic-flatness-consequences} apply whenever
\[
\|w-H_{\alpha,e_d}\|_{L^\infty(B_2)}
\le E_0.
\]
We then choose \(0<\eta\le \eta(E_0)<\frac12\), where \(\eta(E_0)\) is given by
Lemma~\ref{lem:near-maximal-gradient-flatness} with
\(\varepsilon=E_0\).

Suppose that \(w\) is a globally
Lipschitz minimizer satisfying
\(w\in\mathscr P(B_2)\),
\(0\in\Gamma_{tp}(w)\), and the same phasewise
gradient bounds as in the lemma. If
\[
\|w-H_{\alpha,e_d}\|_{L^\infty(B_2)}
\le E_0,
\qquad
|\nabla w|\le\alpha
\quad\text{in }\Omega_w^+,
\qquad  \text{and} \qquad
W:=\alpha-\partial_dw\ge0
\quad\text{in }\Omega_w^+,
\]
then there exist constants $c_1>0$ and $r_4\in(0,\frac{1}{2})$,
independent of $w$ and $\mu$, such that
\begin{equation}
\label{eq:maximal-gradient-persistence-boundary-propagation}
W(e_d)=\mu,
\qquad
W(te_d)\ge c_1\mu\,t
\qquad\text{for }0<t\le r_4.
\end{equation}
By Corollary~\ref{cor:quadratic-flatness-consequences}, $\partial\Omega_w^+$ is a uniformly $C^{1,\sigma}$ graph in a neighborhood of \(0\). Then
\[
\operatorname{div}(B(x)\nabla W)=0,
\qquad c_0 I\le B(x)\le3C_0I
\quad\text{in }\Omega_w^+.
\]
Fix $R\in(0,\frac14)$ within the uniform graph
neighborhood and set $q=\frac R2e_d$.
In the initial choice of $E_0$, we also require
$E_0<\frac{\lambda_+R}{8}$. The flatness assumption ensures that
$\overline{B_{\frac{R}{8}}(q)}\subset\Omega_w^+\cap B_R$. By the gradient estimates in the proof of
Corollary~\ref{cor:quadratic-flatness-consequences}
and \(F\in C^{2,1}\),
\[
B=DA(\nabla w),\qquad
\|B\|_{C^{0,\sigma}
(\overline{\Omega_w^+\cap B_R})}\le C,
\]
where \(C\) is independent of \(w\) and \(\mu\).
Due to
$B_{\frac32}\cap\{x_d>\frac R4\}
\subset\Omega_w^+$, and 
a uniform Harnack inequality gives
\[
\inf_{\partial B_{\frac{R}{8}}(q)}W\ge c\mu,
\]
where  \(c>0\) is a uniform constant.

Let $h$ satisfy $\Div(B\nabla h)=0$ in \(D_R:=(\Omega_w^+\cap B_R)\setminus\overline{B_{\frac{R}{8}}(q)}\), $h=1$ on $\partial B_{\frac{R}{8}}(q)$ and $h=0$ on \(\partial (\Omega_w^+\cap B_R)\).
The comparison principle gives $W\ge c\mu h$ in $D_R$. It follows from
\(C^{1,\theta}\) estimates and the Hopf boundary lemma that there exists a constant \(c_h>0\) satisfies
\[
\partial_dh(0)\ge c_h.
\]

Next, we will prove that the $c_h$ has uniform positive lower bounded. Suppose not, we could choose
\(h_j\) such that \(\partial_dh_j(0)\to0\). By the compactness of the boundary graphs and coefficients, together with the uniform boundary \(C^{1,\theta}\)
estimates, we obtain, after flattening the graphs and
passing to a subsequence, \(h_j\to h_\infty\) in \(C^1\) up to the boundary near \(0\). Since the
inner boundary value is \(1\), we obtain
\[
h_\infty\ge0,\qquad
h_\infty\not\equiv0,\qquad
h_\infty(0)=0.
\]
The strong maximum principle and the Hopf boundary
point lemma therefore give
\[
0<\partial_dh_\infty(0)
=\lim_{j\to\infty}\partial_dh_j(0)=0,
\]
a contradiction.
The uniform boundary \(C^{1,\theta}\) estimate
then yields
\[
h(te_d)
\ge t\,\partial_dh(0)-Ct^{1+\theta}
\ge \frac{c_H}{2}\,t,
\qquad 0<t\le r_4,
\]
for some fixed $r_4\in\left(0,\frac{R}{8}\right)$. Combining these inequalities proves
\eqref{eq:maximal-gradient-persistence-boundary-propagation}.

Recall from \eqref{eq:qf-contraction} that \(q_2=\kappa_3r_6\).
Choose \(N\ge1\) so large that
\begin{equation}
\label{eq:maximal-gradient-persistence-N-choice}
C_1E_0\kappa_3^N
\le
\frac{c_1}{16}\lambda_+\eta,
\qquad
\frac{r_6^N}{2}\le r_4,
\end{equation}
where \(C_1\) is the constant in the final estimate.
Set \(E_N:=q_2^NE_0\) and choose
\begin{equation}
\label{eq:maximal-gradient-persistence-delta-choice}
0<\delta_0<
\min\left\{
\frac12\vartheta_1E_N,\,
E_N
\right\}.
\end{equation}

Next, we show that the axial estimate holds at every finite distance.

\textbf{Step 1.}
Define
\[
T_*:=
\sup\left\{
T>0:
te_d\in\Omega_v^+,\quad
\partial_dv(te_d)\ge\alpha(1-\eta)
\ \text{for every }0<t\le T
\right\}.
\]
By assumption, \(T_*\ge\frac12\). Suppose that \(T_*<+\infty\). Since \(v(0)=0\),
\[
v(T_*e_d)
=
\int_0^{T_*}\partial_dv(se_d)\,ds
\ge
\alpha(1-\eta)T_*>0.
\]
Thus \(T_*e_d\in\Omega_v^+\). 
By interior regularity and the definition of \(T_*\),
\begin{equation}
\label{eq:maximal-gradient-persistence-first-loss}
\partial_dv(T_*e_d)
=
\alpha(1-\eta).
\end{equation}

Set \(w(x):=\frac{v(T_*x)}{T_*}\). Then
\[
p_{w,+}(0)=\gamma e_d,
\qquad
\alpha(1-\delta_0)\le\gamma\le\alpha,
\]
and
\[
te_d\in\Omega_w^+,
\qquad
\partial_dw(te_d)\ge\alpha(1-\eta),
\qquad
0<t\le1,
\]
with equality at \(t=1\).

Therefore,
Lemma~\ref{lem:near-maximal-gradient-flatness} gives
\begin{equation}
\label{eq:maximal-gradient-persistence-flat}
\|w-H_{\alpha,e_d}\|_{L^\infty(B_2)}
\le E_0.
\end{equation}

Let \(W:=\alpha-\partial_dw\). The positive-phase gradient bound gives
\[
W\ge0
\qquad\text{in }\Omega_w^+,
\]
while
\eqref{eq:maximal-gradient-persistence-first-loss} gives \(W(e_d)=\alpha\eta\). 
Since \(w(0)=0\), integrating
\eqref{eq:maximal-gradient-persistence-boundary-propagation}
with \(\mu=\alpha\eta\) gives
\begin{equation}
\label{eq:maximal-gradient-persistence-quadratic-deficit}
w(te_d)
=\alpha t-\int_0^t W(se_d)\,ds
\leq\alpha t-\frac{c_1}{2}\alpha\eta t^2,
\qquad 0<t\leq r_4.
\end{equation}

\textbf{Step 2.}
Let \(\rho_j\) and \(E_j\) be as in
\eqref{eq:finite-N-scales} and set
\(M_0=0\), \(\nu_0=e_d\).
By \eqref{eq:quadratic-function-scaling} and
\eqref{eq:maximal-gradient-persistence-flat},
\[
\|w-V_{\alpha,M_0,\nu_0}\|_{L^\infty(B_1)}
=\|w-H_{\alpha,e_d}\|_{L^\infty(B_1)}
\leq E_0.
\]
Since $|\{w=0\}\cap B_2|=0$, Lemma~\ref{lem:one-phase-zero-density}
excludes one-phase free boundary points in $B_1$.
Hence
\[
w\in\mathscr P(B_1).
\]
Moreover, by Lemma~\ref{free-cd-visco},
$w$ is a viscosity solution of \eqref{free-probelm}.

Furthermore,
\[
p_{\frac{w(\rho_j\cdot)}{\rho_j},+}(0)
=
p_{w,+}(0),
\qquad
|p_{w,+}(0)|
=
\gamma
\ge
\alpha(1-\delta_0),
\]
and
\eqref{eq:maximal-gradient-persistence-delta-choice}
gives \(\delta_0<\frac12\vartheta_1E_N\). 
Thus \eqref{eq:finite-N-initial-calibration}
holds with \(\delta_1=\delta_0\).

Lemma~\ref{lem:finite-N-no-gradient-deficit} therefore excludes
alternative \textup{(QF1)} at every level
\(j=0,\ldots,N-1\). Hence the coefficient \(\alpha\) is preserved
through the first \(N\) quadratic steps. In particular, by
\eqref{eq:finite-N-flatness} -- 
\eqref{eq:finite-N-gradient-calibration}, there exists an admissible
pair \((M_N,\nu_N)\) such that
\begin{equation}
\label{eq:maximal-gradient-persistence-QF-terminal}
\left\|
\frac{w(\rho_N\cdot)}{\rho_N}
-
V_{\alpha,M_N,\nu_N}
\right\|_{L^\infty(B_1)}
\le E_N,
\qquad
\|M_N\|
\le
\delta_3\sqrt{E_N},
\end{equation}
and
\begin{equation*}
|p_{w,+}(0)-\alpha\nu_N|
\le
C_{13}\alpha E_N.
\end{equation*}

Together with
\[
p_{w,+}(0)=\gamma e_d,
\qquad
|\gamma-\alpha|
\le
\alpha\delta_0
\le
\alpha E_N,
\]
this yields
\begin{equation}
\label{eq:maximal-gradient-persistence-normal}
|\nu_N-e_d|
\le
CE_N.
\end{equation}

Since \(M_N\nu_N=0\), we have
\[
e_d^TM_Ne_d
=
(e_d-\nu_N)^TM_N(e_d-\nu_N).
\]
Hence, using
\eqref{eq:maximal-gradient-persistence-QF-terminal}
and
\eqref{eq:maximal-gradient-persistence-normal},
\begin{equation*}
|e_d^TM_Ne_d|
\le
CE_N^{\frac{5}{2}}.
\end{equation*}
Also,
\[
e_d\cdot\nu_N
=
1-\frac12|e_d-\nu_N|^2
\ge
1-CE_N^2.
\]
Therefore, after decreasing \(E_0\) if necessary,
\begin{equation}
\label{eq:maximal-gradient-persistence-reference-positive}
P_{M_N,\nu_N}(\frac{e_d}{2})
=
\frac12 e_d\cdot\nu_N
+
\frac18e_d^TM_Ne_d\ge
\frac12-CE_N^2-CE_N^{\frac{5}{2}}
>0.
\end{equation}

\textbf{Step 3.}
By
\eqref{eq:maximal-gradient-persistence-QF-terminal}
and
\eqref{eq:maximal-gradient-persistence-reference-positive}, we have
\[
\frac{w(\frac{\rho_Ne_d}{2})}{\rho_N}
\ge
\alpha P_{M_N,\nu_N}(\frac{e_d}{2})-E_N
\ge
\frac{\alpha}{2}-C_1E_N.
\]
By \eqref{eq:qf-contraction} and
\eqref{eq:finite-N-scales}, we obtain
\[
E_N
=
q_2^NE_0
=
E_0\kappa_3^N\rho_N.
\]
Thus
\[
w(\frac{\rho_Ne_d}{2})
\ge
\frac{\alpha\rho_N}{2}
-
C_1E_0\kappa_3^N\rho_N^2.
\]
Using
\eqref{eq:maximal-gradient-persistence-N-choice}
and \(\alpha\ge\lambda_+\), we obtain
\begin{equation*}
w(\frac{\rho_Ne_d}{2})
\ge
\frac{\alpha\rho_N}{2}
-
\frac{c_1}{16}\alpha\eta\rho_N^2.
\end{equation*}

On the other hand, \(\frac{\rho_N}{2}\le r_4\). Hence
\eqref{eq:maximal-gradient-persistence-quadratic-deficit},
with \(t=\frac{\rho_N}{2}\) gives
\begin{equation*}
w(\frac{\rho_Ne_d}{2})
\le
\frac{\alpha\rho_N}{2}
-
\frac{c_1}{8}\alpha\eta\rho_N^2.
\end{equation*}
Therefore \(T_*=+\infty\). Consequently,
\[
te_d\in\Omega_v^+,
\qquad
\partial_dv(te_d)\ge\alpha(1-\eta)
\qquad
\text{for every }t>0.
\]
This completes the proof.
\end{proof}

We first fix the constants \(\eta\) and \(\delta_0\) in
Lemma~\ref{lem:maximal-gradient-persistence}.
Then choose a function of the normalized family
in Lemma~\ref{lem:initial-reg-solution}, denoted by
\[
\widetilde u(x)=\frac{u(z+rQx)}{r},
\]
such that
\eqref{eq:initial-reg-solution-gradient-calibration}
and \eqref{eq:initial-reg-solution-axis-derivative}
hold with these constants. By
Lemma~\ref{lem:maximal-gradient-persistence}, we obtain
\[
te_d\in\Omega_{\widetilde u}^+,
\qquad
\partial_d\widetilde u(te_d)\ge\alpha(1-\eta)
\qquad\text{for every }t>0.
\]

This bound is not change under the first-order rescalings of
\(\widetilde u\) at the origin.
Thus Lemma~\ref{lem:near-maximal-gradient-flatness} gives
the initial flatness required to iterate
Proposition~\ref{prop:quadratic-flatness} in
Lemma~\ref{lem:quadratic-flatness-iteration}.
The coefficient preserving dichotomy is used only at
finitely many scales in the proof of
Lemma~\ref{lem:maximal-gradient-persistence}.

\begin{lemma}[Rigidity of the normalized minimizer]
\label{lem:normalized-solution-rigidity}
Let \(L_1>\lambda_+\) and let \(\eta,\delta_0\) be as in
Lemma~\ref{lem:maximal-gradient-persistence}.
Assume also that the hypotheses of
Lemma~\ref{lem:maximal-gradient-persistence}
hold for \(\widetilde u\) and \(\alpha=\sup_{\Omega_{\widetilde u}^+}
|\nabla\widetilde u|\). 
Then there exists
\(
\nu\in\mathbb S^{d-1}\)
 such that
\(
\widetilde u
=
H_{\alpha,\nu}\) in \(\mathbb R^d\).
\end{lemma}

\begin{proof}
Let \(E_0>0\) be the flatness level used in the choice of
\(\eta\) in Lemma~\ref{lem:maximal-gradient-persistence}. In
particular, \(E_0\) is small enough for
Proposition~\ref{prop:quadratic-flatness} and
Lemma~\ref{lem:quadratic-flatness-iteration}.

\textbf{Step 1.}
By Lemma~\ref{lem:maximal-gradient-persistence},
\[
te_d\in\Omega_{\widetilde u}^+,
\qquad
\partial_d\widetilde u(te_d)
\ge
\alpha(1-\eta)
\qquad
\text{for every }t>0.
\]
For \(R\ge1\), set
\[
\widetilde u_R(x)
:=
\frac{\widetilde u(Rx)}{R}.
\]
Then,
\[
te_d\in\Omega_{\widetilde u_R}^+,
\qquad
\partial_d\widetilde u_R(te_d)
=
\partial_d\widetilde u(Rte_d)
\ge
\alpha(1-\eta)
\]
for every \(0<t\le1\). Hence
Lemma~\ref{lem:near-maximal-gradient-flatness} gives
\begin{equation*}
\|\widetilde u_R-H_{\alpha,e_d}\|_{L^\infty(B_2)}
\le
E_0
\qquad
\text{for every }R\ge1.
\end{equation*}

\textbf{Step 2.}
Since \(H_{\alpha,e_d}=V_{\alpha,0,e_d}\), 
we may apply Lemma~\ref{lem:quadratic-flatness-iteration} to
\(\widetilde u_R\). For \(m\ge0\), set
\[
w_{R,m}(x)
:=
\frac{\widetilde u(Rr_5^m x)}
     {Rr_5^m},
\qquad
E_m:=q_1^mE_0.
\]
Then there exist \(\alpha_{R,m}\in[\lambda_+,L_*]\) and admissible pairs \((M_{R,m},\nu_{R,m})\)
such that
\begin{equation}
\label{eq:normalized-rigidity-qg}
\|w_{R,m}
-
V_{\alpha_{R,m},M_{R,m},\nu_{R,m}}
\|_{L^\infty(B_1)}
\le
E_m,
\end{equation}
and
\begin{equation*}
\|M_{R,m}\|
\le
\delta_2\sqrt{E_m}.
\end{equation*}
Here the coefficient \(\alpha_{R,m}\) is allowed to change with \(m\).

\textbf{Step 3.}
Fix \(L>1\). For \(R\ge L\), define
\[
m(R)
:=
\max\bigl\{
m\in\mathbb N_0:
Rr_5^m\ge L
\bigr\},
\qquad
s_R
:=
Rr_5^{m(R)}.
\]
By the definition of \(m(R)\),
\begin{equation*}
L
\le
s_R
<
\frac{L}{r_5},
\qquad
m(R)\to\infty
\quad\text{as }R\to\infty.
\end{equation*}
Using \eqref{eq:quadratic-function-scaling} and rescaling
\eqref{eq:normalized-rigidity-qg} back to the scale \(s_R\),
we obtain
\begin{equation}
\label{eq:normalized-rigidity-fixed-ball-error}
\left\|
\widetilde u
-
V_{
\alpha_{R,m(R)},
s_R^{-1}M_{R,m(R)},
\nu_{R,m(R)}
}
\right\|_{L^\infty(B_L)}
\le
\frac{L}{r_5}E_{m(R)}
\to 0,
\end{equation}
and
\begin{equation}
\label{eq:normalized-rigidity-physical-curvature}
\left\|
s_R^{-1}M_{R,m(R)}
\right\|
\le
\frac{\delta_2}{L}
\sqrt{E_{m(R)}}
\to 0.
\end{equation}

\textbf{Step 4.}
Since \(\alpha_{R,m(R)}\in[\lambda_+,L_*]\) and \(\nu_{R,m(R)}\in\mathbb S^{d-1}\),
we may choose a sequence \(R_k\to\infty\) such that
\[
\alpha_{R_k,m(R_k)}
\to
\alpha_L,
\qquad
\nu_{R_k,m(R_k)}
\to
\nu_L.
\]
Passing to the limit in
\eqref{eq:normalized-rigidity-fixed-ball-error} and using
\eqref{eq:normalized-rigidity-physical-curvature}, we obtain
\[
\widetilde u=H_{\alpha_L,\nu_L}
\qquad\text{in }B_L.
\]
Since \(e_d\in\Omega_{\widetilde u}^+\) by Step~1,
\[
\alpha_L\nu_L=\nabla\widetilde u(e_d)
\qquad\text{for every }L>1.
\]
Thus \(\alpha_L\) and \(\nu_L\) are independent of \(L\),
as is \(\beta(\alpha_L)\) by
\eqref{eq:beta-of-alpha-quadratic}.
Hence, for some \(\bar\alpha\in[\lambda_+,L_*]\)
and \(\bar\nu\in\mathbb S^{d-1}\),
\[
\widetilde u=H_{\bar\alpha,\bar\nu}
\qquad\text{in }\mathbb R^d.
\]
Since \(\alpha=\sup_{\Omega_{\widetilde u}^+}|\nabla\widetilde u|=\bar\alpha\), we conclude that
\[
\widetilde u=H_{\alpha,\bar\nu}
\qquad\text{in }\mathbb R^d.
\]
This completes the proof.
\end{proof}

We now prove Theorems~\ref{thm:classification-global-solutions}
and~\ref{thm:ref-inter}.

\begin{proof}[Proof of Theorem~\ref{thm:classification-global-solutions}]
For \(\alpha,\beta\) in \eqref{eq:maximal-phase-gradients},
Lemma~\ref{lem:maximal-phase-gradient-compatibility} and
\eqref{eq:beta-of-alpha-quadratic} give
\[
\lambda_+\le\alpha<\infty,\qquad
\lambda_-\le\beta=\beta(\alpha)<\infty .
\]

Fix \(L_1>\alpha\) and take \(\eta,\delta_0\) from
Lemma~\ref{lem:maximal-gradient-persistence}.
By Lemma~\ref{lem:initial-reg-solution}, choose a normalized minimizer
\(u_j(x)=r_j^{-1}u(z_j+r_jQ_jx)\) satisfying
\eqref{eq:classification-global-assumptions} and
\[
\begin{gathered}
p_{u_j,+}(0)=\gamma_j e_d,\qquad
\alpha(1-\delta_0)\le\gamma_j\le\alpha,\\
te_d\in\Omega_{u_j}^+,\qquad
\partial_d u_j(te_d)\ge\alpha(1-\eta)
\quad(0<t\le\tfrac12).
\end{gathered}
\]
Since \(Q_j\in SO(d)\) and
\(z_j+r_jQ_j\Omega_{u_j}^\pm=\Omega_u^\pm\),
\[
|\nabla u_j(x)|=|\nabla u(z_j+r_jQ_jx)|
\quad\Longrightarrow\quad
\sup_{\Omega_{u_j}^+}|\nabla u_j|=\alpha,\qquad
\sup_{\Omega_{u_j}^-}|\nabla u_j|=\beta .
\]

Lemma~\ref{lem:normalized-solution-rigidity} gives
\(u_j=H_{\alpha,\nu}\) in \(\mathbb R^d\) for some
\(\nu\in\mathbb S^{d-1}\). With \(e=Q_j\nu\),
\[
u(y)=r_jH_{\alpha,\nu}\!\left(\frac{Q_j^T(y-z_j)}{r_j}\right)
=H_{\alpha,e}(y-z_j)
\qquad(y\in\mathbb R^d).
\]
Since \(0\in\Gamma_{tp}(u)\) and \(\alpha,\beta>0\),
\[
0=u(0)=H_{\alpha,e}(-z_j)
\quad\Longrightarrow\quad z_j\cdot e=0
\quad\Longrightarrow\quad u=H_{\alpha,e}\text{ in }\mathbb R^d .
\]

We have completed the proof of the theorem. 
\end{proof}

\begin{proof}[Proof of Theorem~\ref{thm:ref-inter}]
By the assumption in Theorem~\ref{thm:ref-inter} at \(x_0\), choose \(r_k\downarrow0\)
with \(kr_k\to0\) and set \(u_k=u_{x_0,r_k}\) so that
\[
|B_k\cap\{u_k=0\}|
=r_k^{-d}|B_{kr_k}(x_0)\cap\{u=0\}|
\le k^{-1}.
\]
Thus \(|B\cap\{u_k=0\}|\to0\) for every fixed ball \(B\).
By Theorem~\ref{thm:lipschitz-regularity} and scaling, along a subsequence, one has
\[
u_k\to u_0
\quad\text{locally uniformly and weakly in }H^1_{\mathrm{loc}}(\mathbb R^d),
\qquad
u_0\in\operatorname{Lip}(\mathbb R^d).
\]

For \(0<q_*=\Lambda(\lambda_-^2)\le\Lambda(\lambda_+^2)\), we have for any $v \in K$
\[
J_{\mathrm{tp}}(v,B)+q_*|B\cap\{v=0\}|
=q_*|B|+\int_B
\bigl[F(|\nabla v|^2)+(\Lambda(\lambda_+^2)-q_*)\chi_{\{v>0\}}\bigr]\,dx.
\]
This means that \(u_k\) minimizes \(J_{\mathrm{tp}}\) in \((D-x_0)/r_k\). For \(w-u_0\in H^1_0(B)\), together with \eqref{eq:pure-compactness-upper} gives
\[
\begin{aligned}
J_{\mathrm{tp}}(u_0,B)+q_*|B\cap\{u_0=0\}|
&\le \liminf_{k\to\infty}
\bigl(J_{\mathrm{tp}}(u_k,B)+q_*|B\cap\{u_k=0\}|\bigr)\\
&\le \limsup_{k\to\infty}J_{\mathrm{tp}}(u_k,B)
\le J_{\mathrm{tp}}(w,B).
\end{aligned}
\]
Then \(u_0\) is a global minimizer, and
\(|B\cap\{u_0=0\}|=0\) for every ball \(B\).

Since \(0\in\Gamma_{\mathrm{tp}}(u_k)\), for \(R>0\), Lemma~\ref{non-deg-1}
and local uniform convergence lemma give
\[
u_0(0)=0,\qquad \sup_{B_R}u_0^\pm\ge\sqrt{c_\pm},
\qquad 0\in\Gamma_{\mathrm{tp}}(u_0),
\]
which together with Theorem~\ref{thm:classification-global-solutions} yields
\(u_0=H_{\alpha,e}\), \(\alpha\ge\lambda_+\).
For \(L_1>\alpha\), choose \(\varepsilon_1\) from Theorem~\ref{flat-reg}.
By convergence and the one-homogeneity of \(H_{\alpha,e}\), for \(k\) large, we have
\[
\frac{1}{r_k}
\|u-H_{\alpha,e}(\cdot-x_0)\|_{L^\infty(B_{r_k}(x_0))}
=\|u_k-H_{\alpha,e}\|_{L^\infty(B_1)}
\le\varepsilon_1.
\]
For one such \(k\), Theorem~\ref{flat-reg} and rescaling give
\(C^{1,\eta}\) graphs for \(\partial\Omega_u^\pm\) in
\(B_{r_k r_0}(x_0)\).

We have completed the proof of the theorem.
\end{proof}

\section{Auxiliary lemmas}
In this appendix, we state and prove several auxiliary lemmas used in the paper.

\begin{lemma}\label{asy-1}
Let $0\leq \psi\in C(\overline{B_1^+})$ with $\psi(0)=0$, and suppose that
$\mathcal Q\psi=0$ in
$B_1^+\cap\{\psi>0\}$ in the weak sense.
Assume that
\[
0\le\psi(x)\le M|x|
\quad\text{in }B_1^+
\]
for some $M>0$, and that every sequence of
first-order blow-ups at the origin has a
locally uniformly convergent subsequence in
$\overline{\mathbb R_+^d}$.

Suppose that either
\begin{enumerate}
\item[(i)]
$\psi=0$ on $B_1\cap\{x_d=0\}$ and
$\psi(x)\le Mx_d$ in $B_1^+$; or

\item[(ii)]
$B_1^+\subset\{\psi>0\}$.
\end{enumerate}
Then for some $\alpha\ge0$,
\[
\psi(x)=\alpha x_d+o(|x|)
\quad\text{as }x\to0,\quad
x\in\overline{B_1^+}.
\]
\end{lemma}

\begin{proof}
The proof follows the arguments in
\cite[Lemma A.1]{danielli_singular_2003}
and \cite[Lemma B.1]{fotouhi_minimization_2024}.
These arguments also apply to our quasilinear
operator.

Indeed, for any constant $l$,
the function $h(x)=l x_d$ satisfies
$\mathcal Qh=0$.
If $\psi$ and $h$ solve the equation
in the same open set, then 
\[
\operatorname{div}
\bigl(B(x)\nabla(\psi-h)\bigr)=0,
\]
where
\(
B(x)=\int_0^1
DA\bigl(\nabla h+
t(\nabla\psi-\nabla h)\bigr)\,dt\). 
By \eqref{ellptic-cd}, the matrix $B$
is uniformly elliptic, with constants
depending only on the structural assumptions.
Thus, the comparison and boundary barrier
arguments in \cite[Lemma A.1]{danielli_singular_2003}
and \cite[Lemma B.1]{fotouhi_minimization_2024} still apply. In case (i), comparison is applied in
$\{\psi>0\}$.
Since $\mathcal Q$ is not homogeneous, the
comparison functions are obtained by solving
the corresponding Dirichlet problems separately
for each comparison slope.
Odd reflection and the interior $C^{1,\alpha}$
estimate justify the uniform Hopf boundary
argument in the cited proofs.

In our applications, the required blow-up
compactness follows from the linear growth
at the contact point, the scaling property
of local minimizers, and
Lemma~\ref{BMO-holder}.

\end{proof}

\begin{lemma}
\label{lem:scaled-structure}
For $A>0 $, define \(F_A(t):=\frac{F(A^2t)}{A^2}\), and \(\Lambda_A(t):=2tF_A'(t)-F_A(t)=\frac{\Lambda(A^2t)}{A^2}\) for every \(t\ge 0\), where \(F \in C^{2,1}[0,+\infty)\) is convex on \((0,+\infty)\) and satisfies \eqref{F-condition} and \eqref{F-cd-2}.
Then the following properties hold.
\begin{enumerate}
\item[(i)] $F_A\in C^{2,1}[0,+\infty)$, 
\[
c_0\le F_A'(t)\le C_0, \quad \text{and} \quad 0\le F_A''(t)\le \frac{A^2C_0}{1+A^2t},\qquad t\ge 0.
\]
\item[(ii)] $a_{ij}^{(A)}$ satisfies 
\[
c_0|\xi|^2\le a_{ij}^{(A)}(p)\xi_i\xi_j\le 3C_0|\xi|^2,
\qquad p,\xi\in\mathbb R^d.
\]
\item[(iii)] $\Lambda_A$ is strictly increasing on $[0,+\infty)$, and \(t\Lambda_A'(t)\) is non-decreasing on $[0,+\infty)$.
\end{enumerate}
\end{lemma}

\begin{proof} 
A direct computation gives 
\[
    F'_A(t) = F'(A^2t), \qquad F''_A(t) = A^2F''(A^2t). 
\]
Hence \eqref{F-condition} and \(F \in C^{2,1}[0,+\infty)\) prove (i). The ellipticity in (ii) follows exactly as in \eqref{ellptic-cd}. Finally, 
 \[
     \Lambda'_A(t) = \Lambda'(A^2t), \qquad  t\Lambda'_A(t) = \begin{cases}\dfrac{B_{A\sqrt t}}{2A^2},&t>0,\\[0.5em]0,&t=0.\end{cases},
 \]
 so (iii) follows from the monotonicity assumptions on \(\Lambda\) and \(t\Lambda'(t)\).
\end{proof}

\begin{remark}\label{rmk:uniform-scaled-flatness}
Let \(L:=\lim_{t\to+\infty}F'(t)\).
Since \(\frac{\Lambda(t)}{t}\to L\), the monotonicity in
\eqref{F-cd-2} gives, for every \(\kappa>1\),
\[
F'(t)\leq\Lambda'(t)
\leq
\frac{\Lambda(\kappa t)-\Lambda(t)}{t\log\kappa}.
\]
Letting \(t\to+\infty\) and then \(\kappa\downarrow1\),
we obtain \(\Lambda'(t)\to L\), and hence 
\(tF''(t)=\frac{\Lambda'(t)-F'(t)}{2}\to0\). 
Consequently,
\[
F_A\to Lt
\qquad\text{in }C^2_{\mathrm{loc}}((0,+\infty)).
\]
Fix \(0<m<M\) and suppose that
\(m\leq\alpha,\beta\leq M\).
The preceding convergence gives uniform convergence
of the coefficients in the linearized equations
for such slopes.
In the proof of Lemma~\ref{lem-nonbranch}, the
positive-phase comparison functions touching from
below are small perturbations of the positive plane,
so their slopes are at least \(\frac{m}{2}\).
At a positive one-phase point, however, the viscosity
condition would give
\[
\frac{m}{2}
\leq |\nabla Q^+|
\leq \frac{\lambda_+}{A},
\]
which is impossible for sufficiently large \(A\).
The corresponding negative-phase contacts are
excluded similarly. The same argument excludes the one-phase contacts in the proof of Lemma~\ref{har-2}.
Thus the compactness proof gives constants
\(\varepsilon_2,\rho,C_6\) independent of \(A\).
These constants may depend on \(F\).
\end{remark}

\begin{lemma}[Flat transmission regularity]
\label{lem:frozen-flat-transmission-regularity}
Let \(0<\lambda\leq\Lambda<+\infty\) and
\(0<b_0\leq b_1<+\infty\). Define
\[
L_\pm w
:=A_\pm\Delta_{x'}w+N_\pm\partial_{dd}w,
\]
where
\[
\lambda\leq A_\pm,N_\pm\leq\Lambda,
\qquad
b_0\leq b_\pm\leq b_1.
\]

Suppose that \(w\in C^0(B_2)\) is a viscosity
solution of
\[
\left\{
\begin{aligned}
&L_+w=0 &&\text{in }B_2^+,\\
&L_-w=0 &&\text{in }B_2^-,\\
&w^+=w^- &&\text{on }B_2',\\
&b_+\partial_dw^+-b_-\partial_dw^-=0
&&\text{on }B_2'.
\end{aligned}
\right.
\]
Then, for every \(k\in\mathbb N\) and
\(\alpha\in(0,1)\), there exists
\(C=C(d,k,\alpha,\lambda,\Lambda,b_0,b_1)>0\)
such that
\begin{equation}
\label{eq:frozen-flat-transmission-Cka}
\sum_{\pm}
\|w\|_{C^{k,\alpha}(\overline{B_1^\pm})}
\leq C\|w\|_{L^2(B_2)}.
\end{equation}
\end{lemma}

\begin{proof}
Set
\[
\mathbb A_\pm
:=
\operatorname{diag}
\left(
\frac{b_\pm A_\pm}{N_\pm}I_{d-1},b_\pm
\right),
\qquad
\mathbb A(x)
:=
\mathbb A_+\chi_{\{x_d>0\}}
+\mathbb A_-\chi_{\{x_d<0\}}.
\]
Then
\[
\operatorname{div}(\mathbb A_\pm\nabla w)
=\frac{b_\pm}{N_\pm}L_\pm w=0
\quad\text{in }B_2^\pm,
\]
and the transmission condition becomes
\[
(\mathbb A_+\nabla w^+)\cdot e_d
=
(\mathbb A_-\nabla w^-)\cdot e_d
\quad\text{on }B_2'.
\]
Moreover,
\[
\frac{b_0\lambda}{\Lambda}|\xi|^2
\leq \mathbb A_\pm\xi\cdot\xi
\leq\frac{b_1\Lambda}{\lambda}|\xi|^2.
\]

Fix \(y_0\in B_2'\) and \(r>0\) such that
\(B_{2r}(y_0)\subset\subset B_2\).
Choose smooth functions \(g_j\) on
\(\partial B_{2r}(y_0)\) such that
\(g_j\to w\) uniformly, and let \(v_j\) be the weak
solution of
\[
\begin{cases}
\operatorname{div}(\mathbb A\nabla v_j)=0,
&\text{in }B_{2r}(y_0),\\
v_j=g_j,
&\text{on }\partial B_{2r}(y_0).
\end{cases}
\]
By \cite[Lemma~3.3]{zhuge_regularity_2021},
\(v_j\) is smooth up to the flat interface from
both sides. 
Moreover, the weak formulation gives
\[
b_+\partial_dv_j^+
=
b_-\partial_dv_j^-
\quad\text{on }B_{2r}(y_0)\cap\{x_d=0\}.
\]

For \(\delta>0\), set
\[
h=v_j+\|g_j-w\|_{L^\infty(\partial B_{2r}(y_0))}
+\delta(7-|x_d|-x_d^2).
\]
Then \(h>w\) on \(\partial B_{2r}(y_0)\), and
\[
L_\pm h=-2\delta N_\pm<0,
\qquad
b_+\partial_dh^+-b_-\partial_dh^-
=-\delta(b_++b_-)<0.
\]
Suppose that \(w-h\) attains a positive maximum
at \(x_0\in B_{2r}(y_0)\).
The strict differential inequalities imply
\(x_0\in\{x_d=0\}\).

Choose $C$ and then $K$ sufficiently large.
By the phasewise Taylor expansion of $h$, the polynomial
\[
P(x)={}w(x_0)
+\nabla_{x'}h(x_0)\cdot(x'-x_0')
+C|x'-x_0'|^2-Kx_d^2+\left(\partial_dh^+(x_0)
+\frac{\delta}{2}\right)x_d^+-\left(\partial_dh^-(x_0)
-\frac{\delta}{2}\right)x_d^-
\]
touches \(w\) strictly from above at \(x_0\).
Moreover,
\[
L_\pm P=2(d-1)CA_\pm-2KN_\pm<0,
\qquad
b_+\partial_dP^+(x_0)
-b_-\partial_dP^-(x_0)
=-\frac{\delta}{2}(b_++b_-)<0,
\]
which contradicts the viscosity transmission
condition. 
Thus \(w\leq h\).
Letting \(\delta\downarrow0\) and applying the
same argument to \(-w\) and \(-v_j\), we obtain
\[
\|v_j-w\|_{L^\infty(B_{2r}(y_0))}
\leq
\|g_j-w\|_{L^\infty(\partial B_{2r}(y_0))}
\to0.
\]

By Caccioppoli's inequality,
\[
\int_{B_r(y_0)}|\nabla v_j|^2dx
\leq\frac{C}{r^2}
\int_{B_{2r}(y_0)}|v_j|^2dx.
\]
Hence, after passing to a subsequence,
\[
v_j\rightharpoonup w
\quad\text{weakly in }H^1(B_r(y_0)).
\]
Passing to the limit in the weak formulation,
we obtain
\[
\int_{B_r(y_0)}
\mathbb A\nabla w\cdot\nabla\varphi\,dx=0
\qquad
\text{for every }\varphi\in C_c^\infty(B_r(y_0)).
\]
Since the ball was arbitrary, \(w\) is a weak solution of
\[
\operatorname{div}(\mathbb A\nabla w)=0
\quad\text{in }B_2.
\]
The desired estimate
\eqref{eq:frozen-flat-transmission-Cka}
then follows from
\cite[Lemma~3.3 and estimate~(3.4)]{zhuge_regularity_2021},
the interior estimates and a finite covering argument.
\end{proof}

\begin{remark}
    By translation, rescaling and a finite covering argument, Lemma \ref{lem:frozen-flat-transmission-regularity} implies that, for every fixed \(0<\rho<2, k\in \mathbbm{N}\) and \(\theta \in (0,1)\), 
    \[
      \sum_{\pm}
\|w\|_{C^{k,\theta}(\overline{B_{\rho}^\pm})}
\leq
C\|w\|_{L^2(B_2)},
    \]
where $C=C(d,k,\theta,\lambda,\Lambda,b_0,b_1,\rho)$    
\end{remark}

\

{\bf Data availability} Data sharing not applicable to this article as no datasets were generated or analyzed during the current study.

\

{\bf\Large Declarations}

\

{\bf Conflict of interest} All authors declare that they have no conflict of interest.

\

\end{document}